\documentclass[11pt]{amsart}

\RequirePackage[OT1]{fontenc}
\RequirePackage{amsthm,amsmath,mathrsfs}
\RequirePackage[numbers]{natbib}
\usepackage{xcolor}
\usepackage[colorlinks=true,linkcolor = blue, citecolor=blue, urlcolor=blue]{hyperref}
\usepackage[utf8]{inputenc}
\usepackage[letterpaper,hmargin=1.05in,top=0.925in,bottom=0.925in]{geometry}
\usepackage{nicefrac,amstext,amsfonts,amssymb,verbatim}
\IfFileExists{dsfont.sty}{\usepackage{dsfont}}{\newcommand{\mathds}{\mathbb}}
\IfFileExists{bbm.sty}{\usepackage{bbm}}{\newcommand{\mathbbm}{\mathbf}}
\usepackage{floatrow,rotating}
\usepackage{multicol}
\usepackage{multirow,tabularx,lscape}
\usepackage{booktabs}
\usepackage{comment}

 \newtheorem{thm}{Theorem}[section]
 \newtheorem{cor}[thm]{Corollary}
 \newtheorem{lem}[thm]{Lemma}
 \newtheorem{prop}[thm]{Proposition}

 \theoremstyle{definition}
 
 \newtheorem{rem}[thm]{Remark}
 
 \newtheorem{ass}[thm]{Assumption}

\numberwithin{equation}{section}

 \newcommand{\ind}{\mathbbm{1}}
 \newcommand{\R}{\mathds{R}}
 \newcommand{\Z}{\mathds{Z}}
 \newcommand{\C}{\mathds{C}}
 \newcommand{\E}{\mathds{E}}
 \newcommand{\N}{\mathds{N}}

 \newcommand{\rd}{\mathfrak{r}}
 \newcommand{\ad}{\mathfrak{a}}
 \newcommand{\bd}{\mathfrak{b}}
 \newcommand{\FF}{\mathcal{F}}

\newcommand{\dd}{\mathrm{d}}

\renewcommand{\P}{\mathbb{P}}
\newcommand{\cum}{\operatorname{cum}}

\newcommand{\Aone}{{\bf (A1)}}
\newcommand{\Atwo}{{\bf (A2)}}
\newcommand{\Athree}{{\bf (A3)}}
\newcommand{\Afour}{{\bf (A4)}}
\newcommand{\Afive}{{\bf (A5)}}
\newcommand{\Asix}{{\bf (A6)}}

\usepackage{epstopdf}
\newtheorem*{thmA}{Theorem A}
\newtheorem*{thmB}{Theorem B}
\newtheorem*{thmC}{Theorem C}

\newcommand{\dist}{\operatorname{dist}}
\newcommand{\XX}{\mathds{X}}

\title[Moderate deviations and optimal transport]
{Optimal Cram\'{e}r-type moderate deviation principles,
optimal transport and weak dependence}

\author{Moritz Jirak}
\email{moritz.jirak@univie.ac.at}


\date{}
\hypersetup{pdftitle={Optimal Cramer-type moderate deviation principles, optimal transport and weak dependence},pdfauthor={Moritz Jirak}}
\begin{document}

\begin{abstract}
We prove Cram\'{e}r-type moderate deviation theorems with the optimal relative error
$O((1+x^3)/\sqrt n)$ for partial sums of stationary, weakly dependent sequences, on the
whole scale from exponential moments down to finitely many moments. If $p>3$ moments
exist and the dependence coefficients decay polynomially with exponent $\ad>1/2$,
the bound holds for $0\leq x\leq c\sqrt{\log n}$ whenever
$c^2\leq(p-3)\wedge 2p(\ad-1/2)$, and both restrictions on $c$ are sharp.
Under exponential moment conditions we obtain regions of polynomial size and a
Cram\'{e}r expansion whose coefficients do not depend on $n$.
Secondly, for $p\geq3$ and $1\leq q\leq p-2$, we show that $S_n$ can be coupled with a
Gaussian random variable at bounded cost $|x-y|^q\log(e+|x-y|)$. This gives the optimal rate
$n^{-1/2}$ in the central limit theorem for all Wasserstein distances $\mathrm W_q$ under
the moment condition of the i.i.d.\ case. The logarithm cannot be improved, and for $q>2$ it
is new even for independent summands, where we also identify the limiting constants.
Our main application is the left random walk on $GL_d(\R)$. We show that the norm cocycle
has exponentially decaying dependence coefficients in $L^p$ as soon as the walk has a moment
of order $p$. As a consequence, all of the above results, as well as non-uniform
Berry--Esseen bounds, hold for products of random matrices under moment conditions as in
the i.i.d.\ case. Further applications include stochastic differential equations such as
the Langevin diffusion, functionals of linear processes and nonuniformly expanding
dynamical systems.
\end{abstract}
\maketitle

\section{Introduction}\label{sec:intro}

Let $(X_k)_{k\in\Z}$ be a stationary sequence of centered real-valued random variables
with partial sums $S_n=X_1+\ldots+X_n$ and long-run variance
$\sigma^2=\sum_{k\in\Z}\E X_0X_k>0$. Limit theorems such as the central limit theorem and the
Berry--Esseen bound control the \emph{absolute} error of the normal approximation of $S_n$.
For tail probabilities, which are small, the relevant quantity is the \emph{relative}
error. If the $X_k$ are independent, the theory initiated by Cram\'{e}r \cite{cramer:1938}
shows that, uniformly for $0\leq x\leq r_n$,
\begin{align}\label{intro:cramer}
 \P\big(S_n>x\sqrt{\sigma^2n}\big)
 =\big(1-\Phi(x)\big)\Big(1+O\Big(\frac{1+x^3}{\sqrt n}\Big)\Big),
\end{align}
with the analogous statement for the lower tail. Here $\Phi$ denotes the standard normal
distribution function and $\phi=\Phi'$ its density. How fast $r_n$ may grow depends on the
moments of $X_0$. If $\E e^{v|X_0|}<\infty$ for some $v>0$, one may take $r_n$ of order
$n^{1/6}$, whereas $r_n$ is of order $\sqrt{\log n}$ if only finitely many moments exist;
we refer to \cite{linnik:1960}, \cite{nagaev1979} and \cite{petrov_book_sums}. Results of
this kind are called Cram\'{e}r-type moderate deviation theorems. Besides their direct use
for tail probabilities, they are the main tool for quantile couplings in the spirit of
Koml\'{o}s, Major and Tusn\'{a}dy \cite{komlos_1974}, \cite{komlos_1976}.

A large part of the literature is devoted to extending \eqref{intro:cramer} to dependent
sequences. For martingales we refer to \cite{fan:grama:liu:cramer:2020:jtp},
\cite{fan:qui:man:shao:bernoulli:2019}, \cite{Grama:hausler:jtp:2006} and \cite{grama_1998};
in this generality an additional factor $\log n$ in the error is unavoidable, see
\cite{bolthausen:aop:1982}. Stein's method gives \eqref{intro:cramer} under local
dependence, see \cite{chen:aop:2013:cramer}, \cite{liu:aaop:2023:cramer} and \cite{raic:2007}.
The method of cumulants covers $m$-dependent and mixing sequences, see
\cite{Gorchakov:1996}, \cite{heinrich:ptrf:1982}, the monograph \cite{saulis:statu:book:1991}
and the survey \cite{doering:survey}. Further results under weak dependence, also for
self-normalized sums, can be found in \cite{shao:wu:aos:2016},
\cite{dedecker:moderate:deviation:2009}, \cite{fan:cramer:moderate:weak:dep:2019},
\cite{qui:shao:fan:grama:spa:20205124}, \cite{shao:aos:2022}, \cite{shao:survey:2013} and
\cite{wu_2008_moderate_dev}. Rate-optimal results of the form \eqref{intro:cramer} are,
however, rare. Those we are aware of require exponential moments together with exponential
decay of correlations: bounded, exponentially $\varphi$-mixing Markov chains
\cite[Theorem~4.4]{saulis:statu:book:1991}, and random walks on the general linear group
\cite{grama:spa:2021}, \cite{ion:hui:jems:2022}, \cite{grama:spa:2023}, where the spectral
gap of the transfer operator is available.

In this paper we establish \eqref{intro:cramer} for a large class of stationary sequences
whose dependence may decay at a polynomial rate only, in three moment regimes:
exponential, stretched exponential and polynomial. The case of finitely many moments is
the most delicate one, and here our conditions on the moments and on the decay of
dependence are both sharp. The same ideas lead to optimal bounds for transport distances
in the central limit theorem, and to a rather complete description of products of random
matrices under polynomial moment conditions. We now describe these three groups of results.

\subsection{Moderate deviations under weak dependence}

Let $(\varepsilon_k)_{k\in\Z}$ be i.i.d.\ random elements of some measurable space. We consider
stationary sequences of the form
\begin{align}\label{intro:bernoulli}
 X_k=g_k\big(\ldots,\varepsilon_{k+1},\varepsilon_k,\varepsilon_{k-1},\ldots\big),\qquad k\in\Z,
\end{align}
with measurable functions $g_k$. Following Wu \cite{wu_2005}, we measure dependence by
coupling. Let $X_k^{(l,')}$ be obtained from $X_k$ by replacing the innovations at distance
$l$ from $k$, that is $\varepsilon_{k-l}$ and $\varepsilon_{k+l}$, by independent copies, and put
\begin{align}\label{intro:theta}
 \theta_{l,p}=\sup_{k\in\Z}\big\|X_k-X_k^{(l,')}\big\|_p,\qquad
 \Theta_{\ad,p}=\|X_0\|_p+\sum_{k=1}^\infty k^{\ad}\sup_{l\geq k}\theta_{l,p}.
\end{align}
Thus $\Theta_{\ad,p}<\infty$ means that $\theta_{l,p}$ decays slightly faster than
$l^{-1-\ad}$. Conditions of this type are easy to verify for many time series models and,
by passing to two-sided representations as in \eqref{intro:bernoulli}, for many dynamical
systems. Our main result for finitely many moments is the following.

\begin{thmA}[Theorem~\ref{thm:cramer:weak:III}]
Suppose that $\Theta_{\ad,p}<\infty$ for some $p>3$ and $\ad>1/2$, and that $\sigma^2>0$.
Then \eqref{intro:cramer} and its analogue for the lower tail hold uniformly for
$0\leq x\leq c\sqrt{\log n}$, provided that
\begin{align*}
 c^2\leq(p-3)\wedge 2p(\ad-1/2).
\end{align*}
\end{thmA}

Both restrictions are sharp. The first one cannot be relaxed even for i.i.d.\ sequences
(Proposition~\ref{prop:window:sharp}); in fact Theorem~\ref{thm:cramer:weak:III} gives the
admissible range up to an additive constant in $x^2$. The second one is the price for the
polynomial decay of dependence and cannot be relaxed either
(Proposition~\ref{prop:cramer:coboundary}). In particular $\ad>1/2$ is needed for
every $c>0$, whereas $\ad=1/2$ is the threshold for the Berry--Esseen bound, see
\cite{jirak2022BJ:improve} and \cite{bernoulli:half}.

For lighter tails the admissible range is of polynomial size. If
$\E e^{v|X_0|^{\alpha_1}}<\infty$ and $\theta_{l,1}$ decays like $\varrho^{l^{\alpha_2}}$,
$\alpha_1,\alpha_2\in(0,1]$, then \eqref{intro:cramer} holds for
$0\leq x\leq c\,n^{1/(4d+2)}$ with $d=1/\alpha_1+1/\alpha_2-1$, and this exponent is optimal
(Theorem~\ref{thm:cramer:weak:II}). For $\alpha_1=\alpha_2=1$ this is the classical range
$n^{1/6}$. Finally, if the coupling differences have exponential moments but decay only
polynomially, say with exponent $\ad>1/2$ in the corresponding Orlicz norm, then
\eqref{intro:cramer} holds for $0\leq x\leq n^{1/6\wedge(\ad-1/2)}$. Beyond this range,
up to $x$ of order $n^{\ad/(4\vee(2\ad+2))}$, the ratio in \eqref{intro:cramer} is described
by a Cram\'{e}r polynomial whose coefficients are the limits of the normalized cumulants of
$S_n$ and hence do not depend on $n$ (Theorem~\ref{thm:cramer:weak:I}).

To illustrate the scope, let $f$ be a H\"{o}lder function and
$X_k=f(Y_k)-\E f(Y_k)$, where $Y_k=\sum_{i\geq0}a_i\varepsilon_{k-i}$ is a linear process
with $|a_i|\asymp i^{-1-a_0}$. The covariances of $(X_k)$ decay polynomially, and the
results above apply if $a_0$ is large enough, see Section~\ref{ex:banach:linear}.

\subsection{Optimal transport}

For a convex cost $\psi$ let $\mathrm W_\psi$ be the associated Wasserstein--Orlicz distance,
see \eqref{defn:wasser}; for $\psi(t)=t^q$ this is the usual Wasserstein distance $\mathrm W_q$.
Rates of convergence in the central limit theorem with respect to $\mathrm W_q$ have
received considerable attention, see \cite{Bobkov2017_wasser}, \cite{bonis:2020ptrf},
\cite{fang:koike:2023} and \cite{rio_2009} for independent summands, and \cite{cuny2017},
\cite{dedecker_minimal_distance_2009}, \cite{dedecker:merlevede:rio:2023:H:lebesgue},
\cite{hafouta2025edgeworth} and \cite{austern:edge:w:p:fields:2024} under dependence.
In the i.i.d.\ case the optimal rate $n^{-1/2}$ for $\mathrm W_q$ holds under $q+2$
moments, and for $q\geq2$ this moment condition is sharp. We show that the same is true
under the weakest possible decay of dependence, and that one can do slightly better
than $\mathrm W_q$. For $q\geq1$ and $\gamma\geq0$ put
$\Psi_{q,\gamma}(t)=t^q\log^\gamma(e+t)$, $t\geq0$.

\begin{thmB}[Theorem~\ref{thm:wasserstein:I}]
Suppose that $\Theta_{1/2,p}<\infty$ for some $p\geq3$, and that $\sigma^2>0$. Let
$(S_n,\sigma\sqrt n\,Z_n)$ be the quantile coupling of $S_n$ with a centered normal random
variable of variance $n\sigma^2$. Then, for every $1\leq q\leq p-2$,
\begin{align*}
 \sup_{n\geq1}\E\Psi_{q,1}\big(|S_n-\sigma\sqrt n\,Z_n|\big)<\infty,
 \qquad\text{and hence}\qquad
 \mathrm W_{\Psi_{q,1}}\big(S_n/\sqrt n,\sigma Z\big)\lesssim n^{-1/2}.
\end{align*}
\end{thmB}

In particular $\mathrm W_q(S_n/\sqrt n,\sigma Z)\lesssim n^{-1/2}$ whenever
$\Theta_{1/2,q+2}<\infty$, and the exponent $1/2$ cannot be lowered. The additional logarithm
at the endpoint $q=p-2$ was obtained by Rio \cite{rio:conditional:value:at:risk:2017} for
i.i.d.\ sequences and $1<q\leq2$. For $q>2$ it appears to be new even in the i.i.d.\ case.
It cannot be improved: multiplying the cost by any unbounded nondecreasing function may
result in an unbounded cost for every coupling
(Proposition~\ref{prop:wasserstein:log:sharp}). For independent summands we also determine
the limit of the optimal cost (Theorem~\ref{thm:wasserstein:constants}), extending
\cite{rio_2011}. In contrast to most of the literature, our proof does not match moments or
cumulants of higher order. Instead it relies on a non-uniform Berry--Esseen bound
\begin{align}\label{intro:non:uiform}
 \Big|\P\big(S_n\leq x\sqrt{n\sigma^2}\big)-\Phi(x)\Big|
 \leq\frac{C}{\sqrt n}\,\frac{1}{1+|x|^p},\qquad x\in\R,
\end{align}
in a refined form with an integrable remainder (Theorem~\ref{thm:non:uniform}). We
complement these results by a coupling in probability: under $\Theta_{1/2,3}<\infty$
one can construct $S_n$ and $Z_n$ such that $|S_n-\sigma\sqrt n\,Z_n|\leq C$ outside an
event of probability $O(n^{-1/2})$ (Theorem~\ref{thm:coupling:example:I}).

\subsection{Random walks on the general linear group}

Let $(\varepsilon_k)_{k\geq1}$ be i.i.d.\ random matrices in $GL_d(\R)$, $d\geq2$, with law
$\mu$, and $A_n=\varepsilon_n\cdots\varepsilon_1$. If $\mu$ is strongly irreducible and
proximal and has a moment of order two, then $\log\|A_nv\|$ satisfies the central limit
theorem for every unit vector $v$, see \cite{benoist2016}. Under an exponential moment the
spectral gap of the associated transfer operator yields very precise results, including
Cram\'{e}r-type expansions \cite{ion:hui:jems:2022}. Under polynomial moments
$\int\log^pN(g)\,\mu(\dd g)<\infty$, where $N(g)=\max\{\|g\|,\|g^{-1}\|\}$, much less is known,
and recent work has concentrated on the Berry--Esseen bound, see
\cite{shao:cai2026berryesseenboundsproductsrandom}, \cite{cuny:2023:aop} and
\cite{jirak2022BJ:improve}. In the present
framework the difficulty is the dependence of the increments
$\log\|A_kv\|-\log\|A_{k-1}v\|$ on the past: the best available estimate
\cite{cuny2017} gives polynomial decay of the coefficients $\theta_{l,q}$ only, and only
for $q$ considerably smaller than the number $p$ of moments. We show that this loss does
not occur.

\begin{thmC}[Proposition~\ref{prop:GL:dependence}, Theorems~\ref{thm:GL:cramer}--\ref{thm:GL:transport}]
Let $\mu$ be strongly irreducible and proximal with a moment of order $p\geq1$. Then the
increments of the norm cocycle satisfy $\theta_{l,p}\leq C\varrho^{\,l}$ for some
$\varrho<1$, uniformly in the starting direction. Consequently, if $\sigma^2>0$, the
following hold uniformly in the unit vector $v$, for $S_n=\log\|A_nv\|-\E\log\|A_nv\|$:
\begin{enumerate}
 \item[(a)] if $p>3$, then \eqref{intro:cramer} and its analogue for the lower tail hold
 for $0\leq x\leq\sqrt{(p-3)\log n}$, and the non-uniform bound \eqref{intro:non:uiform} holds;
 \item[(b)] if $p\geq3$, then the conclusions of Theorem B hold for every $1\leq q\leq p-2$.
\end{enumerate}
\end{thmC}

The proof of the dependence estimate combines a recent theorem of P\'{e}neau
\cite{peneau:2024}, which gives exponential contraction on the projective space without
any moment assumption, with a simple geometric argument that makes the size of the last
matrix irrelevant. Parts (a) and (b) are the moment conditions of the i.i.d.\ case. Under
exponential moments, a non-uniform bound and optimal rates for $\mathrm W_q$ were obtained
in \cite{hafouta2023nonuniform} and \cite{hafouta2025edgeworth}, respectively; for
polynomial moments these results appear to be new.
We also obtain \eqref{intro:cramer} for $0\leq x\leq c\,n^{\alpha/(4+2\alpha)}$ under the
stretched exponential moment $\int\exp(v\log^\alpha N(g))\,\mu(\dd g)<\infty$,
$\alpha\in(0,1]$, and we recover the Berry--Esseen bound with rate $n^{-1/2}$ under a third
moment, recently obtained in \cite{shao:cai2026berryesseenboundsproductsrandom} by a
different method.

\subsection{Further applications and comments on the proofs}

Section~\ref{sec:examples} contains further applications: diffusions satisfying a
dissipativity condition, such as the Langevin diffusion, and stochastic Hamiltonian
systems; H\"{o}lder functionals of Banach space valued linear processes, including the
doubling map $x\mapsto2x\bmod1$; and nonuniformly expanding dynamical systems with
polynomial or stretched exponential tails of the return times.

Our approach to \eqref{intro:cramer} is the conjugate method: after an exponential change of
measure (Esscher tilting) one needs a Berry--Esseen bound under the tilted measure, see
\cite{petrov_book_1995}. For dependent sequences, Berry--Esseen bounds are often obtained by
a conditioning argument that makes blocks of the sequence conditionally independent, see
\cite{cuny:2023:aop}, \cite{jirak_be_aop_2016}, \cite{jirak2022BJ:improve} and
\cite{jirak:tams:2021}. This does not combine well with tilting. We therefore proceed
differently. For low frequencies we compare the logarithms of the moment-generating
functions of successive $m$-dependent approximations, using a factorization due to
Heinrich \cite{heinrich:ptrf:1982}. For high frequencies we bound the characteristic
function under the original measure, where conditioning is harmless, and transfer the
bound to the tilted measure by means of Hadamard's three-lines theorem
(Lemma~\ref{lem:higher:fourier}). To pass from the $m$-dependent approximation to $S_n$
without losing the relative error, we use a concentration bound for intervals of random
length (Lemma~\ref{lem:randomized:concentration}). This bound is also the main tool for the
non-uniform Berry--Esseen bound, from which the transport results follow via the quantile
coupling.

\subsection{Organization}

Section~\ref{sec:main} contains the setting and the main results. Section~\ref{ex:matrices:regular} is devoted to products of random matrices and
Section~\ref{sec:examples} to further applications. The main results are proved in
Section~\ref{sec:proofs:main}, and the results of Sections~\ref{ex:matrices:regular} and~\ref{sec:examples} in Section~\ref{sec:proofs:ex}. Appendices~\ref{sec:appendix}--\ref{sec:appendix:heinrich} collect tail bounds, variance estimates and
the comparison of moment-generating functions. The use of AI in preparing the manuscript
is described in Section~\ref{sec:ai}.

\section{Main results}\label{sec:main}

{\bf Notation and conventions:} We assume throughout this work that underlying probability spaces are rich enough. For a random variable $X$, we write $\E X$ for its expectation and, for $p>0$, set $\|X\|_p=\big(\E|X|^p\big)^{1/p}$.
For $p\geq1$, this is the usual $L^p$-norm. In addition, $\lesssim$, $\gtrsim$, ($\asymp$) denote (two-sided) inequalities involving a multiplicative constant. For $a,b \in \R$, we put $a \vee b = \max\{a,b\}$, $a \wedge b = \min\{a,b\}$ and $(a)_+ = a \vee 0$. We set $\sum_{i = a}^b (\cdot) = 0$ if $a>b$. We separate distinct indices by commas. For two random variables $X,Y$, we write $X \stackrel{d}{=} Y$ for equality in distribution. For a set $\mathcal{I}$, we denote by $|\mathcal{I}|$ its cardinality. Next, we introduce the Orlicz norm as follows: Let $\psi: [0,\infty) \to [0,\infty)$ be a nonzero convex and increasing function with $\psi(0) = 0$. The $\psi$-Orlicz norm of $X$ is then defined as
\begin{align}\label{defn:orlicz}
\|X\|_{\psi} = \inf\big\{t > 0:\, \E \psi\big(|X|/t\big) \leq 1 \big\},
\end{align}
see \cite{orlicz:book:1961} for more details on Orlicz spaces.

Over the last few decades, many different ways to define and quantify weak dependence have been proposed in the literature, see for instance \cite{bradley_book_vol1}, \cite{doukhan_2007_book} or \cite{wu_2005}. Our viewpoint is the following. Let $(\varepsilon_k)_{k \in \Z}$ be a sequence of independent and identically distributed random variables taking values in some measurable space, and denote by $\mathcal{E}_k = \sigma( \varepsilon_j, \, j \leq k)$ the corresponding (product) $\sigma$-algebra.
We consider a stationary sequence of real-valued random variables
$(X_k)_{k\in\Z}$ having the representation
\begin{align}\label{eq_structure_condition}
 X_k=g_k\bigl(\ldots,\varepsilon_{k+1},\varepsilon_k,\varepsilon_{k-1},\ldots\bigr),
 \quad k\in\Z,
\end{align}
for some measurable functions $g_k$. In the causal case $X_k$ is
$\mathcal E_k$-measurable and $g_k$ only depends on the innovations
$\varepsilon_k,\varepsilon_{k-1},\ldots$. Whether a stationary process has such
a causal representation (e.g.\ \cite{emery_schachermayer_2001}, \cite{vershik_doc_transl}),
and whether one can take $g_k=g$ (e.g.\ \cite{feldman_rudolph_1998}),
are two well-known questions. For $X_1,\ldots,X_n$ a causal representation
is always possible, see \cite{rosenblatt:book}, \cite{rueschendorf_valk_1993}.
Our conditions concern the dependence coefficients of the given representation.
For a fixed initial state we refer to Section~\ref{ex:matrices:regular}.

Following \cite{wu_2005}, let $(\varepsilon_i')_{i\in\Z}$ be an independent
copy of $(\varepsilon_i)_{i\in\Z}$. For $l\in\N$, $k\in\Z$, put
\begin{align}\label{defn:Xk:prime}
 X_k^{(l,')}&=g_k\big(\ldots,\widetilde\varepsilon_{k+1},
              \widetilde\varepsilon_k,\widetilde\varepsilon_{k-1},\ldots\big),
 \qquad
 \widetilde\varepsilon_i=
 \begin{cases}
  \varepsilon_i',& |k-i|=l,\\
  \varepsilon_i,& |k-i|\ne l .
 \end{cases}
\end{align}
Thus we replace exactly the innovations at distance $l$ from $k$.
In the causal case only $\varepsilon_{k-l}$ needs to be replaced.

Given an Orlicz norm $\|\cdot\|_{\psi}$, we then measure weak dependence in terms of the distance
\begin{align}\label{defn:dep:measure:general}
\theta_{l,\psi} = \sup_{k \in \Z}\big\|X_k - X_k^{(l,')}\big\|_{\psi}, \quad l \in \N.
\end{align}
For $\psi(x)=x^p$, $p\geq1$, we write $\theta_{l,p}$ and use $\theta_{0,p}=\|X_0\|_p$ for centered stationary variables, and for $\psi_1(x)=e^x-1$ we write $\theta_{l,\psi_1}$.
Observe that if the functions $g_k$ satisfy $g_k = g$, that is, they do not depend on $k$, the above simplifies to
\begin{align}\label{defn:dep:measure:bernoulli}
\theta_{l,\psi} = \big\|{X}_{l} - {X}_{l}^{\prime}\big\|_{\psi}, \quad \text{with $X_l' = X_l^{(l,')}$ for $l \in \N$.}
\end{align}
In this case, the process $(X_k)_{k \in \Z}$ is typically referred to as a (time-homogeneous) Bernoulli-shift process.

In the sequel, we require a certain minimal amount of polynomial decay for $\theta_{l,\psi}$ as $l$ increases, and express this as
\begin{align}\label{defn:Theta}
\Theta_{\ad,\psi} = \big\|X_0\big\|_{\psi} +  \sum_{k = 1}^{\infty} k^{\ad} \sup_{l \geq k}\theta_{l,\psi}, \quad \ad \geq 0.
\end{align}

Measuring (weak) dependence in terms of \eqref{defn:Theta}, that is, demanding $\Theta_{\ad,\psi} < \infty$, is fairly general, easy to verify in many prominent cases, and has a long history going back at least to \cite{billingsley_1968}, \cite{ibraginov_1966}; we refer to Section~\ref{sec:examples} for a brief account and some references. Random walks on the general linear group, our main application, are treated in Section~\ref{ex:matrices:regular}. On the other hand, from a dynamical systems point of view, it is sometimes not so obvious how to control $\theta_{l,\psi}$ and validate sufficiently fast decay as $l$ increases. However, as was recently demonstrated in a series of works (cf.\ \cite{cuny_dedecker_korepanov_merlevede_2019}, \cite{cuny_quickly_2020}, \cite{korepanov2018}), it turns out that in many cases, passing to two-sided versions resolves this difficulty and allows one to transfer the concepts. This enables us to apply our results also to many slowly or quickly mixing systems, such as Gibbs--Markov maps, examples of intermittent maps, nonuniformly hyperbolic maps and many more; we refer to Section~\ref{ex:dyn:mixing} for more details. Lastly, let us mention that our setup can also be extended to random fields in the spirit of \cite{volny:wu:spa:2013}, but this will be presented elsewhere.

\subsection{Cram\'{e}r-type moderate deviation principles}\label{sec:main:cmdp}

In this section, we present and discuss Cram\'{e}r-type moderate deviation results subject to varying conditions, depending on the decay of the weak dependence coefficients $\theta_{k,\psi}$ and the underlying moments. Recall that $\psi_1(x) = e^x-1$. Our first set of conditions is the following.

\begin{ass}\label{ass_dependence_main_I}
For $\ad \geq 0$ (specified in the results), $(X_k)_{k\in \Z}$ is stationary and satisfies
\begin{enumerate}
\item[\Aone]\label{A1} $\E X_k = 0$,
\item[\Atwo]\label{A2} $\Theta_{\ad,\psi_1}<\infty$, with $\Theta$ as in \eqref{defn:Theta}.
\end{enumerate}
\end{ass}

\begin{rem}\label{rem:ass:I:ass:III:relation}
Note that for $\ad \geq 0$, \hyperref[A2]{\Atwo} implies that for some $v > 0$ and $C > 0$, we have
\begin{align*}
\E e^{v l^{\bd}|X_k - X_k^{(l,')}|} \leq C, \quad  l \in \N, \, k \in \Z,
\end{align*}
for $\bd \leq \ad + 1$. Moreover, \hyperref[A2]{\Atwo} also implies $\Theta_{\ad,p} < \infty$ for any (fixed) $p \geq 1$.

Indeed, summing over $\lceil l/2\rceil\leq j\leq l$ in \eqref{defn:Theta} gives
$l^{1+\ad}\theta_{l,\psi_1}\lesssim\Theta_{\ad,\psi_1}$, so that one may take
$C=2$ for $v$ sufficiently small. For the second assertion, use
$t^p\leq(p/e)^p e^t$ with $t=|X|/b$, $b>\|X\|_{\psi_1}$.
Taking expectations and letting $b$ decrease to $\|X\|_{\psi_1}$ yields
$\|X\|_p\leq2p\|X\|_{\psi_1}$.

\end{rem}

Recall the notation $S_n = X_1 + \ldots + X_n$, $\sigma^2 = \sum_{k \in \Z} \E X_0 X_k$, and let
\begin{align}\label{defn:Fn}
F_n\big(x\big) = \P\big(S_{n} \leq x \sqrt{\sigma^2 n}\big),
\end{align}
which we will frequently use in the sequel. Our first main result is the following Cram\'{e}r-type moderate deviation bound.

\begin{thm}\label{thm:cramer:weak:I}
Grant Assumption~\ref{ass_dependence_main_I} with $\ad>1/2$, and suppose that $\sigma^2>0$. Put
\begin{align}\label{eq:thm:cramer:weak:I:beta}
 \beta_{\ad}=\frac{2\ad}{D},\qquad
 \gamma_{\ad}=\frac16\wedge\big(\ad-\tfrac12\big),\qquad D=4\vee(2\ad+2).
\end{align}
Then, for every fixed $C_0>0$, uniformly for $0\leq x\leq C_0 n^{\beta_{\ad}/2}$,
\begin{align}\label{eq:corrected:I}
 \frac{1-F_n(x)}{1-\Phi(x)}
 &=e^{nP(x/\sqrt n)}\Big[1+O\Big(\frac{1+x}{\sqrt n}\Big)
                  +o\Big(\frac{x^D}{n^\ad}\Big)\Big],\nonumber\\
 \frac{F_n(-x)}{\Phi(-x)}
 &=e^{nP(-x/\sqrt n)}\Big[1+O\Big(\frac{1+x}{\sqrt n}\Big)
                  +o\Big(\frac{x^D}{n^\ad}\Big)\Big],
\end{align}
where the polynomial $P$ is given in \eqref{eq:polynomial} below.
Moreover, for every fixed $C_0>0$, uniformly for $0\leq x\leq C_0 n^{\gamma_{\ad}}$,
\begin{align}\label{eq:optimal:I}
 \frac{1-F_n(x)}{1-\Phi(x)}&=1+O\Big(\frac{1+x^3}{\sqrt n}\Big),\nonumber\\
 \frac{F_n(-x)}{\Phi(-x)}&=1+O\Big(\frac{1+x^3}{\sqrt n}\Big).
\end{align}
In particular, if $\ad\geq2/3$, both ratios in \eqref{eq:optimal:I} tend to one
uniformly for $0\leq x\leq r_n$ whenever $r_n=o(n^{1/6})$.
\end{thm}

To describe $P$, put $k_*=\lfloor2\ad+2\rfloor$. We shall show in
Section~\ref{sec:proof:cumulants:and:moments} that the limits
\begin{align*}
 \kappa_j=\lim_{n\to\infty}n^{-1}\cum_j(S_n),\qquad 2\leq j\leq k_*,
\end{align*}
exist, where $\cum_j(S_n)$ denotes the $j$th cumulant of $S_n$.
In particular $\kappa_2=\sigma^2$. Let
\begin{align*}
 K_*(z)=\sum_{j=2}^{k_*}\frac{\kappa_j}{j!}z^j,\qquad
 K_*'(h_*(t))=\sigma t,\qquad h_*(0)=0.
\end{align*}
Since $K_*''(0)=\sigma^2>0$, the last two relations determine $h_*$
uniquely in a neighborhood of zero. Denote by $P$ the Taylor polynomial
of order $k_*$ at zero given by
\begin{align}\label{eq:polynomial}
 t^2/2+K_*(h_*(t))-\sigma th_*(t)=P(t)+O(t^{k_*+1}).
\end{align}
The derivative of the left-hand side is $t-\sigma h_*(t)$.
Successive differentiation of $K_*'(h_*(t))=\sigma t$ thus gives
\begin{align*}
 P(t)&=\frac{\kappa_3}{6\sigma^3}t^3,
 &&1/2<\ad<1,\\
 P(t)&=\frac{\kappa_3}{6\sigma^3}t^3+
 \Big(\frac{\kappa_4}{24\sigma^4}-\frac{\kappa_3^2}{8\sigma^6}\Big)t^4+O(t^5),
 &&\ad\geq1.
\end{align*}
In particular, the coefficients do not depend on $n$. The last remainder in
\eqref{eq:corrected:I} is bounded in absolute value by $\delta_n x^D n^{-\ad}$
for some $\delta_n\to0$. In neither region can we replace $C_0$ by an arbitrary
sequence tending to infinity.

\begin{prop}\label{prop:exp:I:sharp}
Fix $\ad>1/2$, put $D=4\vee(2\ad+2)$ and let $w_n\to\infty$.
There exists a symmetric stationary causal process satisfying
Assumption~\ref{ass_dependence_main_I} with $\sigma^2>0$ such that
for no fixed polynomial $P(t)=O(t^3)$ as $t\to0$ do both relations
\begin{align*}
 1-F_n(x)&\asymp(1-\Phi(x))\exp\big(nP(x/\sqrt n)\big),\\
 F_n(-x)&\asymp\Phi(-x)\exp\big(nP(-x/\sqrt n)\big)
\end{align*}
hold uniformly for $0\leq x\leq w_n n^{\ad/D}$.
For $\ad\geq1$ one may take $X_k$ bounded.

Moreover, for every $\ad>1/2$ there is a process satisfying the
hypotheses of Theorem~\ref{thm:cramer:weak:I} for which
\eqref{eq:optimal:I} fails to hold uniformly on
$0\leq x\leq w_n n^{\gamma_{\ad}}$.
\end{prop}

Observe that $\beta_{\ad}\geq2\gamma_{\ad}$ and that $\beta_{\ad}/2\to1/2$
as $\ad\to\infty$. The weak dependence condition $\ad>1/2$ also suffices
for uniform Berry--Esseen bounds, see \cite{jirak2022BJ:improve}.
Indeed, Theorem~\ref{thm:cramer:weak:I} gives the following corollary.

\begin{cor}\label{cor:thm:1:BE}
Grant Assumption~\ref{ass_dependence_main_I} with $\ad>1/2$, and suppose that $\sigma^2>0$. Then
\begin{align*}
\sup_{x \in \R}\big|F_n(x) - \Phi(x)\big| = O\big(n^{-1/2}\big).
\end{align*}
\end{cor}

Recently, the results of \cite{jirak2022BJ:improve} were extended to the case $\ad = 1/2$ in \cite{bernoulli:half}. For $\ad < 1/2$, this is impossible, see \cite{jirak2022BJ:improve} and \cite{bernoulli:half}.

As a next step, we relax the conditions on the underlying moments by demanding a stronger decay in dependence.

\begin{ass}\label{ass_dependence_main_II}
For $v > 0$ and $\alpha_1,\alpha_2 \in (0,1]$, $(X_k)_{k\in \Z}$ is stationary and satisfies
\begin{enumerate}
\item[\Athree]\label{A3} $\E e^{v|X_k|^{\alpha_1}} < \infty$, $\E X_k = 0$,
\item[\Afour]\label{A4} $\E |X_k - X_k^{(l,')}| \leq C \varrho^{l^{\alpha_2}}$, $0 < \varrho < 1$ for $l \in \N$, $k \in \Z$, $C > 0$.
\end{enumerate}
\end{ass}

Thus $\alpha_1$ measures the tails of $X_k$ and $\alpha_2$ the decay of dependence.
Both enter the result only through
\begin{align}\label{eq:defn:d}
 d=\frac1{\alpha_1}+\frac1{\alpha_2}-1\geq1 .
\end{align}

\begin{thm}\label{thm:cramer:weak:II}
Grant Assumption~\ref{ass_dependence_main_II}, and suppose that $\sigma^2>0$.
Then, for some $c_*>0$, \eqref{eq:optimal:I} holds uniformly for
$0\leq x\leq c_* n^{1/(4d+2)}$, with $d$ as in \eqref{eq:defn:d}.
\end{thm}

For $\alpha_1=\alpha_2=1$ we obtain the classical range $n^{1/6}$, and for
$\alpha_1=\alpha_2=\alpha$ the range $n^{\alpha/(8-2\alpha)}$. If the dependence
decays exponentially, that is $\alpha_2=1$, the range is $n^{\alpha_1/(4+2\alpha_1)}$.
The exponent $1/(4d+2)$ is optimal for every choice of $\alpha_1,\alpha_2$.

\begin{prop}\label{prop:exp:II:sharp}
For each $\alpha_1,\alpha_2\in(0,1]$ there is a stationary causal
process satisfying Assumption~\ref{ass_dependence_main_II}
with $\sigma^2>0$ such that, for every sufficiently large fixed $C$,
\begin{align*}
 \frac{1-F_n(x_n)}{1-\Phi(x_n)}\longrightarrow\infty,\qquad
 x_n=Cn^{1/(4d+2)},\qquad d=\frac1{\alpha_1}+\frac1{\alpha_2}-1 .
\end{align*}
In particular, for $\alpha_1=\alpha_2=\alpha$ we have
$x_n=Cn^{\alpha/(8-2\alpha)}$.
\end{prop}

Next, we discuss Cram\'{e}r-type moderate deviation bounds if only $p$ moments exist. To this end, we formulate the following conditions.

\begin{ass}\label{ass_dependence_main_III}
For $\ad \geq 0$, $p \geq 2$, $(X_k)_{k\in \Z}$ is stationary and satisfies
\begin{enumerate}
\item[\Afive]\label{A5} $\E X_k = 0$,
\item[\Asix]\label{A6} $\Theta_{\ad,p}<\infty$, with $\Theta$ as in \eqref{defn:Theta} for the $L^p$ norm.
\end{enumerate}
\end{ass}

Both $\ad$ and $p$ will be specified in the various results, including technical (preliminary) statements. A key result in the sequel is the following.

\begin{thm}\label{thm:cramer:weak:III}
Let $p>3$. Grant Assumption~\ref{ass_dependence_main_III} with $\ad>1/2$,
and suppose that $\sigma^2>0$. Let $\mathrm c_x>0$ satisfy
\begin{align}\label{eq:region:expansion}
 \mathrm c_x^2\leq(p-3)\wedge\big(2p(\ad-1/2)\big).
\end{align}
Then, uniformly for $0\leq x\leq\mathrm c_x\sqrt{\log n}$, \eqref{eq:optimal:I}
holds. More precisely, for any fixed $C_0>0$, the same bounds hold uniformly
for $x\geq0$ satisfying both inequalities
\begin{align}\label{eq:thm:cramer:weak:III:cx}
 x^2&\leq(p-3)\log n+(p+2)\log\log n+C_0,\nonumber\\
 x^2&\leq2p(\ad-1/2)\log n+(2p-1)\log\log n+C_0.
\end{align}
In either case, one may replace $\sigma\sqrt n$ in \eqref{defn:Fn}
by $(\E S_n^2)^{1/2}$.
\end{thm}

For a prescribed $c>0$, \eqref{eq:region:expansion} with $\mathrm c_x=c$
amounts to
\begin{align*}
 p\geq3+c^2,\qquad \ad\geq1/2+c^2/(2p).
\end{align*}
Both conditions on $p$ and $\ad$ for this choice of $c$ are sharp, as the following
two propositions show. Even in the i.i.d.\ case the first upper bound in
\eqref{eq:thm:cramer:weak:III:cx} cannot be increased by any sequence tending to infinity.

\begin{prop}\label{prop:window:sharp}
Let $p>3$ and $u_n\to\infty$. There exist centered symmetric i.i.d.\
random variables with $\E|X_1|^p<\infty$ and $\sigma^2=\E X_1^2>0$
for which the upper-tail estimate of Theorem~\ref{thm:cramer:weak:III}
fails to hold uniformly on
\begin{align*}
 0\leq x^2\leq(p-3)\log n+(p+2)\log\log n+u_n,\qquad x\geq0 .
\end{align*}
\end{prop}

As regards the second condition, see also \cite[Proposition~3.5]{bernoulli:half}.

\begin{prop}\label{prop:cramer:coboundary}
Let $p\geq3$, $c>0$ and $0\leq\ad<1/2+c^2/(2p)$. There exists a
centered stationary causal process with $\Theta_{\ad,p}<\infty$,
$\sigma^2=1$, $\E S_n^2=n+O(\sqrt n)$ and $|\E S_n^3|=O(n)$ such
that, for some $\eta>0$ and all sufficiently large dyadic $n$,
\begin{align}\label{eq:cramer:coboundary:lower}
 \P(S_n>v_n x_n)-(1-\Phi(x_n))
 \gtrsim n^{\eta-1/2}\phi(x_n),\qquad x_n=c\sqrt{\log n}.
\end{align}
This holds for both $v_n=\sqrt n$ and $v_n=(\E S_n^2)^{1/2}$.
\end{prop}

For $x_n=c\sqrt{\log n}$, $\phi(x_n)/(1-\Phi(x_n))\asymp x_n$, so
\eqref{eq:cramer:coboundary:lower} gives a relative error which, divided by
$(1+x_n^3)/\sqrt n$, grows at least as fast as $n^\eta/\log n$.

Next, observe that when $\ad\geq1-3/(2p)$, Theorem~\ref{thm:cramer:weak:III} permits
$\mathrm c_x=\sqrt{p-3}$. For comparison, in the i.i.d.\ case one cannot in general
go beyond $\mathrm c_x<\sqrt{p-2}$ even if one only asks for
\begin{align*}
1-F_n(x)=\big(1-\Phi(x)\big)\big(1+o(1)\big).
\end{align*}
For further details, see Theorem 1.9 in \cite{nagaev1979} and the accompanying discussion.

\subsection{Non-uniform Berry--Esseen bounds}

In the literature, several methods have emerged to establish non-uniform Berry--Esseen type bounds if the number of existing moments is only finite. A prominent method is by means of weighted Fourier transforms (cf.\ \cite{petrov_book_sums}), which has also recently been employed in \cite{hafouta2023nonuniform} to deal with some dynamical systems. Other ideas are based on Stein's method (e.g.\ \cite{chen_2004_aop}, \cite{chen_book_stein_2011}) or Cram\'{e}r-type moderate deviation bounds (see \cite{nagaev:1965}, \cite{petrov_book_sums}), which appears to be among the earliest approaches. Regarding advancements concerning absolute constants and further refined (Fourier-based) techniques, see \cite{PINELIS2017103}.

For the transport problem below we need a more precise estimate of
the error in \eqref{intro:non:uiform}. As in the introduction,
for $q\geq1$ and $\gamma\geq0$ we write
$\Psi_{q,\gamma}(t)=t^q\log^\gamma(e+t)$, $t\geq0$.

\begin{thm}\label{thm:non:uniform}
Let $3\leq r\leq p$, $r>p-2$ and $\delta\geq0$. Suppose that
$(X_k)_{k\in\Z}$ is centered and stationary, $\sigma^2>0$ and,
with $\Psi=\Psi_{p,\delta}$,
\begin{align}\label{eq:nonuniform:condition}
 \Theta_{1/2,r}<\infty,\qquad
 \|X_0\|_\Psi+\sum_{l\geq1}l^{1/2-1/p}\log^{\delta/p}(e+l)
            \sup_{i\geq l}\theta_{i,\Psi}<\infty.
\end{align}
Then there exists a nonincreasing function $B:(0,\infty)\to[0,\infty)$
such that for every $0<d<1-1/r$ and $v=\sigma\sqrt n$,
\begin{align}
 |F_n(x)-\Phi(x)|
 &\leq C_d\big(n^{-1/2}e^{-dx^2/2}+nB(v|x|)\big),\qquad |x|\geq1,
 \notag\\
 &\int_0^\infty t^{p-1}\log^\delta(e+t)B(t)\,\dd t<\infty.
 \label{eq:nonuniform:main}
\end{align}
In particular, for all $x\in\R$ and $n\geq1$,
\begin{align*}
 |F_n(x)-\Phi(x)|\leq\frac{C}{\sqrt n}\frac{1}{1+|x|^p}.
\end{align*}
\end{thm}

For $\delta=0$, the second condition in \eqref{eq:nonuniform:condition}
reads $\Theta_{1/2-1/p,p}<\infty$. Thus for $r=p$ it suffices to assume
$\Theta_{1/2,p}<\infty$. In this case the last bound for $p>3$ was
obtained in \cite[Theorem~2.3]{bernoulli:half}.

As is well known from the i.i.d.\ case, this bound cannot be improved in general, that is, one cannot replace the weight $1+|x|^p$ in Theorem~\ref{thm:non:uniform} with $1+|x|^q$, where $q > p$. For $x\geq0$ satisfying \eqref{eq:thm:cramer:weak:III:cx} under the assumptions of Theorem~\ref{thm:cramer:weak:III}, the relative tail estimate in Theorem~\ref{thm:cramer:weak:III} is more precise.

As already stated above, comparable results in the literature are sparse. Suboptimal bounds in terms of additional $\log n$-factors are, for instance, given in \cite{jirak_be_aop_2016}, see also \cite{Jirak_2015_pol} or \cite{ladokhin_1971} for some earlier results. The recent results in \cite{hafouta2023nonuniform} are hard to compare with ours in general, since they rest on high-level, rather abstract functional analytic conditions which, in addition, appear to require control (and thus existence) of all $p+1$ cumulants for the weight $1+|x|^p$; this is not optimal. A direct comparison is possible, however, in the prominent case of the random walk on the general linear group. The results of \cite{hafouta2023nonuniform} (Section 4.4 therein) require existence of the moment-generating function, whereas we obtain the optimal moment-to-weight-function relation $p \mapsto 1+|x|^p$ for every $p>3$, see Theorem~\ref{thm:GL:BE} in Section~\ref{ex:matrices:regular}.

\subsection{Coupling and optimal transport distances}\label{sec:main:coupling}

For real-valued random variables $X,Y$, we define the Wasserstein--Orlicz
distance between their laws by taking the infimum of the Orlicz norm (recall \eqref{defn:orlicz}) of
their difference over all couplings. Thus, for any given coupling of $X,Y$,
\begin{align}\label{defn:wasser}
 \mathrm W_\psi(X,Y)
 &=\inf\big\{\|\widetilde X-\widetilde Y\|_\psi:
       \widetilde X\stackrel{d}{=}X,\ \widetilde Y\stackrel{d}{=}Y\big\}
       \notag\\
 &\leq \|X-Y\|_\psi\leq 1\vee\E\psi(|X-Y|).
\end{align}
For the last inequality, if the expectation is finite, take
$a=1\vee\E\psi(|X-Y|)$ and use $\psi(t/a)\leq\psi(t)/a$, which follows
from convexity and $\psi(0)=0$. The distance is finite when both marginal
laws have finite $\psi$-Orlicz norm. By homogeneity,
$\mathrm W_\psi(bX,bY)=b\,\mathrm W_\psi(X,Y)$ for $b>0$.
When $\psi(t)=t^q$, $q\geq1$, the Orlicz norm is the $L^q$-norm and
we obtain the usual Wasserstein distance $\mathrm W_q$, see
\cite{villani2008optimal}.

Apart from some special approaches, dedicated to specific Wasserstein distances (e.g.\ \cite{chen_book_stein_2011}, \cite{ronen:aop:2020}), there are a number of rather different, general methods for handling $\mathrm{W}_q$ in connection with the CLT that are currently being investigated more intensively. Based on \cite{ledoux:2015}, the work in \cite{bonis:2020ptrf} provides optimal bounds, see also \cite{fang:koike:2023}, \cite{fathi:aop:2019} and \cite{zhang2026gaussianapproximationwassersteinpmarkovian}. Further approaches are either based on Rio's inequality (e.g.\ \cite{dedecker:merlevede:rio:2023:H:lebesgue}, \cite{austern:EJP:2023}, \cite{rio_2009}) or Fr\'{e}chet's identity (e.g.\ \cite{Bobkov2017_wasser}, \cite{hafouta2025edgeworth}). Conceptually, a key step in the latter two approaches is an argument based on moment (cumulant) matching of higher order. This is typically either done by Edgeworth expansions (e.g.\ \cite{Bobkov2017_wasser}, \cite{hafouta2025edgeworth}) or a method based on Stein's method (e.g.\ \cite{barbour:ptrf:1986}, \cite{austern:EJP:2023}, \cite{rinott:rotar:2003:ptrf}).

We use the optimality of the quantile coupling for convex functions of
the difference. For distribution functions $F,G$ with finite first moments
and a convex function $h:\R\to\R$, Major~\cite[Theorem~(8.1)]{major:1978}
gives
\begin{align*}
 \inf_{X\sim F,\,Y\sim G}\E h(X-Y)
 =\int_0^1 h\big(F^{-1}(u)-G^{-1}(u)\big)\,\dd u,
\end{align*}
where the infimum is over all couplings of the two laws and
$F^{-1},G^{-1}$ are their quantile functions. The earlier theorem of
Cambanis, Simons and Stout~\cite[Theorem~2]{cambanis:simons:stout:1976}
treats a more general class of costs. For a proof by integration by
parts, see R\"uschendorf~\cite[Theorem~6.15]{rueschendorf:2013:risk}.
Taking $h(t)=\psi(|t|/a)$ for each $a>0$ shows that the quantile coupling
also attains the infimum in \eqref{defn:wasser}.

For the last assertion of Theorem~\ref{thm:coupling:example:I}, we use Cram\'{e}r
moderate deviation bounds as in the \textit{Hungarian construction}
(\textit{KMT}) for strong invariance principles
(cf.\ \cite{berkes2014}, \cite{komlos_1974}, \cite{komlos_1976}).
For the resulting coupling inequalities, see \cite{mason:zhou:coupling:2012},
Theorem~\ref{thm:coupling:example:I} below and the quantile bracketing
in Lemma~\ref{lem:coupling}.
This approach was also explored in \cite{Bobkov2017_wasser} and \cite{rio_2009}, but appears to have received much less attention than the moment matching idea. The fact that we bypass these matching arguments seems to lead to weaker dependence assumptions since we do not need to control higher order cumulants in an exact manner, which typically causes considerable technical difficulties in the presence of weak dependence.

We note that in principle, this argument for the quantiles can also be applied to martingales, studentized sample means for i.i.d.\ sequences, $m$-dependent sequences or other dependence structures. The key ingredient is always a Cram\'{e}r-type moderate deviation result, which exists in all those cases, see for instance \cite{Grama:hausler:jtp:2006}, \cite{shao:jing:aop:2003}, \cite{shao:survey:2013}. Precise details are, however, beyond the scope of the present work and will be discussed elsewhere.

For the expected cost we use the two terms in Theorem~\ref{thm:non:uniform}
separately. The first gives a bound for the difference between the quantiles.
For the second it is the integrability of $t^{p-1}\log^\delta(e+t)B(t)$
which allows us to gain an additional logarithm.

\begin{thm}\label{thm:wasserstein:I}
Grant the hypotheses of Theorem~\ref{thm:non:uniform}.
For each $n$, let $(S_n,\sigma\sqrt n\,Z_n)$ be the quantile coupling
with $Z_n$ standard normal, and put $\Delta_n=S_n-\sigma\sqrt n\,Z_n$.
For every $1\leq q\leq p-2$ and $0\leq\gamma\leq1+\delta$, the random variables
$\Psi_{q,\gamma}(|\Delta_n|)$ are uniformly integrable in $n$. In particular,
\begin{align*}
 \sup_{n\geq1}\E|\Delta_n|^q\log^{1+\delta}(e+|\Delta_n|)&<\infty,\\
 \mathrm W_{\Psi_{q,\gamma}}\big(S_n/\sqrt n,\sigma Z_n\big)
 &\lesssim n^{-1/2}.
\end{align*}
For $\gamma=0$ the second bound gives the usual $\mathrm W_q$ rate.
\end{thm}

If $q<p-2$, any fixed $\gamma\geq0$ is admissible since
$\Psi_{q,\gamma}(t)\lesssim1+t^{p-2}$. Taking $r=p$ it suffices to assume
$\Theta_{1/2,\Psi_{p,\delta}}<\infty$, since $\log^{\delta/p}(e+l)\lesssim l^{1/p}$
and $\Psi_{p,\delta}(t)\geq t^p$. In particular, $\Theta_{1/2,p}<\infty$
gives the full logarithm even for $p=3$ and $q=1$.

\begin{rem}
By combining our truncation technique with the approach developed in \cite{bonis:2020ptrf} and \cite{bonis:improved}, the $\log$-augmentation phenomenon can be extended to the multivariate case for i.i.d.\ vectors. A complete exposition of this extension is beyond the scope of this article and will appear elsewhere.
\end{rem}

Theorem~\ref{thm:wasserstein:I} attains the moment relation $p=q+2$ for every
$q\geq1$. For $q\geq2$ this is the same relation as in the i.i.d.\ power-cost results of \cite{Bobkov2017_wasser, rio_2009}.
For $\delta=0$ and $1<q\leq2$, the additional logarithm was already obtained
by Rio in \cite{rio:conditional:value:at:risk:2017} in the i.i.d.\ case.
For $q>2$ the result appears to be new even in this case.
Proposition~\ref{prop:wasserstein:log:sharp} shows that at $q=p-2$
no further unbounded nondecreasing factor is possible in general.

The dependence conditions in \eqref{eq:nonuniform:condition} cannot be weakened either.
The exponent $1/2$ at order $r$ is sharp for every $q\geq1$; this concerns normalization by
the limiting variance, cf.\ \cite{jirak2022BJ:improve} and \cite[Proposition~3.1]{bernoulli:half}.

\begin{prop}\label{prop:transport:variance}
Let $p\geq3$, $\delta\geq0$ and $0\leq\ad<1/2$. There exists a centered stationary Gaussian
sequence with $\sigma^2>0$ which satisfies $\Theta_{\ad,r}<\infty$ for every $r\geq1$ and the
second condition in \eqref{eq:nonuniform:condition}, such that, for some $b<1/2$ and $Z$
standard normal,
\begin{align*}
 \mathrm W_1\big(S_n,\sigma\sqrt n\,Z\big)\asymp n^{1/2-b}.
\end{align*}
In particular, $\sqrt n\,\mathrm W_{\Psi_{q,\gamma}}(S_n/\sqrt n,\sigma Z)\to\infty$ for all
$q\geq1$ and $\gamma\geq0$.
\end{prop}

For $r<p$ the exponent $1/2-1/p$ in \eqref{eq:nonuniform:condition} cannot be decreased,
even for $\delta=\gamma=0$.

\begin{prop}\label{prop:transport:dependence}
Let $3\leq r<p$, $q=p-2$ and $0\leq\ad<1/2-1/p$. There exists
a centered stationary causal process with $\sigma^2>0$ such that,
for $Z$ standard normal,
\begin{align*}
 \Theta_{1/2,r}+\Theta_{\ad,p}<\infty,\qquad
 \sup_{n\geq1}\mathrm W_q(S_n,\sigma\sqrt n\,Z)=\infty .
\end{align*}
\end{prop}

Related transport bounds under weak dependence are given in \cite{dedecker_minimal_distance_2009, dedecker:merlevede:rio:2023:H:lebesgue, hafouta2026optimalclterrorbounds, jirak:tams:2021, austern:edge:w:p:fields:2024, Sunklodas:2007}.
Section~\ref{ex:matrices:regular} gives a direct comparison for the random walk on
the general linear group. The multivariate bounds in \cite{zhang2026gaussianapproximationwassersteinpmarkovian} concern uniformly ergodic Markov chains.

We next compare the condition $\Theta_{1/2,p}<\infty$ with the decay of the interlaced $\alpha$-mixing conditions in \cite{austern:edge:w:p:fields:2024}. While both dependence measures are conceptually rather different, it appears that the underlying conditions reflect some inherent properties of the different methods of proof. Proposition 2.5 in \cite{austern:edge:w:p:fields:2024} states that, for $p>q+2$, if $\alpha_{l,n} \lesssim l^{-\alpha}$, then $\alpha  >  p(\lceil q \rceil +1)/(p-q-2)$ yields optimal bounds. Note in particular that the larger $q$, the larger the exponent $\alpha$ needs to be, reflecting the problem of matching higher-order cumulants and moments, which is precisely the strategy of \cite{austern:edge:w:p:fields:2024}.

We now specialize to the i.i.d.\ case, where we can also identify the exact asymptotic constants,
including the full logarithmic cost. To this end, we combine the uniform integrability
in Theorem~\ref{thm:wasserstein:I} with the local quantile expansions of
\cite[Lemma 2.1 and Section 3]{rio_2011}.

\begin{thm}\label{thm:wasserstein:constants}
Suppose that $(X_k)_{k\in\Z}$ is i.i.d., with $\E X_0=0$,
$\sigma^2=\E X_0^2>0$ and $\E|X_0|^p\log^\delta(e+|X_0|)<\infty$
for some $p\geq3$ and $\delta\geq0$.
Let $h_{\rm lat}$ be the maximal lattice span if the law of $X_0$ is lattice,
and put $h_{\rm lat}=0$ otherwise. For independent $Z\sim\mathcal N(0,1)$ and
$V$ uniform on $[-1/2,1/2]$, put
\begin{align*}
 A_X=\frac{\E X_0^3}{6\sigma^2}(Z^2-1)+h_{\rm lat}V.
\end{align*}
Then, for every $1\leq q\leq p-2$ and $0\leq\gamma\leq1+\delta$,
as well as for any fixed $\gamma\geq0$ when $q<p-2$,
\begin{align}
 \inf_{Z_n\sim\mathcal N(0,1)}
 \E\Psi_{q,\gamma}\big(|S_n-\sigma\sqrt n\,Z_n|\big)
 =\E\Psi_{q,\gamma}(|A_X|)+o(1).
 \label{eq:wasserstein:constants}
\end{align}
Here the infimum is over all couplings of $S_n$ and $Z_n$.
\end{thm}

For $p\geq4$, $q=2$ and $\gamma=0$ we recover the quadratic constant of \cite{rio_2011}.
Indeed, $\E(Z^2-1)^2=2$, $\E V=0$ and $\E V^2=1/12$, so independence gives
\begin{align*}
 \lim_{n\to\infty}\mathrm W_2^2(S_n,\sigma\sqrt n\,Z)
 =\frac{(\E X_0^3)^2}{18\sigma^4}+\frac{h_{\rm lat}^2}{12}.
\end{align*}
If the law is nonlattice and $\E X_0^3=0$, the constant in
\eqref{eq:wasserstein:constants} vanishes for every stated $q$ and $\gamma$.
No Cram\'{e}r condition or smoothness assumption is required.

We next show that multiplying $\log^{1+\delta}(e+t)$ at $q=p-2$ by any nondecreasing unbounded
function can make the expected cost diverge for every coupling. This lower
bound uses only monotonicity of the loss.

\begin{prop}\label{prop:wasserstein:log:sharp}
Let $2\leq p<\infty$, $\delta\geq0$ and put $q=p-2$. For any nondecreasing unbounded
function $M:[0,\infty)\to[1,\infty)$, consider the loss
\begin{align*}
 \psi(t)=t^q\log^{1+\delta}(e+t)M(t),\qquad t\geq0,
\end{align*}
with the convention $t^0=1$ when $p=2$.

There exist symmetric i.i.d.\ random variables $(X_k)_{k\geq1}$ with
$\E|X_1|^p\log^\delta(e+|X_1|)<\infty$ and $\sigma^2=\E X_1^2>0$, and integers
$n_j\to\infty$, such that the partial sums $S_n=\sum_{k=1}^n X_k$
satisfy
\begin{align}\label{eq:wasserstein:log:sharp}
 \inf_{Z_{n_j}\sim\mathcal N(0,1)}
 \E\psi\big(|S_{n_j}-\sigma\sqrt{n_j}\,Z_{n_j}|\big)
 \longrightarrow\infty.
\end{align}
The infimum is over all couplings of $S_{n_j}$ with a standard normal
variable $Z_{n_j}$. The law of $X_1$ and the subsequence may depend on $M$. For the losses
$\psi(t)=t^q\log^\gamma(e+t)$, one can choose a single law and a single
subsequence for which \eqref{eq:wasserstein:log:sharp} holds for every
$\gamma>1+\delta$.
\end{prop}

While moment-cost estimates provide bounds for couplings, one may also be interested in high-probability bounds for couplings.

\begin{thm}\label{thm:coupling:example:I}
Grant Assumption~\ref{ass_dependence_main_III} with $p=3$ and $\ad=1/2$,
and suppose that $\sigma^2>0$. Then there exist constants $C,C'>0$
such that, for every $n\geq1$, $S_n$ can be coupled with a standard
normal random variable $Z_n$ so that
\begin{align*}
 \P\big(|S_n-\sigma\sqrt n\,Z_n|>C\big)\leq\frac{C'}{\sqrt n}.
\end{align*}
If the $X_k$ are i.i.d.\ with law $\mathrm{Exp}(1)-1$, then, for each
fixed $C>0$, there exists $c_C>0$ such that, for all sufficiently large
$n$ and every coupling,
\begin{align*}
 \P\big(|S_n-\sqrt n\,Z_n|>C\big)\geq\frac{c_C}{\sqrt n}.
\end{align*}

Moreover, under the assumptions of Theorem~\ref{thm:cramer:weak:III},
let $(S_n,\sigma\sqrt n\,Z_n)$ be the quantile coupling. Then for each
$B>0$ with $B^2\leq(p-3)\wedge 2p(\ad-1/2)$ and some $C_B>0$,
\begin{align*}
 |S_n-\sigma\sqrt n\,Z_n|\leq C_B(1+Z_n^2)
 \quad\text{on }\{|Z_n|\leq B\sqrt{\log n}\}
\end{align*}
for all sufficiently large $n$. In particular, this bound holds with
probability at least $1-n^{-B^2/2}$.
\end{thm}

Note that such a bound cannot be obtained from estimates based on $\mathrm{W}_q$. Likewise, the (optimal) strong approximation results in \cite{berkes2014} cannot yield this result. On the other hand, Theorem~\ref{thm:coupling:example:I} also does not imply the results in \cite{berkes2014}.

\section{Random walks on the general linear group}\label{ex:matrices:regular}

Products of independent random matrices are among the most thoroughly studied examples of
weakly dependent structures, see \cite{benoist:quint:book:2016}, \cite{bougerol_book_1985}
for monographs and \cite{benoist2016}, \cite{shao:cai2026berryesseenboundsproductsrandom}, \cite{cuny2017},
\cite{CUNY20181347}, \cite{cuny:2023:aop},
\cite{ion:hui:jems:2022} for some recent results. In this
section we show that the logarithm of the norm of such a product is a functional of an
i.i.d.\ sequence whose dependence coefficients decay exponentially in $L^p$, as soon as
the matrices have a logarithmic moment of order $p$. All results of Section~\ref{sec:main}
therefore apply, with moment conditions as for sums of independent random variables.

\subsection{Setting}\label{sec:GL:setting}

Let $(\varepsilon_k)_{k\geq1}$ be independent random matrices with common distribution
$\mu$ on $G=GL_d(\R)$, $d\geq2$. Put $A_0=\mathrm{Id}$ and
$A_n=\varepsilon_n\cdots\varepsilon_1$ for $n\geq1$. We write $\|\cdot\|$ for the Euclidean
norm on $\R^d$ and also for the induced operator norm, and
$N(g)=\max\{\|g\|,\|g^{-1}\|\}$ for $g\in G$. As usual, we say that $\mu$ has a moment of
order $p$, respectively a stretched exponential moment of order $\alpha\in(0,1]$, if
\begin{align*}
 \mathcal L^p=\int_G\big(\log N(g)\big)^p\,\mu(\dd g)<\infty,
 \qquad\text{respectively}\qquad
 \mathcal L^{\mathrm{exp}}_{\alpha,v}=\int_G\exp\big(v\log^\alpha N(g)\big)\,\mu(\dd g)<\infty
\end{align*}
for some $v>0$. Let $\XX$ be the projective space of $\R^d$, and write $\overline x\in\XX$
for the line spanned by $x\in\R^d\setminus\{0\}$. The group $G$ acts on $\XX$ by
$g\overline x=\overline{gx}$. Throughout this section we assume that $\mu$ is
\emph{strongly irreducible and proximal}, see \cite{benoist:quint:book:2016} or
\cite{bougerol_book_1985} for the definitions. Then there is a unique $\mu$-stationary
probability measure $\nu$ on $\XX$, see \cite[Proposition~4.7]{benoist:quint:book:2016}.

The left random walk started at $\overline x\in\XX$ is the Markov chain
$Y_{k,\overline x}=A_k\overline x$, $k\geq0$. The quantity of interest is the norm cocycle
\begin{align}\label{ex:randomwalk:defn}
 X_{k,\overline x}=h\big(\varepsilon_k,Y_{k-1,\overline x}\big),
 \qquad h(g,\overline z)=\log\frac{\|gz\|}{\|z\|},
\end{align}
for $g\in G$ and $z\in\R^d\setminus\{0\}$. Note that
$-\log\|g^{-1}\|\leq h(g,\overline z)\leq\log\|g\|$. By telescoping, for every unit vector
$x$,
\begin{align*}
 S_{n,\overline x}=\sum_{k=1}^n\big(X_{k,\overline x}-\E X_{k,\overline x}\big)
 =\log\|A_nx\|-\E\log\|A_nx\|.
\end{align*}
We also consider the \emph{stationary start}, where the initial direction is random with
law $\nu$ and independent of the matrices, and write $S_n$ for the corresponding centered
sum. If $\mathcal L^2<\infty$, then
\begin{align*}
 \lim_{n\to\infty}n^{-1}\E S_{n,\overline x}^2=\sigma^2
\end{align*}
exists and does not depend on $\overline x$, see \cite{benoist2016}; this is also the
long-run variance for the stationary start. We assume $\sigma^2>0$ in all
results below.

\subsection{Dependence on the starting direction}\label{sec:GL:dependence}

The link to the framework of Section~\ref{sec:main} is the following estimate. For
$q\geq1$ and $k\geq1$ let
\begin{align}\label{eq:GL:bkq}
 b_{k,q}=\sup_{\overline x,\overline y\in\XX}
 \big\|X_{k,\overline x}-X_{k,\overline y}\big\|_q,
\end{align}
where both increments are computed from the same matrices
$\varepsilon_1,\ldots,\varepsilon_k$.

\begin{prop}\label{prop:GL:dependence}
Suppose that $\mu$ is strongly irreducible and proximal. Then there exist constants $C>0$
and $\varrho\in(0,1)$, depending only on $\mu$, such that for all $q\geq1$ and $k\geq1$,
\begin{align}\label{eq:GL:dependence}
 b_{k,q}\leq C\big(1+\|\log N(\varepsilon_1)\|_q\big)\varrho^{\,k/q}.
\end{align}
\end{prop}

The proof is given in Section~\ref{sec:GL:proof}. Let us stress that no moment
assumption enters the constants $C$ and $\varrho$. Thus the coefficients $b_{k,p}$ decay
exponentially as soon as $\mathcal L^p<\infty$, with no loss in the order of integrability.
For comparison, the bound of \cite[Proposition~3]{cuny2017}, which is the basis of several
results under polynomial moments, yields
$\sum_{k\geq1}k^{p-q-1}b_{k,q}^q<\infty$ for $q<p$; in order to have
$\sum_{k\geq1}k^{\ad}\sup_{l\geq k}b_{l,q}<\infty$ one then needs $p>(2+\ad)q$. Under a
stretched exponential moment of order $\alpha$, \cite[Proposition~5]{cuny2023strong} gives
$b_{k,1}\lesssim\varrho^{k^\alpha}$.

The main ingredient of the proof is a recent result of P\'{e}neau \cite{peneau:2024}: the
action of $A_n$ on $\XX$ contracts at an exponential rate, outside an event of
exponentially small probability, and this requires no moment assumption at all. Contraction
alone does not suffice, since $\overline z\mapsto h(g,\overline z)$ may have a very large
Lipschitz constant if $N(g)$ is large, and this is precisely where moments were lost in
earlier arguments. We avoid this by exploiting that $h(\varepsilon_k,A_{k-1}\overline x)$
is a difference of two logarithms of norms of long products, each of which is insensitive
to a small change of the direction at an earlier time, provided this direction is in
general position with respect to the remaining product.

Proposition~\ref{prop:GL:dependence} translates into the dependence coefficients of
Section~\ref{sec:main} as follows.

\begin{cor}\label{cor:GL:theta}
Suppose that $\mathcal L^p<\infty$ for some $p\geq1$. For the stationary start, the
sequence of centered increments of the norm cocycle is stationary and has a causal
representation \eqref{eq_structure_condition} in terms of i.i.d.\ matrices
$(\varepsilon_k)_{k\in\Z}$. Both for the stationary start and for every fixed starting
direction,
\begin{align*}
 \theta_{l,p}\leq b_{l,p}\lesssim\varrho^{\,l/p},\qquad l\geq1.
\end{align*}
In particular, $\Theta_{\ad,p}<\infty$ for every $\ad\geq0$, uniformly in the starting
direction.
\end{cor}

\subsection{Limit theorems for the norm cocycle}\label{sec:GL:results}

We now state the consequences for $S_{n,\overline y}=\log\|A_ny\|-\E\log\|A_ny\|$, where
$y$ is a unit vector. The proofs are given in Section~\ref{sec:proofs:ex}.

\begin{thm}[Moderate deviations]\label{thm:GL:cramer}
Let $\mu$ be strongly irreducible and proximal, and suppose that $\sigma^2>0$.
\begin{enumerate}
\item[(i)] Suppose that $\mathcal L^{\mathrm{exp}}_{\alpha,v}<\infty$ for some
$\alpha\in(0,1]$ and $v>0$. Then there is a constant $c_*>0$ such that, uniformly in
$\overline y\in\XX$ and $0\leq x\leq c_*n^{\alpha/(4+2\alpha)}$,
\begin{align}\label{eq:GL:cramer}
 \frac{\P\big(S_{n,\overline y}>\sigma\sqrt n\,x\big)}{1-\Phi(x)}
 =1+O\Big(\frac{1+x^3}{\sqrt n}\Big),\qquad
 \frac{\P\big(S_{n,\overline y}\leq-\sigma\sqrt n\,x\big)}{\Phi(-x)}
 =1+O\Big(\frac{1+x^3}{\sqrt n}\Big).
\end{align}
\item[(ii)] Suppose that $\mathcal L^p<\infty$ for some $p>3$. Then \eqref{eq:GL:cramer}
holds uniformly in $\overline y\in\XX$ and $0\leq x\leq\sqrt{(p-3)\log n}$.
\end{enumerate}
Both assertions also hold for the stationary start.
\end{thm}

For $\alpha=1$ the range in (i) is $n^{1/6}$. In this case the spectral gap of the
transfer operator is available, and \cite{ion:hui:jems:2022} provides a Cram\'{e}r
expansion in the larger range $x=o(\sqrt n)$. For $\alpha<1$, and under polynomial moments
as in (ii), we are not aware of any previous result of this type. The condition $p>3$ and
the range in (ii) are those of Theorem~\ref{thm:cramer:weak:III} for independent random
variables, where they cannot be improved.

\begin{thm}[Berry--Esseen bounds]\label{thm:GL:BE}
Let $\mu$ be strongly irreducible and proximal, and suppose that $\sigma^2>0$.
\begin{enumerate}
\item[(i)] If $\mathcal L^3<\infty$, then
\begin{align*}
 \sup_{\overline y\in\XX}\,\sup_{x\in\R}
 \Big|\P\big(S_{n,\overline y}\leq\sigma\sqrt n\,x\big)-\Phi(x)\Big|\lesssim n^{-1/2}.
\end{align*}
\item[(ii)] If $\mathcal L^p<\infty$ for some $p>3$, then there is a constant $C>0$ such
that, for all $\overline y\in\XX$, $x\in\R$ and $n\geq1$,
\begin{align*}
 \Big|\P\big(S_{n,\overline y}\leq\sigma\sqrt n\,x\big)-\Phi(x)\Big|
 \leq\frac{C}{\sqrt n}\,\frac{1}{1+|x|^p}.
\end{align*}
\end{enumerate}
For the stationary start, the bound in (ii) also holds for $p=3$.
\end{thm}

The rate $n^{-1/2}$ in (i) was obtained under a moment of order $p>8$ in
\cite{jirak2022BJ:improve}, of order $p=4$ in \cite{cuny:2023:aop}, and recently of order
$p=3$ in \cite{shao:cai2026berryesseenboundsproductsrandom}. The weight in (ii) is that of the i.i.d.\ case. Previously, a non-uniform bound was available under an exponential
moment, see \cite[Section~4.4]{hafouta2023nonuniform}.

\begin{rem}\label{rem:GL:two:three}
Proposition~\ref{prop:GL:dependence} may be combined with any limit theorem for Bernoulli
shifts. For instance, if $\mathcal L^p<\infty$ for some $2<p<3$, then
\cite[Theorem~2.3]{jirak2022BJ:improve} gives the Berry--Esseen bound with rate
$n^{-(p-2)/2}$. For a different proof, which also applies to $\log\|A_n\|$, see
\cite{shao:cai2026berryesseenboundsproductsrandom}.

\end{rem}

\begin{thm}[Transport and coupling]\label{thm:GL:transport}
Let $\mu$ be strongly irreducible and proximal, and suppose that $\sigma^2>0$ and
$\mathcal L^p<\infty$ for some $p\geq3$. Let $1\leq q\leq p-2$ and
$0\leq\gamma\leq1$. Then, uniformly in $n\geq1$ and $\overline y\in\XX$,
\begin{align*}
 \inf_{Z\sim\mathcal N(0,1)}
 \E\Psi_{q,\gamma}\big(|S_{n,\overline y}-\sigma\sqrt n\,Z|\big)\lesssim1,\qquad
 \mathrm W_{\Psi_{q,\gamma}}\big(S_{n,\overline y}/\sqrt n,\sigma Z\big)\lesssim n^{-1/2},
\end{align*}
where the infimum is over all couplings of $S_{n,\overline y}$ with a standard normal
random variable $Z$. Moreover, there are constants $C,C'>0$ such that, for every
$n\geq1$ and $\overline y\in\XX$, $S_{n,\overline y}$ can be coupled with a standard
normal random variable $Z_n$ so that
\begin{align*}
 \P\big(|S_{n,\overline y}-\sigma\sqrt n\,Z_n|>C\big)\leq\frac{C'}{\sqrt n}.
\end{align*}
\end{thm}

In particular, $\mathrm W_q(S_{n,\overline y}/\sqrt n,\sigma Z)\lesssim n^{-1/2}$ whenever
$\mathcal L^{q+2}<\infty$, $q\geq1$, which is the moment condition of the i.i.d.\ case. In
\cite{cuny2017}, bounds for $\mathrm W_q$, $1\leq q\leq3$, are established under polynomial
moments, but without reaching the rate $n^{-1/2}$. The results in
\cite[Section~6.6]{hafouta2025edgeworth} give the optimal rate for every $q\geq1$, but require
$\mathcal L^{\mathrm{exp}}_{1,v}<\infty$ for some $v>0$.

\subsection{Products of positive random matrices}\label{ex:Products:of:positive:random matrices}

Products of positive random matrices have a long history as well, see for instance \cite{hennion:1997} and \cite{hennion:herve:2004:aop}, and \cite{cuny:positive:matrix:2023} and \cite{ion:hui:jems:2022} for some more recent results. For this example, we closely follow the discussion in \cite{hennion:herve:2004:aop}. Let $G$ be the semigroup of $d \times d$ matrices with nonnegative entries which are allowable, namely, every row and every column contains a strictly positive element, and denote by $G^{\circ}$ the ideal of $G$ composed of matrices with strictly positive entries. For $g \in G$ and $w \in \R^d$, we denote by $g(w)$ the image of $w$ under $g$; the cone
\begin{align*}
\mathrm{C} = \{w:w = (w_1,\ldots,w_d) \in \R^d, w_k > 0, k = 1,\ldots,d\}
\end{align*}
is invariant under all $g \in G$. Define $M$ to be the intersection of the hyperplane
$\{w:w \in \R^d, \sum_{k=1}^d w_k = 1\}$ of $\R^d$ with $\mathrm{C}$. The linear space $\R^d$ is endowed with the $\ell_1$-norm $\|\cdot\|$ defined by
\begin{align*}
\|w\| = \sum_{k = 1}^d |w_k|, \quad w = (w_1,\ldots,w_d) \in \R^d,
\end{align*}
and for each $g \in G$, we set
\begin{align*}
\|g\| = \sup\{\|g(y)\| : y \in M\}, \,v(g) = \inf\{\|g(y)\| : y \in M\}.
\end{align*}
The semigroup $G$ being equipped with its Borel $\sigma$-algebra, we consider a probability distribution $\pi$ on $G$ for which there exists an integer $n_0$, such that the support of the random variable $R_{n_0}$ contains a matrix of $G^{\circ}$, where $R_n = \varepsilon_n \ldots \varepsilon_1$ and $\varepsilon_k \in G$ are i.i.d.\ with law $\pi$. This property is sometimes referred to as strictly contracting, see Definition 2.2 in \cite{cuny:positive:matrix:2023}. Denote by $g^{\ast}$ the adjoint of $g$, and let
\begin{align}\label{eq:ex:product:positive:random:L}
\mathcal{L}_+^p = \int_G\big(|\log\|g\|| + |\log v(g)| + |\log v(g^*)| \big)^p \dd \pi(g).
\end{align}
For $y\in M$, put $H_k(y)=\log\big(\|\varepsilon_k R_{k-1}(y)\|/\|R_{k-1}(y)\|\big)$.
Then, by telescoping,
\begin{align}\label{eq:ex:product:positive:random}
 \log\|R_n(y)\|-\E\log\|R_n(y)\|
 =\sum_{k=1}^n X_{k,y},\qquad X_{k,y}=H_k(y)-\E H_k(y).
\end{align}
The normalized direction $R_{k-1}(y)/\|R_{k-1}(y)\|$ has an iterated random function representation, see
\cite[pp.~1943--1944]{hennion:herve:2004:aop}. Under $\mathcal L_+^p<\infty$,
Proposition 4.1 of \cite{cuny:positive:matrix:2023} gives geometric decay of the
differences $H_k(x)-H_k(y)$ in $L^p$, uniformly for $x,y\in M$,
when using the same matrices. In particular,
\begin{align*}
\sup_{y\in M,\,k\geq1}\big\|X_{k,y}-X_{k,y}^{(l,\prime)}\big\|_p \leq C \varrho^l \quad \text{for constants $C > 0$ and $\varrho \in (0, 1)$.}
\end{align*}
This gives the uniform coefficient bound in \hyperref[A6]{\Asix}, including for
the stationary start. If instead there is a stretched exponential moment of the
logarithmic bounds, write, for $\alpha\in(0,1]$,
\begin{align*}
\mathcal{L}_{\alpha,u}^{\mathrm{exp}} = \int_G \exp\big(u (|\log \|g\|| + |\log v(g)| + |\log v(g^*)|)^{\alpha} \big) \dd \pi(g), \quad u> 0,
\end{align*}
then Assumption~\ref{ass_dependence_main_II} is valid for the stationary start with $\alpha_1=\alpha$ and $\alpha_2=1$ if $\mathcal{L}_{\alpha,u}^{\mathrm{exp}} < \infty$.

As for invertible matrices, the following results hold
for a stationary initial direction and uniformly for fixed $y\in M$,
see Section~\ref{sec:proofs:ex}.

\begin{cor}\label{cor:ex:positive:matrix:I}
Suppose that $\mathcal{L}_{\alpha,u}^{\mathrm{exp}} < \infty$, $\alpha \in (0,1]$, $u > 0$. Then Theorem~\ref{thm:cramer:weak:II} applies with $\alpha_1=\alpha$ and $\alpha_2=1$, that is, \eqref{eq:optimal:I} holds uniformly for $0\leq x\leq c_*n^{\alpha/(4+2\alpha)}$.
\end{cor}

As for invertible matrices, the results in \cite{ion:hui:jems:2022} provide a larger range for $x$ if $\mathcal{L}_{1,u}^{\mathrm{exp}} < \infty$, but they are not applicable for $\alpha \in (0,1)$. Regarding non-uniform bounds and Wasserstein distances under polynomial moments, we have the following corollary.

\begin{cor}\label{cor:ex:positive:matrix:be}
Suppose that $\mathcal L_+^p<\infty$ for some $p\geq3$.
Then Theorems~\ref{thm:non:uniform} and~\ref{thm:wasserstein:I} with
$r=p$, $\delta=0$, and the first assertion of Theorem~\ref{thm:coupling:example:I} apply to the centered logarithmic cocycle
in \eqref{eq:ex:product:positive:random}. If $p>3$, Theorem~\ref{thm:cramer:weak:III} and the assertion for the quantile coupling
in Theorem~\ref{thm:coupling:example:I} also apply.
\end{cor}

For classical uniform Berry--Esseen bounds in this setting see \cite{cuny:positive:matrix:2023, hennion:herve:2004:aop}.

\section{Further applications}\label{sec:examples}

The framework of Section~\ref{sec:main} contains a large variety of time series models and
dynamical systems, see e.g.\ \cite{berkes2014}, \cite{wu_2005}, \cite{wu_2011_asymptotic_theory}
and \cite{wu_shao_iterated_2004} for overviews and further references. More recently, based on
\cite{korepanov2018}, a connection was made to many (nonuniformly hyperbolic) dynamical systems,
see \cite{cuny_dedecker_korepanov_merlevede_2019}, \cite{cuny_quickly_2020}, \cite{CUNY20181347}
and Section~\ref{ex:dyn:mixing}. In this section we discuss three classes of examples in some
detail: functionals of linear processes, stochastic differential equations, and dynamical
systems. For the presentation we borrow from \cite{berkes2014}, \cite{jirak:ejp:2023},
\cite{jirak:jems} and \cite{jirak:tams:2021}.

We call a random variable $X$ sub-Gaussian with parameter $\mathfrak{s}$ ($X \in \mathrm{SG}(\mathfrak{s})$ for short) if $\E e^{\mathfrak{s} X^2} < \infty$ for $\mathfrak{s} > 0$. Moreover, we denote the class of H\"{o}lder functions mapping from $\mathbb{S}$ to $\R$ with H\"{o}lder constant $L > 0$ and smoothness $\beta \in (0,1]$ with $\mathcal{H}(\beta,L,\mathbb{S})$, that is, we have $|f(x) - f(y)| \leq L \mathrm{d}^{\beta}(x,y)$, where $(\mathbb{S},\mathrm{d})$ is some metric space, with the selected metric understood from context. Instead of the class $\mathcal{H}(\beta,L,\mathbb{S})$, one may also consider the more general case $|f(x) - f(y)| \leq L \mathrm{d}^{\beta}(x,y) P(\mathrm{d}^{\alpha_1}(x,0),\mathrm{d}^{\alpha_2}(y,0))$, where $P$ is some (bivariate) polynomial and $\alpha_1,\alpha_2 \geq 0$ (cf.\ \cite{jirak:ejp:2023}). Selecting, for instance, $\mathbb{S}=\{x\in\R^{\N}:\sum_{k\geq1}k^{-\mathfrak b}|x_k|<\infty\}$ and $\mathrm{d}(x,y) = \sum_{k \geq 1} k^{-\mathfrak{b}}|x_k-y_k|$, $\mathfrak{b} > 1$, $x =(x_1,x_2,\ldots)$, $y = (y_1,y_2,\ldots)$, we may deal with H\"{o}lder functions mapping from this weighted sequence space to $\R$. However, extensions to functions of this type are almost immediate and therefore not discussed below. Finally, we denote by $\|\cdot\|_{\R^d}$ the Euclidean norm on $\R^d$.

Throughout this section, our main objective is to
verify the weak-dependence conditions introduced
in Section~\ref{sec:main}. When applying the main
theorems, their remaining assumptions, including
moment and non-degeneracy conditions, are understood
and will not be repeated unless relevant.

\subsection{Banach space valued linear processes and integer shifts}\label{ex:banach:linear}

Suppose that $\mathds{B}$ is a separable Banach space with norm $\|\cdot\|_{\mathds{B}}$. Slightly abusing notation, we write $\|X\|_p = \| \|X\|_{\mathds{B}}\|_p $ for the $L^p$-norm for a random variable $X \in \mathds{B}$. Let $(A_i)_{i \geq 0}$ be a sequence of linear operators $A_i : \mathds{B} \to \mathds{B}$, and denote by
$\Vert A_i \Vert_{\mathrm{op}}$ the corresponding operator norm. For a $\mathds{B}$-valued i.i.d.\ sequence $(\varepsilon_k)_{k\in\Z}$, $\varepsilon \stackrel{d}{=} \varepsilon_k$, consider the linear process
\begin{align*}
Y_k = \sum_{i = 0}^{\infty} A_i \varepsilon_{k-i}, \quad k \in \Z,
\end{align*}
which exists if $\|\varepsilon\|_{1} < \infty$ and $\sum_{i \in \N} \|A_i\|_{\mathrm{op}} < \infty$. Recall that (causal) autoregressive processes (even of infinite order) can typically be expressed as (causal) linear processes. We consider $X_k=f(Y_k)-\E f(Y_k)$ for $f \in \mathcal{H}(\beta,L, \mathds{B})$, $\beta \in (0,1]$. In all results below the condition on the filter is
\begin{align}\label{eq:linear:envelope}
 \sum_{k\geq1} k^\ad\sup_{l\geq k}\|A_l\|_{\mathrm{op}}^\beta<\infty .
\end{align}
Under this condition the series defining $Y_k$ converges absolutely almost surely as soon as
$\E\|\varepsilon\|_{\mathds B}^\beta<\infty$. The proofs of the following results are given in
Section~\ref{sec:proofs:linear}.

\begin{cor}\label{cor:ex:linear:process:gen:I}
If $f \in \mathcal{H}(\beta,L, \mathds{B})$, $\E e^{v \|\varepsilon\|_{\mathds{B}}^{\beta}} < \infty$ for some $v > 0$ and \eqref{eq:linear:envelope} holds with $\ad>1/2$, Theorem~\ref{thm:cramer:weak:I} applies to $X_k = f(Y_k) - \E f(Y_k)$.
\end{cor}

One may readily formulate analogous results based on Theorem~\ref{thm:cramer:weak:II}. Another result is the following.

\begin{cor}\label{cor:ex:linear:process:gen:be}
Let $\|\varepsilon\|_r < \infty$, $r > 0$ and suppose that $p=r/\beta>3$. If $f \in \mathcal{H}(\beta,L, \mathds{B})$ and \eqref{eq:linear:envelope} holds with $\ad>1/2$, then Theorems~\ref{thm:cramer:weak:III} and~\ref{thm:non:uniform} apply to $X_k = f(Y_k) - \E f(Y_k)$.
\end{cor}

Observe that since $\|f(Y_k)\|_p < \infty$, the optimal weight in Theorem~\ref{thm:non:uniform} is $1+|x|^{p}$, hence with respect to $p = r/\beta$ and not $r$, which is always upper bounded by $p$ since $\beta \in (0,1]$.

Regarding the augmented transport cost, we can state the following.

\begin{cor}\label{cor:ex:linear:process:gen:w}
Let $\|\varepsilon\|_r<\infty$, $p=r/\beta\geq3$ and
$f\in\mathcal H(\beta,L,\mathds B)$.
If \eqref{eq:linear:envelope} holds for some $\ad\geq1/2$,
then Theorems~\ref{thm:non:uniform}, \ref{thm:wasserstein:I} and
the first assertion of Theorem~\ref{thm:coupling:example:I} apply to
$X_k=f(Y_k)-\E f(Y_k)$, with $1\leq q\leq p-2$ and $0\leq\gamma\leq1$
for the augmented transport cost.
\end{cor}

We next discuss the doubling map $Tx=2x\bmod 1$ on $([0,1],\mathcal B,\lambda)$. Let $U$ be
uniform on $[0,1]$ and consider the sums $S_n = \sum_{k = 1}^{n} f\bigl(T^k U\bigr)$. Expanding $U$ in
binary digits shows that, after reversing the order of time, $(T^kU)_{1\leq k\leq n}$ is a
linear process $Y_i=\sum_{j\geq0}2^{-j-1}\varepsilon_{i-j}$ with i.i.d.\ Bernoulli innovations,
see \cite{ibramigov_1967} and Section~\ref{sec:proofs:linear}. For an integer base $b>1$ the same
construction uses base-$b$ digits. The noninteger case requires a different
dependence estimate, as discussed in Section~\ref{ex:dyn:mixing}.

The study of the behavior of $S_n$ for appropriate functions $f$ has a long history and dates back at least to Kac \cite{kac_1946}. Since then, numerous contributions have been made, see for instance \cite{billingsley_1999}, \cite{borgne_pene_2005}, \cite{dedecker_rio_mean_2008}, \cite{denker_keller_1986}, \cite{ibramigov_1967}, \cite{jirak_be_aop_2016}, \cite{ladokhin_1971}, \cite{mcleish_1975}, \cite{petit_1992}, \cite{postnikov1966ergodic} to name a few. Despite decades of research in this area, it appears that no Cram\'{e}r-type moderate deviation results with the optimal relative error, optimal non-uniform Berry--Esseen bounds or optimal bounds with respect to $\mathrm{W}_q$ ($q > 2$) have been established for nonlinear transformations $f$; for Cram\'{e}r-type results with a larger relative error see \cite{fan:cramer:moderate:weak:dep:2019} and \cite{qui:shao:fan:grama:spa:20205124}. On the other hand, by resorting to Corollaries~\ref{cor:ex:linear:process:gen:I}, \ref{cor:ex:linear:process:gen:be} and~\ref{cor:ex:linear:process:gen:w}, we immediately get these results. Moreover, due to the exponential decay of the system, the class of nonlinear transformations can be significantly enlarged, which is a well-known fact in the literature. To exemplify this further, let $f$ be a function defined on the unit interval $[0,1]$ such that
\begin{align}\nonumber
&\int_0^1 f(t) \mathrm{d} t = 0, \quad \int_0^1 |f(t)|^p \mathrm{d} t < \infty, \quad \text{and}
\\&\int_0^1 t^{-1} |\log(t)|^{\ad} w_p\bigl(f,t\bigr) \dd t < \infty, \label{eq_ibra_condi}
\end{align}
where $w_p(f,t)$ denotes an $L^p([0,1],\lambda)$ modulus of continuity of $f$, that is, $w_p \geq 0$ is increasing such that for $t \in [0,1]$ and $f(x) = f(1)$ for $x >1$, we have
\begin{align*}
\lim_{t \to 0} w_p(f,t) = w_p(f,0) = 0, \quad \int_0^1 \big|f(x+t) - f(x)\big|^p \dd x \leq \big(w_p(f,t)\big)^p.
\end{align*}

\begin{cor}\label{cor:ex:linear:process:gen:be:2xmod1}
Suppose that $p\geq3$, $\ad\geq1/2$, $f\in L^p([0,1],\lambda)$ and
\begin{align*}
\int_0^1t^{-1}|\log(t)|^{\ad}w_p(f,t)\,\dd t<\infty.
\end{align*}
Then Theorems~\ref{thm:non:uniform}, \ref{thm:wasserstein:I} and
the first assertion of Theorem~\ref{thm:coupling:example:I} apply to
$X_k=f(T^kU)-\E f(T^kU)$, with $1\leq q\leq p-2$ and
$0\leq\gamma\leq1$ for the augmented transport cost.
If $p>3$ and $\ad>1/2$, Theorem~\ref{thm:cramer:weak:III} also applies.
\end{cor}

\subsection{Stochastic differential equations}

Over the past decades, there has been much work on moderate and large deviation principles in connection with SDEs, see for instance the book \cite{dupuis:book:2019} and the references therein. On the other hand, general results regarding the more precise Cram\'{e}r-type moderate deviations appear to be lacking in the literature so far, and thus the examples below provide a first step in this direction.

Throughout this section, we always assume that the underlying filtration is complete and right continuous.
We also assume the existence of at least a weak solution.

\subsubsection{Classical SDEs and Langevin diffusion}

An important dynamical system is the (overdamped) \textit{Langevin diffusion}
\begin{align}\label{eq:langevin}
\dd Y_t = - \nabla U(Y_t) \dd t + \sqrt{2/\beta^*} \dd B_t, \quad Y_0 = \xi,
\end{align}
where $(B_t)_{t \geq 0}$ is a (standard) $d$-dimensional Brownian motion, $\beta^*>0$ is the inverse temperature and $U$ is the (sufficiently smooth) potential. Subject to mild conditions, \eqref{eq:langevin} is known to have a solution with invariant distribution, where the density is proportional to $e^{-\beta^* U}$. The Langevin diffusion has been intensively studied over the last decades and is popular in practice, most prominently for sampling from a given distribution and, more recently, in generative models; see for instance \cite{survey:diffusion:20023}, to name just one example from the vast literature in this area.

As we shall see below, the Langevin diffusion --- and much more --- is readily covered by our framework. To see this, we consider the following (more general) stochastic differential equation on $\R^d$ equipped with the Euclidean norm $\| \cdot \|_{\R^d}$:
\begin{align}\label{eq:ex:sde:1}
\dd Y_t = a(Y_t) \dd t + b(Y_t) \dd B_t, \quad Y_0 = \xi,
\end{align}
where $(B_t)_{t \geq 0}$ is a (standard) Brownian motion in $\R^d$, and the functions $a:\R^d \to \R^d$
and $b: \R^d \to \R^{d \times d}$ satisfy the following conditions: For a given matrix
$A$, we define the Hilbert--Schmidt norm $\|A\|_{\mathrm{HS}} = \sqrt{\operatorname{tr}(A^{\top}A)}$.
We assume that the following stability condition (cf.\ \cite{Djellout:AoP:2004}) is satisfied: The functions $a$ and $b$ are Lipschitz continuous, and there exist constants $C < \infty$ and $\gamma > 0$ such that
\begin{align}\nonumber
&\sup_{x \in \R^d}\|b(x)\|_{\mathrm{HS}} \leq C,\\
& \frac12\|b(x)-b(y)\|_{\mathrm{HS}}^2
+\langle x-y,a(x)-a(y)\rangle &\leq -\gamma \|x-y\|_{\R^d}^2, \quad x,y\in\R^d. \label{ass:sde}
\end{align}

Regarding existence of a (strong and pathwise unique) solution, see Section 4 in \cite{Djellout:AoP:2004} or \cite{karatzas_shreve_1991}, Chapter 5 (note that weak solutions are already sufficient for our purposes). Now fix $\delta>0$ and set
\begin{align*}
\varepsilon_i
=\big(B_{(i-1)\delta+u}-B_{(i-1)\delta}\big)_{0\leq u\leq\delta} \in C\big([0,\delta];\R^d\big), \qquad i\geq1.
\end{align*}
The random elements $(\varepsilon_i)_{i\geq1}$ are independent and identically distributed. For every integer $k\geq1$,
we may now write
\begin{align}\label{rep:sde}
Y_{k\delta} =g_{k\delta}\big(\varepsilon_k,\ldots,\varepsilon_1,\xi\big),
\end{align}
for a measurable map $g_{k\delta}:\big(C([0,\delta];\R^d)\big)^k \times\R^d\to\R^d$.

\begin{prop}\label{prop:sde}
Assume \eqref{ass:sde}. Then there is a stationary solution $(Y_t)_{t \geq 0}$, and
\begin{align}\label{eq:sde:subgaussian}
\E\exp\big(\lambda\|Y_t\|_{\R^d}^2\big)<\infty\qquad\text{for some }\lambda>0 .
\end{align}
Moreover, for each fixed $\delta>0$ and $q\geq2$, there exist
$C_{q,\delta},c_{q,\delta}>0$ such that
\begin{align}\label{eq:sde:Lq}
\sup_{t: t/\delta \in \N}\E \big\|Y_t - Y_t^{(l,')}\big\|_{\R^d}^q \leq C_{q,\delta}\exp(-c_{q,\delta}l).
\end{align}
If the diffusion coefficient $b$ is constant, then, in addition, for $t=k\delta$ and
$u=(k-l)\delta$,
\begin{align}\label{eq:sde:pathwise}
\big\|Y_t - Y_t^{(l,')}\big\|_{\R^d}\leq e^{-\gamma l\delta}\,\big\|Y_u - Y_u^{(l,')}\big\|_{\R^d}
\qquad\text{almost surely.}
\end{align}
\end{prop}

The proof is given in Section~\ref{sec:proofs:sde}.

\begin{rem}\label{rem:sde:I:0}
In principle, the above reasoning applies to any $\R^d$-valued Markov process $(Y_t)_{t \geq 0}$ that satisfies
\begin{align}\label{eq:rem:sde:I:0}
\E \big\|Y_{t,x} - Y_{t,y}\big\|_{\R^d}^q \leq C \exp(-c t) h(x,y), \quad x,y \in \R^d,
\end{align}
for a ``nice enough'' function $h:\R^d \times \R^d \to \R$. That is, we use the same source of randomness to construct $Y_{t,x}$, $Y_{t,y}$, but different initial values $x,y$. A standard quantile transformation then provides representation \eqref{eq_structure_condition}, while property \eqref{eq:rem:sde:I:0} yields exponential decay for $\theta_{l,q}$.
\end{rem}

\begin{rem}\label{rem:sde:I:1}
For integrated observations let $f\in\mathcal H(\beta,L,\R^d)$, fix $\delta>0$, and
put
\begin{align*}
 X_{i\delta}=\int_{(i-1)\delta}^{i\delta}(f(Y_s)-\E f(Y_s))\,\dd s .
\end{align*}
Minkowski's inequality bounds the change in a cell by the integral of the
corresponding $L^q$ differences along that cell. This gives the same geometric
lag decay with constants depending on $\delta,q$. For $T/\delta\in\N$,
\begin{align*}
 \int_0^T(f(Y_s)-\E f(Y_s))\,\dd s=\sum_{i=1}^{T/\delta}X_{i\delta}.
\end{align*}
The variance per observation is the long-run variance of these centered cell integrals.
\end{rem}

\begin{rem}\label{rem:sde:I:2}
There are discrete time analogues of \eqref{eq:ex:sde:1} that (naturally) also meet our conditions, see for instance ~\cite{wu_2011_asymptotic_theory}.
\end{rem}

\begin{cor}\label{cor:sde:langevin}
Let $f \in \mathcal{H}(\beta,L,\R^d)$ with $\beta \in (0,1]$, $L > 0$. Assume \eqref{ass:sde},
let $(Y_t)_{t \geq 0}$ be the stationary solution, $\delta>0$, and $X_t = f(Y_t) - \E f(Y_t)$.
\begin{enumerate}
\item[(i)] Theorem~\ref{thm:cramer:weak:II} applies with $\alpha_1=\alpha_2=1$ to
$(X_{k\delta})_{k \in \Z}$, and so do Theorems~\ref{thm:non:uniform} and~\ref{thm:wasserstein:I}, for every $p\geq3$.
\item[(ii)] If $b$ is constant, then Theorem~\ref{thm:cramer:weak:I} applies to
$(X_{k\delta})_{k \in \Z}$ for every $\ad>1/2$.
\end{enumerate}
\end{cor}

For the Langevin diffusion \eqref{eq:langevin} the diffusion coefficient is constant, and
\eqref{ass:sde} holds if $\nabla U$ is Lipschitz continuous and $U$ is strongly convex,
that is, $\langle x-y,\nabla U(x)-\nabla U(y)\rangle\geq\gamma\|x-y\|_{\R^d}^2$ for all
$x,y\in\R^d$. In this case part (ii) applies. Since $\beta_{\ad}/2\to1/2$ as
$\ad\to\infty$, the expansion \eqref{eq:corrected:I} is then available in every range
$0\leq x\leq n^{1/2-\epsilon}$, $\epsilon>0$, with a polynomial $P$ whose degree depends
on $\epsilon$.

\subsubsection{Stochastic Hamiltonian systems}

Consider the following degenerate SDE for $(X_t, Y_t)_{t \geq 0}$ on $\R^d \times \R^d$:

\begin{align*}
&\dd X_t = Y_t \dd t,\\
&\dd Y_t =  \big(\nabla V(X_t) - Y_t \big) \dd t + \sqrt{2}\dd B_t,
\end{align*}
where $V \in C^{2}(\R^d)$ (second derivative is continuous) such that $\mu (\dd x, \dd y) = e^{V(x) - \|y\|_{\R^d}^2/2}\dd x \dd y$ is a probability measure on $\R^d \times \R^d$, and $(B_t)_{t \geq 0}$ is a $d$-dimensional Brownian motion. This type of SDE is known as a \textit{stochastic Hamiltonian system} in probability theory, and the distribution density of the solution solves the kinetic Fokker--Planck equation (see for instance \cite{villani:2009:mem}, \cite{wu:hamiltonian:2000}).
By studying a more general version, we show how this fits into our framework. To this end, consider the SDE $(X_t, Y_t)_{t \geq 0}$ on $\R^m \times \R^d$ ($m \leq d$)
\begin{align} \nonumber
&\dd X_t = (A X_t + B Y_t) \dd t,\\
&\dd Y_t = Z(X_t,Y_t)\dd t + \Gamma \dd B_t, \label{eq:SDE:II:hamilton}
\end{align}
where $A \in \R^{m \times m}$, $B \in \R^{m \times d}$, $\Gamma \in \R^{d \times d}$ are matrices, $(B_t)_{t \geq 0}$ is a $d$-dimensional Brownian motion, and the following conditions are valid.

\begin{itemize}
  \item[{\bf (i)}] $\Gamma$ is invertible and $\mathrm{Rank}[B, AB, \ldots, A^{m-1} B] = m$.
  \item[{\bf (ii)}] $Z: \R^{m+d} \to \R^d$ is Lipschitz continuous.
  \item[{\bf (iii)}] There exist constants $r, \theta > 0$ and $r_0 \in \big(-\|B\|_{\mathrm{op}}^{-1}, \|B\|_{\mathrm{op}}^{-1}\big)$, such that
\begin{align*}
&\big\langle r^2(x - \overline{x}) + r r_0 B(y - \overline{y}), A(x - \overline{x}) + B(y - \overline{y}) \big\rangle
\\&+ \big \langle Z(x,y) - Z(\overline{x},\overline{y}), y - \overline{y} + r r_0 B^* (x - \overline{x}) \big\rangle
\\&\leq - \theta\big(\|x - \overline{x}\|_{\R^m}^2 + \|y - \overline{y}\|_{\R^d}^2\big), \quad (x,y), \, (\overline{x},\overline{y}) \in \R^{m+d}.
\end{align*}
\end{itemize}

We may now take up the same point of view as for \eqref{rep:sde}. The next proposition establishes the necessary connection, and can essentially be found in \cite{wang:hamiltonian:2017:JFA}, see the proof for more details. We note that \cite{wang:hamiltonian:2017:JFA} also provides extensions to Hilbert spaces.

\begin{prop}\label{prop:hamilton}
Under conditions \textbf{(i)}--\textbf{(iii)} above, suppose there exists a (possibly weak) solution $(X_t,Y_t)_{t \geq 0}$ for \eqref{eq:SDE:II:hamilton}. Then there exists a unique, stationary measure of $(X_t,Y_t)_{t \geq 0}$ such that $\|X_t\|_{\R^m} + \|Y_t\|_{\R^d} \in \mathrm{SG}(\mathfrak{s})$ for some $\mathfrak{s}>0$ under this stationary law. Moreover, for any (fixed) $\bd, \delta > 0$ and $v \in \R$, we have for some constant $C > 0$ that
\begin{align*}
\E \exp \Big(v l^{\bd} \big(\|X_t - X_t^{(l,')}\|_{\R^m} + \|Y_t - Y_t^{(l,')}\|_{\R^d} \big) \Big) \leq C, \quad l \in \N, \, t/\delta \in \Z.
\end{align*}
\end{prop}

\begin{cor}\label{cor:sde:hamilton}
Let $f \in \mathcal{H}(\beta,L,\R^{d+m})$ with $\beta \in (0,1]$ and $L > 0$. Grant the hypotheses of Proposition~\ref{prop:hamilton} and take the stationary solution $(X_t,Y_t)_{t \geq 0}$ for \eqref{eq:SDE:II:hamilton}. Then, for every $\delta>0$ and every $\ad>1/2$, Theorem~\ref{thm:cramer:weak:I} applies to the sequence $f(X_{k\delta},Y_{k\delta}) - \E f(X_{k\delta},Y_{k\delta})$, $k\in\N$.
\end{cor}

\subsection{Slowly and quickly mixing dynamical systems}\label{ex:dyn:mixing}

In their study of turbulent bursts, Pomeau and Manneville \cite{pomeau:manneville:1980} introduced simple dynamical
systems, exhibiting intermittent transitions between laminar and turbulent behavior. Since then, such maps have been very popular in dynamical systems and have undergone decades of intensive research. Following \cite{liverani:1999}, consider, for example, the map $f:[0,1] \to [0,1]$ where, for a fixed $\gamma \in (0,1)$, the map $f$ is given by

\begin{align}\label{defn:slow:dyn:sys}
f\big(x\big) =
  \begin{cases}
      x(1 + 2^{\gamma} x^{\gamma}) & \text{if $x \leq 1/2$},\\
      2x-1 & \text{if $x > 1/2$.}
    \end{cases}
\end{align}

There exists a unique absolutely continuous $f$-invariant probability measure $\mu$ on $[0, 1]$, which is equivalent to the Lebesgue measure. On the probability space $([0,1],\mu)$, we may thus view $(X_k)_{k \geq 1} = (\varphi \circ f^k)_{k \geq 1}$ as a stationary process due to the invariance of $f$, where $\varphi:[0,1] \to \R$. In \cite{cuny_dedecker_korepanov_merlevede_2019} (based on \cite{korepanov2018}), it was demonstrated how to make an explicit connection to \eqref{eq_structure_condition} and control $\theta_{k,p}$. In fact, the scheme laid out in \cite{cuny_dedecker_korepanov_merlevede_2019} is much more general and applies to a huge variety of slowly mixing dynamical systems, which was further extended in \cite{cuny_quickly_2020} to quickly mixing systems. Regarding the former, we have the following result.

\begin{prop}\label{prop:dyn:liverani}
Fix $1\leq p<\infty$.
Let $\varphi:[0,1] \to \R$ be a H\"{o}lder continuous function and $X_k = \varphi \circ f^k$, where $f$ is given in \eqref{defn:slow:dyn:sys}. Then for any $\gamma \in (0,1/2)$ and $\delta > 0$, there exists $C_{\delta} > 0$, such that
\begin{align*}
\big\|X_k - X_k^{(l,')}\big\|_p^p \leq C_{\delta} l^{-\beta+1+\delta}, \quad \text{where} \quad \beta = 1/\gamma.
\end{align*}
More generally, let $f:\mathcal{X}\to \mathcal{X}$ be a nonuniformly expanding map (see Section 2.1 in \cite{cuny_quickly_2020} or Section 5.1 in \cite{cuny_dedecker_korepanov_merlevede_2019} for precise definitions), with a complete bounded separable metric state space $\mathcal{X}$, a reference measure $\mathrm{m}$, return time $\tau$ and physical invariant measure $\mu$. Let $\varphi:\mathcal{X} \to \R$ be a H\"{o}lder continuous function. Assume that the inducing scheme is aperiodic, that is, the greatest common divisor of its return times on partition elements of positive reference measure is one. If $\mathrm{m}(\tau > k) \leq C_0 k^{-\beta}$ for constants $C_0 > 0$, $\beta > 2$, then for any $\delta > 0$ we have for some $C_{\delta} > 0$
\begin{align*}
\big\|X_k - X_k^{(l,')}\big\|_p^p \leq C_{\delta} l^{-\beta+1+\delta}.
\end{align*}
\end{prop}

The proof of Proposition~\ref{prop:dyn:liverani} can be found in \cite{cuny_dedecker_korepanov_merlevede_2019}; a compilation of some details with more explicit references is provided in Section~\ref{sec:proofs:ex}. Note that the statement of Proposition~\ref{prop:dyn:liverani} is weaker than what is actually shown: the same bound is also valid if we replace $X_k^{(l,')}$ with $X_k^{(l,*)}$, where all innovations at distance at least $l$ from $k$ are replaced, see \eqref{defn_couple_star}.

As already mentioned, complementary results for quickly mixing systems are provided in \cite{cuny_quickly_2020}, and we may state the following result.

\begin{prop}\label{prop:dyn:quick}
Let $f:\mathcal{X}\to \mathcal{X}$ be a nonuniformly expanding map, with a complete bounded separable metric state space $\mathcal{X}$, a reference measure $\mathrm{m}$, return time $\tau$ and physical invariant measure $\mu$. Let $\varphi:\mathcal{X} \to \R$ be a H\"{o}lder continuous function. Assume that the inducing scheme is aperiodic, that is, the greatest common divisor of its return times on partition elements of positive reference measure is one. If $\mathrm{m}(\tau > k) \leq C_0 e^{-k^{\alpha}}$ for constants $C_0 > 0$, $\alpha \in (0,1]$, then there exists $c_1, C_1 > 0$ such that
\begin{align*}
\big\|X_k - X_k^{(l,')}\big\|_1 \leq C_1 e^{-c_1 l^{\alpha}}.
\end{align*}
\end{prop}

Subject to the aperiodicity and return-time tail assumptions of Proposition~\ref{prop:dyn:quick}, the examples discussed in \cite{cuny_quickly_2020} include the following:
\begin{itemize}
  \item Uniformly expanding maps such as the doubling map (see, however, Section~\ref{ex:banach:linear} for better results in this case), Gauss continued fraction maps, $\beta$-shifts and Gibbs--Markov maps with onto branches;
  \item Maps with critical points, such as logistic maps with Collet--Eckmann parameters (cf.\ \cite{bruin:2003}, \cite{young:1999}) or Alves--Viana maps (cf.\ \cite{gouezel:2006});
  \item Factors of nonuniformly hyperbolic maps, for instance the collision map for dispersing billiards or
H\'{e}non map.
\end{itemize}

For slowly mixing systems, Proposition~\ref{prop:dyn:liverani} has the following consequences.

\begin{cor}\label{cor:dyn:slow}
In the setting of Proposition~\ref{prop:dyn:liverani}, let $X_k=\varphi\circ f^k-\int\varphi\,\dd\mu$
and suppose that $\sigma^2>0$.
\begin{enumerate}
\item[(i)] If $p\geq3$ and $\beta>(11/2)\vee(3p/2)$, then Theorems~\ref{thm:non:uniform} and~\ref{thm:wasserstein:I} apply with $\delta=0$.
\item[(ii)] If $\beta>11/2$, then the first assertion of Theorem~\ref{thm:coupling:example:I}
applies.
\item[(iii)] If $c>0$ and $\beta>11/2+2c^2$, then \eqref{eq:optimal:I} holds uniformly
for $0\leq x\leq c\sqrt{\log n}$.
\end{enumerate}
\end{cor}

For quickly mixing systems, Proposition~\ref{prop:dyn:quick} gives the replacement estimate
\hyperref[A4]{\Afour} of Assumption~\ref{ass_dependence_main_II} with $\alpha_2=\alpha$, and
\hyperref[A3]{\Athree} holds with $\alpha_1=1$ since $\varphi$ is bounded. Thus Theorem~\ref{thm:cramer:weak:II} applies, with range $n^{\alpha/(4+2\alpha)}$. For slowly mixing systems it appears that the conditions on $\beta$ can be improved by using, in addition, Markov properties of the systems. For the special case of the random walk on the general linear group (see Section~\ref{ex:matrices:regular}), this was already demonstrated in \cite{cuny:2023:aop}.

\subsection{Further examples}\label{sec:further:examples}

The coefficients $\theta_{l,p}$ are known to decay geometrically for many other models, and
the results of Section~\ref{sec:main} apply to these as well. We only mention iterated random
functions $Y_k=G(\varepsilon_k,Y_{k-1})$ satisfying a moment contraction condition, see
\cite{diaconis_freedman_1999} and \cite{wu_shao_iterated_2004}, including chains of infinite
order \cite{doukhan:winterberger:2008:spa}; augmented GARCH processes of arbitrary order, see
\cite{berkes_2008_letter}, \cite{duan_1997} and \cite{jirak:koestenberger:1}; Volterra processes
\cite{wu_2011_asymptotic_theory}; and Markov chains satisfying Doeblin's condition
\cite{doukhan:2026}. For H\"{o}lder functionals of such processes the assumptions of
Section~\ref{sec:main} are verified as in Section~\ref{ex:banach:linear}.

\section{Proofs of main results}\label{sec:proofs:main}

We begin with an overview. All Cram\'{e}r-type results are derived from one general
statement, Theorem~\ref{thm:cramer:m:dep} below, which concerns sums $W$ of blocks, each
depending on the innovations in a bounded window only. Its proof follows the classical
conjugate method, see for instance \cite{petrov_book_1995}: one passes to the tilted
(Esscher) measure with density proportional to $e^{hW}$, proves a Berry--Esseen bound under
this measure, and transfers the result back to the original measure. Under dependence, the
difficulty lies in the Berry--Esseen bound for the tilted measure. In the literature this
problem is often dealt with by estimating all, or most, of the cumulants. This leads to
lengthy computations and, typically, to rather strong conditions. In
\cite{cuny:2023:aop}, \cite{jirak_be_aop_2016}, \cite{jirak2022BJ:improve} and
\cite{jirak:tams:2021}, Berry--Esseen bounds were obtained by conditioning on part of the
innovations, which makes blocks of the sequence conditionally independent. This idea does
not combine well with tilting, since the innovations are no longer independent under the
tilted measure. We therefore pursue a different idea, which requires only a small amount of
conditioning, and treat the characteristic function of $W$ under the tilted measure in two
different ways.
\begin{itemize}
\item For low frequencies we expand $K(z)=\log\E e^{zW}$ around the real point $h$. This
requires a bound for $K'''$ in a complex neighborhood of zero. We obtain it by comparing
the logarithms of the moment-generating functions of two block sums
(Lemma~\ref{lem:cum:analytic}), and from estimates for cumulants
(Section~\ref{sec:proof:cumulants:and:moments}).
\item For high frequencies we first bound the characteristic function under the original
measure, where the conditioning argument applies, and then pass to the tilted measure by
means of Hadamard's three-lines theorem (Lemma~\ref{lem:higher:fourier}).
\end{itemize}
The two estimates are combined in Section~\ref{sec:proofs:BE:bound:and:cramer}. To apply
Theorem~\ref{thm:cramer:m:dep} to $S_n$, we approximate $S_n$ by sums $S_{n,m}$ of
$m$-dependent random variables, and truncate if only finitely many moments exist. The
necessary bounds are collected in Sections~\ref{sec:proofs:prelim} and~\ref{sec:proofs:upper:mgf}. Since Cram\'{e}r bounds concern relative errors, the passage from
$S_{n,m}$ back to $S_n$ is delicate. It requires a bound for the probability that $S_{n,m}$
belongs to an interval of random length, which is the subject of
Section~\ref{sec:randomized}. The Cram\'{e}r bounds are then proved in
Section~\ref{sec:proofs:cramer:weak}, and their optimality in
Section~\ref{sec:proofs:sharp}. Sections~\ref{sec:proof:nonuniform} and~\ref{sec:proof:coupling} deal with the non-uniform Berry--Esseen bound and with the
transport and coupling results, respectively.

\subsection{Preliminary results and notation}\label{sec:proofs:prelim}

Throughout the proofs we use the representation \eqref{eq_structure_condition}, and
$(\varepsilon_i')_{i\in\Z}$ denotes an independent copy of the innovations
$(\varepsilon_i)_{i\in\Z}$.

\medskip
\noindent\textit{Coupled versions.}
Recall from \eqref{defn:Xk:prime} that $X_k^{(l,')}$ is obtained from $X_k$ by replacing
the two innovations at distance exactly $l$ from $k$. We also need the version in which
all innovations at distance at least $l$ are replaced,
\begin{align}\label{defn_couple_star}
 X_k^{(l,*)}=g_k(\ldots,\varepsilon'_{k+l},\varepsilon_{k+l-1},
 \ldots,\varepsilon_{k-l+1},\varepsilon'_{k-l},\ldots),\qquad l\geq1.
\end{align}

\medskip
\noindent\textit{Sums over intervals.}
For every finite interval $I$ of consecutive integers put
\begin{align}\label{eq:interval:projection}
 \FF_I=\sigma(\varepsilon_i:i\in I),\qquad
 S_I=\sum_{k\in I}X_k,\qquad U_I=\E[S_I\mid\FF_I].
\end{align}
Thus $U_I$ is the part of $S_I$ that is determined by the innovations in $I$. The reason
for introducing it is that $U_I$ and $U_J$ are independent for disjoint intervals $I,J$.
The tails of such a projection are controlled by those of the sum: for an integrable random
variable $S$, a $\sigma$-algebra $\mathcal G$ and $y>0$,
\begin{align}\label{eq:projection:tail}
 \P\big(|\E[S\mid\mathcal G]|\geq y\big)\leq\frac2y\,\E\big(|S|-y/2\big)_+
 =\frac2y\int_{y/2}^\infty\P(|S|>t)\,\dd t .
\end{align}
Indeed, $|\E[S\mid\mathcal G]|-y/2\leq\E[(|S|-y/2)_+\mid\mathcal G]$ by conditional Jensen's
inequality, and it remains to apply Markov's inequality.

\medskip
\noindent\textit{Approximation by finite memory.}
Following \cite{Wu_fuk_nagaev}, we approximate $X_k$ by a function of the innovations close
to $k$. For $m\geq0$, let
\begin{align}
 \mathcal E_{k,m}&=\sigma(\varepsilon_i:|i-k|\leq m),\qquad
 X_{k,m}=\E[X_k\mid\mathcal E_{k,m}],\label{defn:m:dep}\\
 S_{I,m}&=\sum_{k\in I}X_{k,m},\qquad
 S_{n,m}=S_{\{1,\ldots,n\},m}.\label{eq:lem:m:approx:twosided:1}
\end{align}
The sequence $(X_{k,m})_{k\in\Z}$ is $2m$-dependent, and $m$-dependent in the causal case.
It need not be stationary, even if $(X_k)_{k\in\Z}$ is, since the functions $g_k$ may
depend on $k$. For this reason all bounds below are stated for arbitrary intervals $I$.
They also hold for \emph{rows}, by which we mean centered variables of the form
\eqref{eq_structure_condition} that are not necessarily stationary. For a row we use
$\theta_{0,\psi}=\sup_k\|X_k\|_\psi$ in place of $\|X_0\|_\psi$ in \eqref{defn:Theta}.

\medskip
\noindent\textit{Three elementary relations.}
The objects just introduced are related as follows; each relation is a consequence of
conditional Jensen's inequality. First, integrating out the copies in
\eqref{defn_couple_star} shows that
$\E[X_k^{(m+1,*)}\mid\sigma(\varepsilon_i:i\in\Z)]=X_{k,m}$. Secondly, conditioning
$X_k$ and $X_k^{(l,')}$ on the original and the copied innovations at distance at most $m$
from $k$ gives $X_{k,m}$ and its coupled version $X_{k,m}^{(l,')}$. Hence
\begin{align}\label{eq:m:dep:weak:coef}
 \|X_k-X_{k,m}\|_\psi\leq\|X_k-X_k^{(m+1,*)}\|_\psi,\qquad
 \|X_{k,m}-X_{k,m}^{(l,')}\|_\psi\leq\theta_{l,\psi}.
\end{align}
In particular, the $m$-approximation does not increase the dependence coefficients.
Thirdly, consider the increments
\begin{align*}
 \Delta_{k,j}=X_{k,j}-X_{k,j-1},\qquad j\geq1.
\end{align*}
For fixed $k$ these are martingale differences with respect to
$(\mathcal E_{k,j})_{j\geq0}$. Since $X_k^{(j,')}$ does not depend on
$\varepsilon_{k-j}$ and $\varepsilon_{k+j}$, we have
$\E[X_k^{(j,')}\mid\mathcal E_{k,j}]=X_{k,j-1}$, and therefore
\begin{align}\label{eq:prop:bound:mgf:upper:2}
 \Delta_{k,j}=\E[X_k-X_k^{(j,')}\mid\mathcal E_{k,j}],\qquad
 \|\Delta_{k,j}\|_\psi\leq\theta_{j,\psi}.
\end{align}
By martingale convergence, $X_{k,m}\to X_k$ almost surely and in $L^1$ as $m\to\infty$.
Consequently,
\begin{align}\label{telesope:sum:representation}
 X_k-X_{k,m}=\sum_{j>m}\Delta_{k,j},
\end{align}
where the series converges absolutely almost surely and in $L^1$ whenever
$\sum_{j\geq1}\theta_{j,1}<\infty$.

The following lemma extends the estimates in \cite[Theorem~1(iii)]{wu_2005},
\cite[Theorem~3]{wu_2011_asymptotic_theory} and
\cite[Equation~(2.15)]{Wu_fuk_nagaev} to the two-sided representation. It controls the
error of the $m$-approximation, the size of $S_I$, and the difference between $S_I$ and
its projection $U_I$.

\begin{lem}\label{lem:S_nm:approx:Lp}
For centered variables in $L^p$, $p\geq2$, $m\geq0$ and every finite interval $I$ of length $N$,
\begin{align}
 \tfrac12\|X_k-X_k^{(m+1,*)}\|_p
 &\leq\|X_k-X_{k,m}\|_p
 \leq\sqrt{p-1}\Big(\sum_{j>m}\theta_{j,p}^2\Big)^{1/2},
 \label{eq:single:memory}\\
 \|S_I-S_{I,m}\|_p
 &\leq 3\sqrt{(p-1)N}\sum_{j>m}\theta_{j,p},
 \label{eq:interval:memory}\\
 \|S_I\|_p&\leq 3\sqrt{(p-1)N}\sum_{j\geq0}\theta_{j,p}.
 \label{eq:interval:moment}
\end{align}
If $\Theta_{\ad,p}<\infty$, the upper bounds in \eqref{eq:single:memory}
and \eqref{eq:interval:memory} are $O(m^{-\ad-1/2})$ and
$O(\sqrt N\,m^{-\ad})$ for $m\geq1$.
For $\Psi_{p,\delta}(x)=x^p\log^\delta(e+x)$, $\delta\geq0$, the same
estimates hold up to constants depending on $p,\delta$, with the
$\Psi_{p,\delta}$-norm in place of the $L^p$-norm. In addition,
\begin{align}\label{eq:interval:boundary}
 \|S_I-U_I\|_{\Psi_{p,\delta}}
 \lesssim\sum_{j\geq1}\sqrt{j\wedge N}\,\theta_{j,\Psi_{p,\delta}}
 \leq\Theta_{1/2,\Psi_{p,\delta}}.
\end{align}
\end{lem}

\begin{proof}[Proof of Lemma~\ref{lem:S_nm:approx:Lp}]
\textit{Step~1: A martingale inequality.}
For martingale differences $D_1,D_2,\ldots$ in $L^p$, $p\geq2$, we have
\begin{align}\label{eq:martingale:norm}
 \Big\|\sum_iD_i\Big\|_p^2\leq(p-1)\sum_i\|D_i\|_p^2,
\end{align}
see \cite{rio:2009:moment}. For the reader's convenience we recall the argument. Let $S$
be the sum of the first $i-1$ differences and $\varphi(t)=\|S+tD_i\|_p^2$, $0\leq t\leq1$.
If $S+tD_i=0$ almost surely for some $t$, then $S=0$, or $D_i$ is a multiple of $S$ and
hence $D_i=0$ by the martingale property. In both cases there is nothing to prove.
Otherwise $\varphi$ is twice differentiable, and $\varphi'(0)$ is a multiple of
$\E[|S|^{p-2}SD_i]$, which vanishes by conditioning on $D_1,\ldots,D_{i-1}$. Moreover,
differentiating twice and using H\"older's inequality, we obtain
\begin{align*}
 \varphi''(t)\leq2(p-1)\|S+tD_i\|_p^{2-p}\,\E\big[|S+tD_i|^{p-2}D_i^2\big]
 \leq2(p-1)\|D_i\|_p^2 .
\end{align*}
Taylor's formula gives $\varphi(1)\leq\varphi(0)+(p-1)\|D_i\|_p^2$, and
\eqref{eq:martingale:norm} follows by induction.

\smallskip
\noindent\textit{Step~2: A single variable.}
For fixed $k$, the $\Delta_{k,j}$ are martingale differences in $j$. The upper bound in
\eqref{eq:single:memory} therefore follows from \eqref{telesope:sum:representation},
\eqref{eq:martingale:norm} and \eqref{eq:prop:bound:mgf:upper:2}. For the lower bound,
observe that $X_k$ and $X_k^{(m+1,*)}$ have the same conditional law given
$\mathcal E_{k,m}$, with conditional mean $X_{k,m}$. By the triangle inequality,
$\|X_k-X_k^{(m+1,*)}\|_p\leq2\|X_k-X_{k,m}\|_p$.

\smallskip
\noindent\textit{Step~3: Sums over $k$.}
Fix $j\geq1$. As $k$ varies, the increments $\Delta_{k,j}$ do not form a martingale
difference sequence. However, each of them is the sum of a forward and a backward
martingale difference. To see this, write
\begin{align*}
 \Delta_{k,j}
 =\Big(\Delta_{k,j}-\E[\Delta_{k,j}\mid\varepsilon_{k-j},\ldots,\varepsilon_{k+j-1}]\Big)
 +\E[\Delta_{k,j}\mid\varepsilon_{k-j},\ldots,\varepsilon_{k+j-1}]
 =:\Delta_{k,j}^{+}+\Delta_{k,j}^{-}.
\end{align*}
The first term is a function of the innovations with indices at most $k+j$, and its
conditional mean given those with indices at most $k+j-1$ is zero. Thus
$(\Delta_{k,j}^{+})_k$ is a martingale difference sequence as $k$ increases. The second
term is a function of the innovations with indices at least $k-j$. Integrating out
$\varepsilon_{k-j}$ leaves $\E[\Delta_{k,j}\mid\mathcal E_{k,j-1}]=0$, so that
$(\Delta_{k,j}^{-})_k$ is a martingale difference sequence as $k$ decreases. By
\eqref{eq:prop:bound:mgf:upper:2} and conditional Jensen,
$\|\Delta_{k,j}^{-}\|_p\leq\theta_{j,p}$ and $\|\Delta_{k,j}^{+}\|_p\leq2\theta_{j,p}$.
Applying \eqref{eq:martingale:norm} to both sequences gives, for every finite set $J$,
\begin{align}\label{eq:two:sided:shell:sum}
 \Big\|\sum_{k\in J}\Delta_{k,j}\Big\|_p
 \leq 3\sqrt{(p-1)|J|}\,\theta_{j,p}.
\end{align}
Summing over $j>m$ and using \eqref{telesope:sum:representation} proves
\eqref{eq:interval:memory}. The variables $X_{k,0}=\E[X_k\mid\varepsilon_k]$ are
independent and centered, so that $\|S_{I,0}\|_p\leq\sqrt{(p-1)N}\,\theta_{0,p}$ by
\eqref{eq:martingale:norm}. Together with \eqref{eq:interval:memory} for $m=0$ this gives
\eqref{eq:interval:moment}.

If $\Theta_{\ad,p}<\infty$, then $\sum_{j>m}\theta_{j,p}\leq m^{-\ad}\Theta_{\ad,p}$.
Moreover, $\sup_{j>m}\theta_{j,p}\lesssim m^{-1-\ad}\Theta_{\ad,p}$, as one sees by summing
the terms in \eqref{defn:Theta} with indices between $m/2$ and $m$. These two bounds give
the asserted orders.

\smallskip
\noindent\textit{Step~4: Orlicz norms.}
Put $f(x)=\Psi_{p,\delta}(|x|)$. We verify \eqref{eq:martingale:norm} for the
$\Psi_{p,\delta}$-norm, with a constant depending on $p$ and $\delta$ in place of $p-1$.
The remaining arguments of Steps~2 and 3 then apply without change. By homogeneity we
may assume that $a_i=\|D_i\|_{\Psi_{p,\delta}}$ satisfies $\sum_ia_i^2=1$, omitting zero
terms. Differentiation gives $|f''(x)|\lesssim|x|^{p-2}\log^\delta(e+|x|)$. Comparing $|x|$
and $|y|$ in the Taylor remainder, we obtain for $0\leq a\leq1$
\begin{align*}
 |f(x+ay)-f(x)-ayf'(x)|\leq Ca^2\big(f(x)+f(y)\big).
\end{align*}
Take $x=S$, the sum of the preceding differences, $y=D_i/a_i$ and $a=a_i$. The linear
term has expectation zero by conditioning, and $\E f(D_i/a_i)\leq1$. Hence
$1+\E f(S+D_i)\leq(1+Ca_i^2)(1+\E f(S))$. Iterating, the expectation of $f$ at the
full sum is at most $e^C$, and the bound for the norm follows by convexity.

\smallskip
\noindent\textit{Step~5: The projection.}
Write $S_I-U_I$ as the sum over $k\in I$ of $X_k-\E[X_k\mid\FF_I]$, and expand $X_k$ by
means of \eqref{telesope:sum:representation} with $m=0$. The term $X_{k,0}$ is
$\FF_I$-measurable. So is $\Delta_{k,j}$, unless $k$ is within $j$ places of one of the
ends of $I$. There are at most $2j\wedge N$ such indices. Applying
\eqref{eq:two:sided:shell:sum}, in the version of Step~4, to these indices, and
conditional Jensen to their projections onto $\FF_I$, we obtain
\begin{align*}
 \|S_I-U_I\|_{\Psi_{p,\delta}}
 \lesssim\sum_{j\geq1}\sqrt{2j\wedge N}\,\theta_{j,\Psi_{p,\delta}},
\end{align*}
which is \eqref{eq:interval:boundary}.
\end{proof}

We shall also frequently use the following bounds for the Gaussian
Mills ratio, where the lower bound is due to Birnbaum \cite{birnbaum:1942}:
\begin{align}\label{eq:birnbaum}
\frac{\sqrt{4+x^2}-x}{2}
\leq \frac{1-\Phi(x)}{\phi(x)}
\leq \frac{1}{x}, \qquad x>0.
\end{align}
In particular, $1-\Phi(x)\asymp\rho(x)$ uniformly for $x\geq0$, where
$\rho(x)=\phi(x)/(1+x)$. Moreover, each of the functions $g=\phi$, $g=\rho$ and
$g=1-\Phi$ satisfies $|(\log g)'(z)|\leq1+z$ for $z\geq0$; for the last one this is the
lower bound in \eqref{eq:birnbaum}. Hence a shift of the argument by $v$ changes these
functions as follows:
\begin{align}\label{eq:gauss:shift}
 \Big|\log\frac{g(x+v)}{g(x)}\Big|\leq|v|\,(1+x+v_+),\qquad x\geq0,\ x+v\geq0 .
\end{align}

\subsection{Concentration and exponential moments of block sums}\label{sec:proofs:upper:mgf}

In this section we work under Assumption~\ref{ass_dependence_main_I}, that is, the
dependence coefficients are controlled in the Orlicz norm $\|\cdot\|_{\psi_1}$. We need two
facts: the error of the $m$-approximation has stretched exponential tails, and block sums
have a $\psi_1$-norm of the order of the square root of their length.

\begin{cor}\label{cor:m:approx:psi1}
Grant Assumption~\ref{ass_dependence_main_I} and put $S_{I,\infty}=S_I$.
For $0\leq m<s\leq\infty$ and $u\geq1$ we have
\begin{align}\label{eq:m:approx:psi1:tail}
 \P\Big(|S_{I,s}-S_{I,m}|>C\sqrt{|I|}\,u^{3/2}
                  \sum_{m<j\leq s}\theta_{j,\psi_1}\Big)\leq e^{-u}.
\end{align}
\end{cor}

\begin{proof}[Proof of Corollary~\ref{cor:m:approx:psi1}]
We bound moments of high order and apply Markov's inequality. By Remark~\ref{rem:ass:I:ass:III:relation}, $\theta_{j,q}\leq2q\theta_{j,\psi_1}$ for $q\geq2$.
Summing \eqref{eq:two:sided:shell:sum} over $m<j\leq s$ therefore gives
\begin{align*}
 \|S_{I,s}-S_{I,m}\|_q\leq6q^{3/2}\sqrt{|I|}\,\Sigma,\qquad
 \Sigma=\sum_{m<j\leq s}\theta_{j,\psi_1}.
\end{align*}
If $\Sigma=0$, then $S_{I,s}=S_{I,m}$ almost surely. Otherwise take $q=2u$ and
$y=6(2e)^{3/2}\sqrt{|I|}\,u^{3/2}\Sigma$. By Markov's inequality,
\begin{align*}
 \P\big(|S_{I,s}-S_{I,m}|>y\big)
 \leq\Big(\frac{6q^{3/2}\sqrt{|I|}\,\Sigma}{y}\Big)^q=e^{-3u}\leq e^{-u},
\end{align*}
which is \eqref{eq:m:approx:psi1:tail} with $C=6(2e)^{3/2}$.
\end{proof}

\begin{prop}\label{prop:bound:mgf:upper}
Grant Assumption~\ref{ass_dependence_main_I} with $\ad\geq1/2$.
Then, uniformly in $m$ and $I$,
\begin{align}\label{eq:prop:bound:mgf:upper}
 \|S_{I,m}\|_{\psi_1}\lesssim\sqrt{|I|}\,\Theta_{1/2,\psi_1}.
\end{align}
\end{prop}

\begin{proof}[Proof of Proposition~\ref{prop:bound:mgf:upper}]
\textit{Step~1: Independent summands.}
Let $V_1,\ldots,V_N$ be independent centered random variables with
$\|V_i\|_{\psi_1}\leq b$. We claim that
\begin{align}\label{eq:psi1:independent}
 \|V_1+\ldots+V_N\|_{\psi_1}\lesssim b\sqrt N .
\end{align}
We may assume $b>0$. Then $\E e^{|V_i|/b}\leq2$ and hence
$\E|V_i|^q\leq 2q!\,b^q$ for $q\in\N$. Expanding the exponentials and
using independence, we obtain for $|u|b\leq1/2$
\begin{align*}
 \E e^{u\sum_{i=1}^N V_i}
 \leq\Big(1+2\sum_{q=2}^\infty(|u|b)^q\Big)^N
 \leq e^{4Nu^2b^2}.
\end{align*}
Taking $u=\pm(2b\sqrt N)^{-1}$ and using $e^{|x|}\leq e^x+e^{-x}$ gives
\begin{align*}
 \E\exp\Big(\frac{|V_1+\ldots+V_N|}{2b\sqrt N}\Big)\leq2e .
\end{align*}
By Jensen's inequality, raising the exponential to the power
$\log 2/\log(2e)$ bounds its expectation by two, which proves
\eqref{eq:psi1:independent}.

\smallskip
\noindent\textit{Step~2: Reduction to independence.}
We apply Step~1 to the increments in \eqref{telesope:sum:representation}.
For fixed $j\geq1$, split $I$ into the residue classes
\begin{align*}
 I_l=\{k\in I:k\equiv l\bmod (2j+1)\},\qquad 1\leq l\leq2j+1.
\end{align*}
For distinct $k\in I_l$ the sets of innovations
$\{\varepsilon_{k-j},\ldots,\varepsilon_{k+j}\}$ are disjoint, so that the corresponding
increments $\Delta_{k,j}$ are independent. By \eqref{eq:psi1:independent},
\eqref{eq:prop:bound:mgf:upper:2} and the Cauchy--Schwarz inequality,
\begin{align*}
 \Big\|\sum_{k\in I}\Delta_{k,j}\Big\|_{\psi_1}
 \lesssim\theta_{j,\psi_1}\sum_{l=1}^{2j+1}\sqrt{|I_l|}
 \leq\theta_{j,\psi_1}\sqrt{(2j+1)|I|}.
\end{align*}
The variables $X_{k,0}=\E[X_k\mid\varepsilon_k]$ are independent, whence
$\|S_{I,0}\|_{\psi_1}\lesssim\sqrt{|I|}\,\|X_0\|_{\psi_1}$. Consequently,
\begin{align*}
 \|S_{I,m}\|_{\psi_1}
 &\leq\|S_{I,0}\|_{\psi_1}
       +\sum_{j=1}^m\Big\|\sum_{k\in I}\Delta_{k,j}\Big\|_{\psi_1}\\
 &\lesssim\sqrt{|I|}\Big(\|X_0\|_{\psi_1}
            +\sum_{j=1}^m\sqrt{2j+1}\,\theta_{j,\psi_1}\Big)
 \lesssim\sqrt{|I|}\,\Theta_{1/2,\psi_1},
\end{align*}
as claimed.
\end{proof}

\subsection{Cumulants and moments}\label{sec:proof:cumulants:and:moments}

The purpose of this section is to control the third derivative of
$K(z)=\log\E e^{zW}$ for the block sums $W$ to which Theorem~\ref{thm:cramer:m:dep} will
be applied. We proceed in four steps: a comparison of two such logarithms
(Lemma~\ref{lem:cum:analytic}), a bound for cumulants of the $m$-approximations
(Lemma~\ref{lem:cumulant:chaining}), the effect of truncation
(Lemma~\ref{lem:cumulant:truncation}), and finally the bounds for $K'''$ in the case of
finitely many moments (Corollary~\ref{lem:cumulant:gaussian}) and under Assumption~\ref{ass_dependence_main_I} (Lemma~\ref{lem:log:third:I}).

\subsubsection{Comparison of moment-generating functions}

We use the factorization of Heinrich
\cite[Lemma~3.1, (3.1)--(3.2)]{heinrich:ptrf:1982} for one-dependent
random variables. All logarithms below are chosen to vanish at zero.

\begin{lem}\label{lem:cum:analytic}
Let $(B_i,\widetilde B_i)_{1\leq i\leq L}$ be a centered one-dependent
array and suppose that $\max_i(\|B_i\|_{\psi_1}+\|\widetilde B_i\|_{\psi_1})
\leq b$ for some $b>0$. Then, for $b|z|\leq c$, $z\in\C$, with $c>0$
sufficiently small, both logarithms below are analytic and
\begin{align}\label{eq:log:comparison}
 \bigg|\log\E e^{z\sum_{i=1}^L B_i}
       -\log\E e^{z\sum_{i=1}^L \widetilde B_i}\bigg|
 \lesssim |z|^2 b\sum_{i=1}^L\|B_i-\widetilde B_i\|_4 .
\end{align}
If $|B_i|\vee|\widetilde B_i|\leq b$ almost surely, the same estimate
holds with $\|\cdot\|_1$ in place of $\|\cdot\|_4$.

Moreover, let $W=\sum_{i=1}^L B_i$, $L\lesssim n/m$. If
\begin{align}\label{eq:log:blocks}
 \max_i\|B_i\|_8\lesssim\sqrt m,\qquad
 \max_i\|B_i\|_{\psi_1}\lesssim\rd,\qquad
 |\E W^3|\lesssim n,\qquad \rd\geq m\geq1,
\end{align}
then $K(z)=\log\E e^{zW}$ is analytic for $|z|\leq c/\rd$ and
\begin{align}\label{eq:log:third:II}
 \sup_{|z|\leq c/\rd}|K'''(z)|\lesssim n .
\end{align}
Here $c>0$ depends only on the constants in \eqref{eq:log:blocks}.
\end{lem}

The proof is given in Appendix~\ref{sec:appendix:heinrich}. The second part,
\eqref{eq:log:third:II}, will be used in the proof of Theorem~\ref{thm:cramer:weak:II}.

\subsubsection{Cumulants of the approximating sums}

For a random variable $X$ and $q \in \N$, we denote by
\begin{align}\label{cum:q:def}
\cum_q(X) = \cum(X,\dots,X)
\end{align}
its cumulant of order $q$, where the right-hand side contains $X$ $q$-times, and
$\cum(\cdot)$ denotes the usual joint cumulant. The next lemma shows that the cumulants of
$S_{n,m}$ are of order $n$ if the dependence decays sufficiently fast, and identifies
their limits.

\begin{lem}\label{lem:cumulant:chaining}
Grant Assumption~\ref{ass_dependence_main_III} with $\ad \geq 0$ and $p \geq 2$, $p \in \N$. Then, uniformly for $1\leq m\leq n$,
\begin{align}\label{eq:cumulant:chaining:fixed}
\big|\cum_p(S_{n,m})\big|
\lesssim n\big(1+m^{(p/2-1-\ad)_+}\big).
\end{align}
In particular, if $\Theta_{\ad,3}<\infty$ for some $\ad\geq1/2$, then
\begin{align}\label{eq:cumulant:chaining:third:m}
\sup_{1 \leq m \leq n,\, 1 \leq n} n^{-1}\big|\E S_{n,m}^3\big|<\infty.
\end{align}
If $\ad\geq p/2-1$, then $\kappa_p=\lim_{n\to\infty}n^{-1}\cum_p(S_n)$
exists and, for $1\leq m\leq n$,
\begin{align}\label{eq:cumulant:limit}
 |\cum_p(S_{n,m})-n\kappa_p|
 \lesssim\sum_{l=1}^m l^{p/2}\theta_{l,p}
        +n\sum_{l>m} l^{p/2-1}\theta_{l,p}.
\end{align}
\end{lem}

\begin{proof}[Proof of Lemma~\ref{lem:cumulant:chaining}]
The idea is to increase the memory $m$ step by step, and to control the change of the
cumulant in each step. Throughout, $I$ is an interval of $N$ consecutive integers, and all
bounds are uniform in its position.

\smallskip
\noindent\textit{Step~1: One step of the memory.}
Let $1\leq r<s\leq2r$, or $r=0$ and $s=1$, and put $a=r\vee1$. We show that
\begin{align}\label{eq:lem:cumulant:chaining:4}
 |\cum_p(S_{I,s})-\cum_p(S_{I,r})|
 \lesssim N a^{p/2-1}\sum_{l=r+1}^s\theta_{l,p}.
\end{align}
By Lemma~\ref{lem:S_nm:approx:Lp} and summation of \eqref{eq:two:sided:shell:sum}, we
have for every interval $J$
\begin{align}\label{eq:cumulant:chaining:blockmom}
 \|S_{J,r}\|_p+\|S_{J,s}\|_p\lesssim\sqrt{|J|},\qquad
 \|S_{J,s}-S_{J,r}\|_p\lesssim\sqrt{|J|}\sum_{l=r+1}^s\theta_{l,p}.
\end{align}
Suppose first that $a\leq N$. Divide $I$ into $L=\lfloor N/a\rfloor$
consecutive intervals $\mathcal I_1,\ldots,\mathcal I_L$ of length $a$, adding any
remaining indices to the last interval. By multilinearity,
$\cum_p(S_{I,s})-\cum_p(S_{I,r})$ is the sum over all tuples
$1\leq i_1,\ldots,i_p\leq L$ of
\begin{align}\label{eq:cumulant:tuple}
 \cum(S_{\mathcal I_{i_1},s},\ldots,S_{\mathcal I_{i_p},s})
 -\cum(S_{\mathcal I_{i_1},r},\ldots,S_{\mathcal I_{i_p},r}).
\end{align}
We need two observations. The first is that only few tuples contribute. Recall that a
joint cumulant vanishes whenever its arguments split into two independent groups. The
innovations entering a block extend by at most $2a$ indices beyond either end of the
corresponding interval, so that two blocks are independent if their indices differ by
more than $d=4$. Call a tuple connected if the graph on $\{1,\ldots,p\}$ which joins $j$
and $k$ whenever $|i_j-i_k|\leq d$ is connected. For a tuple that is not connected both
cumulants in \eqref{eq:cumulant:tuple} vanish. For a connected tuple,
$|i_j-i_1|\leq d(p-1)$ for all $j$, by following a path from $1$ to $j$. Thus there are
at most
\begin{align}\label{eq:connected:tuples}
 L\{2d(p-1)+1\}^{p-1}=O(L)
\end{align}
connected tuples, including repetitions.

The second observation is that each term \eqref{eq:cumulant:tuple} is small. For
$Y_1,\ldots,Y_p\in L^p$ we have
\begin{align}\label{eq:moment:cumulant:formula}
 \cum(Y_1,\ldots,Y_p)
 =\sum_{\pi}(-1)^{|\pi|-1}(|\pi|-1)!
           \prod_{A\in\pi}\E\prod_{i\in A}Y_i ,
\end{align}
where $\pi$ runs over the partitions of $\{1,\ldots,p\}$. By H\"older's
inequality the absolute value of this cumulant is bounded by
$C_p\prod_i\|Y_i\|_p$. Replacing the arguments in \eqref{eq:cumulant:tuple} one at a time,
we write the difference as a sum of $p$ cumulants, each of which has one argument of
the form $S_{\mathcal I_i,s}-S_{\mathcal I_i,r}$. By \eqref{eq:cumulant:chaining:blockmom}
each of them is bounded by $Ca^{p/2}\sum_{l=r+1}^s\theta_{l,p}$. Summing over the
connected tuples and using $L\leq N/a$ gives \eqref{eq:lem:cumulant:chaining:4}.
If $a>N$, we use the same argument with the single interval $I$, since
$N^{p/2}\leq Na^{p/2-1}$.

\smallskip
\noindent\textit{Step~2: Proof of \eqref{eq:cumulant:chaining:fixed}.}
The variables $X_{k,0}$ are independent, whence $|\cum_p(S_{I,0})|\lesssim N$. Apply
\eqref{eq:lem:cumulant:chaining:4} first with $r=0$, $s=1$, and then with
$s=2r\wedge m$ for $r=1,2,4,\ldots$, $r<m$. Since $a^{p/2-1}\leq l^{p/2-1}$ for $l>r$,
summation gives
\begin{align*}
 |\cum_p(S_{I,m})|
 \lesssim N\Big(1+\sum_{l=1}^m l^{p/2-1}\theta_{l,p}\Big)
 \lesssim N\big(1+m^{(p/2-1-\ad)_+}\big),
\end{align*}
by \eqref{defn:Theta}. This proves \eqref{eq:cumulant:chaining:fixed}, and
\eqref{eq:cumulant:chaining:third:m} is the special case $p=3$. The argument applies to
rows as well.

\smallskip
\noindent\textit{Step~3: Removing the approximation.}
Now let $\ad\geq p/2-1$. Since $S_{I,r}\to S_I$ in $L^p$ as $r\to\infty$,
\eqref{eq:moment:cumulant:formula} shows that the cumulants converge as well.
Summing \eqref{eq:lem:cumulant:chaining:4} for $r=m,2m,4m,\ldots$
and $s=2r$ therefore yields
\begin{align}\label{eq:cumulant:memory}
 |\cum_p(S_I)-\cum_p(S_{I,m})|
 \lesssim N\sum_{l>m}l^{p/2-1}\theta_{l,p}.
\end{align}

\smallskip
\noindent\textit{Step~4: Additivity over intervals.}
Divide $\{1,\ldots,kn\}$ into $k$ consecutive intervals $I_1,\ldots,I_k$ of
length $n$, and let $m\leq n$. We claim that
\begin{align}\label{eq:cumulant:additive}
 \bigg|\cum_p(S_{kn,m})-\sum_{i=1}^k\cum_p(S_{I_i,m})\bigg|
 \lesssim k\sum_{l=1}^m l^{p/2}\theta_{l,p}.
\end{align}
To see this, we repeat Steps~1 and 2 for the interval $\{1,\ldots,kn\}$, but subdivide
each $I_i$ separately in every step. If we subtract from the difference of cumulants on
$\{1,\ldots,kn\}$ the $k$ differences on the intervals $I_i$, the only tuples that
remain are those containing blocks from two different intervals $I_i$. Since such a
tuple is connected, all its blocks lie within $4(p-1)$ blocks of a division point. Hence
there are $O(1)$ such tuples per division point, each contributing at most
$Ca^{p/2}\sum_{l=r+1}^s\theta_{l,p}\leq C\sum_{l=r+1}^sl^{p/2}\theta_{l,p}$. At $r=0$
the cumulants themselves add up by independence. Summation over the steps gives
\eqref{eq:cumulant:additive}.

\smallskip
\noindent\textit{Step~5: Existence of the limit.}
Put $c_n=\cum_p(S_n)$. By stationarity of the original sequence,
$\cum_p(S_{I_i})=c_n$ for all $i$. Combining \eqref{eq:cumulant:memory}, applied to
$\{1,\ldots,kn\}$ and to each $I_i$, with \eqref{eq:cumulant:additive}, we obtain
\begin{align}\label{eq:cumulant:cauchy}
 \bigg|\frac{c_{kn}}{kn}-\frac{c_n}n\bigg|
 \lesssim\frac1n\sum_{l=1}^m l^{p/2}\theta_{l,p}
             +\sum_{l>m}l^{p/2-1}\theta_{l,p},\qquad 1\leq m\leq n.
\end{align}
Take $m=n$ and denote the right-hand side by $\rho_n$. Since
$\sum_{l\geq1}l^{p/2-1}\theta_{l,p}<\infty$, dominated convergence gives $\rho_n\to0$.
Interchanging the roles of $n$ and $k$ and using the triangle inequality, we get
$|c_n/n-c_k/k|\lesssim\rho_n+\rho_k$. Hence $(c_n/n)_{n\geq1}$ is a Cauchy sequence, with
limit $\kappa_p$, say. Letting $k\to\infty$ in \eqref{eq:cumulant:cauchy} for fixed
$m\leq n$, and applying \eqref{eq:cumulant:memory} once more with $I=\{1,\ldots,n\}$,
proves \eqref{eq:cumulant:limit}.
\end{proof}

\subsubsection{Truncated blocks}

If only finitely many moments exist, the moment-generating function of $S_{n,m}$ need
not be finite, and we have to truncate. We do so at the level of blocks. For $4m\leq n$
put $L=\lfloor n/(4m)\rfloor$ and let
\begin{align*}
 \mathcal I_l=\{4m(l-1)+1,\ldots,4ml\},\quad 1\leq l<L,\qquad
 \mathcal I_L=\{4m(L-1)+1,\ldots,n\}.
\end{align*}
In particular, $4m\leq|\mathcal I_L|<8m$. We use this partition throughout and put
\begin{align}\label{defn:blocks:trunc:1}
B_{l,m}=\sum_{k\in \mathcal{I}_l}X_{k,m},\qquad
\hat B_{l,m}=\mathrm{t}_{\rd}(B_{l,m})-\E\mathrm{t}_{\rd}(B_{l,m}),
\end{align}
where $\rd>0$ is the truncation level and, for any level $b>0$,
\begin{align}\label{eq:common:taper}
 \mathrm t_b(x)=\operatorname{sgn}(x)
 \big\{(|x|\wedge b)-((|x|-b)_+\wedge b)\big\}.
\end{align}
The function $\mathrm t_b$ is $1$-Lipschitz, equals $x$ for $|x|\leq b$, and vanishes for
$|x|\geq2b$. In particular $|\mathrm t_b(x)|\leq b\wedge|x|$ and
$|\hat B_{l,m}|\leq2\rd$. Since $B_{l,m}$ depends only on the innovations at distance at
most $m$ from $\mathcal I_l$, and $|\mathcal I_l|\geq4m$, the blocks are one-dependent.
Define
\begin{align}\label{eq:lem:high:frequency:II}
\widetilde S_{n,m} =\sum_{l=1}^L\mathrm{t}_{\rd}(B_{l,m}), \qquad
\hat S_{n,m} =\sum_{l=1}^L\hat B_{l,m},\qquad \hat\sigma_{n,m}^2=\E\hat S_{n,m}^2.
\end{align}
The next lemma shows that truncation changes the cumulants of low order only slightly.

\begin{lem}\label{lem:cumulant:truncation}
Grant Assumption~\ref{ass_dependence_main_III} with $\ad\geq1/2$ and $p>2$.
Suppose that $m\to\infty$, $m=o(n)$, $\rd\to\infty$, and $\sqrt{m\log\rd}=o(\rd)$.
Then, for every fixed integer $2\leq q<p$ and also for $q=p$ if $p\geq3$ is integral,
\begin{align}\label{eq:cumulant:truncation}
\big|\cum_q(\hat S_{n,m}) -\cum_q(S_{n,m})\big| \lesssim
n\rd^{q-p}.
\end{align}
Moreover, with $\mu_{\rd}=\E\widetilde S_{n,m}$, we have
\begin{align}
 \sum_{l=1}^L\P(|B_{l,m}|>\rd)&\lesssim n\rd^{-p}, \quad
 |\mu_{\rd}| \lesssim n\rd^{1-p},\label{eq:fine:block:tails}\\
 \big|\E\hat S_{n,m}^2-n\sigma^2\big|
 &\lesssim nm^{-\ad}+n^{(1-\ad)_+}
             +n\rd^{2-p}.\label{eq:fine:block:variance}
\end{align}
\end{lem}

\begin{proof}[Proof of Lemma~\ref{lem:cumulant:truncation}]
\textit{Step~1: Tails of a block.}
By \eqref{eq:m:dep:weak:coef}, the dependence coefficients of the row $(X_{k,m})_k$ are
bounded by those of $(X_k)_k$. Hence Lemmas~\ref{lem:S_nm:approx:Lp} and~\ref{lem:fn}
give, uniformly in $l$,
\begin{align}\label{eq:block:tail}
\|B_{l,m}\|_p\lesssim\sqrt m,\qquad
\P(|B_{l,m}|>u) \lesssim mu^{-p}+e^{-cu^2/m},\quad u\geq1.
\end{align}
For $u\geq\rd$ the exponential term is $O(mu^{-p})$, since
$u^2/(m\log u)\geq\rd^2/(m\log\rd)\to\infty$. Since
$\E|Y|^s\ind_{\{|Y|>b\}}=b^s\P(|Y|>b)+s\int_b^\infty u^{s-1}\P(|Y|>u)\,\dd u$ for any
random variable $Y$, we obtain for $b\geq\rd$ and $1\leq s<p$
\begin{align}\label{eq:block:tail:moment}
 \E|B_{l,m}|^s\ind_{\{|B_{l,m}|>b\}}
 &\lesssim m\bigg(b^{s-p}+\int_b^\infty u^{s-p-1}\,\dd u\bigg)
 \lesssim mb^{s-p}.
\end{align}
For $p\geq3$ the bound \eqref{eq:block:tail:moment} also holds for $s=p$. Here we use the
assertion for rows in Lemma~\ref{lem:integrated:tails} with $\delta=0$: the integral of the
exponential term, including the boundary term, is $O(m^{p/2}e^{-c' b^2/m})=o(1)$ since
$\sqrt{m\log m}=o(\rd)$, and the remaining contribution is $O(m)$ by the moment bound
stated there.

\smallskip
\noindent\textit{Step~2: Moments of products.}
Fix $q$ as in the lemma, and let $s\leq q$ and $i_1,\ldots,i_s$ be block indices. Put
$M=\max_{1\leq j\leq s}|B_{i_j,m}|$. The two products below coincide if $M\leq\rd$, and
both are bounded by $M^s$ in absolute value. Hence, by \eqref{eq:block:tail:moment},
\begin{align*}
 \bigg|\E\prod_{j=1}^s\mathrm t_{\rd}(B_{i_j,m})
             -\E\prod_{j=1}^s B_{i_j,m}\bigg|
 \leq2\E M^s\ind_{\{M>\rd\}}
 \leq2\sum_{j=1}^s\E|B_{i_j,m}|^s\ind_{\{|B_{i_j,m}|>\rd\}}
 \lesssim m\rd^{s-p}.
\end{align*}

\smallskip
\noindent\textit{Step~3: Cumulants.}
Centering does not affect cumulants of order $q\geq2$, so we may work with
$\mathrm t_{\rd}(B_{l,m})$ instead of $\hat B_{l,m}$. In each product in
\eqref{eq:moment:cumulant:formula}, replace the moments one at a time. When a moment of
degree $s$ is replaced, the remaining moments have total degree $q-s$, and their product
is $O(m^{(q-s)/2})=O(\rd^{q-s})$ by H\"older's inequality and
\eqref{eq:block:tail}. By Step~2, each joint cumulant of $q$ blocks thus changes by at
most $Cm\rd^{q-p}$. Since the blocks are one-dependent, only the $O(n/m)$ connected tuples
in \eqref{eq:connected:tuples} with $d=1$ contribute. Summation proves
\eqref{eq:cumulant:truncation}.

\smallskip
\noindent\textit{Step~4: Remaining assertions.}
Summing \eqref{eq:block:tail} at $u=\rd$ over $l$ gives the first
bound in \eqref{eq:fine:block:tails}. For the second, we use $\E B_{l,m}=0$ and
\begin{align*}
 |\mathrm t_{\rd}(B_{l,m})-B_{l,m}| \leq 2|B_{l,m}|\ind_{\{|B_{l,m}|>\rd\}},
\end{align*}
and apply \eqref{eq:block:tail:moment} with $s=1$ to each block. Finally,
\eqref{eq:fine:block:variance} follows from \eqref{eq:cumulant:truncation} with $q=2$
and from \eqref{eq:interval:variance} with $I=\{1,\ldots,n\}$.
\end{proof}

\subsubsection{The third derivative for truncated blocks}

For the truncated sum $\hat S_{n,m}$ we bound the derivatives of the logarithm of the
moment-generating function by comparison with independent Gaussian random variables.

\begin{cor}\label{lem:cumulant:gaussian}
Grant Assumption~\ref{ass_dependence_main_III} with $\ad\geq1/2$
and $p\geq3$, and suppose that $\sigma^2>0$. Let $m\to\infty$,
$m=o(n)$, $\rd\to\infty$ and $\sqrt{m\log\rd}=o(\rd)$. Then
$K(z)=\log\E e^{z\hat S_{n,m}}$ is analytic for $|z|\leq c/\rd$
with $c>0$ sufficiently small, and for each fixed integer $j\geq4$,
\begin{align}\label{eq:cumulant:gaussian}
 \sup_{|z|\leq c/\rd}|K^{(j)}(z)|
 \lesssim \frac nm\rd^{j-1}\log(e+m).
\end{align}
Moreover,
\begin{align}\label{eq:cumulant:gaussian:third}
 |K'''(z)|\lesssim n\Big(1+|z|\frac{\rd^3}m\log(e+m)\Big),
 \qquad |z|\leq c/\rd .
\end{align}
\end{cor}

\begin{proof}[Proof of Corollary~\ref{lem:cumulant:gaussian}]
We show that $K(z)$ is close to $n\sigma^2z^2/2$ on a disk of radius $2c/\rd$. Since the
derivatives of order at least three of the latter function vanish, Cauchy's estimate then
gives \eqref{eq:cumulant:gaussian}.

\smallskip
\noindent\textit{Step~1: Gaussian coupling of the blocks.}
Recall that $U_{\mathcal I_l}$ is the conditional expectation of
$S_{\mathcal I_l}$ given the innovations in $\mathcal I_l$. By Lemma~\ref{lem:W1:gaussian:two:sided} we may couple each $U_{\mathcal I_l}$
with $G_l\sim\mathcal N(0,\sigma^2|\mathcal I_l|)$ so that
$\|U_{\mathcal I_l}-G_l\|_1\lesssim\log(e+m)$. More precisely, given
$U_{\mathcal I_l}$, we draw $G_l$ from its conditional law in this coupling, using a
separate independent uniform random variable for each $l$. Since the
$U_{\mathcal I_l}$ are independent, so are the $G_l$. Moreover, the pairs
$(B_{l,m},G_l)$ are one-dependent. By \eqref{eq:interval:memory}
and \eqref{eq:interval:boundary},
\begin{align}\label{eq:cumulant:gaussian:coupling}
 \|B_{l,m}-G_l\|_1
 &\leq\|S_{\mathcal I_l,m}-S_{\mathcal I_l}\|_1
      +\|S_{\mathcal I_l}-U_{\mathcal I_l}\|_1
      +\|U_{\mathcal I_l}-G_l\|_1 \nonumber\\
 &\lesssim m^{1/2-\ad}+1+\log(e+m)\lesssim\log(e+m).
\end{align}

\smallskip
\noindent\textit{Step~2: Comparison with truncated Gaussian variables.}
By symmetry, $\E\mathrm t_{\rd}(G_l)=0$. Since $\mathrm t_{\rd}$ is $1$-Lipschitz,
$\|\hat B_{l,m}-\mathrm t_{\rd}(G_l)\|_1\leq2\|B_{l,m}-G_l\|_1$. Both variables are
bounded by $2\rd$. For $|z|\leq 2c/\rd$, the second assertion of
Lemma~\ref{lem:cum:analytic} for bounded variables, with $b=6\rd$, and
\eqref{eq:cumulant:gaussian:coupling} give
\begin{align*}
 \bigg|K(z)-\sum_{l=1}^L\log\E e^{z\mathrm t_{\rd}(G_l)}\bigg|
 \lesssim |z|^2\rd L\log(e+m)\lesssim \frac n{m\rd}\log(e+m).
\end{align*}

\smallskip
\noindent\textit{Step~3: Removing the truncation of the Gaussian variables.}
By the Cauchy--Schwarz inequality,
\begin{align*}
 |\E e^{z\mathrm t_{\rd}(G_l)}-\E e^{zG_l}|
 &\leq2(\E e^{2|zG_l|})^{1/2}\P(|G_l|>\rd)^{1/2}
 \lesssim e^{-c'\rd^2/m}=o(\rd^{-1}).
\end{align*}
Here we used that $|\mathcal I_l|<8m$ implies
$\E e^{2|zG_l|}\leq2e^{16|z|^2m\sigma^2}=O(1)$, and the assumption
$\sqrt{m\log\rd}=o(\rd)$. Since
$\E e^{zG_l}=e^{z^2|\mathcal I_l|\sigma^2/2}=1+o(1)$ uniformly in $l$,
the difference of the two logarithms is $o(\rd^{-1})$ as well. Summing over $l$
and using $\sum_l|\mathcal I_l|=n$, we conclude that
\begin{align*}
 \sup_{|z|\leq2c/\rd}\big|K(z)-n\sigma^2z^2/2\big|\lesssim\frac n{m\rd}\log(e+m).
\end{align*}

\smallskip
\noindent\textit{Step~4: Derivatives.}
By Cauchy's estimate (cf.\ \cite[Theorem~III.7.3]{lang:book:complex:analysis:1999}) on
circles of radius $c/\rd$, the preceding bound gives, for $j\geq3$,
\begin{align*}
 \sup_{|z|\leq c/\rd}|K^{(j)}(z)|
 \lesssim \rd^j\sup_{|z|\leq2c/\rd}|K(z)-n\sigma^2z^2/2|
 \lesssim \frac nm\rd^{j-1}\log(e+m),
\end{align*}
which is \eqref{eq:cumulant:gaussian}. For the third derivative this is not sufficient,
and we use the third cumulant instead. By \eqref{eq:cumulant:chaining:third:m} and
\eqref{eq:cumulant:truncation} with $q=3$ we have
$|K'''(0)|\lesssim n(1+\rd^{3-p})\lesssim n$. Integrating
\eqref{eq:cumulant:gaussian} with $j=4$ along the segment from zero to
$z$ proves \eqref{eq:cumulant:gaussian:third}.
\end{proof}

\subsubsection{The third derivative under exponential moments}

Under Assumption~\ref{ass_dependence_main_I} no truncation is needed, and we bound the
third derivative by increasing the memory step by step.

\begin{lem}\label{lem:log:third:I}
Grant Assumption~\ref{ass_dependence_main_I} with $\ad>1/2$, and let
$K_r(z)=\log\E e^{zS_{n,r}}$ for $r\geq0$. There is a constant $c>0$ such that, for
$1\leq r<s\leq2r$ and $r\leq n$,
\begin{align}\label{eq:log:dyadic}
 \sup_{|z|\leq c/\sqrt r}|K_s(z)-K_r(z)|
 \lesssim \frac nr\sum_{l=r+1}^s\theta_{l,\psi_1},
\end{align}
and, for $1\leq m\leq n$ and every fixed integer $j\geq3$,
\begin{align}\label{eq:log:third:I}
 \sup_{|z|\leq c/(2\sqrt m)}|K_m^{(j)}(z)|
 \lesssim n\Big(1+\sum_{l=1}^m l^{j/2-1}\theta_{l,\psi_1}\Big).
\end{align}
In particular, $|K_m'''(z)|\lesssim n$ on this disk.
\end{lem}

\begin{proof}[Proof of Lemma~\ref{lem:log:third:I}]
Let $1\leq r<s\leq2r$ and $r\leq n$. Take the intervals $\mathcal I_l$ in
\eqref{defn:blocks:trunc:1} with $r$ in place of $m$, using a single interval if $n<4r$.
The innovations entering $(S_{\mathcal I_l,r},S_{\mathcal I_l,s})$ extend by at most $2r$
indices beyond each end of $\mathcal I_l$, so that these pairs are one-dependent.
Proposition~\ref{prop:bound:mgf:upper} gives
$\|S_{\mathcal I_l,r}\|_{\psi_1}+\|S_{\mathcal I_l,s}\|_{\psi_1}\lesssim\sqrt r$. We may
therefore apply \eqref{eq:log:comparison} with $b=C\sqrt r$. Together with
\eqref{eq:cumulant:chaining:blockmom} for $p=4$ and
$\theta_{l,4}\leq8\theta_{l,\psi_1}$, this yields
\begin{align*}
 \sup_{|z|\leq c/\sqrt r}|K_s(z)-K_r(z)|
 \lesssim \frac1{\sqrt r}\sum_{l}\|S_{\mathcal I_l,s}-S_{\mathcal I_l,r}\|_4
 \lesssim \frac nr\sum_{l=r+1}^s\theta_{l,\psi_1},
\end{align*}
which is \eqref{eq:log:dyadic}. The same argument applies to $r=0$, $s=1$, with $r$
replaced by one in the radius and in the bound, and with the partition used for $r=1$.
Comparing $S_{n,1}$ with zero on this partition gives
$\sup_{|z|\leq c}|K_1(z)|\lesssim n$.

Now let $1\leq m\leq n$ and write
\begin{align*}
 K_m=K_1+\sum_{r}(K_{2r\wedge m}-K_r),
\end{align*}
where the sum runs over $r=1,2,4,\ldots$ with $r<m$. Let $|z|\leq c/(2\sqrt m)$. For each
such $r$, the circle of radius $c/(2\sqrt r)$ about $z$ is contained in the disk
$|w|\leq c/\sqrt r$. By Cauchy's integral formula on this circle and
\eqref{eq:log:dyadic}, the $j$th derivative of $K_{2r\wedge m}-K_r$ at $z$ is bounded by
$Cnr^{j/2-1}\sum_{l=r+1}^{2r\wedge m}\theta_{l,\psi_1}$. The same argument gives
$|K_1^{(j)}(z)|\lesssim n$. Summation yields \eqref{eq:log:third:I}. For $j=3$ the sum
there is bounded by $\Theta_{1/2,\psi_1}<\infty$.
\end{proof}

\subsection{Higher-order frequency bound}\label{sec:proofs:higher:fourier}

We now turn to the characteristic function at high frequencies. We first deal with the
original probability measure, where we can condition on part of the innovations as in
\cite{jirak_be_aop_2016}. We then pass to the tilted measure by means of Hadamard's
three-lines theorem. The blocks $\mathcal I_j$ and the truncation are those of
\eqref{defn:blocks:trunc:1}.

\begin{lem}\label{lem:higher:fourier}
Grant Assumption~\ref{ass_dependence_main_III} with $p\geq3$, $\ad\geq1/2$
and suppose that $\sigma^2>0$, $m\to\infty$ and $m=o(n)$. For the intervals $\mathcal I_j$
in \eqref{defn:blocks:trunc:1}, let $B_{j,m}$ be centered functions of
the innovations with indices between $\min\mathcal I_j-m$ and
$\max\mathcal I_j+m$, satisfying
\begin{align*}
 \max_{1\leq j\leq L}\|B_{j,m}-S_{\mathcal I_j}\|_3\lesssim1 .
\end{align*}
This includes $B_{j,m}=S_{\mathcal I_j,m}$ by \eqref{eq:interval:memory}.
Define $\hat B_{j,m}$ by \eqref{defn:blocks:trunc:1} and put
\begin{align*}
 W=\sum_{j=1}^L B_{j,m},\quad \pi_m=0,\qquad\text{or}\qquad
 W=\sum_{j=1}^L\hat B_{j,m},\quad \pi_m=\max_{1\leq j\leq L}\P(|B_{j,m}|>\rd).
\end{align*}
There exist constants $c_0,c,C>0$ such that, for $|t|\leq c_0$,
\begin{align}\label{eq:fourier:joint}
 \big|\E e^{\mathrm itW}\big|
 \leq\exp\big(-cn(t^2\wedge m^{-1})+CL\pi_m\big).
\end{align}
If, in addition, $\E e^{2hW}\leq\exp(Cnh^2)$, $h\in\R$, then, for $|t|\leq c_0/2$,
\begin{align}\label{eq:fourier:joint:tilt}
 \big|\E e^{(h+\mathrm it)W}\big|
 \leq\exp\big(-cn(t^2\wedge m^{-1})+C(nh^2+L\pi_m)\big).
\end{align}
\end{lem}

\begin{proof}[Proof of Lemma~\ref{lem:higher:fourier}]
\textit{Step~1: Conditioning.}
Let $1\leq l\leq m$, to be chosen in Step~2. In each block $\mathcal I_j$ let $I_j$ be
the interval of $l$ consecutive indices starting at $\min\mathcal I_j+m$, and let
$\mathcal H$ be the $\sigma$-algebra generated by all innovations with indices outside
$I_1\cup\ldots\cup I_L$. Since $|\mathcal I_j|\geq4m$, the interval $I_i$ is at distance
larger than $m$ from $\mathcal I_j$ for $i\neq j$. Hence, among the innovations that are
not in $\mathcal H$, the block $B_{j,m}$ involves only those in $I_j$. It follows that the
blocks are conditionally independent given $\mathcal H$.

\smallskip
\noindent\textit{Step~2: One block.}
Fix $j$, and let $B_{j,m}'$ be obtained from $B_{j,m}$ by replacing the innovations in
$I_j$ by independent copies. Given $\mathcal H$, the variables $B_{j,m}$ and $B_{j,m}'$
are independent and have the same law. Hence
\begin{align}\label{eq:conjugation}
 \E\big|\E[e^{\mathrm itB_{j,m}}\mid\mathcal H]\big|^2
 &=\E e^{\mathrm it(B_{j,m}-B_{j,m}')}
 =\E\cos\big(t(B_{j,m}-B_{j,m}')\big).
\end{align}
This is the argument of G\"otze \cite[Lemma~3.37(i)]{goetze_1979_mmises} and Yurinskii
\cite[proof of Lemma~2.1]{yurinskii_1982}, see also \cite[proof of Lemma~1]{yurinskii_1981}.
To estimate the right-hand side we need the second and third moment of
$B_{j,m}-B_{j,m}'$. Divide $\mathcal I_j$ into the three consecutive intervals
$J_-,I_j,J_+$. By hypothesis and \eqref{eq:interval:boundary},
\begin{align*}
 \|B_{j,m}-U_{J_-}-U_{I_j}-U_{J_+}\|_3
 \lesssim1 .
\end{align*}
Under the replacement, $U_{J_-}$ and $U_{J_+}$ do not change, whereas $U_{I_j}$ is
replaced by an independent copy. Moreover, $\|U_{I_j}\|_3\lesssim\sqrt l$ and
$\E U_{I_j}^2=l\sigma^2+O(\sqrt l)$ by \eqref{eq:projection:variance}. By the
Cauchy--Schwarz and the triangle inequality we therefore obtain
\begin{align*}
 \E(B_{j,m}-B_{j,m}')^2=2l\sigma^2+O(\sqrt l),\qquad
 \E|B_{j,m}-B_{j,m}'|^3\lesssim l^{3/2}.
\end{align*}
Using $\cos u\leq1-u^2/2+|u|^3/6$
(cf.\ \cite[Chapter XV, Section 4]{fellervolume2}), we see that \eqref{eq:conjugation}
is bounded by
\begin{align*}
 1-t^2l\big(\sigma^2+O(l^{-1/2})+O(|t|\sqrt l)\big).
\end{align*}
For $t\ne0$ we now take $l=m\wedge\lfloor c_1/t^2\rfloor$. Choosing first $c_1>0$ and
then $c_0>0$ sufficiently small, the expression in parentheses is at least $\sigma^2/2$
for $|t|\leq c_0$ and all large $m$. Since $t^2l\gtrsim mt^2\wedge1$, this gives
\begin{align}\label{eq:fourier:block:second}
 \E\big|\E[e^{\mathrm itB_{j,m}}\mid\mathcal H]\big|^2
 \leq 1-c(mt^2\wedge1).
\end{align}
For the truncated block $\hat B_{j,m}$ the same bound holds with an additional $4\pi_m$
on the right-hand side. Indeed, centering has no effect on the modulus, and each of
the two blocks in \eqref{eq:conjugation} changes under truncation with
probability at most $\pi_m$.

\smallskip
\noindent\textit{Step~3: All blocks.}
By Step~1, $\E[e^{\mathrm itW}\mid\mathcal H]$ is the product of the conditional
characteristic functions of the blocks. Those of the blocks with odd index are
independent of each other, since they depend on disjoint sets of innovations, and the
same is true for the blocks with even index. Taking absolute values and applying the
Cauchy--Schwarz inequality to the product over the odd and the product over the even
indices, we obtain from \eqref{eq:fourier:block:second}
\begin{align*}
 |\E e^{\mathrm itW}|
 \leq \big(1-c(mt^2\wedge1)+4\pi_m\big)^{L/2}.
\end{align*}
This proves \eqref{eq:fourier:joint}, including $t=0$, since $Lm\asymp n$.

\smallskip
\noindent\textit{Step~4: The tilted measure.}
Let $h>0$; the case $h<0$ is analogous. Consider the function
\begin{align*}
 f(z)=e^{nz^2}\,\E e^{(z+\mathrm it)W}
\end{align*}
on the closed strip $0\leq\Re z\leq2h$. By the assumption on $\E e^{2hW}$, $f$ is
bounded and continuous on the strip and analytic in its interior. On the line $\Re z=0$
we have $|f(\mathrm iu)|=e^{-nu^2}|\E e^{\mathrm i(t+u)W}|$. For $|u|\leq|t|/2$ we apply
\eqref{eq:fourier:joint} at $t+u$, and for $|u|>|t|/2$ we use the factor $e^{-nu^2}$.
On the line $\Re z=2h$ we use the assumption on $\E e^{2hW}$. This gives
\begin{align*}
 \sup_{u\in\R}|f(\mathrm iu)|&\leq
 \exp\big(-cn(t^2\wedge m^{-1})+CL\pi_m\big),\\
 \sup_{u\in\R}|f(2h+\mathrm iu)|&\leq e^{4nh^2}\,\E e^{2hW}
 \leq e^{C'nh^2}.
\end{align*}
By Hadamard's three-lines theorem
(cf.\ \cite[Theorem XII.6.4, p.~368]{lang:book:complex:analysis:1999}),
$|f(h)|$ is bounded by the geometric mean of the two bounds.
Multiplying by $e^{-nh^2}$ gives \eqref{eq:fourier:joint:tilt}.
\end{proof}

\subsection{Berry--Esseen bound and Cram\'{e}r moderate deviations under tilting}
\label{sec:proofs:BE:bound:and:cramer}

We are now in a position to state and prove the general result from which all
Cram\'{e}r-type bounds will be derived. For either sum $W$ in
Lemma~\ref{lem:higher:fourier}, put
$R(z)=\E e^{zW}$ and $K(z)=\log R(z)$, with $K(0)=0$.
For real $h$ with $R$ finite in a neighborhood of $h$, the tilted measure and the
corresponding mean and variance of $W$ are given by
\begin{align}\label{defn:R(h)}
 \overline\P(A)=\frac{\E[\ind_A e^{hW}]}{R(h)},\qquad
 \overline\mu=\overline\E W=K'(h),\qquad
 \overline\sigma^2=\overline\E(W-\overline\mu)^2=K''(h).
\end{align}
Under $\overline\P$, the characteristic function of
$(W-\overline\mu)/\overline\sigma$ is
\begin{align}\label{defn:overline:varphi}
 \overline\varphi(\zeta,h)
 &=\overline\E\exp\Big(\mathrm i\zeta\,\frac{W-\overline\mu}{\overline\sigma}\Big)
 =e^{-\mathrm i\zeta\overline\mu/\overline\sigma}
       \frac{R(h+\mathrm i\zeta/\overline\sigma)}{R(h)}.
\end{align}
In the following theorem, $h$ is chosen such that the mean of $W$ under the tilted
measure is the threshold $y=sx$ of interest. The assumptions are a variance condition, a
bound on $K'''$ as provided by Section~\ref{sec:proof:cumulants:and:moments}, and two
conditions which ensure that the high-frequency bound of Lemma~\ref{lem:higher:fourier}
is effective.

\begin{thm}\label{thm:cramer:m:dep}
Grant the hypotheses on the blocks and the dependence coefficients in
Lemma~\ref{lem:higher:fourier}. Let $s\asymp\sqrt n$, $x\geq0$, $y=sx$
and $L_x=\log(en)+x^2=o(n)$. Suppose that
\begin{align}\label{eq:tilt:assumptions}
 K''(0)&=s^2\big(1+O(d_n)\big),\qquad 0\leq d_n\lesssim(1+x)/\sqrt n,\nonumber\\
 \sup_{|z|\leq A\sqrt{L_x/n}}|K'''(z)|&\lesssim n,\qquad
 n/m\geq A L_x,\qquad L\pi_m\lesssim L_x,
\end{align}
where $K$ is analytic on the indicated disk and $A$ is sufficiently large,
depending only on the constants in these bounds, in $s\asymp\sqrt n$ and
in Lemma~\ref{lem:higher:fourier}. Then the equation $K'(h)=y$ has a
unique solution $h\geq0$ in this disk, and
\begin{align}
 h&=\frac xs\big(1+O(d_n+x/\sqrt n)\big),\qquad
 h\overline\sigma=x\big(1+O(d_n+x/\sqrt n)\big),\label{eq:tilt:mean}\\
 \sup_{u\in\R}\big|\overline\P(W-y\leq u\overline\sigma)-\Phi(u)\big|
 &\lesssim n^{-1/2},\label{eq:be:truncated:tilted}\\
 \frac{\P(W>y)}{1-\Phi(x)}
 &=\exp\big(x^2/2+K(h)-hy\big)\Big[1+O\Big(\frac{1+x}{\sqrt n}\Big)\Big].
 \label{eq:tilt:tail}
\end{align}
The estimate \eqref{eq:be:truncated:tilted} also holds at $h=y=0$ under
the hypotheses at $x$, and \eqref{eq:tilt:tail} holds for $\P(W\geq y)$
as well. Moreover,
\begin{align}\label{eq:tilt:exponent}
 x^2/2+K(h)-hy=O\big(x^2d_n+x^3/\sqrt n\big).
\end{align}
\end{thm}

\begin{proof}[Proof of Theorem~\ref{thm:cramer:m:dep}]
\textit{Step~1: The tilting parameter.}
Since $W$ is centered, $K(0)=K'(0)=0$. By the assumptions on $K''(0)$ and $K'''$,
Taylor's formula gives on the disk in \eqref{eq:tilt:assumptions}
\begin{align}\label{eq:tilt:taylor}
 K''(z)=s^2\big(1+O(d_n+|z|)\big),\qquad
 K'(z)=s^2z\big(1+O(d_n+|z|)\big).
\end{align}
In particular, $K''(h)\geq s^2/2$ for real $h$ in the disk and all large $n$, so that
$K'$ is strictly increasing there. For $A$ sufficiently large, the point $2x/s$ belongs
to the disk, in fact $2x/s\leq A\sqrt{L_x/n}/2$, and $K'(2x/s)\geq sx=y$. Hence there is
a unique $h\in[0,2x/s]$ with $K'(h)=y$. Substituting $h\leq2x/s$ in
\eqref{eq:tilt:taylor} and recalling $\overline\sigma^2=K''(h)$ gives
\eqref{eq:tilt:mean}. Moreover, integrating \eqref{eq:tilt:taylor},
\begin{align*}
 K(h)-hK'(h)=-s^2h^2/2+O\big(nh^2(d_n+h)\big),
\end{align*}
which together with \eqref{eq:tilt:mean} proves \eqref{eq:tilt:exponent}. The expansion
of $K'$ also gives $K(2h)=O(nh^2)$, as required in Lemma~\ref{lem:higher:fourier}.

\smallskip
\noindent\textit{Step~2: The Berry--Esseen bound under the tilted measure.}
We bound the integral in Berry's smoothing inequality for the characteristic function
\eqref{defn:overline:varphi}. Put $T'=C_1\sqrt{L_x}$, where $C_1$ is a sufficiently large
constant, and choose $A$ sufficiently large depending on $C_1$.

\emph{Low frequencies.} Since $\overline\sigma\asymp\sqrt n$, for $|\zeta|\leq T'$
the segment from $h$ to $h+\mathrm i\zeta/\overline\sigma$ lies in the disk
in \eqref{eq:tilt:assumptions}. Taylor's formula at $h$ and the bound on $K'''$ thus give
\begin{align*}
 K(h+\mathrm i\zeta/\overline\sigma)-K(h)-\mathrm i\zeta\overline\mu/\overline\sigma
 =-\zeta^2/2+O(|\zeta|^3/\sqrt n).
\end{align*}
The left-hand side is the logarithm of $\overline\varphi(\zeta,h)$. Since
$T'=o(\sqrt n)$, the remainder is at most $\zeta^2/4$ in absolute value for large $n$.
Using $|e^z-1|\leq |z|e^{|z|}$, we obtain
\begin{align}\label{eq:prop:main:fourier:bound:low}
 \int_{|\zeta|\leq T'}\frac{|\overline\varphi(\zeta,h)-e^{-\zeta^2/2}|}{|\zeta|}\,\dd\zeta
 \lesssim n^{-1/2}\int_\R \zeta^2 e^{-\zeta^2/4}\,\dd\zeta\lesssim n^{-1/2}.
\end{align}

\emph{High frequencies.} Let $T'<|\zeta|\leq T=c_0\overline\sigma/2$. By Jensen's
inequality, $R(h)\geq1$. Hence \eqref{defn:overline:varphi} and
\eqref{eq:fourier:joint:tilt} with $t=\zeta/\overline\sigma$ yield
\begin{align*}
 |\overline\varphi(\zeta,h)|\leq
 \exp\big(-c(\zeta^2\wedge(n/m))+C(nh^2+L\pi_m)\big)\leq e^{-2L_x}.
\end{align*}
For the last inequality note that $nh^2+L\pi_m\lesssim L_x$ by \eqref{eq:tilt:mean} and
\eqref{eq:tilt:assumptions}, whereas $\zeta^2\wedge(n/m)\geq C_1^2 L_x$ if
$A\geq C_1^2$. The corresponding part of the integral is thus bounded by
$C\log n\,e^{-2L_x}=o(n^{-1/2})$.

Since $1/T\lesssim n^{-1/2}$, Berry's smoothing inequality gives
\eqref{eq:be:truncated:tilted}. The same estimates apply at $h=y=0$.

\smallskip
\noindent\textit{Step~3: Back to the original measure.}
We may now follow the classical argument, see for instance \cite{petrov_book_1995}.
Denote by $\overline F$ the distribution function of
$(W-y)/\overline\sigma$ under $\overline\P$, where $K'(h)=y$.
By the definition of the tilted measure and \eqref{eq:be:truncated:tilted},
\begin{align*}
 \frac{\P(W>y)}{R(h)e^{-hy}}
 &=\int_{(0,\infty)}e^{-h\overline\sigma u}\,\dd\overline F(u)\\
 &=\int_0^\infty e^{-h\overline\sigma u}\phi(u)\,\dd u+O(n^{-1/2})
 =\frac{M(h\overline\sigma)}{\sqrt{2\pi}}+O(n^{-1/2}),
\end{align*}
where $M(u)=(1-\Phi(u))/\phi(u)$. For the second equality we integrate by parts and
use that the integrand, extended by zero to $u\leq0$, has total variation at most two.
The last equality follows by completing the square. The same argument applies
to $[0,\infty)$, which gives the assertion for $\P(W\geq y)$.

It remains to compare $M(h\overline\sigma)$ with $M(x)$. By \eqref{eq:birnbaum},
$M(x)\asymp(1+x)^{-1}$ and
\begin{align*}
 0\leq-\frac{M'(u)}{M(u)}=\frac1{M(u)}-u\leq\frac1u,\qquad u>0.
\end{align*}
Integrating between $x$ and $h\overline\sigma$ and using \eqref{eq:tilt:mean}
gives $M(h\overline\sigma)/M(x)=1+O((1+x)/\sqrt n)$; for $x=0$ both sides are equal.
Since $1-\Phi(x)=e^{-x^2/2}M(x)/\sqrt{2\pi}$, dividing by $1-\Phi(x)$ proves
\eqref{eq:tilt:tail}.
\end{proof}

We now apply Theorem~\ref{thm:cramer:m:dep} to the truncated sum $\hat S_{n,m}$ in
\eqref{eq:lem:high:frequency:II} under a finite number of moments. The memory $m$ is a
power of $n$ slightly smaller than $n$, and the truncation level $\rd$ is slightly larger
than the standard deviation $\sqrt m$ of a block.

\begin{cor}\label{cor:cramer:truncated:window}
Grant Assumption~\ref{ass_dependence_main_III} with $p>3$ and $\ad\geq1/2$,
and suppose $\sigma^2>0$. Fix $3/p<\beta<1$. For all sufficiently small
$\epsilon>0$, put
\begin{align}\label{eq:cramer:truncated:parameters}
 m=\lceil n^\beta\rceil,\qquad \rd=n^{\beta/2+\epsilon}.
\end{align}
For some $\delta_x>0$, uniformly for $|x|\leq n^{\delta_x}$,
\begin{align}\label{eq:cramer:truncated:window}
 \big|\P(\hat S_{n,m}\leq x\hat\sigma_{n,m})-\Phi(x)\big|
 \lesssim n^{-1/2}(1+x^2)\phi(x).
\end{align}
Moreover, uniformly for $|h|\leq H\sqrt{\log n}/\hat\sigma_{n,m}$
and any fixed $H>0$,
\begin{align}\label{eq:cramer:truncated:mgf}
 \log\E e^{h\hat S_{n,m}}=\tfrac12 h^2\hat\sigma_{n,m}^2+o(1).
\end{align}
\end{cor}

\begin{proof}[Proof of Corollary~\ref{cor:cramer:truncated:window}]
We verify the assumptions \eqref{eq:tilt:assumptions} of Theorem~\ref{thm:cramer:m:dep} for $W=\hat S_{n,m}$, with $s=\hat\sigma_{n,m}$ and $d_n=0$.
By \eqref{eq:fine:block:variance}, $\hat\sigma_{n,m}^2\sim n\sigma^2$. The block tail
estimate \eqref{eq:block:tail} gives
\begin{align*}
 L\pi_m\lesssim n\rd^{-p}=o(n^{-1/2}),
\end{align*}
since $\beta p>3$ and $\rd^2/m\asymp n^{2\epsilon}$. Take
$0<\delta_x<\epsilon<(1-\beta)/8$. For $|x|\leq n^{\delta_x}$ we then have
$L_x=o(n/m)$ and
\begin{align*}
 \sqrt{L_x/n}\,\frac{\rd^3}m\log(e+m)
 \lesssim n^{-(1-\beta)/2+\delta_x+3\epsilon}\log n=o(1).
\end{align*}
Since $\rd^2\geq m$, this also shows that $\rd\sqrt{L_x/n}=o(1)$. Hence the disk
$|z|\leq A\sqrt{L_x/n}$ is contained in the disk $|z|\leq c/\rd$ for large $n$, and
\eqref{eq:cumulant:gaussian:third} gives the required bound on $K'''$. Thus
\eqref{eq:tilt:assumptions} holds.

Apply Theorem~\ref{thm:cramer:m:dep} to $\hat S_{n,m}$ and to $-\hat S_{n,m}$.
Since $|x|^3/\sqrt n=o(1)$, the exponent in \eqref{eq:tilt:tail} is
$O(|x|^3/\sqrt n)$ by \eqref{eq:tilt:exponent}, and \eqref{eq:birnbaum} gives
\eqref{eq:cramer:truncated:window}. Finally, on the stated range of $h$, Taylor's
formula at zero gives \eqref{eq:cramer:truncated:mgf} with remainder
$O(n|h|^3)=O(n^{-1/2}(\log n)^{3/2})$.
\end{proof}

\subsection{Concentration on random intervals}\label{sec:randomized}

In order to pass from $S_{n,m}$ to $S_n$ we have to estimate probabilities of the form
\begin{align*}
 \P\big(|S_{n,m}-t|\leq D\big),
\end{align*}
where $D\geq0$ is random; in the applications $D$ bounds the approximation error
$|S_n-S_{n,m}|$. If $D$ were a constant, a Berry--Esseen bound would give
$O((1+D)/\sqrt n)$. For random $D$ we show that essentially the same is true, with $D$
replaced by a suitable average, see \eqref{eq:randomized:concentration} below. Estimates of
this kind are known as randomized concentration inequalities and go back to Chen and Shao;
we adapt the argument of \cite[Section~7]{bernoulli:half}. A feature of the present version
is that we are free to select the set $I$ of innovations used in the argument. For
instance, if $D$ depends only on the innovations in the first half of the sample, we may
use the second half, and $D$ is then not affected by the replacements below.

\medskip
\noindent\textit{Setting.}
Let $W=\sum_{k=1}^nY_k$, where the $Y_k$ are centered functions of the innovations as in
\eqref{eq_structure_condition}, possibly depending on $n$. The coefficients
$\theta_{l,p}$ and $\Theta_{\ad,p}$ in \eqref{defn:Theta} refer to the row $(Y_k)$, with
$\sup_k\|Y_k\|_p$ in place of $\|X_0\|_p$. Let $D$ be a real-valued measurable function of
the innovations and, possibly, of auxiliary random variables that are independent of the
innovations and of their copies. For an integer $i$ we write
\begin{align*}
 W^{(i)},\qquad Y_k^{(i)},\qquad D^{(i)}
\end{align*}
for the random variables obtained from $W$, $Y_k$ and $D$ by replacing $\varepsilon_i$ by
its copy $\varepsilon_i'$. Finally, $I\subseteq\{1,\ldots,n\}$ is a nonempty set and $N=|I|$.

\begin{lem}\label{lem:randomized:concentration}
Let $p\geq3$, $C_0,c_0>0$, and suppose that $\Theta_{1/2,p}\leq C_0$. There exists
$K\geq1$, depending only on $p$, $C_0$ and $c_0$, such that the following holds. Let
$f=\mathrm t_K$ be the function in \eqref{eq:common:taper}, which is odd, $1$-Lipschitz,
bounded by $K$ and vanishes outside $[-2K,2K]$. Put
\begin{align*}
 Q_I=\sum_{i\in I}f\big(W-W^{(i)}\big),\qquad
 H_i=\big(W-W^{(i)}\big)f\big(W-W^{(i)}\big),\qquad
 A_I=\Big\{\sum_{i\in I}H_i<\frac{c_0^2N}2\Big\}.
\end{align*}
\begin{enumerate}
\item[(i)] We have $\|Q_I\|_p\lesssim\sqrt N$.
\item[(ii)] If $\|\E[W\mid\FF_I]\|_2\geq c_0\sqrt N$, then $\P(A_I)\lesssim N^{-p/3}$. If,
in addition, each $Y_k$ depends only on the innovations at distance at most $m$ from $k$,
$m\geq1$, then $\P(A_I)\lesssim e^{-cN/m}$.
\item[(iii)] For $D\geq0$, $t\in\R$ and $b\geq0$,
\begin{align}\label{eq:randomized:concentration}
 &\P\big(|W-t|\leq D,\ D\geq b,\ A_I^c\big)\nonumber\\
 &\quad\lesssim \frac1N\E\Big[\ind_{\{W\geq t-4K-D\}}
 \Big(|Q_I|(D+1)\ind_{\{D\geq b/2\}}
       +\sum_{i\in I}|D-D^{(i)}|\Big)\Big],
\end{align}
where the constant may depend on $b$. Here $t$ may be random, and the event on the
left may be intersected with an event $G$, with $\ind_G$ inserted in the expectation
on the right, provided that $t$ and $G$ are measurable with respect to the pairs
$(\varepsilon_j,\varepsilon_j')$, $j\notin I$, and independent auxiliary variables.
\item[(iv)] Suppose that $\|\E[W\mid\FF_I]\|_2\geq c_0\sqrt N$. For a closed set
$F\subseteq\R$ and $v\geq0$ write $F^v=\{x:\inf_{y\in F}|x-y|\leq v\}$. Then, for any
real-valued $D\in L^2$,
\begin{align}\label{eq:randomized:closed}
 \P(W+D\in F)\leq\P(W\in F^{4K})+
 C\bigg(\frac{1+\|D\|_2}{\sqrt N}
       +\frac1N\sum_{i\in I}\E|D-D^{(i)}|\bigg).
\end{align}
The set $F$ may depend on independent auxiliary variables, by conditioning on them.
\end{enumerate}
The random variable $Q_I$ and the event $A_I$ depend only on the differences
$W-W^{(i)}$, $i\in I$, and neither on $D$ nor on $t$.
\end{lem}

\begin{rem}\label{rem:randomized:hypotheses}
In all our applications $W$ is obtained from $S_n$ by replacing the $X_k$, or some of
them, by conditional expectations given the innovations in certain sets of indices,
for instance by $X_{k,m}$. The hypotheses of the lemma are then verified as follows.
First, as in \eqref{eq:m:dep:weak:coef}, the dependence coefficients of such a row are
bounded by those of $(X_k)$, by conditional Jensen's inequality. Secondly, suppose that
$\Theta_{1/2,2}<\infty$, $\sigma^2>0$ and $\|W-S_n\|_2\leq C$. Then, uniformly in the
intervals $I\subseteq\{1,\ldots,n\}$,
\begin{align*}
 \big\|\E[W\mid\FF_I]-U_I\big\|_2\lesssim1,\qquad
 \E U_I^2=|I|\sigma^2+O\big(\sqrt{|I|}\big),
\end{align*}
so that $\|\E[W\mid\FF_I]\|_2\geq\sigma\sqrt{|I|}/2$ if $|I|$ is sufficiently large.
Indeed, $\E[S_I\mid\FF_I]=U_I$, and the two sums over the parts of $\{1,\ldots,n\}$ to
the left and to the right of $I$ differ by $O(1)$ in $L^2$ from their projections onto
their own innovations, by \eqref{eq:interval:boundary}; these projections are centered
and independent of $\FF_I$. This gives the first relation, and the second is
\eqref{eq:projection:variance}. For rows the same is true, provided that
$|\E S_I^2-|I|\sigma^2|\lesssim\sqrt{|I|}$ uniformly in $I$.
\end{rem}

\begin{proof}[Proof of Lemma~\ref{lem:randomized:concentration}]
Throughout, $a_j=\sup_{l\geq j}\theta_{l,p}$ for $j\geq1$, and
$a_0=2\sup_k\|Y_k\|_p$. Thus $\sum_{j\geq0}\sqrt j\,a_j\lesssim\Theta_{1/2,p}$.

\smallskip
\noindent\textit{Step~1: Replacing one innovation.}
We first show that
\begin{align}\label{eq:randomized:single}
 \|Y_k-Y_k^{(i)}\|_p\leq2a_{|k-i|},\qquad
 \sup_i\|W-W^{(i)}\|_p\lesssim1 .
\end{align}
For $k=i$ the first bound is the triangle inequality. Let $k\ne i$ and $l=|k-i|$.
In the definition of $\theta_{l,p}$ both innovations at distance $l$ from $k$ are
replaced, whereas here only $\varepsilon_i$ is replaced. Let $\widetilde Y_k$ be
obtained from $Y_k$ by replacing both of these innovations by a further independent
copy. Then $Y_k-\widetilde Y_k$ and $Y_k^{(i)}-\widetilde Y_k$ both have the law of
$Y_k-Y_k^{(l,')}$, and the triangle inequality gives the first bound in
\eqref{eq:randomized:single}. The second follows by summation over $k$.

\smallskip
\noindent\textit{Step~2: The choice of $K$.}
Suppose that $\|\E[W\mid\FF_I]\|_2\geq c_0\sqrt N$. The random variable
$\E[W\mid\FF_I]$ is a centered function of the independent innovations
$\varepsilon_i$, $i\in I$. Replacing $\varepsilon_i$ by $\varepsilon_i'$ in it gives
$\E[W^{(i)}\mid\FF_I,\varepsilon_i']$. By the Efron--Stein inequality and conditional
Jensen's inequality,
\begin{align*}
 2c_0^2N\leq2\big\|\E[W\mid\FF_I]\big\|_2^2
 \leq\sum_{i\in I}\E\big(W-W^{(i)}\big)^2 .
\end{align*}
Choose $K\geq1$ so large that $K^{2-p}\sup_i\E|W-W^{(i)}|^p\leq c_0^2$, which is
possible by \eqref{eq:randomized:single}. Since $uf(u)\geq0$ for all $u$ and
$uf(u)=u^2$ for $|u|\leq K$, we have $H_i\geq0$ and
\begin{align*}
 \E H_i\geq\E\big(W-W^{(i)}\big)^2-K^{2-p}\E|W-W^{(i)}|^p .
\end{align*}
Consequently,
\begin{align}\label{eq:randomized:H:mean}
 \sum_{i\in I}\E H_i\geq c_0^2N .
\end{align}
Thus $A_I$ is the event that $\sum_{i\in I}H_i$ is less than half the lower bound for
its mean. If no lower bound on $\|\E[W\mid\FF_I]\|_2$ is assumed, as in (i) and (iii),
we use the same $K$.

\smallskip
\noindent\textit{Step~3: Proof of (iii).}
We may assume that $D$ is bounded. Otherwise we apply the result to $D\wedge M$ and
let $M\to\infty$: the events on the left of \eqref{eq:randomized:concentration}
increase to the required event, and the right-hand side does not decrease if
$D\wedge M$ is replaced by $D$, since
$|(D\wedge M)-(D^{(i)}\wedge M)|\leq|D-D^{(i)}|$.

Define $v(D)=D+2K$ if $b=0$, and
\begin{align*}
 v(D)=(D+2K)\big(1\wedge(2D/b-1)_+\big)\qquad\text{if }b>0.
\end{align*}
Thus $v(D)=D+2K$ for $D\geq b$, $v(D)=0$ for $D\leq b/2$, and $v$ is Lipschitz. Let
\begin{align*}
 g(y,D)=\big(y-t+v(D)\big)_+\wedge2v(D).
\end{align*}
As a function of $y$, $g$ vanishes to the left of $t-v(D)$, increases with slope one
on the interval $[t-v(D),t+v(D)]$, and is equal to $2v(D)$ to the right of it. Moreover,
$g$ is Lipschitz in $D$, uniformly in $y$ and $t$.

We claim that, for every $i\in I$,
\begin{align}\label{eq:randomized:pointwise}
 H_i\ind_{\{|W-t|\leq D,\ D\geq b\}}
 \leq f\big(W-W^{(i)}\big)\big(g(W,D)-g(W^{(i)},D)\big).
\end{align}
Indeed, the right-hand side is nonnegative, since $g$ is increasing in $y$ and $f$ has
the sign of its argument. Suppose that $|W-t|\leq D$ and $D\geq b$. If
$|W-W^{(i)}|>2K$, both sides vanish. Otherwise $W$ and $W^{(i)}$ both belong to
$[t-v(D),t+v(D)]$, where $g$ has slope one, and the two sides are equal.

We now take expectations in \eqref{eq:randomized:pointwise}. On the right we write
\begin{align*}
 g(W,D)-g(W^{(i)},D)
 =\big(g(W,D)-g(W^{(i)},D^{(i)})\big)+\big(g(W^{(i)},D^{(i)})-g(W^{(i)},D)\big).
\end{align*}
Interchanging $\varepsilon_i$ and $\varepsilon_i'$ does not change the joint law of the
innovations and their copies. It interchanges $W$ with $W^{(i)}$ and $D$ with
$D^{(i)}$, and changes the sign of $f(W-W^{(i)})$, since $f$ is odd. Hence
\begin{align*}
 \E\Big[f\big(W-W^{(i)}\big)\big(g(W,D)-g(W^{(i)},D^{(i)})\big)\Big]
 =2\E\big[f\big(W-W^{(i)}\big)g(W,D)\big].
\end{align*}
The second difference is bounded by $C|D-D^{(i)}|$ in absolute value. Moreover,
$f(W-W^{(i)})$ vanishes unless $|W-W^{(i)}|\leq2K$, and the second difference vanishes
unless $W^{(i)}\geq t-2K-D$ or $W^{(i)}\geq t-2K-D^{(i)}$. In the first case
$W\geq t-4K-D$. In the second case we interchange $\varepsilon_i$ and $\varepsilon_i'$
once more. Altogether,
\begin{align*}
 \E\big[H_i\ind_{\{|W-t|\leq D,\ D\geq b\}}\big]
 \leq2\E\big[f\big(W-W^{(i)}\big)g(W,D)\big]
 +C\,\E\big[|D-D^{(i)}|\ind_{\{W\geq t-4K-D\}}\big].
\end{align*}
We sum over $i\in I$. On $A_I^c$ the sum of the $H_i$ is at least $c_0^2N/2$. On the
right we use that $0\leq g(W,D)\leq2(D+2K)\ind_{\{D\geq b/2\}}$ and that $g(W,D)$
vanishes for $W<t-2K-D$. This gives \eqref{eq:randomized:concentration}. If $t$ is
random, or if an indicator $\ind_G$ is inserted, the argument applies without change,
since $t$ and $G$ are not affected by the interchanges.

\smallskip
\noindent\textit{Step~4: Proof of (i).}
The summands $f(W-W^{(i)})$ of $Q_I$ are centered, by the interchange of
$\varepsilon_i$ and $\varepsilon_i'$, but they are not independent. We decompose
them according to the range of dependence. For $i\in I$ and $r\geq1$ let
\begin{align*}
 T_{i,r}=f\Big(\sum_{|k-i|<r}\big(Y_k-Y_k^{(i)}\big)\Big),
\end{align*}
where the sum extends over $1\leq k\leq n$. Then
\begin{align*}
 f\big(W-W^{(i)}\big)=T_{i,1}+\sum_{r}V_{i,r},\qquad V_{i,r}=T_{i,2r}-T_{i,r},
\end{align*}
where $r$ runs over the powers of two; the sum is finite. Each of these terms changes
sign if $\varepsilon_i$ and $\varepsilon_i'$ are interchanged. Since $f$ is
$1$-Lipschitz, \eqref{eq:randomized:single} gives
\begin{align}\label{eq:randomized:V:size}
 \|V_{i,r}\|_p\lesssim\sum_{j=r}^{2r-1}a_j .
\end{align}
Moreover, $V_{i,r}$ depends only weakly on distant innovations. Let $|i-j|\geq4r$, and
replace the pair $(\varepsilon_j,\varepsilon_j')$ by an independent copy. The at most
$4r$ indices $k$ entering $V_{i,r}$ are at distance at least $|i-j|/2$ from $j$.
By \eqref{eq:randomized:single}, applied to $Y_k$ and to $Y_k^{(i)}$,
\begin{align}\label{eq:randomized:V:far}
 \text{the replacement changes $V_{i,r}$ by at most }Cr\,a_{\lfloor|i-j|/2\rfloor}
 \text{ in }L^p .
\end{align}

Fix $r$, and let $d\geq4r$ be a power of two. For $i\in I$ let $V_{i,r,d}$ be the
conditional expectation of $V_{i,r}$ given the pair $(\varepsilon_i,\varepsilon_i')$
and all pairs $(\varepsilon_j,\varepsilon_j')$ with $j\not\equiv i$ modulo $d$. Consider
the indices $i\in I$ in a fixed residue class modulo $d$. Given the pairs outside this
class, each $V_{i,r,d}$ is a function of its own pair, and its conditional mean is zero
by antisymmetry. Hence, for $i$ in this class, the $V_{i,r,d}$ form a martingale
difference sequence, and \eqref{eq:martingale:norm} applies. Summing over the $d$
classes by means of the Cauchy--Schwarz inequality and using \eqref{eq:randomized:V:size}
gives
\begin{align*}
 \Big\|\sum_{i\in I}V_{i,r,d}\Big\|_p
 \lesssim\sqrt{dN}\sum_{j=r}^{2r-1}a_j .
\end{align*}
The same reasoning applies to the differences $V_{i,r,2d}-V_{i,r,d}$ and the classes
modulo $2d$. Their size is controlled as follows. The conditioning in $V_{i,r,2d}$
involves, in addition to that in $V_{i,r,d}$, the pairs at the indices $i+(2w+1)d$,
$w\in\Z$. Replacing these pairs successively by independent copies, we obtain from
\eqref{eq:randomized:V:far} and conditional Jensen's inequality
\begin{align*}
 \|V_{i,r,2d}-V_{i,r,d}\|_p
 \lesssim r\sum_{w\geq1}a_{\lfloor wd/2\rfloor}
 \lesssim\frac rd\sum_{j\geq d/4}a_j ,
\end{align*}
where the last step uses that $a_j$ is nonincreasing. If infinitely many pairs are
involved, we first replace finitely many of them and then pass to the limit in $L^p$.
By martingale convergence, $V_{i,r,d}\to V_{i,r}$ in $L^p$ as $d\to\infty$. Starting
with $d=4r$ and doubling $d$ we therefore obtain
\begin{align*}
 \Big\|\sum_{i\in I}V_{i,r}\Big\|_p
 &\lesssim \sqrt N\bigg(\sqrt r\sum_{j=r}^{2r-1}a_j
   +\sum_{d\geq4r}\frac r{\sqrt d}\sum_{j\geq d/4}a_j\bigg),
\end{align*}
where $d$ runs over powers of two. We sum over the powers of two $r$. The first terms
add up to at most $\sum_{j\geq1}\sqrt j\,a_j$. In the double sum we interchange the
order of summation; since $\sum_{r\leq d/4}r\leq d/2$, it is bounded by
\begin{align*}
 \sum_d\sqrt d\sum_{j\geq d/4}a_j\lesssim\sum_{j\geq1}\sqrt j\,a_j .
\end{align*}
The term $T_{i,1}$ is treated in the same way, with $r=1$ in
\eqref{eq:randomized:V:far} and a constant in place of the right-hand side of
\eqref{eq:randomized:V:size}. This proves (i).

\smallskip
\noindent\textit{Step~5: Proof of (ii).}
By \eqref{eq:randomized:H:mean} and Markov's inequality,
\begin{align*}
 \P(A_I)\leq\P\Big(\sum_{i\in I}(\E H_i-H_i)>\frac{c_0^2N}2\Big)
 \lesssim N^{-p}\,\Big\|\sum_{i\in I}(H_i-\E H_i)\Big\|_p^p .
\end{align*}
It therefore suffices to show that the norm on the right is $O(N^{2/3})$. To this end
we approximate $H_i$ by functions of the pairs close to $i$. For $d\geq1$ let
$H_{i,d}$ be the conditional expectation of $H_i$ given the pairs
$(\varepsilon_j,\varepsilon_j')$ with $|j-i|\leq d$. We claim that
\begin{align}\label{eq:randomized:H:local}
 \|H_i-H_{i,d}\|_p\lesssim d^{-1/3}.
\end{align}
Recall that $u\mapsto uf(u)$ is bounded and Lipschitz. In $W-W^{(i)}$ we first omit the
terms with $|k-i|>\lfloor d^{2/3}\rfloor$. By \eqref{eq:randomized:single} this costs at
most $C\sum_{j>d^{2/3}}a_j\lesssim d^{-1/3}$ in $L^p$, since $\sum_j\sqrt j\,a_j<\infty$.
In the remaining terms we replace $Y_k$ and $Y_k^{(i)}$ by their conditional
expectations given the innovations at distance at most $\lfloor d/2\rfloor$ from $k$,
with $\varepsilon_i'$ in place of $\varepsilon_i$ in the case of $Y_k^{(i)}$. By \eqref{eq:single:memory} with $\ad=1/2$, each
replacement costs $O(d^{-1})$, and hence all of them together $O(d^{2/3}d^{-1})$. For
large $d$ the resulting random variable depends only on the pairs at distance at most
$d$ from $i$. It approximates $H_i$ up to $O(d^{-1/3})$ in $L^p$, and the same is then
true for $H_{i,d}$ by conditional Jensen's inequality. This proves
\eqref{eq:randomized:H:local}.

Let $d_*$ be the largest power of two with $d_*\leq N$, and write
\begin{align*}
 H_i-\E H_i=(H_{i,1}-\E H_i)+\sum_{d<d_*}(H_{i,2d}-H_{i,d})+(H_i-H_{i,d_*}),
\end{align*}
where $d$ runs over powers of two. The differences $H_{i,2d}-H_{i,d}$ are centered,
and they are independent for indices $i$ in the same residue class modulo $4d+1$. By
\eqref{eq:martingale:norm}, \eqref{eq:randomized:H:local} and the Cauchy--Schwarz
inequality over the classes, their sum over $i\in I$ is $O(\sqrt{Nd}\,d^{-1/3})$ in
$L^p$. The first term is treated in the same way, and for the last we use the triangle
inequality. Hence
\begin{align*}
 \Big\|\sum_{i\in I}(H_i-\E H_i)\Big\|_p
 \lesssim \sqrt N+\sum_{d\leq N}\sqrt N\,d^{1/6}+N\cdot N^{-1/3}
 \lesssim N^{2/3},
\end{align*}
which proves the first assertion of (ii).

Suppose now that each $Y_k$ depends only on the innovations at distance at most $m$
from $k$. Then $H_i$ depends only on the pairs at distance at most $2m$ from $i$, so
that the $H_i$ are independent within each residue class modulo $4m+1$. Moreover,
$0\leq H_i\leq2K^2$. Applying H\"older's inequality to the product over the classes,
and Hoeffding's bound for the moment-generating function of a bounded centered random
variable within each class, we obtain for $u>0$
\begin{align*}
 \E\exp\Big(u\sum_{i\in I}(\E H_i-H_i)\Big)
 &\leq\prod_{i\in I}\Big(\E e^{u(4m+1)(\E H_i-H_i)}\Big)^{1/(4m+1)}
 \leq e^{Cmu^2N}.
\end{align*}
Markov's inequality with $u=c_0^2/(4Cm)$ gives $\P(A_I)\leq e^{-cN/m}$.

\smallskip
\noindent\textit{Step~6: Proof of (iv).}
We modify the argument of Step~3 in two respects: the function $g$ is adapted to the
set $F$, and we normalize by the random sum of the $H_i$. Let
\begin{align*}
 \overline H=\frac1N\sum_{i\in I}H_i,\qquad
 R=\frac1{\overline H\vee(c_0^2/2)},
\end{align*}
so that $0\leq R\,\overline H\leq1$, with equality on the right on $A_I^c$. Denote by
$R^{[i]}$ the random variable obtained from $R$ by interchanging $\varepsilon_i$ and
$\varepsilon_i'$. We first show that
\begin{align}\label{eq:randomized:R}
 \max_{i\in I}\|R-R^{[i]}\|_2\lesssim N^{-1/2}.
\end{align}
The interchange does not affect $H_i$. Let $j\ne i$. The interchange replaces
$Y_k-Y_k^{(j)}$ by the same difference with $\varepsilon_i'$ in place of
$\varepsilon_i$. The change is a combination of four terms, which may be grouped in
pairs differing in the innovation at $i$, or in pairs differing in the innovation at
$j$. By \eqref{eq:randomized:single} its $L^p$-norm is therefore at most
$4(a_{|k-i|}\wedge a_{|k-j|})$. For every $k$, at least one of the distances $|k-i|$,
$|k-j|$ is at least $|i-j|/2$. Summing over $k$ and using that $u\mapsto uf(u)$ is
Lipschitz, we see that $H_j$ changes by at most $C\sum_{l\geq|i-j|/2}a_l$ in $L^p$.
This bound decreases in $|i-j|$, and at most two indices $j$ are at a given distance
from $i$. Since $u\mapsto1/(u\vee(c_0^2/2))$ is Lipschitz on $[0,\infty)$,
\begin{align*}
 \|R-R^{[i]}\|_2
 \lesssim\frac1N\sum_{s=1}^N\sum_{l\geq s/2}a_l
 \lesssim\frac1N\sum_{l\geq1}(l\wedge N)\,a_l
 \leq\frac1{\sqrt N}\sum_{l\geq1}\sqrt l\,a_l ,
\end{align*}
which is \eqref{eq:randomized:R}.

Now let
\begin{align*}
 g(y,D)=\int_y^{y+D}\ind_{F^{2K}}(w)\,\dd w ,
\end{align*}
with the usual convention if $D<0$. Then $|g(y,D)|\leq|D|$ and
$|g(y,D)-g(y,D')|\leq|D-D'|$. Moreover, $g(W,D)-g(W^{(i)},D)$ is the integral of
$\ind_{F^{2K}}(w+D)-\ind_{F^{2K}}(w)$ over $w$ between $W^{(i)}$ and $W$. If
$|w-W|\leq2K$, then
\begin{align*}
 \ind_{F^{2K}}(w+D)-\ind_{F^{2K}}(w)
 \geq \ind_{\{W+D\in F\}}-\ind_{\{W\in F^{4K}\}} ,
\end{align*}
since $W+D\in F$ implies $w+D\in F^{2K}$, and $w\in F^{2K}$ implies $W\in F^{4K}$.
Recall that $f(W-W^{(i)})$ vanishes unless $|W-W^{(i)}|\leq2K$, and that it has the
sign of $W-W^{(i)}$. Hence, in place of \eqref{eq:randomized:pointwise},
\begin{align*}
 H_i\big(\ind_{\{W+D\in F\}}-\ind_{\{W\in F^{4K}\}}\big)
 \leq f\big(W-W^{(i)}\big)\big(g(W,D)-g(W^{(i)},D)\big).
\end{align*}
We multiply by $R/N$ and sum over $i\in I$. On the left we obtain
$R\,\overline H(\ind_{\{W+D\in F\}}-\ind_{\{W\in F^{4K}\}})$, which is at least
$\ind_{\{W+D\in F\}}-\ind_{A_I}-\ind_{\{W\in F^{4K}\}}$. On the right we interchange
$\varepsilon_i$ and $\varepsilon_i'$ as in Step~3; now $R$ is replaced by $R^{[i]}$ under
the interchange, which produces an additional term. Since $f$ and $R$ are bounded, this
yields
\begin{align*}
 &\P(W+D\in F)-\P(W\in F^{4K})-\P(A_I)\\
 &\quad\leq\frac1N\sum_{i\in I}\E\big[Rf\big(W-W^{(i)}\big)
                  \big(g(W,D)-g(W^{(i)},D)\big)\big]\\
 &\quad\leq\frac2N\E\big[R\,Q_I\,g(W,D)\big]
       +\frac CN\sum_{i\in I}\E\big[|D-D^{(i)}|+|D||R-R^{[i]}|\big].
\end{align*}
By the Cauchy--Schwarz inequality, (i) and \eqref{eq:randomized:R}, the first term and
the terms involving $R-R^{[i]}$ are $O(\|D\|_2/\sqrt N)$. Finally,
$\P(A_I)\lesssim N^{-p/3}\leq N^{-1/2}$ by (ii). This proves
\eqref{eq:randomized:closed}.
\end{proof}

\subsection{Cram\'{e}r moderate deviations and weak dependence}\label{sec:proofs:cramer:weak}

We now prove Theorems~\ref{thm:cramer:weak:I}, \ref{thm:cramer:weak:II} and~\ref{thm:cramer:weak:III}. In each case we first apply Theorem~\ref{thm:cramer:m:dep}
to an approximation of $S_n$, and then remove the approximation.

\subsubsection{Exponential moments: Proof of Theorem~\ref{thm:cramer:weak:I}}

Recall that $K_m(z)=\log\E e^{zS_{n,m}}$, $k_*=\lfloor2\ad+2\rfloor$ and
$D=4\vee(2\ad+2)$. Throughout the proof, $C_0>0$ is fixed,
\begin{align*}
 0\leq x\leq C_0n^{\ad/D},\qquad H=\log(en),\qquad L_x=H+x^2,\qquad
 s=\sigma\sqrt n,\qquad y=sx,\qquad t=\frac x{\sqrt n},
\end{align*}
and all estimates are uniform in $x$. Note that $L_x\lesssim n^{2\ad/D}=o(n)$, since
$2\ad<D$, and that $(1+x)^2\leq2L_x$.

\begin{proof}[Proof of Theorem~\ref{thm:cramer:weak:I}]
The proof has three parts. In the first we establish \eqref{eq:corrected:I} with
$S_{n,m}$ in place of $S_n$, for a suitable $m$. In the second we pass from $S_{n,m}$ to
$S_n$; since we need a bound for the relative error, the approximation error has to be
controlled under the tilted probability measure. In the third part we derive
\eqref{eq:optimal:I}.

\medskip
\noindent\textbf{Part 1: The Cram\'{e}r expansion for $S_{n,m}$.}

\smallskip
\noindent\textit{Step~1: The cumulants and the choice of $m$.}
For $2\leq j\leq k_*$ we have $j/2-1\leq\ad$, and therefore $\Theta_{j/2-1,j}<\infty$ by
Remark~\ref{rem:ass:I:ass:III:relation}. Hence the limits $\kappa_j$ exist by
\eqref{eq:cumulant:limit}, and $\kappa_2=\sigma^2$ by \eqref{eq:variance:rate}.
Let $A_0\geq1$ be a constant, to be chosen sufficiently large in the course of the proof,
and let $m$ be the power of two with
\begin{align*}
 \frac{n}{2A_0 L_x}<m\leq\frac{n}{A_0 L_x}.
\end{align*}
Then $m\to\infty$ and $m=o(n)$. With this choice the block sums of length of order $m$
have standard deviation of order $\sqrt m$, which is small compared to
$1/h\asymp\sqrt n/x$, where $h$ is the tilting parameter.

\smallskip
\noindent\textit{Step~2: Comparison of $K_m$ with $nK_*$.}
We claim that, for every fixed $C_1>0$ and all sufficiently large $A_0$,
\begin{align}\label{eq:cramer:polynomial:comparison}
 \sup_{|z|\leq C_1(1+x)/\sqrt n}|K_m(z)-nK_*(z)|
 =O\Big(\frac{1+x}{\sqrt n}\Big)+o(n^{-\ad}x^D).
\end{align}
Let $c>0$ be the constant in Lemma~\ref{lem:log:third:I}. For $z$ as in
\eqref{eq:cramer:polynomial:comparison},
\begin{align*}
 |z|\sqrt m\leq C_1\sqrt{2/A_0}\leq c/2,
\end{align*}
if $A_0$ is sufficiently large. On this disk $K_m$ is analytic, and its Taylor
coefficients at zero are the cumulants of $S_{n,m}$ divided by $j!$. We treat the
coefficients of order at most $k_*$ and the remaining ones separately.

For $2\leq j\leq k_*$ we use \eqref{eq:cumulant:limit} and
$\theta_{l,j}\leq2j\theta_{l,\psi_1}$. Since $|z|\sqrt l\lesssim1$ for $l\leq m$, the
two error terms in \eqref{eq:cumulant:limit}, multiplied by $|z|^j$, satisfy
\begin{align*}
 |z|^j\sum_{l=1}^m l^{j/2}\theta_{l,j}
 &\lesssim |z|\sum_{l=1}^m\sqrt l\,\theta_{l,\psi_1}
 \lesssim |z|,\\
 n|z|^j\sum_{l>m}l^{j/2-1}\theta_{l,j}
 &\lesssim n|z|^2(|z|\sqrt m)^{j-2}m^{-\ad}
                  \sum_{l>m}l^\ad\theta_{l,\psi_1}
 =o(n^{-\ad}L_x^{1+\ad}).
\end{align*}
In the second line we used $j/2-1\leq\ad$, $n|z|^2\lesssim L_x$ and
$m^{-\ad}\lesssim(L_x/n)^\ad$.

For the coefficients of order larger than $k_*$ we use Taylor's formula with a
remainder of order $k_*+1$, and \eqref{eq:log:third:I} with $j=k_*+1$. Their
contribution is bounded by
\begin{align*}
 Cn|z|^{k_*+1}\Big(1+\sum_{l=1}^m l^{(k_*-1)/2}\theta_{l,\psi_1}\Big)
 &=o\big(n|z|^{k_*+1}m^{(k_*-1)/2-\ad}\big)
 =o(n^{-\ad}L_x^{1+\ad}).
\end{align*}
For the first equality we divide the expression in parentheses by
$m^{(k_*-1)/2-\ad}$ and use dominated convergence; this is possible since
$(k_*-1)/2>\ad$ and $\sum_l l^\ad\theta_{l,\psi_1}<\infty$. The second equality
follows as before.

Finally, $1+\ad\leq D/2$ gives $L_x^{1+\ad}\leq L_x^{D/2}\lesssim H^{D/2}+x^D$, and
$n^{-\ad}H^{D/2}=o(n^{-1/2})$ since $\ad>1/2$. This proves
\eqref{eq:cramer:polynomial:comparison}.

\smallskip
\noindent\textit{Step~3: Application of Theorem~\ref{thm:cramer:m:dep}.}
We verify \eqref{eq:tilt:assumptions} for $W=S_{n,m}$, with $\pi_m=0$. By
\eqref{eq:interval:variance}, $K_m''(0)=\E S_{n,m}^2=s^2(1+O(d_n))$, where
\begin{align*}
 d_n=m^{-\ad}+n^{-(\ad\wedge1)}
 \lesssim (H/n)^\ad+(x^2/n)^\ad+n^{-(\ad\wedge1)}
 =o\Big(\frac{1+x}{\sqrt n}\Big),
\end{align*}
since $2\ad>1$ and $x/\sqrt n=o(1)$. Let $A$ be the constant in
\eqref{eq:tilt:assumptions}. If $A_0$ is sufficiently large, then $n/m\geq AL_x$, and
the disk of radius $A\sqrt{L_x/n}$ is contained in the disk of radius $c/(2\sqrt m)$,
where $|K_m'''|\lesssim n$ by \eqref{eq:log:third:I}. Moreover, on the blocks in
\eqref{defn:blocks:trunc:1} we have
$\|S_{\mathcal I_l,m}-S_{\mathcal I_l}\|_3\lesssim\sqrt m\,m^{-\ad}\lesssim1$ by
\eqref{eq:interval:memory}, as required in Lemma~\ref{lem:higher:fourier}. Thus
Theorem~\ref{thm:cramer:m:dep} applies. Let $h\geq0$ be the solution of $K_m'(h)=y$.
By \eqref{eq:tilt:tail},
\begin{align}\label{eq:cramer:I:m}
 \frac{\P(S_{n,m}>y)}{1-\Phi(x)}
 =\exp\big(x^2/2+K_m(h)-hy\big)\Big[1+O\Big(\frac{1+x}{\sqrt n}\Big)\Big].
\end{align}

\smallskip
\noindent\textit{Step~4: The exponent.}
It remains to compare the exponent in \eqref{eq:cramer:I:m} with $nP(t)$. By
\eqref{eq:tilt:mean} and $h_*(t)=t/\sigma+O(t^2)$, both $h$ and $h_*(t)$ lie in the
interior of the real interval $|z|\leq C_1(1+x)/\sqrt n$, if $C_1$ is sufficiently
large. We fix such a $C_1$ and then choose $A_0$ as in Step~2. On this interval
\begin{align*}
 K_m''(z)/n=\sigma^2+O(d_n+|z|),\qquad K_*''(z)=\sigma^2+O(|z|),
\end{align*}
by \eqref{eq:log:third:I}. Hence, for large $n$, both $z\mapsto K_m(z)-zy$ and
$z\mapsto nK_*(z)-zy$ are convex on the interval. Their derivatives vanish at $h$ and
at $h_*(t)$, respectively; recall that $y=n\sigma t$. These points are therefore the
minimizers, and the two minimal values differ by at most the supremum in
\eqref{eq:cramer:polynomial:comparison}. Together with the definition
\eqref{eq:polynomial} of $P$ this gives
\begin{align*}
 x^2/2+K_m(h)-hy
 =nP(t)+O\big(nt^{k_*+1}\big)+O\Big(\frac{1+x}{\sqrt n}\Big)+o(n^{-\ad}x^D).
\end{align*}
For $x\leq1$ we have $nt^{k_*+1}=O(n^{-1})$, since $k_*\geq3$. For $x>1$,
\begin{align*}
 \frac{nt^{k_*+1}}{n^{-\ad}x^D}
 =t^{k_*+1-(2\ad+2)}x^{2\ad+2-D}=o(1),
\end{align*}
since $k_*+1>2\ad+2$ and $D\geq2\ad+2$. Consequently,
\begin{align*}
 x^2/2+K_m(h)-hy
 =nP(t)+O\Big(\frac{1+x}{\sqrt n}\Big)+o(n^{-\ad}x^D).
\end{align*}
Since $n^{-\ad}x^D\leq C_0^D$, both error terms are $o(1)$. Exponentiating and using
\eqref{eq:cramer:I:m} proves the first relation in \eqref{eq:corrected:I} with
$S_{n,m}$ in place of $S_n$.

\medskip
\noindent\textbf{Part 2: Removal of the approximation.}
The two events $\{S_n>y\}$ and $\{S_{n,m}>y\}$ can only differ if
$|S_{n,m}-y|\leq|S_n-S_{n,m}|$. The probability of this event has to be small
compared to $1-\Phi(x)$. To see that it is, we work under the tilted measure
\begin{align*}
 \overline\P(B)=\E\big[\ind_B\exp\big(hS_{n,m}-K_m(h)\big)\big],
\end{align*}
under which $S_{n,m}$ is centered at $y$ and satisfies the Berry--Esseen bound
\eqref{eq:be:truncated:tilted}. This requires a bound for the approximation error
$S_n-S_{n,m}$ under $\overline\P$.

\smallskip
\noindent\textit{Step~5: Local events under the tilted measure.}
Let $r\geq m$, and let $B$ be an event which depends only on the innovations in $k$
intervals of length at most $5r$. We claim that
\begin{align}\label{eq:local:tilted:event}
 \overline\P(B)\leq\P(B)^{1/2}\exp(Ckrh^2).
\end{align}
To see this, consider the blocks in \eqref{defn:blocks:trunc:1}. Each of them depends
on the innovations in an interval of length $O(m)$. Let $V$ be the sum of those blocks
for which this interval meets one of the $k$ given intervals, and put $U=S_{n,m}-V$.
There are $O(kr/m)$ blocks in $V$, and $U$ is independent of $B$. By the Cauchy--Schwarz
inequality,
\begin{align*}
 \overline\P(B)\leq\P(B)^{1/2}\,
 \frac{\big(\E e^{hU}\,\E e^{h(U+2V)}\big)^{1/2}}{\E e^{hS_{n,m}}}.
\end{align*}
The sums $U$ and $U+2V$ are obtained from $S_{n,m}$ by multiplying the blocks in $V$
by zero and by two, respectively; the pairs formed by a block and its multiple are
again one-dependent. By Proposition~\ref{prop:bound:mgf:upper}, the
$\psi_1$-norms and the $L^4$-norms of all blocks are $O(\sqrt m)$. Since
$h\sqrt m\lesssim A_0^{-1/2}$, we may apply \eqref{eq:log:comparison} for $A_0$
sufficiently large. It shows that each of the two logarithms in the numerator differs
from $K_m(h)$ by at most $Ch^2\sqrt m\,(kr/m)\sqrt m=Ckrh^2$. This proves
\eqref{eq:local:tilted:event}. For $k=1$ and $r\geq n$ we may take $U=0$, and the
estimate then holds for arbitrary events $B$.

\smallskip
\noindent\textit{Step~6: The approximation error under the tilted measure.}
Put $e_m=\sum_{l>m}l^\ad\theta_{l,\psi_1}$, so that $e_m=o(1)$. We show that, for
$u\geq0$ and a sufficiently large constant $C_3$,
\begin{align}\label{eq:memory:tilted:tail}
 \overline\P\big(|S_n-S_{n,m}|>F(u)\big)&\lesssim n^{-3}e^{-u},\\
 F(u)&=C_3 e_m\big\{nm^{-\ad-1/2}+nh^3(n^{1-\ad}\vee m^{1-\ad})
             +m^{1/2-\ad}(H+u)^{3/2}\big\}.\nonumber
\end{align}
We increase the memory step by step. Let $n_*$ be the smallest power of two with
$n_*\geq n$, and let $r$ run over $m,2m,4m,\ldots,n_*$. Put $s_r=2r$ for $r<n_*$ and
$s_{n_*}=\infty$, where $S_{I,\infty}=S_I$. For each $r$ divide $\{1,\ldots,n\}$ into
$M_r=\lceil n/r\rceil$ consecutive intervals $I_{1,r},\ldots,I_{M_r,r}$ of length $r$,
the last one possibly shorter. Then
\begin{align*}
 S_n-S_{n,m}=\sum_r\sum_{i=1}^{M_r}Y_{i,r},\qquad
 Y_{i,r}=S_{I_{i,r},s_r}-S_{I_{i,r},r}.
\end{align*}
By Corollary~\ref{cor:m:approx:psi1}, for $w\geq1$,
\begin{align}\label{eq:memory:single}
 \P\big(|Y_{i,r}|>\tau_r(w)\big)\leq e^{-w},\qquad
 \tau_r(w)=C\sqrt r\,w^{3/2}\sum_{r<l\leq s_r}\theta_{l,\psi_1}.
\end{align}
Fix $r<n_*$. Each $Y_{i,r}$ depends on the innovations in an interval of length at
most $5r$. Among any $k$ of the indices $i$, at least $k/6$ belong to the same residue
class modulo six, and the corresponding $Y_{i,r}$ are independent. Hence the
probability that $|Y_{i,r}|>\tau_r(w)$ for all $k$ indices is at most $e^{-kw/6}$.
Denote by $Y_{(k),r}$ the $k$th largest among $|Y_{1,r}|,\ldots,|Y_{M_r,r}|$. By
\eqref{eq:local:tilted:event} and a union bound over the choice of the $k$ indices,
\begin{align*}
 \overline\P\big(Y_{(k),r}>\tau_r(w)\big)
 \leq \binom{M_r}k\exp\big(Ckrh^2-kw/12\big).
\end{align*}
For $r=n_*$ there is only one interval, and the same bound holds by the last remark of
Step~5. We now take
\begin{align*}
 w=w_k=C_4\Big(\log\frac{eM_r}k+rh^2+\frac{H+u}k\Big),\qquad C_4/12\geq5+C.
\end{align*}
Since $\binom{M_r}k\leq(eM_r/k)^k$, the last probability is then at most
$n^{-5}e^{-u}$. There are at most $n^2$ pairs $(r,k)$. Hence, outside an event of
$\overline\P$-probability $O(n^{-3}e^{-u})$, we have $Y_{(k),r}\leq\tau_r(w_k)$ for all
$r$ and $k$, and summing over $k$ gives
\begin{align*}
 \sum_{i=1}^{M_r} |Y_{i,r}|
 &\lesssim\sqrt r\,\big(M_r+M_rr^{3/2}h^3+(H+u)^{3/2}\big)
             \sum_{r<l\leq s_r}\theta_{l,\psi_1}\\
 &\lesssim\big(nr^{-\ad-1/2}+nh^3r^{1-\ad}+r^{1/2-\ad}(H+u)^{3/2}\big)
             \sum_{r<l\leq s_r}l^\ad\theta_{l,\psi_1}.
\end{align*}
Here we used $\sum_{k\geq1}k^{-3/2}<\infty$,
$\sum_{k=1}^{M}\log^{3/2}(eM/k)\leq M\int_0^1\log^{3/2}(e/v)\,\dd v$ and
$M_r\leq3n/r$. Finally we sum over $r$. The ranges $r<l\leq s_r$ are disjoint, and
$m\leq r<2n$. This proves \eqref{eq:memory:tilted:tail}.

\smallskip
\noindent\textit{Step~7: The size of $F$.}
By \eqref{eq:tilt:mean}, $h\lesssim x/\sqrt n$. Moreover,
$n^{1-\ad}\vee m^{1-\ad}\lesssim n^{1-\ad}L_x^{(\ad-1)_+}$, and
$m^{1/2-\ad}H^{3/2}=o(1)$ since $m\gtrsim n^{1-2\ad/D}$. Using
$1+x\lesssim\sqrt{L_x}$ and $D/2=2\vee(1+\ad)$ we obtain
\begin{align}\label{eq:memory:tilted:cost}
 \frac{1+x}{\sqrt n}F(0)
 &\lesssim e_m n^{-\ad}\big(L_x^{1+\ad}+L_x^{2+(\ad-1)_+}\big)
            +o\Big(\frac{1+x}{\sqrt n}\Big)\nonumber\\
 &=o\Big(\frac{1+x}{\sqrt n}\Big)+o(n^{-\ad}x^D).
\end{align}
In particular, $hF(0)=o(1)$. Let $C_5>0$ be a constant and put
$J=\lceil C_5 L_x\rceil$. Then
\begin{align}\label{eq:memory:tilted:slope}
 \sup_{0\leq u\leq J}hF'(u)
 \lesssim hm^{1/2-\ad}\sqrt{L_x}
 \lesssim n^{-\ad}L_x^{\ad+1/2}=o(1),
\end{align}
since $L_x\lesssim n^{2\ad/D}$ and $2\ad+1<D$.

\smallskip
\noindent\textit{Step~8: Conclusion.}
Put $D_n=|S_n-S_{n,m}|$. By the remark at the beginning of Part 2 and the definition
of $\overline\P$,
\begin{align*}
 e^{hy-K_m(h)}\big|\P(S_n>y)-\P(S_{n,m}>y)\big|
 \leq\overline\E\big[e^{-h(S_{n,m}-y)}
                     \ind_{\{|S_{n,m}-y|\leq D_n\}}\big].
\end{align*}
We split the expectation according to the size of $D_n$.

If $D_n\leq F(0)$, then $|S_{n,m}-y|\leq F(0)$ and the exponential is bounded, since
$hF(0)=o(1)$. By the Berry--Esseen bound \eqref{eq:be:truncated:tilted} and the
boundedness of the Gaussian density,
$\overline\P(|S_{n,m}-y|\leq F(0))\lesssim(1+F(0))/\sqrt n$.

If $F(j)<D_n\leq F(j+1)$ for some $0\leq j<J$, the exponential is at most
$e^{hF(j+1)}$, and $hF(j+1)\leq1+j/2$ for large $n$ by \eqref{eq:memory:tilted:slope}.
By \eqref{eq:memory:tilted:tail} this part contributes at most
$Cn^{-3}\sum_{j\geq0}e^{-j/2}$.

If $D_n>F(J)$, we use the Cauchy--Schwarz inequality and
\eqref{eq:memory:tilted:tail}. By Taylor's formula and \eqref{eq:log:third:I},
$|K_m(\pm h)|\lesssim nh^2$, whence
\begin{align*}
 \overline\E e^{-2h(S_{n,m}-y)}=\exp\big(2hy+K_m(-h)-K_m(h)\big)\leq e^{Cx^2}.
\end{align*}
This part therefore contributes at most $Cn^{-3/2}e^{Cx^2-J/2}\leq Cn^{-3/2}$, if $C_5$
is sufficiently large. Altogether,
\begin{align*}
 e^{hy-K_m(h)}\big|\P(S_n>y)-\P(S_{n,m}>y)\big|\lesssim\frac{1+F(0)}{\sqrt n}.
\end{align*}
On the other hand, $e^{hy-K_m(h)}\P(S_{n,m}>y)\asymp(1+x)^{-1}$ by
\eqref{eq:cramer:I:m} and \eqref{eq:birnbaum}. The relative error caused by replacing
$S_{n,m}$ by $S_n$ is thus $O((1+x)(1+F(0))/\sqrt n)$, which is of the required order
by \eqref{eq:memory:tilted:cost}. This proves the first relation in
\eqref{eq:corrected:I}.

For the second relation we apply the preceding arguments to $(-X_k)_{k\in\Z}$, using
Theorem~\ref{thm:cramer:m:dep} for the closed half-line. The cumulants $\kappa_j$ are
then multiplied by $(-1)^j$, so that $K_*(z)$ becomes $K_*(-z)$ and $h_*(t)$ becomes
$-h_*(-t)$. Consequently, $P(t)$ is replaced by $P(-t)$.

\medskip
\noindent\textbf{Part 3: The optimal rate.}
By \eqref{eq:thm:cramer:weak:I:beta}, $(D-3)\gamma_{\ad}\leq\ad-1/2$ and
$3\gamma_{\ad}\leq1/2$. Adding the two inequalities gives $\gamma_{\ad}\leq\ad/D$, so
that \eqref{eq:corrected:I} applies for $0\leq x\leq C_0n^{\gamma_{\ad}}$. Since $P$
vanishes to order at least three at zero, we have, uniformly for these $x$,
\begin{align*}
 n^{-\ad}x^D+n\big|P(\pm x/\sqrt n)\big|\lesssim\frac{x^3}{\sqrt n}\lesssim1.
\end{align*}
Using $|e^v-1|\leq|v|e^{|v|}$ in \eqref{eq:corrected:I} now gives
\eqref{eq:optimal:I}.
\end{proof}

\begin{proof}[Proof of Corollary~\ref{cor:thm:1:BE}]
Put $u_n=n^{\gamma_{\ad}/2}$. For $0\leq x\leq u_n$ we apply \eqref{eq:optimal:I}. The
absolute error is bounded by $Cn^{-1/2}(1+x^3)(1-\Phi(x))=O(n^{-1/2})$, and likewise for
the lower tail. For $x>u_n$, by monotonicity, each of the two tails is bounded by its
value at $u_n$, which is $O((1+u_n^3)(1-\Phi(u_n)))=o(n^{-1/2})$.
\end{proof}

\subsubsection{Stretched exponential moments: Proof of Theorem~\ref{thm:cramer:weak:II}}

We first note that Assumption~\ref{ass_dependence_main_II} implies that the dependence
coefficients decay at a stretched exponential rate in every $L^p$.

\begin{lem}\label{lem:exp:weak:to:Lp}
Grant Assumption~\ref{ass_dependence_main_II}. For each $p\geq1$ there is $C_p<\infty$ such that
\begin{align*}
 \theta_{l,p}=\sup_{k\in\Z}\|X_k-X_k^{(l,')}\|_p
 \leq C_p\varrho^{\,l^{\alpha_2}/(2p-1)},\qquad l\geq1 .
\end{align*}
In particular $\Theta_{\ad,p}<\infty$ for every fixed $\ad\geq0$.
\end{lem}

\begin{proof}[Proof of Lemma~\ref{lem:exp:weak:to:Lp}]
For $p=1$ this is \hyperref[A4]{\Afour}. Let $p>1$ and
$\eta=1/(2p-1)$, so that $1/p=\eta+(1-\eta)/(2p)$. By \hyperref[A3]{\Athree},
$\|X_0\|_{2p}<\infty$, and therefore $\|X_k-X_k^{(l,')}\|_{2p}\leq2\|X_0\|_{2p}$. H\"older's
inequality and \hyperref[A4]{\Afour} give
\begin{align*}
 \|X_k-X_k^{(l,')}\|_p\leq\|X_k-X_k^{(l,')}\|_1^\eta\,\|X_k-X_k^{(l,')}\|_{2p}^{1-\eta}
 \leq C_p\varrho^{\,l^{\alpha_2}/(2p-1)},
\end{align*}
uniformly in $k$. The last assertion follows by summation.
\end{proof}

\begin{proof}[Proof of Theorem~\ref{thm:cramer:weak:II}]
The moment-generating function of $S_{n,m}$ need not exist. We therefore truncate the
variables $X_k$ at a level $\tau$ before passing to the $m$-approximation. The point
is that, for the function $\mathrm t_\tau$ in \eqref{eq:common:taper},
\begin{align}\label{eq:exp:II:taper}
 |\mathrm t_\tau(u)|\leq |u|\wedge\tau\leq\tau^{1-\alpha_1}|u|^{\alpha_1},\qquad u\in\R,
\end{align}
so that the truncated variables have a $\psi_1$-norm of order $\tau^{1-\alpha_1}$.

\smallskip
\noindent\textit{Step~1: Truncation and approximation.}
Let $L_x=\log(en)+x^2$ and put
\begin{align*}
 m=\lceil C_0 L_x^{1/\alpha_2}\rceil,\qquad
 \tau=C_0 L_x^{1/\alpha_1},\qquad \rd=m\tau^{1-\alpha_1}\asymp L_x^{d},
\end{align*}
where $C_0\geq1$ is sufficiently large and $d$ is given in \eqref{eq:defn:d}. Let
\begin{align*}
 \widetilde X_k&=\mathrm t_\tau(X_k)-\E\mathrm t_\tau(X_k),\\
 W_I&=\sum_{k\in I}\E[\widetilde X_k\mid\mathcal E_{k,m}],\qquad
 W=W_{\{1,\ldots,n\}}.
\end{align*}
We show that, for every interval $I$ with $|I|\leq n$,
\begin{align}\label{eq:thm:cramer:weak:IIb:approx}
 \|W_I-S_I\|_8
 \lesssim\sqrt{|I|}\,e^{-cm^{\alpha_2}}+|I|e^{-c\tau^{\alpha_1}}
 \lesssim ne^{-4L_x},
\end{align}
where the last inequality holds if $C_0$ is so large that
$cC_0^{\alpha_1\wedge\alpha_2}\geq4$. The first term bounds the error of the
$m$-approximation of $(\widetilde X_k)$: by Lemma~\ref{lem:exp:weak:to:Lp} and the
Lipschitz property of $\mathrm t_\tau$,
\begin{align*}
 \sup_{k\in\Z}\|\widetilde X_k-\widetilde X_k^{(l,')}\|_8
 \leq\theta_{l,8}\lesssim e^{-2cl^{\alpha_2}},
\end{align*}
and we apply \eqref{eq:interval:memory} to $(\widetilde X_k)$, together with
$\sum_{l>m}e^{-2cl^{\alpha_2}}\lesssim e^{-cm^{\alpha_2}}$. The second term bounds the
error of the truncation: since
$u^8\ind_{\{u>\tau\}}\leq C e^{vu^{\alpha_1}-v\tau^{\alpha_1}/2}$ for $u\geq0$,
\hyperref[A3]{\Athree} gives
\begin{align*}
 \|\widetilde X_k-X_k\|_8
 \leq2\|\mathrm t_\tau(X_k)-X_k\|_8
 \leq4\|X_k\ind_{\{|X_k|>\tau\}}\|_8\lesssim e^{-v\tau^{\alpha_1}/16}.
\end{align*}

\smallskip
\noindent\textit{Step~2: Moments of $W$.}
By \eqref{eq:thm:cramer:weak:IIb:approx} and \eqref{eq:interval:moment},
$\|W_I\|_8\lesssim\sqrt{|I|}$. Moreover, $\E S_n^2=n\sigma^2+O(1)$ by Lemma~\ref{lem:bound:cov}, and $|\E S_n^3|\lesssim n$ since $n^{-1}\E S_n^3\to\kappa_3$ by
Lemma~\ref{lem:cumulant:chaining}. For $j=2,3$, H\"older's inequality and
\eqref{eq:thm:cramer:weak:IIb:approx} give
\begin{align*}
 |\E W^j-\E S_n^j|
 \leq j\|W-S_n\|_j\big(\|W\|_j+\|S_n\|_j\big)^{j-1}
 \lesssim n^{(j+1)/2}e^{-4L_x}=o(1).
\end{align*}
Hence
\begin{align}\label{eq:thm:cramer:weak:II:variance}
 \E W^2=n\sigma^2+O(1),\qquad |\E W^3|\lesssim n.
\end{align}

\smallskip
\noindent\textit{Step~3: The blocks.}
Let $B_i=W_{\mathcal I_i}$, with the intervals $\mathcal I_i$ in
\eqref{defn:blocks:trunc:1}. These blocks are centered and one-dependent, since
$B_i$ depends only on the innovations at distance at most $m$ from $\mathcal I_i$.
By conditional Jensen's inequality, $|\mathcal I_i|<8m$, \eqref{eq:exp:II:taper} and
\hyperref[A3]{\Athree},
\begin{align*}
 \|B_i\|_{\psi_1}
 &\leq\sum_{k\in\mathcal I_i}\|\widetilde X_k\|_{\psi_1}
 \lesssim m\tau^{1-\alpha_1}\big\||X_0|^{\alpha_1}\big\|_{\psi_1}\lesssim\rd .
\end{align*}
Together with $\|B_i\|_8\lesssim\sqrt m$, $\rd\geq m$ and
\eqref{eq:thm:cramer:weak:II:variance}, this verifies \eqref{eq:log:blocks}. Hence
$K(z)=\log\E e^{zW}$ satisfies \eqref{eq:log:third:II}, that is, $|K'''(z)|\lesssim n$
for $|z|\leq c/\rd$. Moreover, $\|B_i-S_{\mathcal I_i}\|_3\lesssim ne^{-4L_x}$ by
\eqref{eq:thm:cramer:weak:IIb:approx}, as required in Lemma~\ref{lem:higher:fourier} with $\pi_m=0$.

\smallskip
\noindent\textit{Step~4: Application of Theorem~\ref{thm:cramer:m:dep}.}
Uniformly for $0\leq x\leq c_* n^{1/(4d+2)}$,
\begin{align*}
 \rd\sqrt{\frac{L_x}{n}}
 &\lesssim\frac{L_x^{d+1/2}}{\sqrt n}
 \lesssim\frac{\log^{d+1/2}(en)}{\sqrt n}+c_*^{2d+1},\\
 \frac{mL_x}{n}&\leq\rd\sqrt{\frac{L_x}{n}}\sqrt{\frac{L_x}{n}}=o(1).
\end{align*}
This is where the restriction on $x$ enters. We apply Theorem~\ref{thm:cramer:m:dep}
to $W$ at all points $0\leq v\leq x+1$, with $m$ and $\tau$ determined by $x$. For such
$v$ we have $L_v\leq4L_x$. Let $A$ be the constant in \eqref{eq:tilt:assumptions}, and
choose $c_*>0$ so small that $2A\rd\sqrt{L_x/n}\leq c$ for all large $n$, with $c$ as in
\eqref{eq:log:third:II}. Then $A\sqrt{L_v/n}\leq c/\rd$ and $n/m\geq AL_v$. Thus
\eqref{eq:tilt:assumptions} holds at $v$, with $s=\sigma\sqrt n$ and
$d_n=n^{-1}$ by \eqref{eq:thm:cramer:weak:II:variance}. By \eqref{eq:tilt:tail} and
\eqref{eq:tilt:exponent},
\begin{align}\label{eq:exp:II:W}
 \frac{\P(W>sv)}{1-\Phi(v)}
 &=\exp\Big(O\Big(\frac{v^2}{n}+\frac{v^3}{\sqrt n}\Big)\Big)
   \Big[1+O\Big(\frac{1+v}{\sqrt n}\Big)\Big]
 =1+O\Big(\frac{1+v^3}{\sqrt n}\Big),
\end{align}
uniformly for $0\leq v\leq x+1$. Here we used that $v^3/\sqrt n=O(1)$, since $d\geq1$.

\smallskip
\noindent\textit{Step~5: Removal of the approximation.}
By Markov's inequality, \eqref{eq:thm:cramer:weak:IIb:approx} and \eqref{eq:birnbaum},
\begin{align*}
 \P(|S_n-W|\geq1)\leq\|S_n-W\|_8^2
 \lesssim n^2e^{-8L_x}=o\big(n^{-1/2}(1-\Phi(x))\big).
\end{align*}
On the complementary event, $W>sx+1$ implies $S_n>sx$, and $S_n>sx$ implies $W>sx-1$,
compare \cite[Lemma 5.1]{hormann_2009}. Hence
\begin{align*}
 \P(W>sx+1)-\P(|S_n-W|\geq1)\leq\P(S_n>sx)\leq\P(W>sx-1)+\P(|S_n-W|\geq1).
\end{align*}
Let $x>1$. The two points $v=x\pm1/s$ belong to $[0,x+1]$ for large $n$, and
$\log(1-\Phi)$ changes by $O((1+x)/\sqrt n)$ between $x$ and $v$, by
\eqref{eq:gauss:shift}. Together with \eqref{eq:exp:II:W} this gives the first relation in
\eqref{eq:optimal:I}. For $0\leq x\leq1$ we use instead the Berry--Esseen bound
\eqref{eq:be:truncated:tilted} at $h=0$, noting that
$(sx\pm1)/\sqrt{\E W^2}=x+O(n^{-1/2})$ by \eqref{eq:thm:cramer:weak:II:variance} and
$1-\Phi(x)\geq1-\Phi(1)>0$. The second relation in \eqref{eq:optimal:I} follows by
applying the argument to $(-X_k)_{k\in\Z}$, with the closed half-line in
\eqref{eq:tilt:tail}.
\end{proof}

\subsubsection{Finite moments: a second truncation}

We now turn to the case of finitely many moments. Corollary~\ref{cor:cramer:truncated:window} provides the Cram\'{e}r bound for the truncated sum
$\hat S_{n,m}$. If we simply remove the truncation, we commit an error of order
$n\rd^{-p}$, the probability that one of the blocks exceeds $\rd$. This is too large
at the upper end of the region for $x$. We therefore truncate a second time, at a
level $b_n$ of order $\sqrt{n\log n}$, and compare the two truncated sums by means of
their moment-generating functions. In this way the event that a block exceeds $\rd$
is paid for only on the scale of the Gaussian tail, cf.\ \cite{de_la_pena_book_2009, wang1999}.

\begin{lem}\label{lem:second:truncation}
Grant Assumption~\ref{ass_dependence_main_III} with $p>3$, $\ad>1/2$ and
suppose $\sigma^2>0$. Choose
$\max\{3/p,1/(2\ad)\}<\beta<1$ and let $m,\rd$ be as in
\eqref{eq:cramer:truncated:parameters}. For any fixed $B>0$, uniformly
for $|x|\leq B\sqrt{\log n}$,
\begin{align}\label{eq:coarse:comparison}
 \big|\P(S_{n,m}\leq\sigma\sqrt n\,x)-\Phi(x)\big|
 \lesssim \frac{1+x^2}{\sqrt n}\phi(x)+n^{1-p/2}(\log n)^{-p/2}.
\end{align}
\end{lem}

\begin{proof}[Proof of Lemma~\ref{lem:second:truncation}]
Recall the blocks $B_{j,m}$, the truncated sum $\hat S_{n,m}$ and its variance
$\hat\sigma_{n,m}^2$ from \eqref{defn:blocks:trunc:1} and
\eqref{eq:lem:high:frequency:II}, and that $\mu_{\rd}=\sum_j\E\mathrm t_{\rd}(B_{j,m})$.
Write $s=\hat\sigma_{n,m}$ and let $b_n=\eta_0\sqrt{n\log n}$, where the constant
$\eta_0>0$ will be chosen in Step~2. Put
\begin{align*}
 U=\sum_{j=1}^L\mathrm t_{b_n}(B_{j,m})-\mu_{\rd},\qquad
 E_j=\{|B_{j,m}|>\rd\},\qquad E=\bigcup_{j=1}^L E_j.
\end{align*}
Thus $U$ is truncated at the higher level $b_n$, with the centering of $\hat S_{n,m}$.
Since $\rd\leq b_n$ for large $n$, we have $U=\hat S_{n,m}$ on $E^c$.

\smallskip
\noindent\textit{Step~1: Preliminaries.}
By \eqref{eq:fine:block:tails} and \eqref{eq:fine:block:variance}, there is $\eta>0$
such that
\begin{align}\label{eq:log:preliminary}
 \sum_{j=1}^L\P(E_j)\lesssim n^{-1/2-\eta},\qquad
 |\mu_{\rd}|=o(1),\qquad s^2=n\sigma^2+O(\sqrt n).
\end{align}
Indeed, the three bounds follow from $\beta p>3$, from $\beta(p-1)>2$, and from
$\beta(p-2)>1$ and $\beta\ad>1/2$, respectively.

\smallskip
\noindent\textit{Step~2: Exponential moments on $E$.}
Let $W$ stand for $U$ or for $\hat S_{n,m}$. We claim that, uniformly for
$|h|\leq(B+1)\sqrt{\log n}/s$,
\begin{align}\label{eq:tilt:bound:2}
 \E\big[e^{hW}\ind_{E}\big]\leq C n^{-1/2-\eta/2}\,\E e^{hW}.
\end{align}
Fix $j$, and let $W^{(j)}$ be obtained from $W$ by deleting the summands with indices
$j-1,j,j+1$, keeping the centering. Since the blocks are one-dependent, $W^{(j)}$ is
independent of $E_j$. Moreover, $|W-W^{(j)}|\leq3b_n$. Hence
\begin{align*}
 \E\big[e^{hW}\ind_{E_j}\big]
 &\leq e^{3|h|b_n}\,\P(E_j)\,\E e^{hW^{(j)}}
 \leq e^{6|h|b_n}\,\P(E_j)\,\E e^{hW}.
\end{align*}
We now choose $\eta_0$ so small that $12\eta_0(B+1)/\sigma<\eta/2$. Then
$e^{6|h|b_n}\leq n^{\eta/2}$ for large $n$, and \eqref{eq:tilt:bound:2} follows by
summation over $j$ and \eqref{eq:log:preliminary}.

Since $U=\hat S_{n,m}$ on $E^c$, \eqref{eq:tilt:bound:2} for $W=U$ gives, for large $n$,
\begin{align}\label{eq:tilt:bound:3}
 \E e^{hU}\leq2\,\E\big[e^{hU}\ind_{E^c}\big]\leq 2\,\E e^{h\hat S_{n,m}}.
\end{align}

\smallskip
\noindent\textit{Step~3: Comparison of $U$ and $\hat S_{n,m}$.}
Let $0\leq x\leq(B+1)\sqrt{\log n}$ and $h=x/s$. The events $\{U>sx\}$ and
$\{\hat S_{n,m}>sx\}$ coincide on $E^c$. On each of them the corresponding exponential
$e^{h(W-sx)}$ is at least one. By \eqref{eq:tilt:bound:2}, \eqref{eq:tilt:bound:3}
and \eqref{eq:cramer:truncated:mgf},
\begin{align*}
 \big|\P(U>sx)-\P(\hat S_{n,m}>sx)\big|
 &\lesssim n^{-1/2-\eta/2}e^{-hsx}\,\E e^{h\hat S_{n,m}}
 \lesssim n^{-1/2-\eta/2}e^{-x^2/2}.
\end{align*}
For $-(B+1)\sqrt{\log n}\leq x<0$ the same argument applies to the lower tails.
Together with \eqref{eq:cramer:truncated:window} this gives, uniformly for
$|x|\leq(B+1)\sqrt{\log n}$,
\begin{align}\label{eq:log:Ucenter}
 |\P(U\leq sx)-\Phi(x)|\lesssim n^{-1/2}(1+x^2)\phi(x).
\end{align}

\smallskip
\noindent\textit{Step~4: Removal of the second truncation.}
We have $U+\mu_{\rd}=S_{n,m}$ unless $|B_{j,m}|>b_n$ for some $j$. By
\eqref{eq:block:tail}, the probability of this event is at most
$Cnb_n^{-p}\lesssim n^{1-p/2}(\log n)^{-p/2}$; the exponential term in
\eqref{eq:block:tail} is negligible, since $b_n^2/m\asymp n^{1-\beta}\log n$. It
remains to adjust the argument in \eqref{eq:log:Ucenter}. For
$|x|\leq B\sqrt{\log n}$, the point $(\sigma\sqrt n\,x-\mu_{\rd})/s$ differs from $x$ by
$O((1+|x|)/\sqrt n)$, by \eqref{eq:log:preliminary}. Between these two points $\phi$ is
comparable to $\phi(x)$, by \eqref{eq:gauss:shift}. This proves \eqref{eq:coarse:comparison}.
\end{proof}

\subsubsection{Finite moments: Proof of Theorem~\ref{thm:cramer:weak:III}}

By Lemma~\ref{lem:second:truncation}, the assertion of Theorem~\ref{thm:cramer:weak:III} holds for $S_{n,m}$ with $m=\lceil n^\beta\rceil$, $\beta<1$.
It remains to pass from $S_{n,m}$ to $S_n$. Here we face the following difficulty.
Under Assumption~\ref{ass_dependence_main_III} the approximation error $S_n-S_{n,m}$ is
only polynomially small in $L^p$, so that we cannot afford to treat the event that it
is large separately, as in the proof of Theorem~\ref{thm:cramer:weak:II}. Instead we use
the concentration bound \eqref{eq:randomized:concentration}, with the approximation
error as the random length $D$. The indicator on its right-hand side allows us to retain
the Gaussian factor.

Throughout, $x\geq0$ satisfies \eqref{eq:thm:cramer:weak:III:cx}, so that
$x\lesssim\sqrt{\log n}$, and
\begin{align*}
 t=\sigma\sqrt n\,x,\qquad
 u=\frac{\sqrt n}{\log n},\qquad q=\frac p{p-1}.
\end{align*}
Recall that $\rho(x)=\phi(x)/(1+x)\asymp1-\Phi(x)$. We repeatedly use the following two
consequences of the first inequality in \eqref{eq:thm:cramer:weak:III:cx}:
\begin{align}\label{eq:finite:rho}
 \rho(x)\gtrsim n^{-(p-3)/2}(\log n)^{-(p+3)/2},\qquad
 nu^{-p}=n^{1-p/2}(\log n)^p\lesssim n^{-1/2}(\log n)^{C}\rho(x).
\end{align}
Since $q^{-1}=1-1/p$ and $(p-2)^2=(p-3)(p-1)+1$, they imply
\begin{align}\label{eq:finite:exceptional}
 (nu^{-p})^{1-2/p}\lesssim n^{-1/(2p)}(\log n)^{C}\rho(x)^{1/q}.
\end{align}

\begin{proof}[Proof of Theorem~\ref{thm:cramer:weak:III}]
\textit{Step~1: Parameters.}
Choose $\beta<1$ so close to one that
\begin{align}\label{eq:thm:cramer:weak:III:beta}
 \beta>3/p,\qquad p(\beta\ad-1/2)>\ad-1/2,\qquad
 \ad(1-\beta)<1/(2p),
\end{align}
and let $m=\lceil n^\beta\rceil$ and $W=S_{n,m}$. Note that $\beta\ad>1/2$, so that
Lemma~\ref{lem:second:truncation} applies. We shall use Lemma~\ref{lem:randomized:concentration} for $W$, that is, for the row $Y_k=X_{k,m}$, and
for intervals $I\subseteq\{1,\ldots,n\}$ with $|I|\geq n/8$. Its hypotheses hold
uniformly in such $I$ by Remark~\ref{rem:randomized:hypotheses}, since
$\|W-S_n\|_2=o(1)$ by \eqref{eq:interval:memory}. Moreover, $X_{k,m}$ depends only on
the innovations at distance at most $m$ from $k$, so that the exceptional events
satisfy $\P(A_I)\lesssim e^{-cn/m}$, which decreases faster than any power of $n$.

\smallskip
\noindent\textit{Step~2: A tail bound for $W$.}
By \eqref{eq:coarse:comparison} and \eqref{eq:birnbaum},
\begin{align}\label{eq:transfer:Wtail}
 \P(W\geq t-4u)\lesssim\rho(x).
\end{align}
Indeed, $(t-4u)/(\sigma\sqrt n)=x-4/(\sigma\log n)$, and by \eqref{eq:gauss:shift}
$\rho$ changes only by a bounded factor between this point and $x$, since
$x/\log n=o(1)$. The second term in
\eqref{eq:coarse:comparison} is negligible by \eqref{eq:finite:rho}. Here and below
we use \eqref{eq:coarse:comparison} also for closed upper tails, by taking left limits.

\smallskip
\noindent\textit{Step~3: The sum $Q_I$ on the tail event.}
Let $I$ be as in Step~1, with $f$ and $Q_I$ as in Lemma~\ref{lem:randomized:concentration}. We show that
\begin{align}\label{eq:transfer:Qtail}
 \big\|Q_I\ind_{\{W\geq t-2u\}}\big\|_q
 \lesssim\sqrt{n\log n}\,\rho(x)^{1/q}.
\end{align}
By Lemma~\ref{lem:randomized:concentration}(i) and H\"older's inequality, the left-hand
side is at most $C\sqrt n\,\P(W\geq t-2u)^{1/q-1/p}$, which is not sufficient. To gain
the missing power of $\rho(x)$ we use that $Q_I$ is a sum of terms each of which is
almost independent of $W$.

Divide $I$ into consecutive intervals $J_1,J_2,\ldots$ of length $m$, the last one
possibly shorter, and write $Q_I=\sum_jQ_{J_j}$, with the same function $f$ for every
$j$. Then $\E Q_{J_j}=0$ and $\|Q_{J_j}\|_p\lesssim\sqrt m$ by Lemma~\ref{lem:randomized:concentration}(i). Moreover, $Q_{J_j}$ depends only on the pairs
$(\varepsilon_i,\varepsilon_i')$ at distance at most $2m$ from $J_j$. In particular,
the $Q_{J_j}$ are independent for indices $j$ in the same residue class modulo six. We
treat the small and the large values of $Q_{J_j}$ separately, that is, we write
\begin{align*}
 Q_I=T+\sum_jQ_{J_j}\ind_{\{|Q_{J_j}|>u\}},\qquad
 T=\sum_jQ_{J_j}\ind_{\{|Q_{J_j}|\leq u\}}.
\end{align*}

\emph{Small values.} Since $\E Q_{J_j}=0$, the absolute value of the mean of $T$ is
at most
\begin{align*}
 \sum_j\E|Q_{J_j}|\ind_{\{|Q_{J_j}|>u\}}
 \lesssim\frac nm\,m^{p/2}u^{1-p}=o(\sqrt n).
\end{align*}
Within each residue class modulo six, the summands of $T$ are independent and
bounded by $u$, and their variances add up to $O(n)$. By Bernstein's inequality, for
every $H>0$ there is $C_H$ such that
\begin{align*}
 \P\big(|T|>C_H\sqrt{n\log n}\big)\lesssim n^{-H};
\end{align*}
note that $u\sqrt{n\log n}=O(n)$. Since $|T|\leq nu$, we obtain from
\eqref{eq:transfer:Wtail}
\begin{align*}
 \big\|T\ind_{\{W\geq t-2u\}}\big\|_q
 \lesssim\sqrt{n\log n}\,\rho(x)^{1/q}+nu\,n^{-H/q}
 \lesssim\sqrt{n\log n}\,\rho(x)^{1/q},
\end{align*}
if $H$ is sufficiently large, by \eqref{eq:finite:rho}.

\emph{Large values.} Let $J_j'$ be the interval $J_j$ enlarged by $3m$ at both ends,
within $\{1,\ldots,n\}$. By Lemma~\ref{lem:fn}, applied to the row $(X_{k,m})$,
\begin{align}\label{eq:finite:Jprime}
 \P\Big(\max_j|S_{J_j',m}|>u\Big)
 \lesssim nu^{-p}+\frac nm\,e^{-cu^2/m}\lesssim nu^{-p}.
\end{align}
On this event we use H\"older's inequality, Lemma~\ref{lem:randomized:concentration}(i) and \eqref{eq:finite:exceptional}: the $L^q$-norm
of $Q_I$, restricted to this event, is at most
$C\sqrt n\,(nu^{-p})^{1-2/p}\lesssim\sqrt n\,\rho(x)^{1/q}$. On the complementary event,
$W\geq t-2u$ implies
\begin{align*}
 W-S_{J_j',m}\geq t-3u\qquad\text{for every }j.
\end{align*}
For each $j$ this last event is independent of $Q_{J_j}$, since $W-S_{J_j',m}$ depends
only on innovations at distance larger than $2m$ from $J_j$. Its probability is at most
$C\rho(x)$, by \eqref{eq:transfer:Wtail}, \eqref{eq:finite:Jprime} and
\eqref{eq:finite:rho}. Consequently,
\begin{align*}
 \sum_j\big\|Q_{J_j}\ind_{\{|Q_{J_j}|>u,\ W-S_{J_j',m}\geq t-3u\}}\big\|_q
 \lesssim \rho(x)^{1/q}\,\frac nm\big(m^{p/2}u^{q-p}\big)^{1/q}
 \lesssim\sqrt n\,\rho(x)^{1/q}.
\end{align*}
The last inequality holds since $p/q=p-1$ and $p>3$: the expression in question is
$n\,m^{(p-3)/2}u^{2-p}$, and $m\leq2n^\beta$ with $\beta<1$. This completes the proof
of \eqref{eq:transfer:Qtail}.

\smallskip
\noindent\textit{Step~4: Decomposition of the approximation error.}
Fix an integer $M\geq16$, to be chosen in Step~7, and divide $\{1,\ldots,n\}$ into $M$
consecutive intervals $J$ whose lengths differ by at most one. Let
$r=\lfloor n/M\rfloor$, so that $r>m$ for large $n$. For each $J$ put
\begin{align*}
 D_1=2M|S_J-S_{J,r}|,\qquad D_2=2M|S_{J,r}-S_{J,m}|.
\end{align*}
Since $S_n-W$ is the sum over $J$ of $(S_J-S_{J,r})+(S_{J,r}-S_{J,m})$, we have
$|S_n-W|\leq\max_J(D_1\vee D_2)$. The first error is very small, but depends on all
innovations; the second is larger, but depends only on the innovations at distance at
most $r$ from $J$. By \eqref{eq:interval:memory},
\begin{align}\label{eq:finite:D:norms}
 \|D_1\|_p\lesssim n^{1/2-\ad},\qquad
 \|D_2\|_p\lesssim n^{1/2-\beta\ad}.
\end{align}
In particular, for $D=D_1$ and $D=D_2$, Markov's inequality gives
$\P(D>u)\lesssim nu^{-p}$.

For each $J$ we choose an interval $I\subseteq\{1,\ldots,n\}$ of length at least
$n/8$ at distance at least $n/4$ from $J$; this is possible since $M\geq16$. For
$i\in I$ we then have
\begin{align}\label{eq:finite:D:change}
 D_2^{(i)}=D_2,\qquad
 \|D_1-D_1^{(i)}\|_p\lesssim\sum_{l\geq n/4}\theta_{l,p}\lesssim n^{-\ad}.
\end{align}
We apply \eqref{eq:randomized:concentration} with this $I$, with $b=1$, and with
$D=D_1$ or $D=D_2$. Since $D+1\leq3D$ on $\{D\geq1/2\}$, it gives
\begin{align}\label{eq:finite:concentration}
 \P\big(|W-t|\leq D,\ D\geq1,\ A_I^c\big)
 &\lesssim\frac1n\E\big[\ind_{\{W\geq t-C-D\}}|Q_I|D\ind_{\{D\geq1/2\}}\big]\nonumber\\
 &\quad+\frac1n\sum_{i\in I}\E\big[\ind_{\{W\geq t-C-D\}}|D-D^{(i)}|\big].
\end{align}
In Steps~5--7 we show that the right-hand side is
$O(\sqrt{\log n}\,n^{-\ad}\rho(x)^{1/q})$.

\smallskip
\noindent\textit{Step~5: The second term in \eqref{eq:finite:concentration}, and large $D$.}
The second term vanishes for $D=D_2$. For $D=D_1$ we distinguish $D_1\leq u$ and
$D_1>u$. In the first case $W\geq t-2u$, an event of probability $O(\rho(x))$ by
\eqref{eq:transfer:Wtail}; the second case has probability $O(nu^{-p})=O(\rho(x))$.
By H\"older's inequality and \eqref{eq:finite:D:change}, the second term is therefore
$O(n^{-\ad}\rho(x)^{1/q})$.

In the first term we first consider the event $\{D>u\}$, or any other event $G$ with
$\P(G)\lesssim nu^{-p}$. By H\"older's inequality, Lemma~\ref{lem:randomized:concentration}(i), \eqref{eq:finite:D:norms} and
\eqref{eq:finite:exceptional},
\begin{align}\label{eq:finite:G}
 \frac1n\E\big[|Q_I|D\ind_G\big]
 &\lesssim n^{-\beta\ad}(nu^{-p})^{1-2/p}
 \lesssim n^{-\ad}\rho(x)^{1/q}.
\end{align}
The last inequality uses $\ad(1-\beta)<1/(2p)$.

\smallskip
\noindent\textit{Step~6: The first term for $D_1\leq u$.}
On this event $W\geq t-C-D_1$ implies $W\geq t-2u$. By H\"older's inequality,
\eqref{eq:transfer:Qtail} and \eqref{eq:finite:D:norms},
\begin{align*}
 \frac1n\E\big[\ind_{\{W\geq t-2u\}}|Q_I|D_1\big]
 \lesssim\frac1n\sqrt{n\log n}\,\rho(x)^{1/q}\,n^{1/2-\ad}
 =\sqrt{\log n}\,n^{-\ad}\rho(x)^{1/q}.
\end{align*}

\smallskip
\noindent\textit{Step~7: The first term for $D_2\leq u$.}
For $D_2$ the preceding argument is not sufficient, since $\|D_2\|_p$ is too large.
Instead we use that $D_2$ is independent of the innovations far from $J$. Let $J''$
be the interval $J$ enlarged by $2r$ at both ends, within $\{1,\ldots,n\}$, and put
$v=\epsilon\sqrt{n\log n}$, where $\epsilon>0$ is a small constant. By Lemma~\ref{lem:fn},
\begin{align*}
 \P(|S_{J'',m}|>v)\lesssim nv^{-p}+e^{-c M\epsilon^2\log n}
 \lesssim nu^{-p},
\end{align*}
if $M$ is sufficiently large, depending on $\epsilon$. This event is covered by
\eqref{eq:finite:G}. On its complement, $W\geq t-2u$ implies
$W-S_{J'',m}\geq t-2v$. We claim that
\begin{align}\label{eq:finite:shifted}
 \P\big(W-S_{J'',m}\geq t-2v\big)\lesssim n^{C_1\epsilon}\rho(x),
\end{align}
where $C_1$ does not depend on $\epsilon$ and $M$. Indeed, the probability is at
most $\P(W\geq t-3v)+\P(|S_{J'',m}|>v)$. We apply \eqref{eq:coarse:comparison} at
the point $(t-3v)/(\sigma\sqrt n)=x-3\epsilon\sqrt{\log n}/\sigma$. By
\eqref{eq:gauss:shift}, the function $\log\rho$ changes by at most
$3\epsilon(1+x)\sqrt{\log n}/\sigma\lesssim\epsilon\log n$ between
$(x-3\epsilon\sqrt{\log n}/\sigma)_+$ and $x$. If $t<3v$, we use $1\lesssim\rho(0)$.

The pair $(Q_I,W-S_{J'',m})$ is independent of $D_2$: the first two random variables
depend only on innovations at distance larger than $r$ from $J$. Using
$D_2\ind_{\{D_2\geq1/2\}}\leq2^{p-1}D_2^p$, H\"older's inequality for $Q_I$,
\eqref{eq:finite:D:norms} and \eqref{eq:finite:shifted}, we obtain
\begin{align*}
 \frac1n\E\big[|Q_I|D_2\ind_{\{D_2\geq1/2,\ W-S_{J'',m}\geq t-2v\}}\big]
 &\lesssim n^{-1/2}\|D_2\|_p^p
                \big(n^{C_1\epsilon}\rho(x)\big)^{1/q}
 \lesssim n^{-\ad}\rho(x)^{1/q}.
\end{align*}
The last inequality holds if $C_1\epsilon/q<p(\beta\ad-1/2)-(\ad-1/2)$, which is
possible by \eqref{eq:thm:cramer:weak:III:beta}. We fix such an $\epsilon$ and then
choose $M$.

\smallskip
\noindent\textit{Step~8: Conclusion.}
If the indicators of $\{S_n\leq t\}$ and $\{W\leq t\}$ differ, then $|W-t|\leq|S_n-W|$.
Hence either $|W-t|\leq1$, or $1<|W-t|\leq D$ for $D=D_1$ or $D=D_2$ and some $J$. The
probability of the first event is bounded by means of \eqref{eq:coarse:comparison},
applied at $(t\pm1)/(\sigma\sqrt n)$. The remaining events are covered by Steps~4--7
and the bound for $\P(A_I)$ in Step~1; there are $2M$ of them. Using
\eqref{eq:coarse:comparison} once more, at $x$, we arrive at
\begin{align}\label{eq:finite:transfer:probability}
 |F_n(x)-\Phi(x)|
 &\lesssim \frac{1+x^2}{\sqrt n}\phi(x)
 +n^{1-p/2}(\log n)^{-p/2}
 +\sqrt{\log n}\,n^{-\ad}\rho(x)^{1-1/p}.
\end{align}
We compare the last two terms with the first. Let $c>0$ be a small constant. For
$x^2\geq c\log n$ the ratios of the second and the third term to the first are bounded
by constant multiples of
\begin{align*}
 n^{-(p-3)/2}e^{x^2/2}(\log n)^{-(p+2)/2},\qquad
 n^{1/2-\ad}e^{x^2/(2p)}(\log n)^{-1+1/(2p)},
\end{align*}
respectively. These are bounded if and only if the two inequalities in
\eqref{eq:thm:cramer:weak:III:cx} hold for some $C_0$. For $x^2<c\log n$ the powers
of $n$ suffice, if $c<(p-3)\wedge2p(\ad-1/2)$. Hence the right-hand side of
\eqref{eq:finite:transfer:probability} is $O(n^{-1/2}(1+x^2)\phi(x))$. Dividing by
$1-\Phi(x)\asymp\phi(x)/(1+x)$ proves the first relation in \eqref{eq:optimal:I}. The
second follows by applying the argument to $(-X_k)_{k\in\Z}$, with left limits in
order to include a possible atom at the threshold.

\smallskip
\noindent\textit{Step~9: Normalization by the actual variance.}
Let $z=x\|S_n\|_2/(\sigma\sqrt n)$, so that
$\P(S_n\leq x\|S_n\|_2)=F_n(z)$. By \eqref{eq:variance:rate},
$|z-x|\lesssim xn^{-(\ad\wedge1)}$. Hence $|z^2-x^2|=o(1)$, and
\eqref{eq:thm:cramer:weak:III:cx} holds at $z$ with $C_0+1$ in place of $C_0$. Since
$\phi(z)\asymp\phi(x)$ by \eqref{eq:gauss:shift}, the mean value theorem gives
$|\Phi(z)-\Phi(x)|\lesssim n^{-1/2}x\phi(x)$. Applying the bounds of Step~8 at $z$
completes the proof.
\end{proof}

\subsection{Optimality of the regions}\label{sec:proofs:sharp}

We now prove Propositions~\ref{prop:exp:I:sharp}, \ref{prop:exp:II:sharp},
\ref{prop:window:sharp} and~\ref{prop:cramer:coboundary}, which show that the regions
for $x$ in Section~\ref{sec:main:cmdp} cannot be enlarged. Each proof consists of an
explicit example. In the examples for Theorems~\ref{thm:cramer:weak:I} and~\ref{thm:cramer:weak:III} we perturb an i.i.d.\ sequence by terms which are small in
the relevant norm, but which become visible in the tails just beyond the region in
question.

\subsubsection{Exponential moments: Proof of Proposition~\ref{prop:exp:I:sharp}}

Throughout, $(\xi_k)_{k\in\Z}$ are independent symmetric signs,
\begin{align*}
 R_n=\sum_{k=1}^n\xi_k,\qquad
 T_{k,M}=\frac1{\sqrt M}\sum_{l=0}^{M-1}\xi_{k-l},\qquad
 b_j=j^{-2},\quad j\geq2 .
\end{align*}
Replacing $w_n$ by $w_n\wedge\log(en)$, we may assume that $w_n\leq\log(en)$. We need
two elementary properties of the normalized sums $T_{k,M}$. First, by Hoeffding's
inequality, $\P(T_{k,M}^2>t)\leq2e^{-t/2}$ for $t>0$, and hence
\begin{align}\label{eq:exp:sharp:T}
 \E e^{T_{k,M}^2/6}
 =1+\frac16\int_0^\infty e^{t/6}\,\P(T_{k,M}^2>t)\,\dd t\leq2,\qquad
 \sup_{k,M}\E|T_{k,M}|^q<\infty\quad(q\geq1).
\end{align}
Secondly, replacing one of the signs changes $T_{k,M}$ by at most $2/\sqrt M$.

\begin{proof}[Proof of Proposition~\ref{prop:exp:I:sharp}]
The proof has three parts: the first assertion for $1/2<\ad<1$, the first assertion
for $\ad\geq1$, and the assertion on \eqref{eq:optimal:I}.

\medskip
\noindent\textbf{Part 1: The case $1/2<\ad<1$.}
In this case $D=4$. The idea is as follows. We add to the signs a perturbation which
lives on a sparse sequence of scales $M_j$. At time $n=M_j$, and on the event that
$R_n$ is large and positive, this perturbation is positive and of order
$n^{1/2-\ad}x^3$, where $x=R_n/\sqrt n$; on the event that $R_n$ is large and negative,
it is negative. Thus both tails of $S_n$ are heavier than those of $R_n$. This cannot
be described by a factor $\exp(nP(\pm x/\sqrt n))$, whose leading term is odd.

\smallskip
\noindent\textit{Step~1: The process.}
Choose integers $M_2<M_3<\ldots$ such that $w_{M_j}\geq j^3$ and
$M_{j+1}\geq\exp(M_j^2)$, and let
\begin{align*}
 X_k=\xi_k+\sum_{j\geq2}b_jM_j^{-\ad-1/2}
 \big(T_{k,M_j}^3-T_{k-M_j,M_j}^3\big).
\end{align*}
The process is stationary and causal, and symmetric, since the perturbation is an
odd function of the signs. Since $|T_{k,M}|\leq\sqrt M$, \eqref{eq:exp:sharp:T} gives
$\|T_{k,M}^3\|_{\psi_1}\leq6\sqrt M$. Hence the series converges in the
$\psi_1$-norm, because $\sum_jb_jM_j^{-\ad}<\infty$. A sign $\xi_{k-l}$ enters the
$j$th term only if $l<2M_j$. Using $|a^3-b^3|\leq2|a-b|(a^2+b^2)$ and the second
property of $T_{k,M}$ we obtain
\begin{align}\label{eq:exp:sharp:theta}
 \theta_{l,\psi_1}\lesssim\sum_{j:2M_j>l}b_j M_j^{-\ad-1},
 \qquad \Theta_{\ad,\psi_1}\lesssim 1+\sum_j b_j<\infty .
\end{align}
Thus Assumption~\ref{ass_dependence_main_I} holds. Next,
\begin{align*}
 S_n-R_n=\sum_{j\geq2}b_jM_j^{-\ad-1/2}\,V_{n,j},\qquad
 V_{n,j}=\sum_{k=1}^n\big(T_{k,M_j}^3-T_{k-M_j,M_j}^3\big).
\end{align*}
The sum $V_{n,j}$ telescopes: all but at most $2(n\wedge M_j)$ of its terms cancel.
By \eqref{eq:exp:sharp:T},
\begin{align*}
 \|S_n-R_n\|_2\lesssim\sum_j b_jM_j^{-\ad-1/2}(n\wedge M_j)
 \lesssim1 ,
\end{align*}
so that $\sigma^2=1$.

\smallskip
\noindent\textit{Step~2: The perturbation at time $n=M_j$.}
Let
\begin{align*}
 n=M_j,\qquad x=jn^{\ad/4},\qquad u=\eta\,b_jn^{1/2-\ad}x^3=\eta jn^{1/2-\ad/4},
\end{align*}
where $\eta>0$ is a small constant. Then $x\leq w_nn^{\ad/4}$ and $u=o(x\sqrt n)$. We
consider the terms with $i<j$, $i>j$ and $i=j$ in $S_n-R_n$ separately.

For $i<j$ we use the cancellation in $V_{n,i}$ and $|T_{k,M_i}|\leq\sqrt{M_i}$. The
sum of these terms is bounded in absolute value by
\begin{align*}
 2\sum_{i<j}b_iM_i^{2-\ad}\lesssim M_{j-1}^{2-\ad}
 \leq(\log n)^{1-\ad/2}=o(u).
\end{align*}
For $i>j$ we have $M_i\geq e^{n^2}$, and $\E|V_{n,i}|\lesssim n$ by
\eqref{eq:exp:sharp:T}. By Markov's inequality, the probability that the sum of
these terms exceeds $u$ in absolute value is at most
\begin{align}\label{eq:exp:sharp:far}
 \frac{Cn}u\sum_{i>j}b_iM_i^{-\ad-1/2}
 \lesssim\frac nu e^{-(\ad+1/2)n^2}=o(e^{-n}/u).
\end{align}
It remains to consider the term $i=j$. For $1\leq k\leq n$,
\begin{align*}
 \sqrt n\,T_{k,n}=R_k+\sum_{i=k-n+1}^0\xi_i,\qquad
 \sqrt n\,T_{k-n,n}=\sum_{i=k-2n+1}^{k-n}\xi_i .
\end{align*}
Thus $T_{k-n,n}$ depends only on signs with indices $i\leq0$, which are independent
of $R_n$. Let $s>x\sqrt n-u$. Conditionally on $R_n=s$, the signs
$\xi_1,\ldots,\xi_k$ form a sample without replacement from a population with mean
$s/n$. Applying Hoeffding's inequality to these samples and to the sums of the
signs with indices in $[1-2n,0]$, we obtain for fixed $\epsilon>0$
\begin{align}\label{eq:exp:sharp:path}
 &\P\bigg(\max_{1\leq k\leq n}\Big|R_k-\frac{ks}n\Big|
 \vee\max_{1-2n\leq l\leq k\leq0}\bigg|\sum_{i=l}^k\xi_i\bigg|
 >\epsilon x\sqrt n\,\bigg|\,R_n=s\bigg)
 \lesssim n^2e^{-c\epsilon^2 x^2}=o(1).
\end{align}
On the complementary event, since $u=o(x\sqrt n)$, we have for large $j$
\begin{align*}
 T_{k,n}\geq-2\epsilon x,\quad |T_{k-n,n}|\leq\epsilon x
 \quad(1\leq k\leq n),\qquad
 T_{k,n}\geq x/3\quad(n/2\leq k\leq n).
\end{align*}
Consequently,
\begin{align*}
 b_jn^{-\ad-1/2}\,V_{n,j}
 \geq b_jn^{1/2-\ad}x^3\big(1/54-9\epsilon^3\big)\geq3u,
\end{align*}
if $\epsilon$ and then $\eta$ are sufficiently small. Altogether, outside the
events in \eqref{eq:exp:sharp:far} and \eqref{eq:exp:sharp:path},
$R_n>x\sqrt n-u$ implies $S_n>x\sqrt n$, for all large $j$.

\smallskip
\noindent\textit{Step~3: The lower bound for the tails.}
For the independent signs we apply \eqref{eq:corrected:I} with dependence exponent
one at the point $x-u/\sqrt n$. The third cumulant vanishes and $x^4/n=o(1)$, so that
\begin{align*}
 \P(R_n>x\sqrt n-u)&=(1+o(1))\big(1-\Phi(x-u/\sqrt n)\big),\\
 1-\Phi(x-u/\sqrt n)&=\int_x^\infty e^{tu/\sqrt n-u^2/(2n)}\phi(t)\,\dd t
 \geq e^{xu/\sqrt n-u^2/(2n)}(1-\Phi(x)).
\end{align*}
Integrating \eqref{eq:exp:sharp:path} over $s>x\sqrt n-u$ and using
\eqref{eq:exp:sharp:far} and \eqref{eq:birnbaum}, we conclude from Step~2 that
\begin{align*}
 \frac{1-F_n(x)}{1-\Phi(x)}
 &\geq\frac{(1-o(1))\P(R_n>x\sqrt n-u)-o(e^{-n}/u)}{1-\Phi(x)}\\
 &\geq(1-o(1))\exp\big(xu/\sqrt n-u^2/(2n)\big)-o(1)\longrightarrow\infty ,
\end{align*}
since $xu/\sqrt n=\eta j^2$ and $u^2/n=o(1)$. By symmetry the same holds for
$F_n(-x)/\Phi(-x)$.

\smallskip
\noindent\textit{Step~4: Conclusion.}
Suppose that both relations of the proposition hold with some polynomial
$P(t)=O(t^3)$. By Step~3, both $nP(x/\sqrt n)$ and $nP(-x/\sqrt n)$ tend to infinity
along the sequence above. On the other hand, the terms of odd degree cancel in the
sum, so that
\begin{align*}
 n\big(P(x/\sqrt n)+P(-x/\sqrt n)\big)=O(x^4/n)=o(1).
\end{align*}
This is a contradiction.

\medskip
\noindent\textbf{Part 2: The case $\ad\geq1$.}
Now $D=2\ad+2$. Here the perturbation is bounded and changes the variance. We compare
$S_n$ with the sum $S_n^{(j)}$ in which the scales $M_i$, $i\geq j$, have been removed.
The two sums differ by a small deterministic amount, whereas their variances differ
by an amount which, on the enlarged region, is too large to be compatible with a
fixed polynomial.

\smallskip
\noindent\textit{Step~1: The process.}
Let $n_2<n_3<\ldots$ be integers, to be chosen successively, and put
\begin{align*}
 M_j=\lfloor n_j^{1/(\ad+1)}/w_{n_j}\rfloor,\qquad
 X_k=\xi_k+\sum_{j\geq2}b_jM_j^{-\ad-1/2}\tanh(T_{k-M_j,M_j}).
\end{align*}
We require that $w_{n_j}\geq j^3$ and $M_j\geq4M_{j-1}$. The variables $X_k$ are
bounded, the process is symmetric, and \eqref{eq:exp:sharp:theta} follows as
before, since $\tanh$ is Lipschitz. Fix $j$, write $n=n_j$ and $M=M_j$, and let
$S_n^{(j)}$ be the sum of the variables
\begin{align*}
 X_k^{(j)}=\xi_k+\sum_{2\leq i<j}b_iM_i^{-\ad-1/2}\tanh(T_{k-M_i,M_i}),
\end{align*}
with limiting variance $\sigma_j^2$. Since $M_i\geq4^{i-j}M_j$ for $i\geq j$,
\begin{align}\label{eq:exp:sharp:dj}
 |S_n-S_n^{(j)}|\leq d_j,\qquad d_j=2nb_jM^{-\ad-1/2}.
\end{align}
Moreover, put
\begin{align*}
 B_j=nb_jM^{-\ad-1}\sim b_jw_n^{\ad+1}\longrightarrow\infty .
\end{align*}

\smallskip
\noindent\textit{Step~2: The variances.}
Both $X_k^{(j)}$ and $X_k-X_k^{(j)}$ are increasing functions of the signs, and
increasing functions of independent random variables have nonnegative covariance.
Hence $1\leq\sigma_j^2\leq\sigma^2$, and $\sigma^2-\sigma_j^2$ is at least the sum of
the covariances between the signs and the term with index $j$ of the perturbation,
that is,
\begin{align}\label{eq:exp:sharp:variance}
 \sigma^2-\sigma_j^2
 &\geq2b_j M^{-\ad-1/2}
       \sum_{l=0}^{M-1}\E\big[\xi_{-l}\tanh(T_{0,M})\big]\nonumber\\
 &=2b_jM^{-\ad}\,\E\big[T_{0,M}\tanh(T_{0,M})\big]
 \gtrsim b_jM^{-\ad},
\end{align}
by the central limit theorem and $\E T_{0,M}^2=1$.

\smallskip
\noindent\textit{Step~3: The expansion for $S_n^{(j)}$.}
For fixed $j$, the process $(X_k^{(j)})$ depends only on $n_2,\ldots,n_{j-1}$, it is
bounded, and $X_k^{(j)}$ depends on finitely many signs. Hence Theorem~\ref{thm:cramer:weak:I} applies to it with any $\ad'>\ad$. Let $P_j$ be the
corresponding polynomial in \eqref{eq:corrected:I}, let $k_*=\lfloor2\ad+2\rfloor$, and
let $I_j$ be the Taylor polynomial of order $k_*$ at zero of
\begin{align*}
 z\mapsto\frac{z^2}{2\sigma_j^2}-P_j(z/\sigma_j).
\end{align*}
We claim that, if $n_j$ is sufficiently large, then uniformly for
$0\leq z\leq(j+1)/\sqrt M$,
\begin{align}\label{eq:exp:sharp:polynomial}
 \log\P(S_n^{(j)}>nz)=-nI_j(z)-\log(1+\sqrt n\,z)+O(1),
 \qquad |I_j'(z)|\leq2z,
\end{align}
where the $O(1)$ is bounded by a constant which does not depend on $j$. Indeed, the argument $nz$
corresponds to $x=\sqrt n\,z/\sigma_j$ in \eqref{eq:corrected:I}, and
\begin{align*}
 \sqrt{n/M}\sim n^{\ad/(2\ad+2)}\sqrt{w_n}
 =o\big(n^{\ad'/(2\ad'+2)}\big),\qquad nM^{-(k_*+1)/2}=o(1).
\end{align*}
The first relation shows that these $x$ belong to the region of Theorem~\ref{thm:cramer:weak:I} for $S_n^{(j)}$, so that we may take $n_j$ so large that the
relative error in \eqref{eq:corrected:I} is at most $1/2$. The second relation shows
that the terms of degree larger than $k_*$ in the exponent contribute at most one.
The first part of \eqref{eq:exp:sharp:polynomial} now follows from
\eqref{eq:birnbaum}, and the second from $I_j''(0)=\sigma_j^{-2}\leq1$.

\smallskip
\noindent\textit{Step~4: Conclusion.}
Suppose that the first relation of the proposition holds with a polynomial $P$, and
put $I(z)=z^2/(2\sigma^2)-P(z/\sigma)$. Fix $\lambda\geq1$ and let $u=\lambda/\sqrt M$.
Then $u\sqrt n/\sigma\leq w_nn^{\ad/D}$ for large $j$, and the assumed relation gives
\begin{align*}
 \log\P(S_n>nu)=-nI(u)-\log(1+\sqrt n\,u)+O(1).
\end{align*}
By \eqref{eq:exp:sharp:dj},
\begin{align*}
 \P(S_n^{(j)}>nu+d_j)\leq\P(S_n>nu)\leq\P(S_n^{(j)}>nu-d_j).
\end{align*}
Since $d_j/n=o(u)$, we may apply \eqref{eq:exp:sharp:polynomial} at $u\pm d_j/n$, and
obtain
\begin{align}\label{eq:exp:sharp:rate}
 n|I_j(u)-I(u)|&\leq4ud_j+O(1)=8\lambda B_j+O(1).
\end{align}
As in Step~3, the terms of degree larger than $k_*$ in $I$ contribute $o(1)$, and we
may discard them.

Now fix $L\geq2$ and consider the polynomial
\begin{align*}
 q(t)=\frac n{B_j}\,(I_j-I)\big(Lt/\sqrt M\big)
\end{align*}
of degree at most $k_*$. By \eqref{eq:exp:sharp:rate} with $\lambda=Lt$, we have
$|q(t)|\leq8L+o(1)$ at any $k_*+1$ fixed points $t\in[1/2,1]$. By Lagrange
interpolation, the coefficients of $q$ are linear combinations of these values, with
weights depending only on the points. Hence each coefficient of $q$ is bounded by
$CL+o(1)$, where $C$ does not depend on $L$. On the other hand, by
\eqref{eq:exp:sharp:variance} the coefficient of $t^2$ is
\begin{align*}
 \frac{nL^2}{2MB_j}\big(\sigma_j^{-2}-\sigma^{-2}\big)\gtrsim L^2.
\end{align*}
For $L$ sufficiently large this is a contradiction.

\medskip
\noindent\textbf{Part 3: The optimal rate in \eqref{eq:optimal:I}.}
Let first $1/2<\ad<2/3$, so that $\gamma_{\ad}=\ad-1/2$. We use the process of Part 1
at $n=M_j$, now with
\begin{align*}
 x=j^3n^{\ad-1/2},\qquad u=\eta\,b_jn^{1/2-\ad}x^3=\eta j^7n^{2\ad-1}.
\end{align*}
Then $x\leq w_nn^{\gamma_{\ad}}$, $u\to\infty$, $u=o(x\sqrt n)$, and
\begin{align*}
 \delta_j=\frac{xu}{\sqrt n}=\eta j^{10}n^{3\ad-2}\longrightarrow0,\qquad
 \frac{x^3}{\sqrt n}=\frac{\delta_j}{\eta j}=o(\delta_j),\qquad
 \frac{u^2}n=o(\delta_j).
\end{align*}
The estimates of Step~2 in Part 1 remain valid: $(\log n)^{1-\ad/2}=o(u)$, the bound
\eqref{eq:exp:sharp:far} is unchanged, and the right-hand side of
\eqref{eq:exp:sharp:path} is $o(\delta_j)$. For the independent signs we use
\eqref{eq:optimal:I} with dependence exponent one; this is possible since
$\ad-1/2<1/6$. The relative error at $x-u/\sqrt n$ is
$O((1+x^3)/\sqrt n)=o(\delta_j)$. As in Step~3 of Part 1 we obtain
\begin{align*}
 \frac{1-F_n(x)}{1-\Phi(x)}
 &\geq(1-o(\delta_j))\exp\big(\delta_j-u^2/(2n)\big)-o(\delta_j)
 \geq1+(1-o(1))\delta_j .
\end{align*}
Since $(1+x^3)/\sqrt n=o(\delta_j)$, this contradicts \eqref{eq:optimal:I}.

Let now $\ad\geq2/3$, so that $\gamma_{\ad}=1/6$. Take independent random variables
with law $\operatorname{Exp}(1)-1$, which satisfy Assumption~\ref{ass_dependence_main_I} for every $\ad$, and $x=w_nn^{1/6}$. Then $x^4/n=o(1)$,
since $w_n\leq\log(en)$. The third cumulant is two, and \eqref{eq:corrected:I}
with dependence exponent one gives
\begin{align*}
 \frac{1-F_n(x)}{1-\Phi(x)}=\exp\big(w_n^3/3+o(1)\big),
\end{align*}
which is not $O(1+w_n^3)$.
\end{proof}

\subsubsection{Stretched exponential moments: Proof of Proposition~\ref{prop:exp:II:sharp}}

The example is a superposition of independent pulses: at each time $j$ a pulse of
random height $A_j$ starts, which lasts for a random time $L_j$. The tail of the
height governs $\alpha_1$, and the tail of the duration governs $\alpha_2$. A large
value of $S_n$ is most easily produced by a single high and long pulse, and the
probability of this event exceeds the Gaussian tail beyond $n^{1/(4d+2)}$.

\begin{proof}[Proof of Proposition~\ref{prop:exp:II:sharp}]
Let $\varepsilon_j=(A_j,L_j)$, $j\in\Z$, be i.i.d.\ with independent components,
where $A_j$ is symmetric, $L_j$ takes values in the positive integers, and
\begin{align*}
 \P(|A_j|>u)=e^{-u^{\alpha_1}},\quad u\geq0,\qquad
 \P(L_j>l)=e^{-l^{\alpha_2}},\quad l=0,1,\ldots .
\end{align*}
Put
\begin{align*}
 X_k=\sum_{j\leq k} A_j\ind_{\{L_j>k-j\}}.
\end{align*}
Almost surely only finitely many terms are nonzero, since
$\sum_l\P(L_0>l)<\infty$. The sequence is centered, stationary and causal.

\smallskip
\noindent\textit{Step~1: Assumption~\ref{ass_dependence_main_II} holds.}
Since $\alpha_1\leq1$, the function $u\mapsto u^{\alpha_1}$ is subadditive on
$[0,\infty)$. By independence, for $0<v<1$,
\begin{align*}
 \E e^{v|X_0|^{\alpha_1}}
 &\leq\prod_{l\geq0}\big(1+e^{-l^{\alpha_2}}
                  (\E e^{v|A_0|^{\alpha_1}}-1)\big)<\infty .
\end{align*}
Replacing $\varepsilon_{k-l}$ changes only one term of $X_k$, whence
$\theta_{l,1}\leq2\E|A_0|\,e^{-l^{\alpha_2}}$ for $l\geq1$. Finally, for $h\geq0$
only the terms with the same index contribute to $\E X_0X_h$, so that
\begin{align*}
 \E X_0X_h=\E A_0^2\,\E(L_0-h)_+,\qquad
 \sigma^2=\E A_0^2\,\E L_0^2>0 .
\end{align*}

\smallskip
\noindent\textit{Step~2: One large pulse.}
Let $b=\sigma\sqrt n\,x_n$ and $\beta=1/(d+1)$, so that
$\beta/\alpha_1+\beta/\alpha_2=1$. The pulse starting at time one contributes
$A_1(L_1\wedge n)$ to $S_n$. The remainder $S_n-A_1(L_1\wedge n)$ is symmetric and
independent of $\varepsilon_1$. Moreover,
$b^{\beta/\alpha_2}\asymp n^{1/((2d+1)\alpha_2)}=o(n)$, since
$(2d+1)\alpha_2\geq2+\alpha_2$. Hence, for large $n$,
\begin{align*}
 \P(S_n>b)
 &\geq\tfrac12\,\P\big(A_1>b^{\beta/\alpha_1}\big)\,
       \P\big(L_1>\lfloor b^{\beta/\alpha_2}\rfloor\big)
 \geq\tfrac14e^{-2b^\beta}.
\end{align*}
On the other hand, $b^\beta=(\sigma C)^\beta n^{1/(2d+1)}$ and
$x_n^2=C^2n^{1/(2d+1)}$. For $C$ sufficiently large,
\begin{align*}
 x_n^2/2-2b^\beta=\big(C^2/2-2(\sigma C)^\beta\big)n^{1/(2d+1)}
 \longrightarrow\infty ,
\end{align*}
and the assertion follows from \eqref{eq:birnbaum}.
\end{proof}

\subsubsection{Finite moments: Proof of Proposition~\ref{prop:window:sharp}}

The first inequality in \eqref{eq:thm:cramer:weak:III:cx} reflects the probability
that a single summand is of the order of the threshold. In the following example the
law has atoms precisely at such thresholds, along a sparse sequence $n_j$.

\begin{proof}[Proof of Proposition~\ref{prop:window:sharp}]
For all sufficiently large $n$ put
\begin{align*}
 v_n=u_n\wedge\log\log n,\qquad
 x_n^2=(p-3)\log n+(p+2)\log\log n+v_n,\qquad x_n>0 .
\end{align*}

\smallskip
\noindent\textit{Step~1: The law.}
Let $n_2<n_3<\ldots$ be integers, to be chosen successively, and
$a_j=4\sqrt{n_j}\,x_{n_j}$. We require that $a_2\geq2$ and $a_{j+1}\geq2a_j$. Assign
weight one to the set $\{-1,1\}$ and weight $w_j=j^{-2}a_j^{-p}$ to the set
$\{-a_j,a_j\}$, $j\geq2$, dividing each weight equally between the two points, and
normalize by the sum of all weights. The resulting law is symmetric,
\begin{align*}
 \E|X_1|^p\leq1+\sum_{j\geq2}j^{-2}<2,\qquad 1\leq\sigma^2\leq2,
\end{align*}
and, since the $a_j$ increase geometrically,
\begin{align}\label{eq:window:sharp:atoms}
 \P(|X_1|\geq a_j)\lesssim w_j,\qquad
 0\leq\sigma^2-\sigma_j^2\lesssim w_ja_j^2,
\end{align}
where $\sigma_j^2$ denotes the variance of the conditional law given $|X_1|<a_j$.

\smallskip
\noindent\textit{Step~2: The truncated law.}
The conditional law given $|X_1|<a_j$ has finite support and depends only on
$n_2,\ldots,n_{j-1}$. Denote by $\P_j$ the probability measure under which the $X_k$
are i.i.d.\ with this law. By Theorem~\ref{thm:cramer:weak:I} and
\eqref{eq:birnbaum}, there is a constant $C_j\geq1$ such that, for all sufficiently
large $n$ and $0\leq y\leq2x_n$,
\begin{align}\label{eq:window:sharp:truncated}
 \big|\P_j(S_n>\sigma_j\sqrt n\,y)-(1-\Phi(y))\big|
 \leq C_jn^{-1/2}(1+y^2)\phi(y).
\end{align}
We choose $n_j$ so large that \eqref{eq:window:sharp:truncated} holds for
$n=n_j$, that $a_j\geq2a_{j-1}$, and that $e^{v_{n_j}/2}\geq j^4C_j$.

\smallskip
\noindent\textit{Step~3: The lower bound.}
Let $n=n_j$ and $x=x_n$. We bound $\P(S_n>\sigma\sqrt n\,x)$ from below by the sum of
the probabilities of two disjoint events.

On the first event all summands are smaller than $a_j$ in absolute value. This
event has probability at least $1-Cnw_j$, and conditionally on it the summands are
i.i.d.\ with the truncated law. Let $y=\sigma x/\sigma_j$. By
\eqref{eq:window:sharp:atoms}, $0\leq y-x\lesssim xa_j^{2-p}=o(n^{-1/2})$, since
$p>3$. Hence \eqref{eq:window:sharp:truncated} and the mean value theorem give
\begin{align*}
 \P\Big(S_n>\sigma\sqrt n\,x,\ \max_{k\leq n}|X_k|<a_j\Big)
 \geq 1-\Phi(x)-C C_j n^{-1/2}(1+x^2)\phi(x)-o(n w_j).
\end{align*}
On the second event exactly one summand is equal to $a_j$, and the remaining ones
are smaller than $a_j$ in absolute value and have a nonnegative sum. On this event
$S_n\geq a_j>\sigma\sqrt n\,x$. By symmetry, and since $nw_j=o(1)$, its probability
is at least $cnw_j$. Finally, by the definition of $x_n$ and $w_j$,
\begin{align*}
 \frac{n w_j}{C_j n^{-1/2}(1+x^2)\phi(x)}
 \asymp\frac{e^{v_n/2}}{j^2C_j}\geq j^2 .
\end{align*}
Adding the two probabilities we obtain
\begin{align*}
 \P(S_n>\sigma\sqrt n\,x)-(1-\Phi(x))\gtrsim j^2n^{-1/2}(1+x^2)\phi(x).
\end{align*}
By \eqref{eq:birnbaum}, the relative error at $x=x_{n_j}$ is therefore at least
$cj^2(1+x^3)/\sqrt n$. Since $v_n\leq u_n$, these points belong to the region in
question.
\end{proof}

\subsubsection{Finite moments: Proof of Proposition~\ref{prop:cramer:coboundary}}

Here the perturbation is a coboundary $H_k-H_{k-1}$, so that it enters $S_n$ only
through $H_n-H_0$. The function $H_n$ is nonnegative, and it is of order $n^\eta$
precisely when the Gaussian sum is close to the threshold $x_n\sqrt n$. This shifts
mass across the threshold.

\begin{proof}[Proof of Proposition~\ref{prop:cramer:coboundary}]
Choose $0<\lambda<1$ sufficiently close to one, $s>1$ sufficiently large, and
$0<\eta<1/2$ sufficiently small, such that
\begin{align}\label{eq:coboundary:parameters}
 \eta+(\ad-1/2)_+<\frac{\lambda^2c^2}{2p}\Big(1-\frac1s\Big).
\end{align}
Let $(\varepsilon_k)_{k\in\Z}$ be i.i.d.\ standard normal random variables and, for
$m\geq1$,
\begin{align*}
 G_{k,m}=\frac1{\sqrt m}\sum_{l=0}^{m-1}\varepsilon_{k-l},
 \qquad f_m(y)=(y-\lambda x_m)_+\wedge1 .
\end{align*}
With $m$ running over the powers of two, $m\geq2$, put
\begin{align*}
 H_k=\sum_{m}m^{\eta-1}
       \sum_{l=0}^{m-1}f_m(G_{k-l,m}),\qquad
 X_k=\varepsilon_k+H_k-H_{k-1}.
\end{align*}

\smallskip
\noindent\textit{Step~1: Moments and dependence.}
Since $0\leq f_m\leq1$ and $\P(G_{k,m}>\lambda x_m)\leq m^{-\lambda^2c^2/2}$, we have
\begin{align*}
 \|H_k\|_p\leq\sum_{m}m^{\eta-\lambda^2c^2/(2p)}<\infty .
\end{align*}
In particular, $(X_k)$ is well defined, centered, stationary and causal. The sum over
$l$ telescopes, so that
\begin{align*}
 H_k-H_{k-1}=\sum_{m}m^{\eta-1}
 \big(f_m(G_{k,m})-f_m(G_{k-m,m})\big).
\end{align*}
Let $l\geq1$. Replacing $\varepsilon_{k-l}$ affects at most one of the two terms in
parentheses, and neither of them if $l\geq2m$. The corresponding Gaussian sum
changes by $C/\sqrt m$ in $L^{ps}$. Since $f_m$ is $1$-Lipschitz and vanishes on
$(-\infty,\lambda x_m]$, the term in question changes only if the original or the
new Gaussian sum exceeds $\lambda x_m$. By H\"older's inequality,
\begin{align*}
 \theta_{l,p}\lesssim\sum_{m>l/2}m^{\eta-3/2-\lambda^2c^2(1-1/s)/(2p)},
\end{align*}
and hence, by \eqref{eq:coboundary:parameters},
\begin{align*}
 \sum_{l\geq1}l^\ad\sup_{u\geq l}\theta_{u,p}
 &\lesssim\sum_{m}
 m^{\ad-1/2+\eta-\lambda^2c^2(1-1/s)/(2p)}<\infty .
\end{align*}
Moreover,
\begin{align*}
 S_n=\sqrt n\,G_{n,n}+H_n-H_0 .
\end{align*}
Expanding the second and the third power and using $\|H_n-H_0\|_3\leq2\|H_0\|_3$ gives
$\E S_n^2=n+O(\sqrt n)$ and $|\E S_n^3|=O(n)$. Thus $\sigma^2=1$ and
$|v_n-\sqrt n|\lesssim1$ for $v_n=(\E S_n^2)^{1/2}$.

\smallskip
\noindent\textit{Step~2: Mass moved above the threshold.}
Let $n$ be a power of two, $\kappa=(1-\lambda)/2$ and $a=\kappa/4$. We consider the
event that $G_{n,n}$ lies just below $x_n$, namely
\begin{align*}
 x_n-an^{\eta-1/2}\leq G_{n,n}\leq x_n .
\end{align*}
Given $G_{n,n}=y$, the random variable $G_{n-l,n}$, $0\leq l\leq\kappa n$, is Gaussian
with mean $(1-l/n)y$ and variance at most one. Uniformly for $y$ in the above
interval and $0\leq l\leq\kappa n$,
\begin{align*}
 (1-l/n)y-\lambda x_n-1\geq\kappa x_n-O(1)\longrightarrow\infty .
\end{align*}
Hence the conditional expected number of indices $0\leq l\leq\kappa n$ with
$f_n(G_{n-l,n})<1$ is $o(n)$. By Markov's inequality, with conditional probability
$1-o(1)$ at least $\kappa n/2$ of these summands are equal to one. Retaining only
the term $m=n$ in $H_n$, we obtain $H_n\geq2an^\eta$ on this event. Since $H_0$ is
independent of $G_{n,n}$, we also have $H_0\leq an^\eta/2$ with conditional
probability $1-o(1)$. As $|v_n-\sqrt n|x_n=o(n^\eta)$, it follows that $S_n>v_nx_n$
with conditional probability $1-o(1)$. Integrating over $y$ gives
\begin{align*}
 \P(S_n>v_nx_n,\ G_{n,n}\leq x_n)
 &\geq(1-o(1))\,an^{\eta-1/2}\phi(x_n).
\end{align*}

\smallskip
\noindent\textit{Step~3: Mass moved below the threshold.}
Since $H_n\geq0$, and since $H_0$ and $G_{n,n}$ are independent,
\begin{align*}
 \P(S_n\leq v_nx_n,\ G_{n,n}>x_n)
 &\leq \P\big(x_n<G_{n,n}\leq x_n+(H_0+Cx_n)/\sqrt n\big)\\
 &\leq n^{-1/2}(\E H_0+Cx_n)\phi(x_n).
\end{align*}
Since $\P(G_{n,n}>x_n)=1-\Phi(x_n)$, subtracting this bound from that of Step~2
proves \eqref{eq:cramer:coboundary:lower}. The same argument applies with
$v_n=\sqrt n$.
\end{proof}

\subsection{Non-uniform Berry--Esseen bounds}\label{sec:proof:nonuniform}

The proof of Theorem~\ref{thm:non:uniform} proceeds by induction on the sample size,
compare \cite[Theorem~2.3]{bernoulli:half}. We divide the sample into a fixed number
of blocks, replace the block sums by their projections $U_I$ in
\eqref{eq:interval:projection}, which are independent, and then replace these
projections one at a time by Gaussian random variables. For each replacement we use
the induction hypothesis on the block. The start of the induction, and the passage
from the block sums to their projections, rest on the following uniform bounds.

\begin{lem}\label{lem:be:interval}
Suppose that $(X_k)_{k\in\Z}$ is centered and stationary,
$\Theta_{1/2,3}<\infty$ and $\sigma^2>0$. Then, uniformly in the
consecutive intervals $I$ of length $n$, we have
\begin{align}\label{eq:unif:smooth}
 \big|\E e^{\mathrm it S_I}-e^{-nt^2\sigma^2/2}\big|
 +\big|\E e^{\mathrm it U_I}-e^{-nt^2\sigma^2/2}\big|
 &\lesssim |t|,\qquad t\in\R,\\
 \sup_{x\in\R}\big|\P(S_I\leq \sigma\sqrt n\,x)-\Phi(x)\big|
 +\sup_{x\in\R}\big|\P(U_I\leq \sigma\sqrt n\,x)-\Phi(x)\big|
 &\lesssim n^{-1/2}.\nonumber
\end{align}
Both estimates remain valid for centered rows satisfying
$|\E S_I^2-n\sigma^2|\lesssim\sqrt n$ uniformly in $I$.

Moreover, suppose that $\Theta_{1/2,p}<\infty$ for some $p\geq3$. Let $\mathcal J$ be a
partition of $I$ into a fixed number $k\geq4$ of consecutive intervals whose lengths
differ by at most one, and put
\begin{align*}
 W=\sum_{J\in\mathcal J}U_J,\qquad
 D_J=|S_J-U_J|\quad\text{or}\quad D_J=\big|\E[S_J\mid\FF_I]-U_J\big| .
\end{align*}
Let $J,J'\in\mathcal J$ be separated by at least one interval of the partition, and
let $G$ be an event which is measurable with respect to the innovations outside
$J'$. Then
\begin{align}\label{eq:unif:exterior}
 \sup_{t\in\R}\P\big(\{|W-t|\leq k D_J\}\cap G\big)
 \lesssim n^{-1/2}\,\P(G)^{1-1/p}.
\end{align}
\end{lem}

\begin{proof}[Proof of Lemma~\ref{lem:be:interval}]
\textit{Step~1: Characteristic functions at low frequencies.}
Let $\Lambda\geq1$ be a constant. For $nt^2\leq\Lambda$ we apply
\eqref{eq:smooth:comparison} to the real and the imaginary part of
$x\mapsto e^{\mathrm itx}$. This gives \eqref{eq:unif:smooth} for these $t$, since
$|t|+n|t|^3\leq(1+\Lambda)|t|$.

\smallskip
\noindent\textit{Step~2: Characteristic functions at high frequencies.}
We use induction on $n$. Split $I$ into two consecutive intervals $J_1,J_2$ whose
lengths differ by at most one. The projections $U_{J_1}$ and $U_{J_2}$ are
independent, and $\|U_I-U_{J_1}-U_{J_2}\|_1\lesssim1$ by
\eqref{eq:interval:boundary}. Hence there is a constant $C_0$ such that
\begin{align*}
 \big|\E e^{\mathrm itU_I}-\E e^{\mathrm itU_{J_1}}\,\E e^{\mathrm itU_{J_2}}\big|
 \leq C_0 |t| .
\end{align*}
Choose $\Lambda$ so large that $e^{-\Lambda\sigma^2/6}\leq1/8$, and then $C\geq2C_0+1$
so large that the second difference in \eqref{eq:unif:smooth} is at most $C|t|$ for
$nt^2\leq\Lambda$, by Step~1. We show by induction on $n$ that the same holds for all
$|t|\leq1/(4C)$. Let $nt^2>\Lambda$. Since $|J_1|,|J_2|\geq n/3$, the two Gaussian
factors $e^{-|J_i|t^2\sigma^2/2}$ are at most $1/8$, and their product is
$e^{-nt^2\sigma^2/2}$. By the induction hypothesis for $J_1$ and $J_2$,
\begin{align*}
 \big|\E e^{\mathrm itU_{J_1}}\,\E e^{\mathrm itU_{J_2}}-e^{-nt^2\sigma^2/2}\big|
 \leq\frac{2C|t|}8+C^2t^2\leq\frac{C|t|}2 .
\end{align*}
Adding $C_0|t|$ completes the induction. For $|t|>1/(4C)$ the trivial bound two
suffices. The estimate for $S_I$ follows from that for $U_I$ and
\eqref{eq:interval:boundary}.

\smallskip
\noindent\textit{Step~3: Proof of \eqref{eq:unif:exterior}.}
We apply Lemma~\ref{lem:randomized:concentration}(iii) with $b=0$, $D=kD_J$, and with
the set $J'$ in place of $I$. Here $W$ is the sum of the row
$Y_i=\E[X_i\mid\FF_{J''}]$, $i\in J''$, $J''\in\mathcal J$, so that
$\E[W\mid\FF_{J'}]=U_{J'}$, and its hypotheses hold by Remark~\ref{rem:randomized:hypotheses}. For $i\in J'$, the
difference $W-W^{(i)}$ depends only on the innovations in $J'$ and their copies.
Hence so do $Q_{J'}$ and the event $A_{J'}$, which are therefore independent of $G$.
By \eqref{eq:interval:boundary} and \eqref{eq:randomized:single},
\begin{align*}
 \|D_J\|_p\lesssim1,\qquad
 \sum_{i\in J'}\|D_J-D_J^{(i)}\|_p
 \lesssim\sum_{i\in J'}\sum_{l\in J}\theta_{|i-l|,p}
 \lesssim n\sum_{j\geq c n}\theta_{j,p}\lesssim\sqrt n ;
\end{align*}
here we used that $J$ and $J'$ are at distance at least $cn$. By
H\"older's inequality, Lemma~\ref{lem:randomized:concentration}(i) and the
independence of $Q_{J'}$ and $G$,
\begin{align*}
 \E\big[|Q_{J'}|(k D_J+1)\ind_G\big]
 &\leq \|k D_J+1\|_p\,\|Q_{J'}\|_{p/(p-1)}\,\P(G)^{1-1/p}
 \lesssim\sqrt n\,\P(G)^{1-1/p},\\
 \sum_{i\in J'}\E\big[|D_J-D_J^{(i)}|\ind_G\big]
 &\lesssim\sqrt n\,\P(G)^{1-1/p}.
\end{align*}
Since $|J'|\asymp n$, \eqref{eq:randomized:concentration} bounds the probability in
\eqref{eq:unif:exterior}, intersected with $A_{J'}^c$, by
$Cn^{-1/2}\P(G)^{1-1/p}$. Finally,
\begin{align*}
 \P(A_{J'}\cap G)=\P(A_{J'})\,\P(G)\lesssim n^{-p/3}\P(G)\leq n^{-1/2}\,\P(G)^{1-1/p}
\end{align*}
by Lemma~\ref{lem:randomized:concentration}(ii).

\smallskip
\noindent\textit{Step~4: Reduction to $W$.}
Let $p=3$, and let $\mathcal J$ and $W$ be as in the statement. We have
\begin{align*}
 S_I-W=\sum_{J\in\mathcal J}(S_J-U_J),\qquad
 U_I-W=\sum_{J\in\mathcal J}\big(\E[S_J\mid\FF_I]-U_J\big).
\end{align*}
Hence the indicators of $\{S_I\leq t\}$ and $\{W\leq t\}$ can only differ if
$|W-t|\leq kD_J$ for some $J\in\mathcal J$, and similarly for $U_I$. For every $J$
there is $J'\in\mathcal J$ separated from $J$ by at least one interval, since
$k\geq4$. By \eqref{eq:unif:exterior} with $G=\Omega$, the distribution functions of
$S_I$ and $U_I$ therefore differ from that of $W$ by $O(n^{-1/2})$, uniformly.

\smallskip
\noindent\textit{Step~5: The Berry--Esseen bound for $W$.}
Let $J\in\mathcal J$. We apply Lemma~\ref{lem:randomized:concentration}(iii) to $U_J$
in place of $W$, with $D=1$, $b=0$ and the set $J$. Since $|J|\asymp n$ and
$\|U_J\|_2\asymp\sqrt n$, parts (i) and (ii) of that lemma give
\begin{align}\label{eq:unif:concentration}
 \sup_{t\in\R}\P(|U_J-t|\leq1)\lesssim n^{-1/2}.
\end{align}
Let $U_J'$ be an independent copy of $U_J$. Then
\begin{align*}
 \int_{-1}^1|\E e^{\mathrm itU_J}|^2\,\dd t
 &\leq e^{1/2}\int_\R e^{-t^2/2}|\E e^{\mathrm itU_J}|^2\,\dd t
 =\sqrt{2\pi e}\,\E e^{-(U_J-U_J')^2/2}\lesssim n^{-1/2}.
\end{align*}
For the last inequality we condition on $U_J'$ and sum
\eqref{eq:unif:concentration} over intervals of unit length, with the Gaussian
weights. The same bound holds for the Gaussian characteristic function
$e^{-|J|t^2\sigma^2/2}$.

The characteristic function of $W$ is the product of those of the $U_J$. We replace
the factors one at a time by their Gaussian counterparts. By
\eqref{eq:unif:smooth}, each replacement changes the factor by at most $C|t|$. Of
the remaining factors, which are at least three in number, we bound two in
$L^2([-1,1])$ and the others by one. This gives
\begin{align*}
 \int_{-1}^1\frac{|\E e^{\mathrm itW}-e^{-nt^2\sigma^2/2}|}{|t|}\,\dd t
 \lesssim n^{-1/2}.
\end{align*}
Berry's smoothing inequality for $W/(\sigma\sqrt n)$ with cutoff $\sigma\sqrt n$,
together with Step~4, proves the second assertion of the lemma. For rows the
argument is the same.
\end{proof}

\begin{proof}[Proof of Theorem~\ref{thm:non:uniform}]
We prove the assertion for both $S_I$ and $U_I$, uniformly in the intervals $I$ of
length $n$. The projections $U_I$ are included since they are independent for
disjoint intervals, which is what makes the induction work. Throughout we keep track
of the precise form of the tails: a bound of order $n^{1-p/2}|x|^{-p}$ alone would
not be sufficient for the proof of Theorem~\ref{thm:wasserstein:I}.

\smallskip
\noindent\textit{Step~1: The function $B$.}
Let $D$ be the random variable in Lemma~\ref{lem:integrated:tails}, and put
$D_0=1\vee(D/\sigma)$. Then $\E\Psi_{p,\delta}(D_0)<\infty$, and for $x\geq1$
\begin{align}\label{eq:nonuniform:outer}
 \P(|S_I|\geq\sigma\sqrt n\,x)+\P(|U_I|\geq\sigma\sqrt n\,x)
 \lesssim e^{-cx^2}+n\,\P(D_0>\sqrt n\,x).
\end{align}
Choose $0<\nu<1-(p-2)/r$ and put
\begin{align*}
 g(y)=\E\Big[1\wedge\Big(\frac{D_0}{y}\Big)^{p+\nu}\Big],\qquad y>0,\qquad
 B(t)=g(t/\sigma),\qquad t>0 .
\end{align*}
The function $g$ is continuous and nonincreasing, and
\begin{align}\label{eq:nonuniform:g}
 \P(D_0>y)\leq g(y),\qquad
 g(y)\geq y^{-p-\nu}\quad(y\geq1),\qquad
 g(by)\leq b^{-p-\nu}g(y)\quad(0<b\leq1).
\end{align}
To see that the integral in \eqref{eq:nonuniform:main} is finite, let $V_0$ be
independent of $D_0$ with $\P(V_0>y)=1\wedge y^{-p-\nu}$, $y>0$. Then
$B(t)=\P(\sigma D_0V_0>t)$. Since $V_0$ has a moment of order $p+\nu/2$, and
$\log(e+\sigma D_0 V_0)\leq\log(e+\sigma D_0)+\log(e+V_0)$, independence gives
$\E\Psi_{p,\delta}(\sigma D_0V_0)<\infty$. The integral in question is bounded by a
constant multiple of this expectation.

\smallskip
\noindent\textit{Step~2: The induction hypothesis.}
Fix $0<d<1-1/r$. We shall prove, for $Y=S_I$ and $Y=U_I$ and all $|x|\geq1$,
\begin{align}\label{eq:nonuniform:induction}
 \big|\P(Y\leq\sigma\sqrt n\,x)-\Phi(x)\big|
 \leq A\Big\{\frac{e^{-dx^2/2}}{\sqrt n}
 +(1+|x|^{-1/4})\,n\,g(\sqrt n\,|x|)\Big\}
\end{align}
by induction on $n$, with a constant $A$ which does not depend on $I$ and $n$. The
factor $1+|x|^{-1/4}$ is a technical device: it leaves room for the errors which
arise in the induction step. Some ranges of $x$ are immediate. If $L$ is sufficiently
large, then $e^{-cx^2}+\Phi(-|x|)\lesssim n(\sqrt n\,|x|)^{-p-\nu}$ for
$|x|\geq L\sqrt{\log n}$, and \eqref{eq:nonuniform:induction} follows from
\eqref{eq:nonuniform:outer} and \eqref{eq:nonuniform:g}. For $1\leq|x|\leq x_0$,
with $x_0$ fixed, it follows from Lemma~\ref{lem:be:interval}, if $A$ is
sufficiently large. It thus suffices to consider
\begin{align*}
 x_0\leq x\leq L\sqrt{\log n},
\end{align*}
where $x_0$ is a large constant to be chosen below. For negative $x$ we apply the
argument to $-Y$, taking left limits in order to include a possible atom at the
threshold; this is possible since $g$ is continuous.

Divide $I$ into $K$ consecutive intervals $I_1,\ldots,I_K$ of lengths
$n_1,\ldots,n_K$ differing by at most one, where $K$ is a constant to be chosen in
Step~4, and put
\begin{align*}
 W=\sum_{j=1}^K U_{I_j}.
\end{align*}

\smallskip
\noindent\textit{Step~3: A tail bound for sums of projections.}
Let $V$ be the sum of the projections $U_{I_j}$ over a nonempty set of indices $j$,
where any of them may be replaced by independent centered normal random variables
with variances $n_j\sigma^2$. Let $v=n^{-1}\sum_jn_j$, with the sum over the same
indices. We claim that, for every fixed $0<a<1$ and $\eta>0$, and for
$0\leq z\leq L\sqrt{\log n}$,
\begin{align}\label{eq:nonuniform:rough}
 \P(|V|\geq\sigma\sqrt n\,z)
 \lesssim \exp\big(-az^2/(2v)\big)+n^{1-p/2+\eta}.
\end{align}
It suffices to consider $z\geq1$. Choose $0<\epsilon<1/2$ with
$(1-2\epsilon)^2>a$. We modify $V$ in two steps.

First, we subdivide each interval $I_j$ whose projection is retained into
$\lceil(\log n)^4\rceil$ intervals $J$ of nearly equal length, and replace $U_{I_j}$
by the sum of the $U_J$. By \eqref{eq:interval:boundary} and conditional Jensen's
inequality, the error is $O((\log n)^4)$ in $L^r$. By Markov's inequality, the
probability that it exceeds $\epsilon\sigma\sqrt n\,z$ is
$O(n^{-r/2}(\log n)^{4r})=o(n^{1-p/2})$, since $r>p-2$.

Secondly, we truncate each $U_J$ at the level $\sqrt n/\log n$, setting it equal to
zero beyond this level. By \eqref{eq:nonuniform:outer} and Markov's inequality,
the probability that one of the $U_J$ is changed is
\begin{align*}
 O\big((\log n)^4 e^{-c(\log n)^2}+n^{1-p/2}(\log n)^p\big).
\end{align*}
The means of the truncated variables add up to $o(\sqrt n)$ in absolute value, by
the Cauchy--Schwarz inequality and $\sum_J\E U_J^2=O(n)$. The sum of the variances,
including those of the normal variables, is at most $vn\sigma^2+o(n)$, by
$\E U_J^2\leq\E S_J^2$ and \eqref{eq:variance:rate}.

The modified sum consists of independent summands. Let
$h=(1-2\epsilon)z/(v\sigma\sqrt n)$. Then $h$ times each centered truncated summand
is $O((\log n)^{-1/2})$ in absolute value. Expanding the exponential to second
order, and using the exact moment-generating function for the normal summands, we
see that the logarithm of the moment-generating function of the centered sum at
$\pm h$ is at most $(1+o(1))h^2vn\sigma^2/2$. Markov's inequality at the level
$(1-2\epsilon)\sigma\sqrt n\,z$ gives the bound
\begin{align*}
 2\exp\big(-(1+o(1))(1-2\epsilon)^2z^2/(2v)\big)
\end{align*}
for the modified sum, and \eqref{eq:nonuniform:rough} follows by the choice of
$\epsilon$.

\smallskip
\noindent\textit{Step~4: Comparison of $Y$ and $W$.}
Choose $a<1$ so close to one and $\epsilon>0$ so small that
\begin{align*}
 a(1-2\epsilon)^2(1-1/r)>d,
\end{align*}
and let $K\geq8/\epsilon$. Put $t=\sigma\sqrt n\,x$ and, for $1\leq l\leq K$,
\begin{align*}
 D_l=K|S_{I_l}-U_{I_l}| \quad\text{if }Y=S_I,\qquad
 D_l=K\big|\E[S_{I_l}\mid\FF_I]-U_{I_l}\big|\quad\text{if }Y=U_I.
\end{align*}
As in Step~4 of the proof of Lemma~\ref{lem:be:interval}, the indicators of
$\{Y\leq t\}$ and $\{W\leq t\}$ can only differ if $|W-t|\leq D_l$ for some $l$.
Since $\|D_l\|_r\lesssim1$, we have $\P(D_l>\epsilon t)=O(n^{-r/2})$. Suppose now
that $|W-t|\leq D_l\leq\epsilon t$. We claim that then one of the following two
events occurs:
\begin{align}\label{eq:nonuniform:alternative}
 W-U_{I_j}\geq(1-2\epsilon)t\quad\text{for some }j\text{ with }|j-l|>1,
 \qquad\text{or}\qquad
 \sum_{|j-l|\leq1}U_{I_j}\leq-t .
\end{align}
Indeed, we have $(1-\epsilon)t\leq W\leq(1+\epsilon)t$. If the first event does not
occur, then $U_{I_j}>\epsilon t$ for all $j$ with $|j-l|>1$. There are at least
$K-3$ such indices, and hence the sum in the second event is at most
$(1+\epsilon)t-(K-3)\epsilon t\leq-t$.

Each of the events in \eqref{eq:nonuniform:alternative} is measurable with respect
to the innovations outside $I_j$, for the index $j$ in question in the first case,
and for any $j$ with $|j-l|>1$ in the second. Denote these events by $G_j$. By
\eqref{eq:nonuniform:rough},
\begin{align*}
 \P(G_j)\lesssim e^{-a(1-2\epsilon)^2x^2/2}+n^{1-p/2+\eta}.
\end{align*}
We now apply \eqref{eq:unif:exterior} with $J=I_l$, $J'=I_j$, $G=G_j$, $k=K$ and
moment order $r$. Summing over $l$ and $j$ we obtain
\begin{align}\label{eq:nonuniform:comparison}
 \big|\P(Y\leq t)-\P(W\leq t)\big|
 &\lesssim n^{-r/2}+n^{-1/2}\sum_{l,j}\P(G_j)^{1-1/r}\notag\\
 &\lesssim n^{-1/2}e^{-dx^2/2}+ x^{-1/4}\,n\,g(\sqrt n\,x).
\end{align}
For the last step we choose $\eta$ such that
\begin{align*}
 0<2\eta< (1-\nu)\wedge\frac{1-\nu-(p-2)/r}{1-1/r}.
\end{align*}
Then $-1/2+(1-p/2+\eta)(1-1/r)<1-(p+\nu)/2$, and also $-r/2<1-(p+\nu)/2$ by the
choice of $\nu$. Since $g(\sqrt n\,x)\geq(\sqrt n\,x)^{-p-\nu}$ and
$x\lesssim\sqrt{\log n}$, these strict inequalities give the second line of
\eqref{eq:nonuniform:comparison}.

\smallskip
\noindent\textit{Step~5: Replacing the projections by normal variables.}
We replace $U_{I_1},\ldots,U_{I_K}$ in $W$ successively by independent normal random
variables with variances $n_j\sigma^2$. After the last replacement we arrive at a
normal random variable with variance $n\sigma^2$. Consider the $j$th replacement.
Let $Z$ be the sum of all the other summands at this stage, divided by
$\sigma\sqrt n$, and put
\begin{align*}
 \lambda=\frac{n_j}n,\qquad u=\frac{x-Z}{\sqrt\lambda}.
\end{align*}
Since $Z$ is independent of $U_{I_j}$, the replacement changes the distribution
function at $t$ by at most the expectation of the error in the normal approximation
of $U_{I_j}$ at the point $\sigma\sqrt{n_j}\,u$. For $|u|\geq1$ this error is bounded
by the induction hypothesis \eqref{eq:nonuniform:induction} for $n_j$, and for
$|u|<1$ it is $O(n_j^{-1/2})$ by Lemma~\ref{lem:be:interval}. We estimate the
expectations of the two terms in \eqref{eq:nonuniform:induction} separately.

\emph{The Gaussian term.} Let $w(z)=e^{-d(x-z)^2/(2\lambda)}$, so that
$e^{-du^2/2}=w(Z)$. Since $w$ increases on $(-\infty,x]$ and is bounded by one,
\begin{align*}
 w(Z)\leq w(0)+\int_0^x w'(z)\ind_{\{Z>z\}}\,\dd z .
\end{align*}
We take expectations and apply \eqref{eq:nonuniform:rough} to $Z$, with
$v=1-\lambda$. The minimum over $z$ of
$d(x-z)^2/\lambda+az^2/(1-\lambda)$ is $x^2/(\lambda/d+(1-\lambda)/a)$, and
$\int_0^xw'(z)\,\dd z\leq1$. Hence
\begin{align*}
 \E e^{-du^2/2}
 &\lesssim (1+x^2)\exp\bigg(-\frac{x^2}
                   {2(\lambda/d+(1-\lambda)/a)}\bigg)+n^{1-p/2+\eta}.
\end{align*}
Since $d<a$ and $1/(2K)\leq\lambda\leq2/K$, the coefficient of $-x^2/2$ in the
exponent is larger than $d$ by a positive constant, uniformly in $j$. Therefore, if
$x_0$ and $n$ are sufficiently large, the Gaussian terms of all $K$ replacements,
including the contributions of $|u|<1$, add up to at most
\begin{align}\label{eq:nonuniform:gaussian:part}
 \frac{A}{2\sqrt n}e^{-dx^2/2}
 +\frac{A}{16}\,x^{-1/4}\,n\,g(\sqrt n\,x).
\end{align}
For the second summand we used $\eta<(1-\nu)/2$ and
$g(\sqrt n\,x)\geq(\sqrt n\,x)^{-p-\nu}$.

\emph{The term involving $g$.} Here it is essential not to lose a constant factor.
On the event $|Z|\leq\sqrt x$ we have $|u|\geq2x$ and
$\sqrt{n_j}\,|u|\geq\sqrt n\,x(1-x^{-1/2})$, if $x_0$ is sufficiently large. By
\eqref{eq:nonuniform:g},
\begin{align*}
 (1+|u|^{-1/4})g(\sqrt{n_j}|u|)
 &\leq (1+2^{-1/4}x^{-1/4})(1-x^{-1/2})^{-p-\nu}g(\sqrt n\,x).
\end{align*}
On the event $|Z|>\sqrt x$, $|u|\geq1$, the left-hand side is at most
$2g(\sqrt{n_j})\leq Cx^{p+\nu}g(\sqrt n\,x)$, again by \eqref{eq:nonuniform:g}. By
\eqref{eq:nonuniform:rough}, $x^{p+\nu}\,\P(|Z|>\sqrt x)=o(x^{-1/4})$ as
$x_0\to\infty$, uniformly in the range considered. Since $2^{-1/4}<7/8$, we
conclude that, for $x_0$ sufficiently large,
\begin{align*}
 \E\Big[(1+|u|^{-1/4})g(\sqrt{n_j}|u|)\ind_{\{|u|\geq1\}}\Big]
 \leq\big(1+\tfrac78x^{-1/4}\big)g(\sqrt n\,x).
\end{align*}
In \eqref{eq:nonuniform:induction} for $n_j$, this term carries the factor $An_j$.
Since $\sum_jn_j=n$, the terms involving $g$ of all $K$ replacements add up to at
most $A(1+\tfrac78x^{-1/4})\,n\,g(\sqrt n\,x)$.

\smallskip
\noindent\textit{Step~6: Conclusion.}
By Step~5, including \eqref{eq:nonuniform:gaussian:part},
\begin{align*}
 \big|\P(W\leq t)-\Phi(x)\big|
 \leq\frac{A}{2\sqrt n}e^{-dx^2/2}
 +A\big(1+\tfrac{15}{16}x^{-1/4}\big)\,n\,g(\sqrt n\,x).
\end{align*}
Together with \eqref{eq:nonuniform:comparison}, whose constant does not depend on
$A$, this proves \eqref{eq:nonuniform:induction} for $n$, provided that $A$ is
sufficiently large. The choice of $x_0$ and the lower bound on $n$ did not depend on
$A$. We may therefore increase $A$ once more, in order to cover the finitely many
remaining sample sizes by means of \eqref{eq:nonuniform:outer}.

Since $g(\sqrt n\,|x|)=B(\sigma\sqrt n\,|x|)$, and since $B$ does not depend on $d$,
this proves \eqref{eq:nonuniform:main}. For the last assertion of the theorem we
note that $B(t)=\P(\sigma D_0V_0>t)\lesssim t^{-p}$ by Markov's inequality. Hence,
for $|x|\geq1$,
\begin{align*}
 nB(\sigma\sqrt n\,|x|)\lesssim n^{1-p/2}|x|^{-p}
 \leq n^{-1/2}|x|^{-p},
\end{align*}
and $(1+|x|^p)e^{-dx^2/2}$ is bounded. For $|x|\leq1$ we apply Lemma~\ref{lem:be:interval}.
\end{proof}

\subsection{Coupling and logarithmically augmented transport}\label{sec:proof:coupling}

We now prove the results of Section~\ref{sec:main:coupling}: the transport bounds of
Theorems~\ref{thm:wasserstein:I} and~\ref{thm:wasserstein:constants}, the coupling
bound of Theorem~\ref{thm:coupling:example:I}, and the optimality statements in
Propositions~\ref{prop:wasserstein:log:sharp}, \ref{prop:transport:variance} and~\ref{prop:transport:dependence}.

\subsubsection{The transport cost of the quantile coupling: Proof of Theorem~\ref{thm:wasserstein:I}}

In the quantile coupling the displacement $\Delta_n$ is controlled by the difference
$F_n-\Phi$: if $|\Delta_n|$ is large, then $F_n$ and $\Phi$ differ on an interval of
length $|\Delta_n|/(\sigma\sqrt n)$. We combine this with the two terms of the
non-uniform bound \eqref{eq:nonuniform:main}. The Gaussian term is used to bound the
displacement itself, and the term involving $B$ is used through the integrability
of $t^{p-1}\log^\delta(e+t)B(t)$. In the latter step one of the logarithms of
$|\Delta_n|$ is bounded in terms of the location $x$ rather than of $\sqrt n\,|x|$;
this is the source of the additional logarithm.

We first record the form in which the integrability of $B$ will be used. Let
$R\geq1$ and $v=\sigma\sqrt n$. Substituting $t=vx$ gives
\begin{align}\label{eq:nonuniform:integral}
 n^{p/2}\int_R^\infty x^{p-1}\log^\delta(e+\sqrt n\,x)B(vx)\,\dd x
 &=\frac1{\sigma^p}\int_{vR}^\infty
 t^{p-1}\log^\delta(e+t/\sigma)B(t)\,\dd t\nonumber\\
 &\lesssim\int_{\sigma R}^\infty
 t^{p-1}\log^\delta(e+t)B(t)\,\dd t.
\end{align}
By \eqref{eq:nonuniform:main} the last integral tends to zero as $R\to\infty$,
uniformly in $n$.

\begin{proof}[Proof of Theorem~\ref{thm:wasserstein:I}]
We first consider $q=p-2$ and $\gamma=1+\delta$. Since $r>p-2$, we can choose $d$ in
\eqref{eq:nonuniform:main} such that
\begin{align}\label{eq:transport:d}
 \frac{q-1}{q}<d<1-\frac1r.
\end{align}

\smallskip
\noindent\textit{Step~1: The crossing interval.}
Recall that $\Delta_n=S_n-\sigma\sqrt n\,Z_n$ and that, in the quantile coupling,
$S_n/(\sigma\sqrt n)=F_n^{-1}(\Phi(Z_n))$ almost surely. Consider the interval
between $Z_n$ and $S_n/(\sigma\sqrt n)$, including its smaller endpoint only. Its
length is $|\Delta_n|/(\sigma\sqrt n)$, and a point $x\in\R$ belongs to it if and only
if the indicators of $\{S_n\leq\sigma\sqrt n\,x\}$ and $\{Z_n\leq x\}$ differ. These
two events are $\{\Phi(Z_n)\leq F_n(x)\}$ and $\{\Phi(Z_n)\leq\Phi(x)\}$,
respectively. Hence, for every $x$,
\begin{align*}
 \P\big(x\text{ belongs to the interval}\big)=|F_n(x)-\Phi(x)|,
\end{align*}
and for $x$ in the interval,
\begin{align}\label{eq:transport:crossing}
 |\Phi(Z_n)-\Phi(x)|\leq |F_n(x)-\Phi(x)|.
\end{align}
Denote by $\mathcal I_n$ the set of all $x$ in the interval for which
\begin{align*}
 |x|\wedge|x-Z_n|\geq\frac{|\Delta_n|}{8\sigma\sqrt n}.
\end{align*}
The points removed have total length at most $|\Delta_n|/(2\sigma\sqrt n)$. Hence
the Lebesgue measure of $\mathcal I_n$ is at least $|\Delta_n|/(2\sigma\sqrt n)$.

\smallskip
\noindent\textit{Step~2: Two bounds for the displacement.}
We claim that, for $x\in\mathcal I_n$,
\begin{align}\label{eq:transport:displacement}
 |\Delta_n|&\leq 8\sigma\sqrt n\,|x|,\qquad
 |\Delta_n|\lesssim \sqrt n\,(1+x^2)\frac{|F_n(x)-\Phi(x)|}{\phi(x)}.
\end{align}
The first bound holds by the definition of $\mathcal I_n$. For the second, we
integrate $\phi$ from $x$ in the direction of $Z_n$, over a distance
$|x-Z_n|\wedge(1+|x|)^{-1}$. On this segment $\phi\geq e^{-3/2}\phi(x)$. By
\eqref{eq:transport:crossing} and the definition of $\mathcal I_n$,
\begin{align*}
 \frac{|F_n(x)-\Phi(x)|}{\phi(x)}
 \gtrsim \frac{|\Delta_n|}{8\sigma\sqrt n}\wedge\frac{1}{1+|x|}
 \gtrsim \frac{|\Delta_n|}{\sqrt n\,(1+x^2)},
\end{align*}
where the last step uses the first bound in \eqref{eq:transport:displacement}.
In particular, by the uniform Berry--Esseen bound,
\begin{align}\label{eq:transport:log}
 \log(e+|\Delta_n|)\lesssim 1+x^2,\qquad x\in\mathcal I_n .
\end{align}
Hence, for every $T>1$ there is a constant $M_T$ such that $|\Delta_n|>M_T$ implies
that $\mathcal I_n$ does not meet $[-T,T]$.

\smallskip
\noindent\textit{Step~3: Integration over the location.}
Let $T>1$. Since the measure of $\mathcal I_n$ is at least
$|\Delta_n|/(2\sigma\sqrt n)$, Tonelli's theorem gives
\begin{align}\label{eq:transport:tonelli}
 &\E\big[\Psi_{q,1+\delta}(|\Delta_n|)\ind_{\{|\Delta_n|>M_T\}}\big]\nonumber\\
 &\qquad\leq 2\sigma\sqrt n\int_{|x|>T}
 \E\big[|\Delta_n|^{q-1}\log^{1+\delta}(e+|\Delta_n|)
                    \ind_{\{x\in\mathcal I_n\}}\big]\,\dd x ,
\end{align}
where for $q=1$ the power with exponent zero is understood as one. Recall that
$\P(x\in\mathcal I_n)\leq|F_n(x)-\Phi(x)|$. We bound the integrand by means of
\eqref{eq:nonuniform:main}, and distinguish which of the two terms there is the
larger.

Consider first those $x$ for which the Gaussian term $n^{-1/2}e^{-dx^2/2}$ is the
larger. Then the second bound in \eqref{eq:transport:displacement} gives
$|\Delta_n|\lesssim(1+x^2)e^{(1-d)x^2/2}$ on $\{x\in\mathcal I_n\}$. The contribution
of these $x$ to the right-hand side of \eqref{eq:transport:tonelli} is at most
\begin{align*}
 C\int_{|x|>T}(1+x^2)^{q+\delta}
          \exp\big(-(qd-q+1)x^2/2\big)\,\dd x .
\end{align*}
By \eqref{eq:transport:d}, $qd-q+1>0$, so that this tends to zero as $T\to\infty$.

For the remaining $x$ the term $nB(\sigma\sqrt n\,|x|)$ is the larger. Here we use
\eqref{eq:transport:log} for one of the logarithms, and
$|\Delta_n|\leq8\sigma\sqrt n\,|x|$ for all other factors. Since $q+1=p-1$, the
contribution of these $x$ is at most
\begin{align*}
 C n^{p/2}\int_{|x|>T}|x|^{p-1}
       \log^\delta(e+\sqrt n\,|x|)B(\sigma\sqrt n\,|x|)\,\dd x ,
\end{align*}
which tends to zero as $T\to\infty$, uniformly in $n$, by
\eqref{eq:nonuniform:integral}. This proves that the random variables
$\Psi_{p-2,1+\delta}(|\Delta_n|)$ are uniformly integrable.

\smallskip
\noindent\textit{Step~4: General $q$ and $\gamma$.}
Let $1\leq q\leq p-2$ and $0\leq\gamma\leq1+\delta$. Then
\begin{align}\label{eq:cost:domination}
 \Psi_{q,\gamma}(t)&\leq\log^{1+\delta}(e+1)+\Psi_{p-2,1+\delta}(t),\qquad
 \Psi_{q,\gamma}(2t)\leq 2^{q+\gamma}\Psi_{q,\gamma}(t).
\end{align}
For the first inequality we distinguish $t\leq1$ and $t>1$, and for the second we
use $\log(e+2t)\leq2\log(e+t)$. The first inequality and Step~3 give the uniform
integrability of $\Psi_{q,\gamma}(|\Delta_n|)$. If $q<p-2$, any fixed $\gamma\geq0$ is
admissible, since then $\Psi_{q,\gamma}(t)\lesssim1+t^{p-2}$.

It remains to pass to the Orlicz norm. The function $t\mapsto\Psi_{q,\gamma}(|t|)$
is convex. Indeed, $L(t)=\log^\gamma(e+t)$ satisfies $tL''(t)\geq-2L'(t)$, as is seen
by differentiation, whence $(t^qL(t))''\geq0$ for $t>0$ and $q\geq1$. By convexity
and \eqref{defn:wasser},
\begin{align*}
 \sqrt n\,\mathrm W_{\Psi_{q,\gamma}}(S_n/\sqrt n,\sigma Z_n)
 \leq 1\vee\E\Psi_{q,\gamma}(|\Delta_n|)\lesssim1 .
\end{align*}
\end{proof}

We note in passing that \eqref{eq:nonuniform:main} and
\eqref{eq:nonuniform:integral} also give a weighted $L^1$-bound. Since $p\geq3$, and
since $x^{p-1}\log^\delta(e+x)e^{-dx^2/2}$ is integrable,
\begin{align*}
 \lim_{R\to\infty}\sup_{n\geq1}\sqrt n
 \int_{|x|>R}|x|^{p-1}\log^\delta(e+|x|)\,|F_n(x)-\Phi(x)|\,\dd x=0.
\end{align*}

\subsubsection{Asymptotic constants: Proof of Theorem~\ref{thm:wasserstein:constants}}

\begin{proof}[Proof of Theorem~\ref{thm:wasserstein:constants}]
Let $Z$ be standard normal, and let $F_n$ be the distribution function of
$S_n/(\sigma\sqrt n)$. The displacement in the quantile coupling is
\begin{align*}
\Delta_n=\sigma\sqrt n\big(F_n^{-1}(\Phi(Z))-Z\big).
\end{align*}
We show that $\Delta_n$ converges in distribution to $A_X$, and then use the
uniform integrability provided by Theorem~\ref{thm:wasserstein:I}. Put
\begin{align*}
 a(u)=\frac{\E X_0^3}{6\sigma^2}\big((\Phi^{-1}(u))^2-1\big),\qquad 0<u<1 .
\end{align*}

\smallskip
\noindent\textit{Step~1: The nonlattice case.}
By \cite[Lemma~2.1(a)]{rio_2011},
\begin{align}\label{eq:rio:quantile}
\sigma\sqrt n\big(F_n^{-1}(u)-\Phi^{-1}(u)\big)=a(u)+o(1),
\end{align}
uniformly on compact subintervals of $(0,1)$. Substituting $u=\Phi(Z)$ gives
$\Delta_n\to A_X$ almost surely.

\smallskip
\noindent\textit{Step~2: The lattice case.}
We first remove the lattice effect by adding to $S_n$ an independent random
variable which is uniformly distributed on $[-h_{\rm lat}/2,h_{\rm lat}/2]$. Let
$\bar F_n$ be the distribution function of the sum, normalized by $\sigma\sqrt n$. By
\cite[Lemma~2.1(b)]{rio_2011}, \eqref{eq:rio:quantile} holds with $\bar F_n^{-1}$
in place of $F_n^{-1}$. To recover the lattice correction, consider a jump of $F_n$
at $x$. For $u=F_n(x-)+w(F_n(x)-F_n(x-))$, $0<w<1$, we have
\begin{align*}
F_n^{-1}(u)=x,\qquad
\bar F_n^{-1}(u)=x+\frac{h_{\rm lat}}{\sigma\sqrt n}(w-1/2).
\end{align*}
By the central limit theorem and the continuity of $\Phi$,
$\sup_x|F_n(x)-\Phi(x)|\to0$, so that the largest jump of $F_n$ tends to zero. Fix
$0<\eta<1/2$, and let $g$ be bounded and continuous. On each interval $(u_0,u_1)$
which corresponds to a jump of $F_n$ and is contained in $[\eta,1-\eta]$, the last
display and the expansion for $\bar F_n^{-1}$ give
\begin{align*}
 &\int_{u_0}^{u_1} g\big(\sigma\sqrt n(F_n^{-1}(u)-\Phi^{-1}(u))\big)\,\dd u\\
 &\qquad=(u_1-u_0)\int_0^1 g\big(a(u_0)+h_{\rm lat}(1/2-w)\big)\,\dd w
       +o(u_1-u_0),
\end{align*}
where the remainder is uniform, by uniform continuity on compact sets. The at most
two jump intervals which meet $[\eta,1-\eta]$ without being contained in it have
total length tending to zero. Summing over the jumps and passing to the limit in
the Riemann sums, we obtain the integral of $g(a(u)+h_{\rm lat}(1/2-w))$ with
respect to $\dd u\,\dd w$ on $[\eta,1-\eta]\times[0,1]$, as in
\cite[Section~3]{rio_2011}. The values $u\notin[\eta,1-\eta]$ contribute at most
$2\eta\|g\|_\infty$. Letting $\eta\to0$ we conclude that $\Delta_n$ converges in
distribution to $A_X$.

\smallskip
\noindent\textit{Step~3: Convergence of the costs.}
With $\varepsilon_k=X_k$ we have $\theta_{l,\Psi_{p,\delta}}=0$ for every $l\geq1$,
so that the hypotheses of Theorem~\ref{thm:non:uniform} hold with $r=p$. By Theorem~\ref{thm:wasserstein:I}, the random variables $\Psi_{q,\gamma}(|\Delta_n|)$ are
uniformly integrable for the stated $q$ and $\gamma$. Since $\Psi_{q,\gamma}$ is
continuous, Steps~1 and 2 give
\begin{align*}
 \E\Psi_{q,\gamma}(|\Delta_n|)\longrightarrow \E\Psi_{q,\gamma}(|A_X|).
\end{align*}
Finally, $t\mapsto\Psi_{q,\gamma}(|t|)$ is convex, so that
$\E\Psi_{q,\gamma}(|\Delta_n|)$ is equal to the infimum in
\eqref{eq:wasserstein:constants}, by \cite[Theorem~(8.1)]{major:1978}.
\end{proof}

\subsubsection{Coupling in probability: Proof of Theorem~\ref{thm:coupling:example:I}}

For the first assertion we use Strassen's theorem. It reduces the construction of a
coupling to the inequality
\begin{align*}
 \P(S_n\in F)\leq\P(\sigma\sqrt n\,Z\in F^{v})+C'n^{-1/2}
\end{align*}
for all closed sets $F$ and some constant $v$, where $F^v$ is the closed
$v$-neighborhood of $F$ as in Lemma~\ref{lem:randomized:concentration}(iv), and
$Z$ is standard normal. Such an inequality is stable under perturbations: by
\eqref{eq:randomized:closed}, a perturbation which is bounded in $L^2$, and which
hardly depends on a suitable set of innovations, costs $O(n^{-1/2})$ and enlarges the
neighborhood by a constant. We use this in order to replace $S_n$ by the sum of two
independent projections, and then each projection by a normal random variable.

\begin{proof}[Proof of Theorem~\ref{thm:coupling:example:I}]
\textit{Step~1: Reduction to independent projections.}
Let $n$ be sufficiently large, and divide $\{1,\ldots,n\}$ into two consecutive
intervals $J_1,J_2$ whose lengths differ by at most one. For $j=1,2$ put
$D_j=S_{J_j}-U_{J_j}$, so that $\|D_j\|_2\lesssim1$ by \eqref{eq:interval:boundary}.
Let
\begin{align*}
 W_1=U_{J_1}+S_{J_2},\qquad W_2=U_{J_1}+U_{J_2}.
\end{align*}
Then $S_n=W_1+D_1$ and $W_1=W_2+D_2$. We apply \eqref{eq:randomized:closed} to
$W_1$ with $D=D_1$, and then to $W_2$ with $D=D_2$. For $W_j$ we take as $I$ the
middle half of the other interval $J_{3-j}$. Then $|I|\asymp n$, and every $i\in I$
is at distance at least $n/10$ from $J_j$. Hence $U_{J_j}^{(i)}=U_{J_j}$ and, by
\eqref{eq:randomized:single},
\begin{align*}
 \|D_j-D_j^{(i)}\|_2\lesssim\sum_{l\geq n/10}\sup_{k\geq l}\theta_{k,3}
 \lesssim n^{-1/2}\Theta_{1/2,3},\qquad i\in I.
\end{align*}
Since $\|W_j-S_n\|_2\lesssim1$, the hypotheses of Lemma~\ref{lem:randomized:concentration} are satisfied by Remark~\ref{rem:randomized:hypotheses}. Consequently, for every closed set $F\subseteq\R$,
\begin{align}\label{eq:coupling:step1}
 \P(S_n\in F)&\leq\P(W_1\in F^{4K})+Cn^{-1/2}
 \leq\P(U_{J_1}+U_{J_2}\in F^{8K})+2Cn^{-1/2}.
\end{align}
Here and below $K$ is the constant of Lemma~\ref{lem:randomized:concentration},
chosen so large that it serves in all three applications of
\eqref{eq:randomized:closed}.

\smallskip
\noindent\textit{Step~2: Gaussian couplings of the projections.}
By Theorem~\ref{thm:wasserstein:I} with $p=r=3$, $q=1$ and $\delta=\gamma=0$,
stationarity and \eqref{eq:interval:boundary},
\begin{align*}
 \mathrm W_1(U_{J_j},\sigma\sqrt{|J_j|}\,Z)
 \leq\|U_{J_j}-S_{J_j}\|_1+
     \mathrm W_1(S_{J_j},\sigma\sqrt{|J_j|}\,Z)\lesssim1 .
\end{align*}
Since $U_{J_1}$ and $U_{J_2}$ are independent, there are independent pairs
$(U_{J_1},G_1)$ and $(U_{J_2},G_2)$ with $G_j\sim\mathcal N(0,\sigma^2|J_j|)$ and
$\E|U_{J_j}-G_j|\lesssim1$.

\smallskip
\noindent\textit{Step~3: Replacing $U_{J_1}$ by $G_1$.}
Fix $u,g\in\R$. We apply \eqref{eq:randomized:closed} to $W=U_{J_2}$, with $I=J_2$,
the constant $D=u-g$, and the closed set $F^{8K}-g$. Here
$\E U_{J_2}^2\sim|J_2|\sigma^2$ and $D^{(i)}=D$. This gives
\begin{align*}
 \P(u+U_{J_2}\in F^{8K})\leq\P(g+U_{J_2}\in F^{12K})+Cn^{-1/2}(1+|u-g|).
\end{align*}
Integrating with respect to the law of $(U_{J_1},G_1)$, we obtain
\begin{align}\label{eq:coupling:step3}
 \P(U_{J_1}+U_{J_2}\in F^{8K})
 &\leq\P(G_1+U_{J_2}\in F^{12K})
       +Cn^{-1/2}(1+\E|U_{J_1}-G_1|).
\end{align}

\smallskip
\noindent\textit{Step~4: Replacing $U_{J_2}$ by $G_2$.}
Now the first summand has a smooth density, and no enlargement of the set is
needed. Let $g_1$ be the density of $G_1$. For $u,g\in\R$,
\begin{align*}
 \int_\R|g_1(x-u)-g_1(x-g)|\,\dd x
 \leq |u-g|\int_\R|g_1'(x)|\,\dd x
 =\frac{|u-g|\,\E|G_1|}{\sigma^2|J_1|}\lesssim\frac{|u-g|}{\sqrt n}.
\end{align*}
Conditioning on $(U_{J_2},G_2)$, we may therefore replace $U_{J_2}$ by $G_2$ on the
right-hand side of \eqref{eq:coupling:step3}, at a cost of at most
$Cn^{-1/2}\E|U_{J_2}-G_2|$. Since $G_1+G_2$ has the law of $\sigma\sqrt n\,Z$,
\eqref{eq:coupling:step1} and \eqref{eq:coupling:step3} give
\begin{align*}
 \P(S_n\in F)\leq\P(\sigma\sqrt n\,Z\in F^{12K})+C'n^{-1/2}
\end{align*}
for every closed set $F$. By Strassen's theorem \cite{strassen:1965}, applied with
the closed set $\{(x,y):|x-y|\leq12K\}$, there is a coupling with
$\P(|S_n-\sigma\sqrt n\,Z_n|>12K)\leq C'n^{-1/2}$. Increasing $C'$ covers the
finitely many remaining $n$.

\smallskip
\noindent\textit{Step~5: Optimality.}
Let the $X_k$ be i.i.d.\ with law $\mathrm{Exp}(1)-1$, so that $\sigma^2=1$ and
$\E X_k^3=2$. Fix $x>0$ and put $z_n=\Phi^{-1}(F_n(x))$. Then $z_n\to x$ by the
central limit theorem, and $F_n^{-1}(F_n(x))=x$, since $S_n+n$ has a strictly
positive density on $(0,\infty)$. By \eqref{eq:rio:quantile} at $u=F_n(x)$,
\begin{align*}
 \sqrt n\,(x-z_n)=(z_n^2-1)/3+o(1)=(x^2-1)/3+o(1).
\end{align*}
Consider any coupling of $S_n$ with a standard normal $Z_n$. If $S_n>\sqrt n\,x$
and $|S_n-\sqrt n\,Z_n|\leq C$, then $Z_n>x-C/\sqrt n$. Since $F_n(x)=\Phi(z_n)$,
Taylor's formula gives
\begin{align*}
 \P(|S_n-\sqrt n\,Z_n|>C)
 &\geq\P(S_n>\sqrt n\,x)-\P(Z_n>x-C/\sqrt n)\\
 &=\Phi(x-C/\sqrt n)-\Phi(z_n)
 =\frac{\phi(x)}{\sqrt n}\Big(\frac{x^2-1}{3}-C+o(1)\Big).
\end{align*}
It remains to take $x^2>1+3C$ and $c_C=\phi(x)((x^2-1)/3-C)/2$.

\smallskip
\noindent\textit{Step~6: The quantile coupling.}
Grant the assumptions of Theorem~\ref{thm:cramer:weak:III}, and let $B$ be as in
the statement. By Theorem~\ref{thm:cramer:weak:III} and \eqref{eq:birnbaum},
\begin{align*}
 |F_n(x)-\Phi(x)|\lesssim n^{-1/2}(1+x^2)\phi(x),
 \qquad x^2\leq B^2\log n+1 ;
\end{align*}
the additional one is covered by the terms of order $\log\log n$ in
\eqref{eq:thm:cramer:weak:III:cx}. The proof of Lemma~\ref{lem:coupling} uses its
hypothesis only at the two points $z\pm C(1+z^2)/\sqrt n$. For
$|z|\leq B\sqrt{\log n}$ the squares of these points are at most $B^2\log n+o(1)$.
Hence the conclusion of that lemma holds for $G=F_n$ and $|z|\leq B\sqrt{\log n}$.
Substituting $z=Z_n$ and recalling that
$S_n=\sigma\sqrt n\,F_n^{-1}(\Phi(Z_n))$ proves the bound for the quantile coupling.
Finally, $\P(|Z_n|>B\sqrt{\log n})\leq n^{-B^2/2}$ for all large $n$, by
\eqref{eq:birnbaum}.
\end{proof}

\subsubsection{Optimality of the logarithmic factor: Proof of Proposition~\ref{prop:wasserstein:log:sharp}}

The example is an i.i.d.\ sequence whose law has atoms at a sparse sequence of
levels $\pm a_j$. For a suitable sample size $n_j$, a single summand of size $a_j$
occurs with a probability which is much larger than the probability that the
Gaussian variable is of this size. Every coupling must then move mass over a
distance of order $a_j$.

\begin{proof}[Proof of Proposition~\ref{prop:wasserstein:log:sharp}]
\textit{Step~1: A lower bound for couplings.}
Let $S_n=X_1+\cdots+X_n$ with i.i.d.\ summands and $\sigma^2=\E X_1^2$. For any
coupling of $S_n$ with a standard normal $Z_n$ and any $a>0$,
\begin{align}\label{eq:wasserstein:atom:tail}
 \P\big(|S_n-\sigma\sqrt n\,Z_n|\geq a/2\big)
 \geq \P\big(|S_n|\geq a\big)
      -\P\big(\sigma\sqrt n\,|Z_n|>a/2\big).
\end{align}

\smallskip
\noindent\textit{Step~2: The law.}
Let $(a_j)_{j\geq2}$ be strictly increasing with $a_j\geq e^{j^2}$. We assign mass
\begin{align*}
 \pi_j=\frac{1}{j^2a_j^p(\log a_j)^\delta}
\end{align*}
to the set $\{-a_j,a_j\}$, divided equally between the two points, and divide the
remaining mass equally between $-1$ and $1$. The law is symmetric and
nondegenerate, and
\begin{align*}
 \E|X_1|^p\log^\delta(e+|X_1|)
 \lesssim 1+\sum_{j\geq2}\pi_j a_j^p(\log a_j)^\delta
 =1+\sum_{j\geq2}j^{-2}<\infty,
\end{align*}
whatever the choice of the $a_j$. This freedom will be used in Step~4.

\smallskip
\noindent\textit{Step~3: One large summand.}
For all sufficiently large $j$ let
\begin{align*}
 n_j=\bigg\lfloor\frac{a_j^2}{8p\sigma^2\log a_j}\bigg\rfloor.
\end{align*}
The probability that exactly one of the first $n_j$ summands has absolute value
$a_j$ is $n_j\pi_j(1-\pi_j)^{n_j-1}$. Given this event, the index of this summand
and the values of the other summands, its sign is still positive or negative with
probability $1/2$ each. If the other summands add up to $s$, then at least one of
$|s+a_j|$ and $|s-a_j|$ is at least $a_j$. Since
\begin{align*}
 n_j\pi_j\asymp\frac{a_j^{2-p}}{j^2(\log a_j)^{1+\delta}}\longrightarrow0,
\end{align*}
we obtain
\begin{align*}
 \P\big(|S_{n_j}|\geq a_j\big)
 \geq \tfrac12 n_j\pi_j(1-\pi_j)^{n_j-1}
 =\big(\tfrac12+o(1)\big)n_j\pi_j.
\end{align*}
On the other hand, by the choice of $n_j$,
\begin{align*}
 \P\big(\sigma\sqrt{n_j}\,|Z_{n_j}|>a_j/2\big)
 &\leq 2\exp\bigg(-\frac{a_j^2}{8n_j\sigma^2}\bigg)
 \leq 2a_j^{-p}
 =o(n_j\pi_j),
\end{align*}
since $a_j^{-p}/(n_j\pi_j)=j^2(\log a_j)^\delta/n_j\to0$. By
\eqref{eq:wasserstein:atom:tail}, for all large $j$ every coupling has a
displacement of at least $a_j/2$ with probability at least $n_j\pi_j/4$. Hence, for
every nonnegative nondecreasing function $\psi$,
\begin{align}\label{eq:wasserstein:atom:cost}
 \inf_{Z_{n_j}\sim\mathcal N(0,1)}
 \E\psi\big(|S_{n_j}-\sigma\sqrt{n_j}\,Z_{n_j}|\big)
 \gtrsim \frac{a_j^{2-p}}{j^2(\log a_j)^{1+\delta}}\,\psi(a_j/2).
\end{align}

\smallskip
\noindent\textit{Step~4: The choice of the levels.}
Let $\psi(t)=t^{p-2}\log^{1+\delta}(e+t)M(t)$. Then the power of $a_j$ and the
logarithmic factors cancel in \eqref{eq:wasserstein:atom:cost}:
\begin{align*}
 \frac{a_j^{2-p}}{j^2(\log a_j)^{1+\delta}}\,\psi(a_j/2)
 =\frac{1}{2^{p-2}j^2}
   \Big(\frac{\log(e+a_j/2)}{\log a_j}\Big)^{1+\delta}M(a_j/2)
 \asymp \frac{M(a_j/2)}{j^2}.
\end{align*}
Since $M$ is unbounded, we may choose the $a_j$ successively such that
$M(a_j/2)\geq j^4$. Then the infimum in \eqref{eq:wasserstein:atom:cost} tends to
infinity along $(n_j)$. The law depends on $M$, but not on the sample size.

For the losses $\psi(t)=t^{p-2}\log^\gamma(e+t)$ a single law and a single
subsequence suffice for all $\gamma>1+\delta$. Indeed, for $a_j=\exp(e^j)$ the lower
bound in \eqref{eq:wasserstein:atom:cost} is of order
\begin{align*}
 \frac{(\log a_j)^{\gamma-1-\delta}}{j^2}
 =\frac{e^{(\gamma-1-\delta)j}}{j^2}\longrightarrow\infty .
\end{align*}
\end{proof}

\subsubsection{Optimality of the dependence conditions: Proofs of Propositions~\ref{prop:transport:variance} and~\ref{prop:transport:dependence}}

\begin{proof}[Proof of Proposition~\ref{prop:transport:variance}]
The example is a Gaussian linear process for which $\E S_n^2$ approaches $n\sigma^2$
too slowly. Choose $\ad\vee(1/2-1/p)<b<1/2$, and let
\begin{align*}
 X_k=\sum_{j\geq0}(1+j)^{-1-b}\varepsilon_{k-j},
\end{align*}
with independent standard normal innovations. Then $\theta_{l,r}\lesssim l^{-1-b}$
for every $r\geq1$, so that $\Theta_{\ad,r}<\infty$. The second condition in
\eqref{eq:nonuniform:condition} holds as well, since
$\theta_{l,\Psi_{p,\delta}}\lesssim l^{-1-b}$. For $h\geq1$ we have
$\E X_0X_h\asymp h^{-1-b}$, whence
\begin{align*}
 n\sigma^2-\E S_n^2=2\sum_{h\geq1}(h\wedge n)\,\E X_0X_h\asymp n^{1-b}.
\end{align*}
Both $S_n$ and $\sigma\sqrt n\,Z$ are centered normal random variables, and the
quantile coupling of two such variables gives
\begin{align*}
 \mathrm W_1(S_n,\sigma\sqrt n\,Z)
 =\E|Z|\,\big|\|S_n\|_2-\sigma\sqrt n\big|\asymp n^{1/2-b}.
\end{align*}
The last assertion follows from
$\mathrm W_{\Psi_{q,\gamma}}\gtrsim\mathrm W_1$ and homogeneity.
\end{proof}

For Proposition~\ref{prop:transport:dependence} we again perturb an i.i.d.\ Gaussian
sequence at a sparse sequence of scales $L_j$. At scale $L_j$ the perturbation is a
smooth indicator of the event that a normalized sum of $L_j$ auxiliary Gaussian
variables exceeds a high level $x_j$. Such an exceedance persists for a time of
order $L_j/x_j^2$, and thus produces a large value of $S_n$. The parameters are
chosen such that this event is rare enough for the dependence conditions to hold,
but much more likely than a Gaussian deviation of the same size.

\begin{proof}[Proof of Proposition~\ref{prop:transport:dependence}]
\textit{Step~1: The process.}
Let $\zeta_k$ and $\xi_{k,j}$, $k\in\Z$, $j\geq1$, be independent standard normal
random variables, and $\varepsilon_k=(\zeta_k,\xi_{k,1},\xi_{k,2},\ldots)$. Choose
$0<\eta<p(1/2-\ad)-1$, and then $d>0$ so large that
\begin{align}\label{eq:transport:dep:d}
 d\Big(\frac1r-\frac1p\Big)>\frac12-\ad,\qquad \frac{2d}p>2\ad+\eta .
\end{align}
Let $L_j=2^j$, $b_j=j^{-2}$ and $\rho_j=L_j^{-d}$, and define $x_j$ by
$1-\Phi(x_j)=\rho_j$. Increasing $d$ if necessary, we have $x_j\geq2$, and
$x_j^2\asymp\log L_j$ by \eqref{eq:birnbaum}. Put
\begin{align*}
 T_{k,j}&=L_j^{-1/2}\sum_{i=k-L_j+1}^k\xi_{i,j},\qquad
 f_x(t)=1\wedge\big(x(t-x)+2\big)_+,\\
 X_k&=\zeta_k+\sum_{j\geq1}c_j\big(f_{x_j}(T_{k,j})-\E f_{x_j}(T_{k,j})\big),
 \qquad c_j=\frac{b_j L_j^{-\ad-1/2}\rho_j^{-1/p}}{x_j} .
\end{align*}
The function $f_x$ is $x$-Lipschitz, it vanishes on $(-\infty,x-2/x]$, and it is
equal to one on $[x-1/x,\infty)$. Since $T_{k,j}$ is standard normal and
$\phi(x_j-2/x_j)/\phi(x_j)\leq e^2$, \eqref{eq:birnbaum} gives
$\P(T_{k,j}>x_j-2/x_j)\lesssim\rho_j$. Hence
\begin{align*}
 \sum_{j\geq1}c_j\|f_{x_j}(T_{k,j})\|_p
 \lesssim\sum_{j\geq1}c_j\rho_j^{1/p}
 =\sum_{j\geq1}\frac{b_j L_j^{-\ad-1/2}}{x_j}<\infty .
\end{align*}
Thus the series converges in $L^p$ and defines a centered stationary causal
process.

\smallskip
\noindent\textit{Step~2: The dependence coefficients.}
Let $s\in\{r,p\}$ and $k-L_j<i\leq k$, and let $\xi_{i,j}'$ be an independent copy
of $\xi_{i,j}$. Given $T_{k,j}=z$, the random variable $\xi_{i,j}$ is normal with
mean $z/\sqrt{L_j}$ and variance $1-1/L_j$. Hence, with $x=x_j$,
\begin{align*}
 \E\big[|\xi_{i,j}-\xi_{i,j}'|^s\ind_{\{T_{k,j}>x-2/x\}}\big]
 \lesssim\int_{x-2/x}^\infty(1+|z|^s L_j^{-s/2})\phi(z)\,\dd z
 \lesssim\rho_j .
\end{align*}
For the last step we note that, for $a=x-2/x\geq1$, the substitution $z=a+u/a$
gives
\begin{align*}
 \int_a^\infty z^s\phi(z)\,\dd z
 \leq a^{s-1}\phi(a)\int_0^\infty(1+u)^se^{-u}\,\dd u
 \lesssim x^s\rho_j ,
\end{align*}
and that $x^2\lesssim\log L_j$. The same estimate holds with the roles of
$\xi_{i,j}$ and $\xi_{i,j}'$ interchanged. By the properties of $f_x$, we obtain for
$l\geq1$
\begin{align*}
 \theta_{l,s}
 \lesssim\sum_{j:L_j>l}c_j x_j L_j^{-1/2}\rho_j^{1/s}
 =\sum_{j:L_j>l}b_j L_j^{-\ad-1}\rho_j^{1/s-1/p}.
\end{align*}
The right-hand side decreases in $l$. Summing first over $l<L_j$ we find, for
$\bd\geq0$,
\begin{align*}
 \sum_{l\geq1}l^\bd\sup_{i\geq l}\theta_{i,s}
 \lesssim\sum_{j\geq1} b_j L_j^{\bd-\ad-d(1/s-1/p)} .
\end{align*}
For $(\bd,s)=(\ad,p)$ and for $(\bd,s)=(1/2,r)$ the exponent of $L_j$ is nonpositive,
by \eqref{eq:transport:dep:d}. Hence $\Theta_{1/2,r}+\Theta_{\ad,p}<\infty$. Since
the $\zeta_k$ are independent of the perturbation, Lemma~\ref{lem:bound:cov} gives
$n\leq\E S_n^2=n\sigma^2+O(\sqrt n)$, so that $1\leq\sigma^2<\infty$.

\smallskip
\noindent\textit{Step~3: The scale $L_j$.}
Fix $j$ and let
\begin{align*}
 A_j=\frac{c_j L_j}{128x_j^2},\qquad
 n=n_j=\lfloor A_j^2 L_j^{-\eta}\rfloor,\qquad
 m=\lfloor L_j/(4x_j^2)\rfloor .
\end{align*}
By \eqref{eq:transport:dep:d} and $p>2$,
\begin{align}\label{eq:transport:dep:n}
 \frac n{L_j}\asymp\frac{b_j^2 L_j^{2d/p-2\ad-\eta}}{x_j^6}\longrightarrow\infty,\qquad
 \frac{nc_j\rho_j}{A_j}=\frac{128x_j^2 n\rho_j}{L_j}=o(1).
\end{align}
Divide $\{1,\ldots,n\}$ into consecutive intervals of length $2L_j$, omitting the
remainder, and let $k$ be the $L_j$th index of such an interval. For
$1\leq l\leq m$, the normal variables $T_{k,j}$ and $T_{k+l,j}$ have $L_j-l$
summands in common, so that
\begin{align*}
 \E[T_{k+l,j}\mid T_{k,j}=z]=(1-l/L_j)z\geq x_j-1/x_j,\qquad z\geq x_j .
\end{align*}
The conditional law is normal, hence symmetric about its mean, and
$f_{x_j}(t)=1$ for $t\geq x_j-1/x_j$. It follows that
\begin{align*}
 \P\big(f_{x_j}(T_{k+l,j})=1\,\big|\,T_{k,j}\geq x_j\big)\geq\frac12,\qquad
 1\leq l\leq m.
\end{align*}
Let $V$ be the number of indices $1\leq l\leq m$ with $f_{x_j}(T_{k+l,j})=1$. Then
\begin{align*}
 \frac m2\leq \E[V\mid T_{k,j}\geq x_j]
 \leq \frac m4+\frac{3m}4\,\P\big(V\geq m/4\mid T_{k,j}\geq x_j\big),
\end{align*}
and therefore
\begin{align*}
 \rho_j/3\leq\P(T_{k,j}\geq x_j,\ V\geq m/4)\leq\rho_j.
\end{align*}
These events, one for each interval, depend only on the variables $\xi_{i,j}$ with
$i$ in the respective interval. They are therefore independent. Let $E$ be their
union. By \eqref{eq:transport:dep:n}, $n\rho_j/L_j=o(1)$, and hence
\begin{align*}
 \P(E)\asymp\frac{n\rho_j}{L_j}.
\end{align*}

\smallskip
\noindent\textit{Step~4: A large value of $S_n$.}
On the event $E$ we have
\begin{align*}
 c_j\sum_{k=1}^n f_{x_j}(T_{k,j})\geq\frac{c_jm}4\geq4A_j
\end{align*}
for large $j$. The centering of this sum is $O(nc_j\rho_j)=o(A_j)$, by
\eqref{eq:transport:dep:n}. The remaining terms of $S_n$ are independent of $E$,
and their sum has variance at most $\E S_n^2\lesssim n=o(A_j^2)$. By Chebyshev's
inequality, this sum exceeds $-A_j$ with probability $1-o(1)$. Consequently,
\begin{align*}
 \P(S_n>2A_j)\gtrsim\frac{n\rho_j}{L_j},\qquad
 \P(\sigma\sqrt n\,Z>A_j)\leq e^{-cL_j^\eta}=o\Big(\frac{n\rho_j}{L_j}\Big).
\end{align*}
For the Gaussian bound we used $A_j^2/n\geq L_j^\eta$, and that
$n\rho_j/L_j\geq L_j^{-d}$ for large $j$. As in \eqref{eq:wasserstein:atom:tail},
for any coupling the probability of $|S_n-\sigma\sqrt n\,Z|>A_j$ is at least the
difference of these two probabilities. We conclude that
\begin{align*}
 \mathrm W_q^q(S_n,\sigma\sqrt n\,Z)
 \gtrsim A_j^{p-2}\,\frac{n\rho_j}{L_j}
 \asymp \frac{b_j^p L_j^{p(1/2-\ad)-1-\eta}}{x_j^{3p}}\longrightarrow\infty ,
\end{align*}
since $p(1/2-\ad)-1-\eta>0$ and $x_j^2\asymp j$.
\end{proof}

\section{Proofs for Sections~\ref{ex:matrices:regular} and~\ref{sec:examples}}\label{sec:proofs:ex}

\subsection{Proof of Proposition~\ref{prop:GL:dependence}}\label{sec:GL:proof}

For lines $\overline u,\overline w\in\XX$ spanned by unit vectors $u,w$, let
\begin{align*}
 \dist(\overline u,\overline w)=\big(1-\langle u,w\rangle^2\big)^{1/2}
\end{align*}
be the sine of the angle between them. This defines a metric on $\XX$, and
\begin{align}\label{eq:GL:sine}
 \min\big\{\|u-w\|,\|u+w\|\big\}\leq\sqrt2\,\dist(\overline u,\overline w).
\end{align}
Indeed, let $\vartheta\in[0,\pi/2]$ be the angle between the two lines. Then the
left-hand side is equal to $2\sin(\vartheta/2)=\sin\vartheta/\cos(\vartheta/2)$, and
$\cos(\vartheta/2)\geq1/\sqrt2$.

We first collect the three ingredients of the proof. The first one is the contraction
property mentioned above.

\begin{lem}\label{lem:GL:peneau}
There exist constants $a_0,b_0,C_0>0$ such that the following holds for every
$\ell\geq1$. Let $\Pi$ be the product, in any fixed order, of $\ell$ independent matrices
with law $\mu$, and let $\overline u,\overline w$ be random lines independent of $\Pi$. Then
\begin{align}\label{eq:GL:peneau}
 \P\big(\dist(\Pi\overline u,\Pi\overline w)>2e^{-a_0\ell}\big)\leq2C_0e^{-b_0\ell}.
\end{align}
The same is true if $\Pi$ is a product of $\ell$ independent transposed matrices
$\varepsilon_i^{\top}$.
\end{lem}

\begin{proof}
By conditioning we may assume that $\overline u,\overline w$ are deterministic. Since the
law of the product does not depend on the order of the factors, we may also assume that
$\Pi=\varepsilon_1\cdots\varepsilon_\ell$. By \cite[Theorem~1.7, (14)]{peneau:2024}
there are constants $a_0,b_0,C_0>0$ and a random line $Z_\infty$ such that, for every
fixed line $\overline u$,
\begin{align*}
 \P\big(\dist(\varepsilon_1\cdots\varepsilon_\ell\overline u,Z_\infty)>e^{-a_0\ell}\big)
 \leq C_0e^{-b_0\ell}.
\end{align*}
Applying this to $\overline u$ and $\overline w$, the triangle inequality gives
\eqref{eq:GL:peneau}. Finally, the law of $\varepsilon_1^{\top}$ is strongly irreducible and
proximal if and only if $\mu$ is. Indeed, if a finite union of proper subspaces is
invariant under the matrices in the support of $\mu$, then these matrices permute the
subspaces of maximal dimension in it, and the transposed matrices permute their
orthogonal complements. Moreover, transposition preserves the rank of limits of
normalized products. See also \cite{benoist:quint:book:2016} and
\cite{bougerol_book_1985}. Decreasing $a_0,b_0$
and increasing $C_0$, we may use the same constants for both laws.
\end{proof}

The second ingredient is a deterministic estimate. It shows that the logarithm of
$\|Dz\|$ is Lipschitz in the direction of $z$, with a constant that does not depend on the
size of $D$, as long as $z$ is not too close to being orthogonal to any row of $D$.

\begin{lem}\label{lem:GL:lipschitz}
Let $D\in G$ and $0<\eta\leq1$, and denote by
$r_i=D^{\top}e_i/\|D^{\top}e_i\|$, $1\leq i\leq d$, the normalized rows of $D$. Let $z,z'$
be unit vectors such that $|\langle r_i,z\rangle|\geq\eta$ and
$|\langle r_i,z'\rangle|\geq\eta$ for all $i$. Then
\begin{align*}
 \big|\log\|Dz\|-\log\|Dz'\|\big|\leq\frac{\sqrt2}{\eta}\,\dist(\overline z,\overline z').
\end{align*}
\end{lem}

\begin{proof}
Since the Hilbert--Schmidt norm dominates the operator norm,
\begin{align*}
 \|Dz\|^2=\sum_{i=1}^d\langle D^{\top}e_i,z\rangle^2
 \geq\eta^2\sum_{i=1}^d\|D^{\top}e_i\|^2\geq\eta^2\|D\|^2,
\end{align*}
and the same holds for $z'$. Replacing $z'$ by $-z'$ if necessary, we have
$\|z-z'\|\leq\sqrt2\,\dist(\overline z,\overline z')$ by \eqref{eq:GL:sine}. Hence, using
$|\log a-\log b|\leq|a-b|/(a\wedge b)$ for $a,b>0$,
\begin{align*}
 \big|\log\|Dz\|-\log\|Dz'\|\big|
 \leq\frac{\|D\|\,\|z-z'\|}{\eta\|D\|}
 \leq\frac{\sqrt2}{\eta}\,\dist(\overline z,\overline z').\qedhere
\end{align*}
\end{proof}

The third ingredient is that the stationary measure does not charge hyperplanes. More
precisely, there exists $\eta\in(0,1/4]$ such that
\begin{align}\label{eq:GL:transversal}
 \sup_{\|f\|=1}\nu\big\{\overline z\in\XX:\ |\langle z,f\rangle|<4\eta\|z\|\big\}
 \leq\frac18.
\end{align}
Indeed, $\nu(H)=0$ for every projective hyperplane $H$, see
\cite[Lemma~4.6]{benoist:quint:book:2016}, \cite[Chapter~III]{bougerol_book_1985} or
\cite{furstenberg:1973}. If
\eqref{eq:GL:transversal} failed for every $\eta$, there would be unit vectors $f_n\to f$
and $\eta_n\to0$ such that the sets in \eqref{eq:GL:transversal} have $\nu$-measure
larger than $1/8$. These sets are contained in
$\{|\langle z,f\rangle|\leq\delta_n\|z\|\}$ with
$\delta_n=\sup_{m\geq n}(4\eta_m+\|f_m-f\|)\to0$, and the latter sets decrease to the
hyperplane orthogonal to $f$, a contradiction. See also \cite[Corollary~1.5]{peneau:2024} for
quantitative versions.

\begin{proof}[Proof of Proposition~\ref{prop:GL:dependence}]
Let $a_0,b_0,C_0$ be as in Lemma~\ref{lem:GL:peneau} and $\eta$ as in
\eqref{eq:GL:transversal}. Fix an integer $\ell\geq1$ so large that
\begin{align}\label{eq:GL:ell}
 \epsilon:=2e^{-a_0\ell}\leq\eta\qquad\text{and}\qquad
 (4d+4)\,C_0e^{-b_0\ell}\leq\frac18.
\end{align}
Fix lines $\overline x,\overline y\in\XX$ spanned by unit vectors $x,y$, and
$k\geq4\ell+1$. We abbreviate
\begin{align*}
 \Delta=X_{k,\overline x}-X_{k,\overline y}.
\end{align*}
Since $h(g,\cdot)$ takes values in $[-\log\|g^{-1}\|,\log\|g\|]$, we always have the
trivial bound
\begin{align}\label{eq:GL:trivial}
 |\Delta|\leq\log\big(\|\varepsilon_k\|\,\|\varepsilon_k^{-1}\|\big)
 \leq2\log N(\varepsilon_k).
\end{align}
We shall construct an event $\mathcal G$ on which $|\Delta|$ is exponentially small in
$k$, and whose complement has exponentially small conditional probability given
$\varepsilon_k$.

\medskip
\noindent\textit{Step~1: Blocks.}
Let $M=\lfloor(k-1)/(2\ell)\rfloor$. For $1\leq j\leq M$ we call the indices
$2(j-1)\ell<i\leq2j\ell$ the $j$th block, and $t_j=(2j-1)\ell$ its midpoint. All blocks
are contained in $\{1,\ldots,k-1\}$. For $0\leq t\leq k-1$ write
\begin{align*}
 C_t=\varepsilon_{k-1}\cdots\varepsilon_{t+1},\qquad\text{so that}\qquad
 A_{k-1}=C_tA_t,
\end{align*}
and let $z_t=A_tx/\|A_tx\|$ and $z_t'=A_ty/\|A_ty\|$. Then
\begin{align}\label{eq:GL:decomposition}
 \Delta=\Big(\log\|\varepsilon_kC_tz_t\|-\log\|\varepsilon_kC_tz_t'\|\Big)
 -\Big(\log\|C_tz_t\|-\log\|C_tz_t'\|\Big).
\end{align}
We apply Lemma~\ref{lem:GL:lipschitz} to the two matrices $D=\varepsilon_kC_t$ and
$D=C_t$. Their rows span the lines
\begin{align*}
 \overline{C_t^{\top}\varepsilon_k^{\top}e_i}\qquad\text{and}\qquad
 \overline{C_t^{\top}e_i},\qquad 1\leq i\leq d.
\end{align*}
To verify the hypothesis of the lemma at $t=t_j$, we compare the directions
$\overline{z_t},\overline{z_t'}$ with a random line $Z_j$ that depends on the first half of
the $j$th block only, and the $2d$ lines above with a random line $F_j$ that depends on
the second half of the $j$th block only. Let $U_1,\ldots,U_M$ be random lines with law
$\nu$, independent of each other and of all the matrices, and put
\begin{align*}
 Z_j=\varepsilon_{t_j}\cdots\varepsilon_{t_j-\ell+1}U_j,\qquad
 F_j=\overline{\varepsilon_{t_j+1}^{\top}\cdots\varepsilon_{t_j+\ell}^{\top}e_1}.
\end{align*}
Since $\nu$ is $\mu$-stationary, $Z_j$ has law $\nu$. Moreover, $Z_j$ and $F_j$ are
independent. Denote by $\zeta_j$ and $f_j$ unit vectors spanning $Z_j$ and $F_j$, and
consider the events
\begin{align*}
 \mathcal T_j&=\big\{|\langle\zeta_j,f_j\rangle|\geq4\eta\big\},\\
 \mathcal V_j&=\big\{\dist(\overline{z_{t_j}},Z_j)\leq\epsilon,\
                \dist(\overline{z_{t_j}'},Z_j)\leq\epsilon\big\},\\
 \mathcal R_j&=\big\{\dist(\overline{C_{t_j}^{\top}e_i},F_j)\leq\epsilon,\
                \dist(\overline{C_{t_j}^{\top}\varepsilon_k^{\top}e_i},F_j)\leq\epsilon
                \ \text{ for all }1\leq i\leq d\big\},\\
 \mathcal K_j&=\big\{\dist(\overline{z_{t_j}},\overline{z_{t_j}'})\leq2e^{-a_0t_j}\big\}.
\end{align*}

\medskip
\noindent\textit{Step~2: The bound on a good block.}
We claim that, on $\mathcal T_j\cap\mathcal V_j\cap\mathcal R_j\cap\mathcal K_j$,
\begin{align}\label{eq:GL:good}
 |\Delta|\leq\frac{4\sqrt2}{\eta}\,e^{-a_0t_j}.
\end{align}
Let $r$ be a unit vector spanning one of the $2d$ lines in the definition of
$\mathcal R_j$. By \eqref{eq:GL:sine} and the definition of $\mathcal R_j$ and
$\mathcal V_j$, after changing signs if necessary, $\|r-f_j\|\leq\sqrt2\epsilon$ and
$\|z_{t_j}-\zeta_j\|\leq\sqrt2\epsilon$. Hence, on $\mathcal T_j$,
\begin{align*}
 |\langle r,z_{t_j}\rangle|
 \geq|\langle f_j,\zeta_j\rangle|-\|r-f_j\|-\|z_{t_j}-\zeta_j\|
 \geq4\eta-2\sqrt2\,\epsilon\geq\eta,
\end{align*}
where we used $\epsilon\leq\eta$. The same holds for $z_{t_j}'$. Thus Lemma~\ref{lem:GL:lipschitz} applies to both matrices in \eqref{eq:GL:decomposition}, and each
of the two differences there is bounded in absolute value by
$(\sqrt2/\eta)\dist(\overline{z_{t_j}},\overline{z_{t_j}'})$. On $\mathcal K_j$ this
gives \eqref{eq:GL:good}.

\medskip
\noindent\textit{Step~3: Good blocks are frequent.}
Let $\mathcal J=\{j:\ M/2<j\leq M\}$. Since $k-1\geq4\ell$, we have
\begin{align}\label{eq:GL:J}
 |\mathcal J|\geq\frac{k-1}{8\ell}\qquad\text{and}\qquad
 t_j\geq\frac{k-1}{4}\quad\text{for }j\in\mathcal J.
\end{align}
We show that, with $\mathcal G_j=\mathcal T_j\cap\mathcal V_j\cap\mathcal R_j$,
\begin{align}\label{eq:GL:frequent}
 \P\Big(\bigcap_{j\in\mathcal J}\mathcal G_j^c\,\Big|\,\varepsilon_k\Big)
 \leq3\Big(\frac78\Big)^{|\mathcal J|}.
\end{align}
If none of the $\mathcal G_j$, $j\in\mathcal J$, occurs, then at least one of the three
families $(\mathcal T_j)$, $(\mathcal V_j)$, $(\mathcal R_j)$ fails for at least
$|\mathcal J|/3$ indices $j\in\mathcal J$. It therefore suffices to show that each of the
three numbers of failures, say $N_{\mathcal T}$, $N_{\mathcal V}$ and $N_{\mathcal R}$,
satisfies
\begin{align}\label{eq:GL:binomial}
 \E\big[4^{N}\,\big|\,\varepsilon_k\big]\leq\Big(\frac{11}{8}\Big)^{|\mathcal J|}.
\end{align}
Indeed, by Markov's inequality the conditional probability of
$N\geq|\mathcal J|/3$ is then at most $(4^{-1/3}\cdot11/8)^{|\mathcal J|}\leq
(7/8)^{|\mathcal J|}$. For independent events of probability at most $1/8$ the bound
\eqref{eq:GL:binomial} on the number of occurrences is immediate. We show that in each
of the three cases a failure has conditional probability at most $1/8$, given the
outcome of the blocks considered before, which gives \eqref{eq:GL:binomial} by
successive conditioning.

\smallskip
\noindent\textit{Transversality.} The pair $(Z_j,F_j)$ depends only on $U_j$ and the
matrices of the $j$th block. Hence the events $\mathcal T_j$ are independent of each other
and of $\varepsilon_k$. Since $Z_j$ has law $\nu$ and is independent of $F_j$,
\eqref{eq:GL:transversal} gives $\P(\mathcal T_j^c)\leq1/8$.

\smallskip
\noindent\textit{Forward comparison.} Let $s=2(j-1)\ell$ be the last index before the
$j$th block, and let $\Pi_j=\varepsilon_{t_j}\cdots\varepsilon_{s+1}$ be the product over
the first half of this block. Then
\begin{align*}
 \overline{z_{t_j}}=\Pi_j\overline{A_sx},\qquad
 \overline{z_{t_j}'}=\Pi_j\overline{A_sy},\qquad Z_j=\Pi_jU_j.
\end{align*}
Let $\mathscr A_j$ be the $\sigma$-algebra generated by $\varepsilon_1,\ldots,\varepsilon_s$
and $U_1,\ldots,U_{j-1}$. The lines $\overline{A_sx}$, $\overline{A_sy}$ are
$\mathscr A_j$-measurable, whereas $\Pi_j$ and $U_j$ are independent of $\mathscr A_j$ and of
each other. Two applications of Lemma~\ref{lem:GL:peneau}, conditionally on
$\mathscr A_j$, give
$\P(\mathcal V_j^c\mid\mathscr A_j)\leq4C_0e^{-b_0\ell}\leq1/8$ by \eqref{eq:GL:ell}.
Since $\mathcal V_i\in\mathscr A_j$ for $i<j$, conditioning successively on
$\mathscr A_j$ for decreasing $j\in\mathcal J$ proves \eqref{eq:GL:binomial} for
$N_{\mathcal V}$. Note that the $\mathcal V_j$ are independent of $\varepsilon_k$.

\smallskip
\noindent\textit{Backward comparison.} Here we argue in the opposite direction. Let
$\Pi_j'=\varepsilon_{t_j+1}^{\top}\cdots\varepsilon_{2j\ell}^{\top}$ be the product of the
transposed matrices over the second half of the $j$th block, and
$Q_j=\varepsilon_{2j\ell+1}^{\top}\cdots\varepsilon_{k-1}^{\top}$, with $Q_j=\mathrm{Id}$
if $2j\ell=k-1$. Then $C_{t_j}^{\top}=\Pi_j'Q_j$ and
\begin{align*}
 \overline{C_{t_j}^{\top}e_i}=\Pi_j'\,\overline{Q_je_i},\qquad
 \overline{C_{t_j}^{\top}\varepsilon_k^{\top}e_i}
 =\Pi_j'\,\overline{Q_j\varepsilon_k^{\top}e_i},\qquad F_j=\Pi_j'\overline{e_1}.
\end{align*}
Let $\mathscr B_j$ be the $\sigma$-algebra generated by the matrices
$\varepsilon_i$ with $i>2j\ell$; it contains $\varepsilon_k$. The lines
$\overline{Q_je_i}$ and $\overline{Q_j\varepsilon_k^{\top}e_i}$ are
$\mathscr B_j$-measurable, and $\Pi_j'$ is independent of $\mathscr B_j$. By Lemma~\ref{lem:GL:peneau} for transposed matrices, applied $2d$ times conditionally on
$\mathscr B_j$, we obtain
$\P(\mathcal R_j^c\mid\mathscr B_j)\leq4dC_0e^{-b_0\ell}\leq1/8$. Since
$\mathcal R_i\in\mathscr B_j$ for $i>j$, conditioning successively on $\mathscr B_j$ for
increasing $j\in\mathcal J$ proves \eqref{eq:GL:binomial} for $N_{\mathcal R}$. This
completes the proof of \eqref{eq:GL:frequent}.

\medskip
\noindent\textit{Step~4: Conclusion.}
By Lemma~\ref{lem:GL:peneau} with $t_j$ in place of $\ell$ and \eqref{eq:GL:J}, the
events $\mathcal K_j$, which are independent of $\varepsilon_k$, satisfy
\begin{align*}
 \P\Big(\bigcup_{j\in\mathcal J}\mathcal K_j^c\Big)
 \leq2C_0\,|\mathcal J|\,e^{-b_0(k-1)/4}.
\end{align*}
Let $\mathcal G$ be the event that $\mathcal G_j$ occurs for at least one
$j\in\mathcal J$ and that $\mathcal K_j$ occurs for all $j\in\mathcal J$. By
\eqref{eq:GL:good} and \eqref{eq:GL:J}, on $\mathcal G$ we have
$|\Delta|\leq(4\sqrt2/\eta)e^{-a_0(k-1)/4}$. By \eqref{eq:GL:frequent} and the last display
there are constants $C_1>0$ and $\varrho_1\in(0,1)$, depending only on
$a_0,b_0,C_0,\eta$ and $\ell$, such that
$\P(\mathcal G^c\mid\varepsilon_k)\leq C_1\varrho_1^{\,k}$. Together with the trivial
bound \eqref{eq:GL:trivial} this yields, for every $q\geq1$,
\begin{align*}
 \E|\Delta|^q
 \leq\Big(\frac{4\sqrt2}{\eta}\Big)^qe^{-a_0q(k-1)/4}
 +C_1\varrho_1^{\,k}\,2^q\,\E\log^qN(\varepsilon_1).
\end{align*}
Taking the $q$th root gives \eqref{eq:GL:dependence} for $k\geq4\ell+1$, with
$\varrho=\varrho_1\vee e^{-a_0/4}$. For $k\leq4\ell$ we use \eqref{eq:GL:trivial} and
increase $C$. All bounds are uniform in $\overline x,\overline y$.
\end{proof}

\subsection{Limit theorems for products of random matrices}\label{sec:proofs:matrices}

We treat invertible and positive matrices at the same time. Let
\begin{align*}
 b_{j,q}&=\sup_{\overline x,\overline y\in\XX}
      \|X_{j,\overline x}-X_{j,\overline y}\|_q
      &&\text{in \eqref{ex:randomwalk:defn}},\\
 b_{j,q}&=\sup_{x,y\in M}\|H_j(x)-H_j(y)\|_q
      &&\text{in \eqref{eq:ex:product:positive:random}},
\end{align*}
where in either case both terms are computed from the same matrices. In the first
case this is \eqref{eq:GL:bkq}, and Proposition~\ref{prop:GL:dependence} gives
$b_{j,q}\lesssim\varrho^{\,j/q}$ whenever $\mathcal L^q<\infty$. In the second case
$b_{j,q}\lesssim\varrho^{\,j}$ if $\mathcal L_+^q<\infty$, by Proposition 4.1 of
\cite{cuny:positive:matrix:2023}. In both cases, therefore,
\begin{align}\label{eq:matrix:b:summable}
 \sum_{j\geq1}j^{\ad}\sup_{l\geq j}b_{l,q}<\infty\qquad\text{for every }\ad\geq0 .
\end{align}

\medskip
\noindent\textit{The initial direction.}
Denote by $S_{I,y}$ the sum over a consecutive interval
$I\subseteq\{1,\ldots,n\}$, centered for the initial direction $y$
($\overline y$ in the first example), and by $S_I$ the centered sum
for a stationary initial direction independent of the future matrices.
For positive matrices the normalized action is continuous on the
closed simplex since every column is nonzero. Thus a stationary measure
exists by taking a subsequential weak limit of the averages of the
first $n$ laws of the direction. It gives mass one to $M$, since a product
of length $n_0$ maps the closed simplex into $M$ with positive probability
and $M$ is invariant.

Take the stationary chain indexed by $\Z$. Starting instead from a fixed
direction at time $k-j$, the error in the logarithmic increment at $k$
is bounded in $L^q$ by $b_{j,q}$, by conditioning on the direction at
$k-j$. As $b_{j,q}\to0$, this gives a representation in terms of
$\varepsilon_k,\varepsilon_{k-1},\ldots$. For a fixed start, condition
on the two directions just after replacing $\varepsilon_{k-l}$.
The following $l$ matrices are independent of these directions, so that
$\theta_{l,q}\leq b_{l,q}$. There is no change if the replacement
precedes the first update. Applying this bound for a start at $k-j$,
$j>l$, and passing to the $L^q$ limit gives the same estimate in the
stationary case, since replacing an innovation preserves the joint law
of all the innovations. The marginal bounds follow from
$|X_{k,\overline y}|\leq\log N(\varepsilon_k)$ and
$|H_k(y)|\leq|\log\|\varepsilon_k\||+|\log v(\varepsilon_k)|$.
Together with \eqref{eq:matrix:b:summable} this proves Corollary~\ref{cor:GL:theta}.

Let $q\geq3$ be such that the moment of order $q$ is finite, and let $\ad\geq1/2$
be arbitrary. Adding the subscript $y$ in \eqref{eq:interval:projection} and
\eqref{defn:m:dep} for a fixed start, the triangle inequality,
\eqref{eq:interval:memory} and \eqref{eq:matrix:b:summable} give, for $N=|I|$,
\begin{align}\label{eq:matrix:interval:coupling}
 \|S_{I,y}-S_I\|_q&\leq2\sum_{j\in I}b_{j,q}\lesssim1,\notag\\
 \|S_{I,m,y}-S_{I,y}\|_q&\lesssim\sqrt N\sum_{j>m}b_{j,q}
 \lesssim\sqrt N\,m^{-\ad}.
\end{align}
In particular $\|S_{I,y}\|_q\lesssim\sqrt N$ by \eqref{eq:interval:moment}.
Factoring the difference of the squares and applying Cauchy--Schwarz,
we obtain from \eqref{eq:variance:rate} and \eqref{eq:interval:boundary}
\begin{align}\label{eq:matrix:interval:variance}
 |\E S_{I,y}^2-N\sigma^2|&\lesssim\sqrt N,\qquad
 \|S_{I,y}-U_{I,y}\|_q\lesssim1,\notag\\
 |\E S_{I,m,y}^2-N\sigma^2|&\lesssim\sqrt N+Nm^{-\ad}.
\end{align}
In particular, the limiting variance is the same for both starts.
These estimates are uniform in $y$ and the position of $I$.

\medskip
\noindent\textit{Transfer to a fixed initial direction.}
For the stationary start, the results of Section~\ref{ex:matrices:regular} follow
directly from the theorems of Section~\ref{sec:main} and Corollary~\ref{cor:GL:theta}. For a fixed initial direction the centered increments form a
row which is not stationary, and we have to go through the proofs of Section~\ref{sec:proofs:main}. This is possible, since those proofs use stationarity only
through the following facts, all of which have been stated for rows.
\begin{itemize}
\item The moment bounds of Lemma~\ref{lem:S_nm:approx:Lp}, the tail bounds of Lemmas~\ref{lem:fn} and~\ref{lem:integrated:tails}, the cumulant bound
\eqref{eq:cumulant:chaining:fixed} and Lemma~\ref{lem:randomized:concentration}
require only uniform bounds on the dependence coefficients.
\item The Gaussian comparisons of Lemmas~\ref{lem:W1:gaussian:two:sided} and~\ref{lem:be:interval} require, in addition, that
$|\E S_I^2-|I|\sigma^2|\lesssim\sqrt{|I|}$ uniformly in $I$.
\item Lemma~\ref{lem:higher:fourier} and Theorem~\ref{thm:cramer:m:dep} are
formulated for blocks which are close in $L^3$ to the stationary block sums.
\end{itemize}
By Corollary~\ref{cor:GL:theta}, \eqref{eq:matrix:interval:coupling} and
\eqref{eq:matrix:interval:variance}, these requirements are met uniformly in the
initial direction. In the proofs below we therefore only indicate where the
argument for a fixed start differs from that for the stationary sequence.

\begin{proof}[Proof of Theorem~\ref{thm:GL:cramer} (i) and Corollary~\ref{cor:ex:positive:matrix:I}]
Under a stretched exponential moment all polynomial moments are finite. Hence
$b_{j,q}\lesssim e^{-c_qj}$ for every fixed $q\geq3$, and we are in the situation of
Theorem~\ref{thm:cramer:weak:II} with $\alpha_1=\alpha$ and $\alpha_2=1$, for which
$1/(4d+2)=\alpha/(4+2\alpha)$. For the stationary start the assertion follows directly
from that theorem and Corollary~\ref{cor:GL:theta}. For a fixed start $y$ we follow
the five steps of its proof, and define $W_{I,y}$ as there, in terms of the centered
increments for the start $y$.

\smallskip
\noindent\textit{Step~1.}
The marginal exponential moments are bounded uniformly in $k$ and $y$, by the
logarithmic bounds above; here we decrease the constant $v$ if necessary, in order
to allow for the centering. The second bound in
\eqref{eq:matrix:interval:coupling} is $O(\sqrt N e^{-c'_q m})$. Hence
\eqref{eq:thm:cramer:weak:IIb:approx} holds also for the fixed start. Together with
the first bound in \eqref{eq:matrix:interval:coupling},
\begin{align*}
 \|W_{I,y}-S_I\|_3
 \leq\|W_{I,y}-S_{I,y}\|_3+\|S_{I,y}-S_I\|_3\lesssim ne^{-4L_x}+1 .
\end{align*}

\smallskip
\noindent\textit{Steps~2 and 3.}
For $I=\{1,\ldots,n\}$ the last display, H\"older's inequality and
Lemma~\ref{lem:cumulant:chaining} for the stationary sum give
\begin{align*}
 |\E W_{I,y}^2-\E S_n^2|\lesssim\sqrt n,\qquad
 |\E W_{I,y}^3-\E S_n^3|\lesssim n,\qquad |\E W_{I,y}^3|\lesssim n .
\end{align*}
For $I=\mathcal I_i$ it verifies the hypothesis of Lemma~\ref{lem:higher:fourier},
with the stationary sum $S_{\mathcal I_i}$. The bounds for the eighth moments and the
$\psi_1$-norms of the blocks in \eqref{eq:log:blocks} are unchanged, since they only
use the supremum of the marginal moments over $k$ and $y$.

\smallskip
\noindent\textit{Steps~4 and 5.}
By \eqref{eq:matrix:interval:variance} we may take $s=\sigma\sqrt n$ and
$d_n=n^{-1/2}$ in \eqref{eq:tilt:assumptions}. Since
$x^2d_n\leq(1+x^3)/\sqrt n$ in \eqref{eq:tilt:exponent}, we again obtain
\eqref{eq:exp:II:W}, and the removal of the approximation is unchanged.
\end{proof}

\begin{proof}[Proof of Theorem~\ref{thm:GL:cramer} (ii)
and the relative bounds in Corollary~\ref{cor:ex:positive:matrix:be}]
Take $q=p>3$ in both examples; we may choose any fixed $\ad>1/2$. For the
stationary start the assertion follows from Theorem~\ref{thm:cramer:weak:III}
and Corollary~\ref{cor:GL:theta}: since $\ad$ is arbitrary, only the restriction
$\mathrm c_x^2\leq p-3$ remains in \eqref{eq:region:expansion}. For a fixed start
$y$ we go through the proof of that theorem, with $\beta$ as in
\eqref{eq:thm:cramer:weak:III:beta}.

\smallskip
\noindent\textit{Step~1: The truncated sum.}
We first check that Corollary~\ref{cor:cramer:truncated:window} holds for the
fixed start. For the blocks $J=\mathcal I_l$ in \eqref{defn:blocks:trunc:1},
\eqref{eq:matrix:interval:coupling} and \eqref{eq:matrix:interval:variance}
give
\begin{align*}
 \|S_{J,m,y}-S_{J,y}\|_3+\|S_{J,m,y}-U_{J,y}\|_3
 \lesssim m^{1/2-\ad}+1\lesssim1.
\end{align*}
Together with $\|S_{J,y}-S_J\|_3\lesssim1$ this verifies the hypothesis of Lemma~\ref{lem:higher:fourier}, with the stationary sum $S_J$. Lemma~\ref{lem:W1:gaussian:two:sided} applies by \eqref{eq:matrix:interval:variance},
so that \eqref{eq:cumulant:gaussian:coupling} holds with the same bound
$O(\log(e+m))$. The estimates for the cumulants under truncation in Lemma~\ref{lem:cumulant:truncation} rest on \eqref{eq:block:tail} and
\eqref{eq:block:tail:moment}, which hold for rows by Lemmas~\ref{lem:fn} and~\ref{lem:integrated:tails}. By \eqref{eq:matrix:interval:variance}, the bound
\eqref{eq:fine:block:variance} becomes
\begin{align*}
 \big|\E\hat S_{n,m,y}^2-n\sigma^2\big|
 \lesssim \sqrt n+nm^{-\ad}+n\rd^{2-p}\lesssim\sqrt n,
\end{align*}
since $\beta\ad>1/2$ and $\beta(p-2)>1$.

\smallskip
\noindent\textit{Step~2: The second truncation.}
The proof of Lemma~\ref{lem:second:truncation} uses, apart from Corollary~\ref{cor:cramer:truncated:window}, only the one-dependence of the blocks, the block
tails \eqref{eq:block:tail} and the three bounds in \eqref{eq:log:preliminary},
which hold by Step~1. Hence \eqref{eq:coarse:comparison} holds for $S_{n,m,y}$.

\smallskip
\noindent\textit{Step~3: Removal of the approximation.}
By \eqref{eq:matrix:interval:coupling}, $\|S_{n,m,y}-S_{n,y}\|_2=o(1)$. Hence, by
\eqref{eq:matrix:interval:variance}, Remark~\ref{rem:randomized:hypotheses} gives the
variance condition of Lemma~\ref{lem:randomized:concentration} for $|I|\geq n/8$.
Steps~2--8 of that proof use only the uniform
bounds on the dependence coefficients, Lemma~\ref{lem:fn} and the independence of
functions of disjoint sets of innovations. They therefore apply without change,
and prove the assertion for both tails.

\smallskip
\noindent\textit{Step~4: Normalization by the actual variance.}
By \eqref{eq:matrix:interval:variance}, the change of the argument in Step~9 of
that proof is now $O(x/\sqrt n)$, which still gives a term of order
$n^{-1/2}x\phi(x)$.
\end{proof}

\begin{proof}[Proof of Theorem~\ref{thm:GL:BE}]
(i) By Corollary~\ref{cor:GL:theta} and \eqref{eq:matrix:interval:variance} with $q=3$,
the centered row $(X_{k,\overline y}-\E X_{k,\overline y})_{k\geq1}$ satisfies
$\Theta_{1/2,3}\lesssim1$ and $|\E S_{I,\overline y}^2-|I|\sigma^2|\lesssim\sqrt{|I|}$,
uniformly in $\overline y$ and $I$. The assertion therefore follows from Lemma~\ref{lem:be:interval}.

(ii) For the stationary start and $p\geq3$, Theorem~\ref{thm:non:uniform} applies
with $r=p$ and $\delta=0$, by Corollary~\ref{cor:GL:theta}. For a fixed start
Lemma~\ref{lem:integrated:tails} does not provide a single random variable $D$ for
all intervals. We therefore argue with a slightly smaller moment order in the
central region, and use the Fuk--Nagaev inequality at the full moment order $p$
outside.

\smallskip
\noindent\textit{Step~1: The tails.}
Let $p>3$, and choose $3<s<p$. For an interval $I$ of length $N$ and
$z\geq\sqrt N$, Lemma~\ref{lem:fn} gives
\begin{align*}
 \P(|S_{I,\overline y}|>z)+\P(|U_{I,\overline y}|>z)
 \lesssim Nz^{-p}+e^{-cz^2/N}.
\end{align*}
For the projection we used \eqref{eq:projection:tail}. Thus
\eqref{eq:nonuniform:outer} holds with
$\P(D_0>t)=1\wedge t^{-p}$, $t>0$, and $\E D_0^s<\infty$.

\smallskip
\noindent\textit{Step~2: The central region.}
We now follow the proof of Theorem~\ref{thm:non:uniform} with $s$ in place of both
$p$ and $r$, and with $\delta=0$. Its Step~1 is replaced by the preceding
step, with the same $D_0$ for every interval. Steps~2--6 use, in addition, only
Lemmas~\ref{lem:W1:gaussian:two:sided} and~\ref{lem:be:interval} on subintervals,
which hold by \eqref{eq:matrix:interval:variance}, and the uniform bounds on the
dependence coefficients. Since the function $B$ in \eqref{eq:nonuniform:main} then
satisfies $B(t)\lesssim t^{-s}$, we obtain, for $|x|\geq1$ and some $d>0$,
\begin{align*}
 \Big|\P\big(S_{n,\overline y}\leq\sigma\sqrt n\,x\big)-\Phi(x)\Big|
 \lesssim n^{-1/2}e^{-dx^2/2}+n^{1-s/2}|x|^{-s}.
\end{align*}
Let $0<\eta<(s-3)/(2(p-s))$. For $1\leq|x|\leq n^\eta$ we have
$n^{1-s/2}|x|^{p-s}\leq n^{1-s/2+\eta(p-s)}\leq n^{-1/2}$, which gives the
assertion in this range. For $|x|\leq1$ we use (i).

\smallskip
\noindent\textit{Step~3: The outer region.}
For $|x|>n^\eta$, the bound of Step~1 for $I=\{1,\ldots,n\}$ gives
\begin{align*}
 \P\big(|S_{n,\overline y}|\geq\sigma\sqrt n\,|x|\big)
       +1-\Phi(|x|)
 \lesssim n^{1-p/2}|x|^{-p}+e^{-cx^2}
 \lesssim n^{-1/2}(1+|x|^p)^{-1},
\end{align*}
which bounds the difference of the two distribution functions in this range. All
estimates are uniform in $\overline y$, and the finitely many small $n$ are covered
by the uniform bound on the moments of order $p$.
\end{proof}

\begin{proof}[Proof of Theorem~\ref{thm:GL:transport}]
\textit{Step~1: The transport cost.}
By Corollary~\ref{cor:GL:theta}, Theorem~\ref{thm:wasserstein:I} applies to the
stationary sequence with $r=p$ and $\delta=0$. It provides a coupling of the
stationary sum $S_n$ with a standard normal $Z$ such that
$\E\Psi_{q,\gamma}(|S_n-\sigma\sqrt n\,Z|)\lesssim1$ for $1\leq q\leq p-2$ and
$0\leq\gamma\leq1$. Given $S_n$, we draw $Z$ according to its conditional law in
this coupling. By \eqref{eq:matrix:interval:coupling},
$\|S_{n,\overline y}-S_n\|_p\lesssim1$ for every $\overline y$. Since
$\Psi_{q,\gamma}(t)\lesssim1+t^p$, the second inequality in
\eqref{eq:cost:domination} gives the required bound for the expected cost. The
bound for the distance follows from \eqref{defn:wasser}, on scaling both variables
by $n^{-1/2}$.

\smallskip
\noindent\textit{Step~2: The coupling in probability.}
For the stationary sum, Steps~1--4 of the proof of Theorem~\ref{thm:coupling:example:I} show that, for every closed set $F\subseteq\R$,
\begin{align}\label{eq:GL:strassen:stationary}
 \P(S_n\in F)\leq\P\big(\sigma\sqrt n\,Z\in F^{12K}\big)+Cn^{-1/2}.
\end{align}
To pass to a fixed start we apply \eqref{eq:randomized:closed} with $W=S_n$,
$D=S_{n,\overline y}-S_n$ and $I=\{\lfloor n/2\rfloor+1,\ldots,n\}$. The hypotheses
of Lemma~\ref{lem:randomized:concentration} hold by Remark~\ref{rem:randomized:hypotheses}, and $\|D\|_2\lesssim1$ by
\eqref{eq:matrix:interval:coupling}. Let $i\in I$. Replacing $\varepsilon_i$ by an
independent copy affects only the increments with indices $j\geq i$. Both before
and after the replacement, the increments at $j$ for the two starts differ by at
most $b_{j,1}$ in $L^1$, and the centering is not affected. Hence
\begin{align*}
 \E|D-D^{(i)}|\leq2\sum_{j\geq i}b_{j,1}\lesssim\varrho^{\,n/2},\qquad i\in I .
\end{align*}
By \eqref{eq:randomized:closed}, and by \eqref{eq:GL:strassen:stationary} for the
closed set $F^{4K}$, we obtain, uniformly in $\overline y$,
\begin{align*}
 \P(S_{n,\overline y}\in F)\leq\P(S_n\in F^{4K})+Cn^{-1/2}
 \leq\P\big(\sigma\sqrt n\,Z\in F^{16K}\big)+C'n^{-1/2}.
\end{align*}
The assertion now follows from Strassen's theorem, as in the proof of Theorem~\ref{thm:coupling:example:I}.
\end{proof}
\begin{proof}[Proof of the remaining assertions of Corollary~\ref{cor:ex:positive:matrix:be}]
We verify \eqref{eq:nonuniform:outer} with a single $D_0$ in $L^p$,
independent of the choice of $I$ and $y$. Let $e_i$, $1\leq i\leq d$,
be the coordinate vectors. Since every column is nonzero, $H_j$ extends
continuously to the closed simplex. Also,
\begin{align*}
 \frac{\|R_j(y)\|}{\|R_{j-1}(y)\|}
 =\sum_{i=1}^d
 \frac{y_i\|R_{j-1}(e_i)\|}{\|R_{j-1}(y)\|}
 \frac{\|R_j(e_i)\|}{\|R_{j-1}(e_i)\|}.
\end{align*}
The weights sum to one since the matrices have nonnegative entries
and we use the $\ell_1$-norm. Hence $H_j(y)$ lies between the smallest and
largest of the $H_j(e_i)$. Put
\begin{align*}
 D=\sum_{j\geq1}\max_{1\leq i,l\leq d}|H_j(e_i)-H_j(e_l)|.
\end{align*}
By Fatou's lemma the bound $b_{j,p}$ extends to the coordinate vectors,
so $\|D\|_p\leq d^2\sum_{j\geq1} b_{j,p}<\infty$ by geometric decay.
Consequently $|S_{I,y}-S_I|\leq D+\E D$, and the absolute difference
of the projections is at most $\E[D+\E D\mid\FF_I]$. For each of these
differences the probability of exceeding $t>0$ is bounded by
\begin{align*}
 \frac2t\E(D+\E D-t/2)_+ .
\end{align*}
This follows from \eqref{eq:projection:tail}. Multiplying by $t^{p-1}$
and integrating gives a finite integral by Tonelli's theorem, since
$\int_0^{2u} t^{p-2}(u-t/2)\,\dd t=2^{p-1}u^p/(p(p-1))$.
Thus we may add this decreasing bound to the tail in
\eqref{eq:integrated:tails} for the stationary sum, evaluating both at
half the threshold and taking the minimum with one. After rescaling
by a fixed constant this gives the required tail for $D_0$.

By \eqref{eq:matrix:interval:variance}, the same argument as for
Theorem~\ref{thm:GL:BE} now gives
\eqref{eq:nonuniform:main} with $r=p$ and $\delta=0$, uniformly on all
intervals. The proof of Theorem~\ref{thm:wasserstein:I} uses only this
bound and the uniform Berry--Esseen estimate of Lemma~\ref{lem:be:interval}.
In particular, $\mathrm W_1(S_{I,y},\sigma\sqrt N\,Z)\lesssim1$
for every $I$. Together with \eqref{eq:matrix:interval:variance} this
gives the comparison for $U_{I,y}$ in the proof of Theorem~\ref{thm:coupling:example:I}. Its applications of Lemma~\ref{lem:randomized:concentration} use the same variance and projection
estimates and the uniform bound on $\Theta_{1/2,3}$. This proves the
first coupling assertion. For $p>3$ the quantile bound follows from the
relative bounds already proved, as in Theorem~\ref{thm:coupling:example:I}.
\end{proof}

\subsection{Linear processes and the doubling map}\label{sec:proofs:linear}

\begin{proof}[Proof of Corollaries~\ref{cor:ex:linear:process:gen:I},
\ref{cor:ex:linear:process:gen:be} and~\ref{cor:ex:linear:process:gen:w}]
We verify the dependence conditions of the respective theorems.
Replacing $\varepsilon_0$ gives $Y_k-Y_k'=A_k(\varepsilon_0-\varepsilon_0')$. H\"older continuity and subadditivity of the power $\beta$ give
\begin{align*}
 |f(Y_k)-f(Y_k')|
 &\leq L\|A_k\|_{\mathrm{op}}^\beta
           \|\varepsilon_0-\varepsilon_0'\|_{\mathds B}^\beta\\
 &\leq L\|A_k\|_{\mathrm{op}}^\beta
       \big(\|\varepsilon_0\|_{\mathds B}^\beta+\|\varepsilon_0'\|_{\mathds B}^\beta\big).
\end{align*}
In the first line, use the triangle inequality in $L^{\beta p}$ if $\beta p\geq1$
and subadditivity of the power $\beta p$ if $\beta p<1$. For the exponential
moment, use independence of $\varepsilon_0$ and $\varepsilon_0'$ in the second line. This gives
\begin{align*}
&\|f(Y_k) - f(Y_k')\|_p \leq 2^{\beta \vee (1/p)} L \|\varepsilon_k\|_{\beta p }^{\beta} \|A_k\|_{\mathrm{op}}^{\beta},\\
&\E e^{v k^{\ad} |f(Y_k) - f(Y_k')|} \leq  \Big(\E e^{L v k^{\ad} \|\varepsilon_k\|_{\mathds{B}}^{\beta} \|A_k\|_{\mathrm{op}}^{\beta}}\Big)^2.
\end{align*}

By \eqref{eq:linear:envelope}, in particular $\sum_{i\geq0}\|A_i\|_{\mathrm{op}}^\beta<\infty$.
To check the marginal moment, use subadditivity again to obtain
\begin{align*}
 \|Y_k\|_{\mathds B}^\beta
 \leq\sum_{i\geq0}\|A_i\|_{\mathrm{op}}^\beta\,
                       \|\varepsilon_{k-i}\|_{\mathds B}^\beta .
\end{align*}
When $\E\|\varepsilon\|_{\mathds B}^\beta<\infty$, the series on the right is
finite almost surely, so the linear series itself converges absolutely.
Taking $L^p$ norms, $p\geq1$, gives
\begin{align*}
 \big\|\|Y_k\|_{\mathds B}^\beta\big\|_p
 \leq\|\varepsilon\|_{\beta p}^\beta\sum_{i\geq0}\|A_i\|_{\mathrm{op}}^\beta,
\end{align*}
including when $\beta p<1$. Taking $\psi_1$ norms gives the same bound with
$\|\varepsilon\|_{\beta p}^\beta$ replaced by $\big\|\|\varepsilon\|_{\mathds B}^\beta\big\|_{\psi_1}$.
Since $|f(y)|\leq|f(0)|+L\|y\|_{\mathds B}^\beta$, this also bounds the
marginal norm of the centered observable. Summing the single-replacement bounds
with the monotone envelope in \eqref{eq:linear:envelope} now gives the assertions.
\end{proof}

\begin{proof}[Proof of Corollary~\ref{cor:ex:linear:process:gen:be:2xmod1}]
Let $U$ be uniform on $[0,1]$ and choose its binary digits $\zeta_0,\zeta_1,\ldots$,
using the terminating expansion at dyadic rationals. These digits are independent
Bernoulli variables with parameter $1/2$, and almost surely
\begin{align*}
 U=\sum_{j\geq0}2^{-j-1}\zeta_j,\qquad
 T^kU=\sum_{j\geq0}2^{-j-1}\zeta_{k+j}.
\end{align*}
See \cite{ibramigov_1967}. To read the orbit in causal order, extend the digits
independently to all integer indices and take i.i.d.\ Bernoulli innovations $\varepsilon_i$.
The stationary process $Y_i=\sum_{j\geq0}2^{-j-1}\varepsilon_{i-j}$ has
$(Y_1,\ldots,Y_n)$ distributed as $(T^nU,\ldots,TU)$, as one sees by setting
$\varepsilon_i=\zeta_{n+1-i}$ for this finite-block comparison. Hence reversal
preserves the sum of $f$ over the orbit.

Apply the causal representation above. Replacing the digit at lag $k$ either leaves
$Y_i$ unchanged or displaces it by $h=2^{-k-1}$. Conditional on that digit, $Y_i$
is uniform with density $2$ on the corresponding half of each binary cell. Pairing
each lower half with its translate by $h$ therefore gives
\begin{align*}
 \|f(Y_i)-f(Y_i^{(k,')})\|_p^p
 \leq 2\int_0^{1-h}|f(x+h)-f(x)|^p\,\dd x\leq 2w_p(f,h)^p .
\end{align*}
By monotonicity of $w_p$ this bounds the monotone envelope as well. For $k\geq1$,
the integral of $t^{-1}|\log t|^{\ad}$ on $[2^{-k-1},2^{-k}]$ is comparable to
$(k+1)^{\ad}$. Bounding $w_p$ by its values at the two endpoints and summing shows
that \eqref{eq_ibra_condi} is equivalent to $\sum_{k\geq1}k^{\ad}w_p(f,2^{-k})<\infty$.
In particular $\Theta_{\ad,p}<\infty$, and the assertions follow from the respective theorems.
\end{proof}

\subsection{Stochastic differential equations}\label{sec:proofs:sde}

\begin{proof}[Proof of Proposition~\ref{prop:sde}]
\textit{Step~1: Exponential moments.}
Let $C$ be the bound for $\|b\|_{\mathrm{HS}}$ in \eqref{ass:sde}, and put
$V(x)=\exp(\lambda\|x\|^2)$ with $\lambda=\gamma/(2C^2)$. Taking $y=0$ in
\eqref{ass:sde} gives $\langle x,a(x)\rangle\leq\|a(0)\|\,\|x\|-\gamma\|x\|^2$. Hence the
generator $\mathcal A$ of \eqref{eq:ex:sde:1} satisfies
\begin{align*}
 \mathcal AV(x)
 &=\lambda V(x)\Big(2\langle x,a(x)\rangle+\|b(x)\|_{\mathrm{HS}}^2
   +2\lambda\|b(x)^{\top}x\|^2\Big)\\
 &\leq\lambda V(x)\Big(2\|a(0)\|\,\|x\|+C^2-\gamma\|x\|^2\Big)
 \leq K-\lambda V(x)
\end{align*}
for some constant $K$, since the last bracket is at most $-1$ outside a ball. By
It\^o's formula and a localization argument, the solution started at $x$ satisfies
\begin{align}\label{eq:sde:lyapunov}
 \E V(Y_{t,x})\leq e^{-\lambda t}V(x)+K/\lambda,\qquad t\geq0 .
\end{align}

\smallskip
\noindent\textit{Step~2: The stationary solution.}
For two solutions driven by the same Brownian motion, It\^o's formula and \eqref{ass:sde} give
\begin{align}\label{eq:sde:contraction}
 \E\|Y_{t,x}-Y_{t,y}\|^2\leq e^{-2\gamma t}\|x-y\|^2 .
\end{align}
We use Brownian path increments indexed by all integers, and let $Y^{(j)}$ be the
solution started from $0$ at time $-j\delta$. For $j<j'$, the solutions $Y^{(j)}$ and
$Y^{(j')}$ are driven by the same increments from time $-j\delta$ on. By
\eqref{eq:sde:contraction} and \eqref{eq:sde:lyapunov}, $\|Y^{(j)}_0-Y^{(j')}_0\|_2\lesssim
e^{-\gamma j\delta}$. Hence $Y^{(j)}_0$ converges in $L^2$ and almost surely to a limit
$Y_0$, which is measurable with respect to the past increments. The solution started
from $Y_0$ is stationary; see also Proposition 3.4 in \cite{jirak:jems}. By Fatou's lemma
and \eqref{eq:sde:lyapunov}, $\E V(Y_0)\leq1+K/\lambda$.

\smallskip
\noindent\textit{Step~3: The dependence coefficients.}
Now replace $\varepsilon_{k-l}$ and condition on the two states at time
$(k-l)\delta$, the end of the replaced increment. Both states have the stationary
marginal. The next $l$ Brownian increments are common to the two solutions and
independent of these states, so the contraction just proved applies for time
$l\delta$. Taking expectations and using $\|x-y\|^2\leq2(\|x\|^2+\|y\|^2)$ gives
\begin{align*}
 \E\big\|Y_{k\delta}-Y_{k\delta}^{(l,')}\big\|_{\R^d}^2
 \leq 4e^{-2\gamma l\delta}\E\|Y_0\|_{\R^d}^2 .
\end{align*}
For $q>2$, choose $0<t<1$ so that $1/q=t/2+(1-t)/(2q)$.
By stationarity, the triangle inequality and Step~2, the $L^{2q}$ norm of the distance
at time $k\delta$ is at most $2\|Y_0\|_{2q}<\infty$.
Interpolating with the $L^2$ bound gives an $L^q$ norm bounded by
$C e^{-\gamma t l\delta}$, uniformly in $k$. Raising to the $q$th power proves
\eqref{eq:sde:Lq}.

\smallskip
\noindent\textit{Step~4: Constant diffusion coefficient.}
If $b$ is constant, the noise cancels in the difference $\Delta_s=Y_s-Y_s^{(l,')}$ for
$s\geq u$, since both solutions are driven by the same increments after time $u$. Thus
$\Delta_s$ is absolutely continuous in $s$, and \eqref{ass:sde} gives
\begin{align*}
 \frac{\dd}{\dd s}\|\Delta_s\|^2
 =2\big\langle\Delta_s,a(Y_s)-a(Y_s^{(l,')})\big\rangle\leq-2\gamma\|\Delta_s\|^2 ,
\end{align*}
which implies \eqref{eq:sde:pathwise}.
\end{proof}

\begin{proof}[Proof of Corollary~\ref{cor:sde:langevin}]
Since $|f(y)|\leq|f(0)|+L\|y\|^\beta$ and $\beta\leq1$, Proposition~\ref{prop:sde} shows
that $X_t$ has a finite exponential moment of every order. Moreover,
$|X_t-X_t^{(l,')}|\leq L\|Y_t-Y_t^{(l,')}\|^\beta$. By \eqref{eq:sde:Lq}, the coefficients
$\theta_{l,p}$ of $(X_{k\delta})$ therefore decay exponentially for every $p\geq1$. This
gives Assumption~\ref{ass_dependence_main_II} with $\alpha_1=\alpha_2=1$, and the
hypotheses of Theorems~\ref{thm:non:uniform} and~\ref{thm:wasserstein:I} for every
$p\geq3$, which is (i). If $b$ is constant, then \eqref{eq:sde:pathwise} gives
$|X_t-X_t^{(l,')}|\leq Le^{-\gamma\beta l\delta}\|Y_u-Y_u^{(l,')}\|^\beta$. The last factor
has the same law for all $l$ and $t$, and a finite $\psi_1$-norm. Hence
$\theta_{l,\psi_1}$ decays exponentially, and Assumption~\ref{ass_dependence_main_I}
holds for every $\ad$. This is (ii).
\end{proof}

\begin{proof}[Proof of Proposition~\ref{prop:hamilton}]
Under \textbf{(i)}--\textbf{(iii)}, Theorem 3.1 and Lemma 3.4 in \cite{wang:hamiltonian:2017:JFA}
give the unique invariant probability and a quadratic exponential moment under this
law. Fix the grid $\delta>0$ and write $D(u)$ for the sum of the two component
distances between the original and coupled solutions at time $u$. If $t=k\delta$,
the resampled innovation ends at $u=(k-l)\delta$. From that time on the two
solutions have identical Brownian increments. Lemma 3.3 in
\cite{wang:hamiltonian:2017:JFA} and equivalence of the contraction norm with
the Euclidean norm give
\begin{align*}
 D(t)\leq C e^{-c(t-u)}D(u)=C e^{-cl\delta}D(u).
\end{align*}
As in the proof of Proposition~\ref{prop:sde}, apply this contraction
from time $-j\delta$ to a solution started at zero and a stationary one.
The $L^2$ distance at time zero is $O(e^{-cj\delta})$ by the second
moment of the invariant law. Thus we may use the stationary solution
generated by the past Brownian increments.
Both states at $u$ have the same stationary law. The triangle inequality and
Cauchy--Schwarz therefore give $\sup_u\E e^{wD(u)}<\infty$ for each fixed $w$,
using the quadratic exponential moment. Since
$\sup_{l\geq1}l^\bd e^{-cl\delta}<\infty$, substitution of
$w=C|v|\sup_l l^\bd e^{-cl\delta}$ proves the claim on the whole grid.
\end{proof}

\begin{proof}[Proof of Corollary~\ref{cor:sde:hamilton}]
Write $Z_k=(X_{k\delta},Y_{k\delta})$ and let $D_l$ be the distance between $Z_k$ and
$Z_k^{(l,')}$, as in Proposition~\ref{prop:hamilton}. Since
$|f(z)|\leq|f(0)|+L\|z\|^\beta$ and $\beta\leq1$, the sub-Gaussian bound of
Proposition~\ref{prop:hamilton} shows that $f(Z_k)$ has a finite exponential moment of
every order. Moreover, $|f(Z_k)-f(Z_k^{(l,')})|\leq LD_l^\beta$, and
$\|D_l^\beta\|_{\psi_1}\lesssim\|D_l\|_{\psi_1}^\beta$ because $u^\beta\leq1+u$ for
$u\geq0$. By Proposition~\ref{prop:hamilton}, $\|D_l\|_{\psi_1}\lesssim l^{-\bd}$ for
every $\bd>0$. Hence $\theta_{l,\psi_1}$ decays faster than any power of $l$, and
Assumption~\ref{ass_dependence_main_I} holds for every $\ad$.
\end{proof}
\subsection{Dynamical systems}\label{sec:proofs:dyn}

\begin{proof}[Proof of Corollary~\ref{cor:dyn:slow}]
For the centered observable, Proposition~\ref{prop:dyn:liverani} gives
$\Theta_{\ad,p}<\infty$ whenever $\beta>1+p(1+\ad)$, by choosing
$\delta>0$ sufficiently small in the bound on $\theta_{l,p}^p$.
For $p\geq3$, take $\delta=0$ in \eqref{eq:nonuniform:condition}.
Then $\Theta_{1/2-1/p,p}<\infty$ if $\beta>3p/2$, whereas
$\Theta_{1/2,r}<\infty$ if $3\leq r<2(\beta-1)/3$.
Choosing $r\leq p$, $r>p-2$, thus gives (i). The first assertion of Theorem~\ref{thm:coupling:example:I} requires $\Theta_{1/2,3}<\infty$, that is $\beta>11/2$, which
is (ii). Finally, since $\varphi$ is bounded, we are free to choose $p$ in (iii). Let
$p=3+c^2$. The condition $\beta>11/2+2c^2$ is equivalent to
$1/2+c^2/(2p)<(\beta-1)/p-1$, and therefore allows us to choose $\ad>1/2+c^2/(2p)$
with $\beta>1+p(1+\ad)$. Then $c^2\leq(p-3)\wedge2p(\ad-1/2)$, and (iii) follows from
Theorem~\ref{thm:cramer:weak:III}.
\end{proof}

\begin{proof}[Proof of Proposition~\ref{prop:dyn:liverani}]
The proof follows \cite{cuny_dedecker_korepanov_merlevede_2019}.
We use $\beta>2$ as in the statement.
Let $T$ be the meeting time of the two copies of the regenerative
Markov chain in Section 3 of that paper, with independent stationary
initial states and common future innovations.
Write $\check X_{k,l}$ for the approximation defined after
Equation (4.2) there, with truncation horizon $l-1$.
Its conditional expectation given $\mathcal E_{k,l-1}$ equals
$X_{k,l-1}$ from \eqref{defn:m:dep}, see Equation (4.7) there.
By the triangle inequality,
\begin{align*}
\|X_k - X_{k,l-1} \|_1 \leq \|X_k - \check{X}_{k,l}\|_1 + \|\check{X}_{k,l} - X_{k,l-1}\|_1.
\end{align*}
By Proposition 3.2 in \cite{cuny_dedecker_korepanov_merlevede_2019}, we obtain for fixed (and sufficiently large) $r > 0$
\begin{align*}
\|X_k - \check{X}_{k,l}\|_1 \lesssim l^{-r/2} + \P(T > l/r).
\end{align*}
For the general statement, the aperiodicity assumption ensures that the associated regenerative Markov chain is aperiodic, as required for the meeting-time estimates below.
It suffices to consider $0<\delta<\beta-2$.
By Proposition 2.2 and Lemma 3.1(a) in
\cite{cuny_dedecker_korepanov_merlevede_2019}, we have
$\E T^{\beta-1-\delta}<\infty$. Put $q=\beta-1-\delta$.
Markov's inequality gives $t^q\P(T>t)\leq\E T^q$ for $t>0$.
Taking $r>2(\beta-1)$ sufficiently large, $l^{-r/2}\leq l^{-q}$
and $\P(T>l/r)\leq r^q l^{-q}\E T^q$, whence
\begin{align*}
\|X_k - \check{X}_{k,l}\|_1 \lesssim l^{-\beta + 1 + \delta}, \quad \delta > 0.
\end{align*}
Following \cite{cuny_dedecker_korepanov_merlevede_2019} (see Equation (4.10)) and using $\P(T > t) \lesssim t^{-\beta + 1 + \delta}$ from above, we have
\begin{align*}
\|\check{X}_{k,l} - X_{k,l-1}\|_1 \lesssim \P(T > l) \lesssim l^{-\beta + 1 + \delta}.
\end{align*}
Since $\|X_k\|_{\infty} \leq C$ and $\|X_{k,l-1}\|_{\infty} \leq C$, we thus obtain
\begin{align*}
\|X_k - X_{k,l-1}\|_p^p \lesssim \|X_k - X_{k,l-1}\|_1 \lesssim l^{-\beta + 1+ \delta}.
\end{align*}
Finally, $X_k,X_k^{(l,')}$ and $X_k^{(l,*)}$ have the same conditional
law given $\mathcal E_{k,l-1}$. Subtracting their common conditional
mean $X_{k,l-1}$ gives
\begin{align*}
 \|X_k-X_k^{(l,')}\|_p\vee\|X_k-X_k^{(l,*)}\|_p
 \leq2\|X_k-X_{k,l-1}\|_p ,
\end{align*}
which proves both assertions.
\end{proof}

\begin{proof}[Proof of Proposition~\ref{prop:dyn:quick}]
In the notation of the proof of Proposition~\ref{prop:dyn:liverani},
the estimates for approximation by a finite number of innovations in
\cite{cuny_quickly_2020} give $\|X_k-X_{k,l-1}\|_1\lesssim e^{-cl^\alpha}$
for $l\geq2$. Thus the preceding conditional comparison gives
$\|X_k-X_k^{(l,')}\|_1\leq2\|X_k-X_{k,l-1}\|_1\lesssim e^{-cl^\alpha}$.
For $l=1$ the left-hand side is bounded by $2\|\varphi\|_\infty$.
\end{proof}

\section{AI statement}\label{sec:ai}

The results, the proof strategies and the underlying ideas were developed and worked out
by the author, with the following exceptions. The counterexamples and the derivation of
the sharp constants for the i.i.d.\ case regarding optimal transport were obtained with
the help of AI, and this also applies to Proposition~\ref{prop:GL:dependence}. AI was also used for spelling,
for writing, and for assessing the correctness of the proofs.

\appendix

\section{Tail probabilities and quantile bounds}\label{sec:appendix}

We use the notation of Section~\ref{sec:proofs:prelim}. The first lemma is a
Fuk--Nagaev inequality for sums over intervals in the two-sided case; we follow the
proof of \cite[Theorem~2(ii), (3.7)--(3.10)]{Wu_fuk_nagaev}. For the transport
problem we need, in addition, a version in which the polynomial term is replaced by
the tail of an integrable random variable. This is the second lemma.

\begin{lem}\label{lem:fn}
Let $(X_k)_{k\in\Z}$ be centered and stationary, $p>2$,
$\ad\geq1/2$ and $\Theta_{\ad,p}<\infty$.
For every finite consecutive interval $I$ of length $N$, $y>0$ and $m\geq1$,
\begin{align*}
 \P(|S_I|\geq y)
 &\lesssim Ny^{-p}+\exp(-cy^2/N),\\
 \P(|S_I-S_{I,m}|\geq y)
 &\lesssim \frac{N}{m^{1+p(\ad-1/2)}y^p}
       +\exp(-c m^{2\ad}y^2/N).
\end{align*}
The constants depend only on $p,\ad$ and $\Theta_{\ad,p}$.
Both estimates hold also for centered rows.
\end{lem}

\begin{lem}\label{lem:integrated:tails}
Let $p>2$, $\delta\geq0$, $\Psi=\Psi_{p,\delta}$ and suppose that
\begin{align}\label{eq:integrated:hypotheses}
 \Theta_{1/2,2}+\theta_{0,\Psi}
 +\sum_{l\geq1}l^{1/2-1/p}\log^{\delta/p}(e+l)\sup_{i\geq l}\theta_{i,\Psi}<\infty .
\end{align}
In particular, \eqref{eq:nonuniform:condition} suffices.
For a centered stationary sequence there is a nonnegative random variable
$D$, $\E\Psi_{p,\delta}(D)<\infty$, such that for every $I$ of length
$N$ and $y\geq\sqrt N$,
\begin{align}\label{eq:integrated:tails}
 \P(|S_I|\geq y)+\P(|U_I|\geq y)
 \leq C\exp(-cy^2/N)+N\P(D>y).
\end{align}
For centered rows satisfying \eqref{eq:integrated:hypotheses} uniformly,
in particular for $S_{I,m}$, the bound for $S_I$ holds with $D$
possibly depending on the interval and the row, but with uniformly
bounded $\E\Psi_{p,\delta}(D)$. These costs are uniformly
integrable if the marginal costs $\Psi_{p,\delta}(|X_k|)$ are uniformly
integrable and the coefficients $\theta_{l,\Psi}$ admit a common
majorant satisfying the summability condition in \eqref{eq:integrated:hypotheses},
with $\Theta_{1/2,2}$ uniformly bounded.
\end{lem}

Both proofs start from the Fuk--Nagaev inequality for martingales, which follows from
\cite[Corollary~2.5]{FAN:Fuk:2017}.

\begin{lem}\label{lem:fn:martingale}
Let $(\xi_i)_{1\leq i\leq n}$ be martingale differences with respect to $(\mathcal F_i)_{0\leq i\leq n}$, and let $p>2$. Assume $\big\|\E[|\xi_i|^p|\mathcal{F}_{i-1}]\big\|_{\infty} < \infty$ for $1 \leq i \leq n$. Then there exists a constant $c_p > 0$, such that for all $x > 0$
\begin{align*}
\P\big(|\xi_1 + \ldots + \xi_n| \geq c_p x \big) \leq 2 e^{-x^2/(2V^2)} + 2U x^{-p},
\end{align*}
where $V^2 = \big\|\sum_{i = 1}^n \E[\xi_i^2|\mathcal{F}_{i-1}]\big\|_{\infty}$ and $U = \big\|\sum_{i = 1}^n \E[|\xi_i|^p|\mathcal{F}_{i-1}]\big\|_{\infty}$.
\end{lem}

\begin{proof}[Proof of Lemma~\ref{lem:fn}]
\textit{Step~1: Independent summands.}
Let $Y_1,Y_2,\ldots$ be finitely many independent centered random variables with
$\sum_i\E Y_i^2\leq v^2$, and put $g(t)=1\wedge t^{p+1}$, $t\geq0$. We show that
\begin{align}\label{eq:integrated:independent}
 \P\Big(\Big|\sum_iY_i\Big|\geq u\Big)
 \leq C\exp(-cu^2/v^2)+C\sum_i\E g(|Y_i|/u),\qquad u>0 .
\end{align}
For $u^2<2v^2$ this is trivial, if $C$ is sufficiently large. Let $u^2\geq2v^2$, and
replace each $Y_i$ by $Y_i\ind_{\{|Y_i|\leq u\}}$. The probability that one of the
summands is changed is at most $\sum_i\P(|Y_i|>u)$, which is bounded by the sum on
the right. The means of the truncated variables add up to at most $v^2/u\leq u/2$ in
absolute value. We center the truncated variables and apply Lemma~\ref{lem:fn:martingale} with $p+1$ in place of $p$, at the threshold $u/2$. The
centering increases the $L^{p+1}$-norms by a factor of at most two, and
$\E|Y_i|^{p+1}\ind_{\{|Y_i|\leq u\}}\leq u^{p+1}\E g(|Y_i|/u)$.

\smallskip
\noindent\textit{Step~2: Decomposition according to the memory.}
For the second assertion we let $r$ run over the values $m,2m,4m,\ldots$, and
put
\begin{align*}
 D_{k,r}=X_{k,2r}-X_{k,r},\qquad
 T_{J,r}=\sum_{k\in J}D_{k,r}
\end{align*}
for intervals $J$. Then $S_I-S_{I,m}=\sum_rT_{I,r}$. For the first assertion we use
the same notation with $m=1$, except that $D_{k,1}=X_{k,2}$; then $S_I=\sum_rT_{I,r}$.
By \eqref{eq:two:sided:shell:sum}, summed over the lags between $r$ and $2r$, and by
\eqref{eq:interval:moment} for $D_{k,1}=X_{k,2}$,
\begin{align}\label{eq:dyadic:increments}
 \|T_{J,r}\|_p\lesssim\sqrt{|J|}\,r^{-\ad}\Theta_{\ad,p}.
\end{align}
For each $r$ we divide $I$ into consecutive intervals $J$ of length $r$, the last one
possibly shorter. The variable $T_{J,r}$ depends only on the innovations at distance
at most $2r$ from $J$. Hence the $T_{J,r}$ belonging to every fifth interval are
independent. This gives five families of independent random variables, and by
\eqref{eq:dyadic:increments} for $p=2$ the variances in each family add up to at most
$CNr^{-2\ad}$.

\smallskip
\noindent\textit{Step~3: The tail bound.}
Fix $0<\kappa<1/p$, and for $r=2^jm$ let $a_j=(1-2^{-\kappa})2^{-j\kappa}/10$, so
that $5\sum_{j\geq0}a_j=1/2$. If the sum in question is at least $y$ in absolute
value, then for some $j$ one of the five families at $r=2^jm$ has a sum of absolute
value at least $a_jy$. By \eqref{eq:integrated:independent} with $u=a_jy$, the
probability of this event is bounded by the sum of
\begin{align}
 C\sum_{j\geq0}\exp(-ca_j^2r^{2\ad}y^2/N)\qquad\text{and}\qquad
 C\sum_{j\geq0}\sum_J\E g\big(|T_{J,r}|/(a_jy)\big).
 \label{eq:dyadic:tails}
\end{align}
In the first sum the exponents increase geometrically in $j$, with ratio
$2^{2(\ad-\kappa)}>1$. If $m^{2\ad}y^2/N\geq1$, the sum is therefore at most
$C\exp(-c'm^{2\ad}y^2/N)$; otherwise the assertion is trivial. In the second sum we
use $g(t)\leq t^p$, \eqref{eq:dyadic:increments} and
$\sum_J|J|^{p/2}\lesssim Nr^{p/2-1}$. Since $\kappa p<1$, it is at most
\begin{align*}
 CNy^{-p}\sum_{j\geq0}a_j^{-p}r^{-1-p(\ad-1/2)}
 \lesssim Ny^{-p}m^{-1-p(\ad-1/2)}.
\end{align*}
Stationarity has not been used, so that the estimates also hold for rows.
\end{proof}

\begin{proof}[Proof of Lemma~\ref{lem:integrated:tails}]
We refine the preceding proof. Instead of bounding the function $g$ by a power, we
keep track of the contribution of each summand, and integrate the resulting tail
bound against $\Psi'$. We use the notation of Step~2 above with $m=1$, so that $r$
runs over the powers of two, and
\begin{align*}
 G(t)=\int_0^t(1\wedge u^p)\,\dd u,\quad t\geq0,\qquad
 b_r=\sup_k\|D_{k,r}\|_\Psi,\qquad d_r=r^{1-1/p}\log^{\delta/p}(e+r)\,b_r.
\end{align*}
The function $G$ is convex, $g\lesssim G$, and $G(t)\asymp t^{p+1}\wedge t$.

\smallskip
\noindent\textit{Step~1: The sequence $(d_r)$ is summable.}
We have $b_1\leq\theta_{0,\Psi}$. For $r\geq2$ we apply \eqref{eq:martingale:norm},
in the version for the $\Psi$-norm, to the martingale differences $\Delta_{k,l}$,
$r<l\leq2r$. This gives
\begin{align*}
 b_r\lesssim\sqrt r\sup_{i\geq r}\theta_{i,\Psi},\qquad
 d_r\lesssim\sum_{r/2\leq l<r}
 l^{1/2-1/p}\log^{\delta/p}(e+l)\sup_{i\geq l}\theta_{i,\Psi},
\end{align*}
and hence $\sum_rd_r<\infty$ by \eqref{eq:integrated:hypotheses}.

\smallskip
\noindent\textit{Step~2: The tail of $T_{I,r}$.}
We apply \eqref{eq:integrated:independent} at $u/5$ to each of the five families of
Step~2 in the preceding proof. By \eqref{eq:dyadic:increments} with $p=2$ and
$\ad=1/2$, the variances in each family add up to at most $CN/r$. Since
$g\lesssim G$ and $G$ is convex, Jensen's inequality on each interval $J$, with the
last one padded by zeros, gives
\begin{align}\label{eq:integrated:block}
 \P(|T_{I,r}|\geq u)
 &\lesssim e^{-cru^2/N}+\sum_J \E G(5|T_{J,r}|/u)\nonumber\\
 &\leq e^{-cru^2/N}+\frac1r\sum_{k\in I}\E G(5r|D_{k,r}|/u).
\end{align}

\smallskip
\noindent\textit{Step~3: The tail of $S_I$.}
Choose weights $w_r=C_0(d_r+r^{-1/4})$ with $\sum_rw_r=1$. If $|S_I|\geq y$, then
$\sum_r(|T_{I,r}|-w_ry/2)_+\geq y/2$. By Markov's inequality and
\eqref{eq:integrated:block}, for $y\geq\sqrt N$,
\begin{align}\label{eq:integrated:site}
 \P(|S_I|\geq y)
 &\leq2\sum_r\int_{w_r/2}^\infty \P(|T_{I,r}|>sy)\,\dd s
 \lesssim e^{-c'y^2/N}+\sum_{k\in I} B_k(y),\nonumber\\
 B_k(y)&=\sum_r\frac1r\int_{w_r/2}^\infty
                 \E G\big(5r|D_{k,r}|/(sy)\big)\,\dd s .
\end{align}
For the Gaussian terms we used that $rw_r^2\gtrsim\sqrt r$. Their sum is therefore
at most
\begin{align*}
 C\sum_r r^{-1/2}\exp(-c\sqrt r\,y^2/N)\lesssim e^{-c'y^2/N}.
\end{align*}

\smallskip
\noindent\textit{Step~4: Integrability of $B_k$.}
We show that
\begin{align}\label{eq:integrated:site:cost}
 \sup_k\int_0^\infty\Psi'(y)B_k(y)\,\dd y
 \lesssim\sum_r d_r^p w_r^{1-p}\lesssim\sum_r d_r<\infty.
\end{align}
For $z>0$ the substitution $t=z/y$ gives
\begin{align*}
 \int_0^\infty\Psi'(y)G(z/y)\,\dd y
 \lesssim\Psi(z)\int_0^\infty t^{-p-1}(1+|\log t|)^\delta G(t)\,\dd t
 \lesssim\Psi(z),
\end{align*}
since $G(t)\asymp t^{p+1}\wedge t$. We apply this with $z=5r|D_{k,r}|/s$. By the
choice of $w_r$, $rb_r/s\lesssim r^{1/p}$ for $s\geq w_r/2$. Using
$\Psi(at)\leq2^\delta a^p\log^\delta(e+a)\Psi(t)$ and the definition of $b_r$, we
get
\begin{align*}
 \E\Psi(5r|D_{k,r}|/s)
 \lesssim \Big(\frac{rb_r}s\Big)^p\log^\delta(e+r),\qquad s\geq w_r/2 .
\end{align*}
Integrating over $s$ and summing over $r$, Tonelli's theorem gives the first bound
in \eqref{eq:integrated:site:cost}. The second holds since $w_r\geq C_0d_r$.

\smallskip
\noindent\textit{Step~5: A bound which does not depend on the interval.}
Only $(X_k)$ is assumed to be stationary, so that $B_k$ may depend on $k$. To remove
this dependence we average \eqref{eq:integrated:site} over the intervals of length
$N$ starting at $1,\ldots,M$, where $M\geq N$. The left-hand side does not depend
on the interval, and each $B_k$ occurs at most $N$ times. Letting $M\to\infty$,
\begin{align*}
 \P(|S_I|\geq y)\lesssim e^{-c'y^2/N}+NH(y),\qquad
 H(y)=\liminf_{M\to\infty}\frac1M\sum_{k=1}^{2M}B_k(y).
\end{align*}
By Fatou's lemma and \eqref{eq:integrated:site:cost},
$\int_0^\infty\Psi'(y)H(y)\,\dd y<\infty$. Moreover, $G(t)\leq G(t/a)\leq a^{-p-1}G(t)$
for $0<a\leq1$, and hence $H(y)\leq H(ay)\leq a^{-p-1}H(y)$. Thus $H$ is nonincreasing
and continuous on $(0,\infty)$.

\smallskip
\noindent\textit{Step~6: The projection, and the choice of $D$.}
By \eqref{eq:projection:tail}, for $y\geq2\sqrt N$,
\begin{align*}
 \P(|U_I|\geq y)
 \lesssim e^{-c''y^2/N}+N\int_{1/2}^\infty H(ty)\,\dd t .
\end{align*}
For $\sqrt N\leq y<2\sqrt N$ the exponential term suffices. The last integral, as a
function of $y$, is integrable against $\Psi'(y)\,\dd y$, since
$t^{-1}\Psi'(v/t)\lesssim t^{-p}\Psi'(v)$ for $t\geq1/2$. We now define the law of $D$
by
\begin{align*}
 \P(D>y)=1\wedge C\Big\{H(y)+\int_{1/2}^\infty H(ty)\,\dd t\Big\},\qquad y>0 .
\end{align*}
Then $\E\Psi(D)<\infty$, and \eqref{eq:integrated:tails} holds. Indeed, where the
minimum is equal to one, $y$ is bounded, and the bound is trivial if the constant
in front of the exponential is sufficiently large.

\smallskip
\noindent\textit{Step~7: Rows and uniform integrability.}
For a centered row we take $H(y)=N^{-1}\sum_{k\in I}B_k(y)$ and
$\P(D>y)=1\wedge CH(y)$ in the bound for $S_I$. Then $\E\Psi(D)$ is bounded
uniformly, by \eqref{eq:integrated:site:cost}. This applies in particular to
$S_{I,m}$, by \eqref{eq:m:dep:weak:coef}.

Suppose now that the hypotheses for uniform integrability hold, and define $b_r$,
$d_r$ and $w_r$ by means of the common majorant. Since $H$ is nonincreasing,
$\Psi(2A)H(2A)\lesssim\int_A^{2A}\Psi'(y)H(y)\,\dd y$, so that it suffices to show
that $\int_A^\infty\Psi'(y)B_k(y)\,\dd y\to0$ as $A\to\infty$, uniformly. We consider
the sum over $r$ and the integral over $s$ in the definition of $B_k$. By
\eqref{eq:integrated:site:cost}, the contribution of large $r$ is small, uniformly.
For fixed $r$, the same is true for the integral over large $s$, by the bound of
order $s^{-p}$ in Step~4. It remains to consider fixed $r$ and $s$ in a compact
subset of $[w_r/2,\infty)$. For bounded $z$, the integral of $\Psi'(y)G(z/y)$ over
$y>A$ tends to zero uniformly as $A\to\infty$. For large values of
$z=5r|D_{k,r}|/s$ we use the bound $C\Psi(z)$ of Step~4 and the uniform integrability
of $\Psi(|D_{k,r}|)$. The latter follows from that of $\Psi(|X_k|)$: uniform
integrability passes to conditional expectations by Jensen's inequality, and to
their differences by $\Psi(2t)\lesssim\Psi(t)$.
\end{proof}

We finally record the following quantile estimate, used in Section~\ref{sec:proof:coupling}. Related results can be found in the literature, see for
instance \cite{mason:zhou:coupling:2012}.

\begin{lem}\label{lem:coupling}
Fix $B>0$. Let $G$ be a distribution function satisfying
$|G(x)-\Phi(x)|\leq K n^{-1/2}(1+x^2)\phi(x)$ for
$|x|\leq(B+1)\sqrt{\log n}$. Then, for all large $n$,
\begin{align*}
 |G^{-1}(\Phi(z))-z|\leq C(1+z^2)/\sqrt n,\qquad |z|\leq B\sqrt{\log n},
\end{align*}
where $G^{-1}(u)=\inf\{x:G(x)\geq u\}$.
\end{lem}

\begin{proof}[Proof of Lemma~\ref{lem:coupling}]
Let $|z|\leq B\sqrt{\log n}$ and $a=C(1+z^2)/\sqrt n$. Then $(1+|z|)a=o(1)$,
uniformly in $z$, so that $\phi(z+v)/\phi(z)=\exp(-zv-v^2/2)=1+o(1)$ for $|v|\leq a$.
In particular, both $\Phi(z+a)-\Phi(z)$ and $\Phi(z)-\Phi(z-a)$ are equal to
$(1+o(1))a\phi(z)$. At the two points $z\pm a$, the hypothesis bounds
$|G-\Phi|$ by $(K+o(1))(1+z^2)\phi(z)/\sqrt n$. For $C>2K+1$ we therefore have
\begin{align*}
 G(z-a)<\Phi(z)<G(z+a)
\end{align*}
for large $n$. By the definition of the generalized inverse,
$z-a\leq G^{-1}(\Phi(z))\leq z+a$. No continuity of $G$ is needed.
\end{proof}

\section{Variance estimates and Gaussian approximation}\label{sec:appendix:double}

\begin{lem}\label{lem:bound:cov}
Grant Assumption~\ref{ass_dependence_main_III} with $\ad \geq 0$ and
$p \geq 2$. Then
\begin{align*}
\sigma^2=\sum_{k\in\Z}\E X_0X_k
\end{align*}
is finite. For every $\ad\geq0$, we have
\begin{align}\label{eq:variance:rate}
\big|\E S_n^2-n\sigma^2\big|
\lesssim n^{(1-\ad)_+}\Theta_{0,2}\Theta_{\ad,2}.
\end{align}
For every consecutive interval $I$, it follows that
\begin{align}\label{eq:interval:variance}
 \big|\E S_{I,m}^2-|I|\sigma^2\big|
 \lesssim |I|m^{-\ad}\Theta_{\ad,2}\Theta_{0,2}
        +|I|^{(1-\ad)_+}\Theta_{\ad,2}\Theta_{0,2}.
\end{align}
\end{lem}

\begin{proof}[Proof of Lemma~\ref{lem:bound:cov}]
Let $\mathcal E_l=\sigma(\varepsilon_k,k\leq l)$ and
\begin{align*}
 \mathcal{P}_l(\cdot) = \E[\cdot|\mathcal{E}_l] -\E[\cdot|\mathcal{E}_{l-1}].
\end{align*}
By the martingale convergence theorem and the triviality of the tail
$\sigma$-algebra, $X_k=\sum_{i\in\Z}\mathcal P_i(X_k)$ in $L^2$. Let $i\ne k$ and
$l=|k-i|$. Since the innovation $\varepsilon_i$ has been replaced in
$X_k^{(l,')}$, we have $\mathcal P_i(X_k^{(l,')})=0$, and therefore
\begin{align*}
 \|\mathcal P_i(X_k)\|_2
 \leq\|X_k-X_k^{(l,')}\|_2\leq\theta_{l,2}.
\end{align*}
For $i=k$ we use $\|\mathcal P_k(X_k)\|_2\leq\|X_k\|_2=\theta_{0,2}$.
By orthogonality and the Cauchy--Schwarz inequality,
\begin{align*}
 |\E X_0X_h|
 \leq\sum_{i\in\Z}\|\mathcal P_i(X_0)\|_2\|\mathcal P_i(X_h)\|_2
 \leq\sum_{i\in\Z}\theta_{|i|,2}\theta_{|h-i|,2}.
\end{align*}
We multiply by $(1+|h|)^\ad\lesssim(1+|i|)^\ad+(1+|h-i|)^\ad$ and sum over $h$. This
gives
\begin{align*}
 \sum_{h\in\Z}(1+|h|)^\ad|\E X_0X_h|
 \lesssim\Theta_{0,2}\Theta_{\ad,2}.
\end{align*}
In particular, the series defining $\sigma^2$ converges absolutely. Since
\begin{align*}
 \E S_n^2-n\sigma^2=-\sum_{h\in\Z}(n\wedge|h|)\,\E X_0X_h
\end{align*}
and $n\wedge|h|\leq n^{(1-\ad)_+}(1+|h|)^\ad$, this proves \eqref{eq:variance:rate}.
Finally, Lemma~\ref{lem:S_nm:approx:Lp} gives
\begin{align*}
 |\E S_{I,m}^2-\E S_I^2|
 \leq\|S_{I,m}-S_I\|_2(\|S_{I,m}\|_2+\|S_I\|_2)
 \lesssim |I|m^{-\ad}\Theta_{\ad,2}\Theta_{0,2},
\end{align*}
and $\E S_I^2=\E S_{|I|}^2$ by stationarity. Together with
\eqref{eq:variance:rate} this proves \eqref{eq:interval:variance}.
\end{proof}

In this proof stationarity is used only for the estimate of $\E S_I^2-|I|\sigma^2$.
For a centered row which satisfies $|\E S_I^2-|I|\sigma^2|\lesssim\sqrt{|I|}$
uniformly in $I$, the last display therefore gives \eqref{eq:interval:variance} with
$\sqrt{|I|}$ in place of $|I|^{(1-\ad)_+}$. We use this convention also for the
variance estimates below. All moment and dependence bounds for a row are understood
to hold uniformly in the indices. We also note that, for $\ad\geq1/2$, the same
estimate holds for the projections: by orthogonality and
\eqref{eq:interval:boundary},
\begin{align}\label{eq:projection:variance}
 \E U_I^2=\E S_I^2-\|S_I-U_I\|_2^2=|I|\sigma^2+O\big(\sqrt{|I|}\big).
\end{align}

Next we give the Gaussian comparison which is used in the proofs of Corollary~\ref{lem:cumulant:gaussian} and Lemma~\ref{lem:be:interval}. For smooth test
functions we use a Lindeberg-type argument along a bisection of the interval. For
the distance $\mathrm W_1$ a logarithmic rate is sufficient for our purposes; here we
use the smoothing argument of Dedecker and Rio \cite{dedecker_rio_mean_2008}.

\begin{lem}\label{lem:W1:gaussian:two:sided}
Let $\Theta_{1/2,3}<\infty$ and $\sigma^2>0$. Suppose that the variables
are centered and $|\E S_I^2-N\sigma^2|\lesssim\sqrt N$ for every
interval $I$ of length $N$, as in Lemma~\ref{lem:bound:cov}. Then, for
$Z$ standard normal and $f\in C^3(\R)$ with bounded first and third
derivatives,
\begin{align}\label{eq:smooth:comparison}
 &\big|\E f(S_I)-\E f(\sigma\sqrt N\,Z)\big|
 +\big|\E f(U_I)-\E f(\sigma\sqrt N\,Z)\big|\nonumber\\
 &\qquad\lesssim\|f'\|_\infty+N\|f'''\|_\infty.
\end{align}
Moreover,
\begin{align}\label{eq:w1:interval}
 \mathrm W_1(S_I,\sigma\sqrt N\,Z)
 +\mathrm W_1(U_I,\sigma\sqrt N\,Z)\lesssim\log(e+N).
\end{align}
\end{lem}

\begin{proof}[Proof of Lemma~\ref{lem:W1:gaussian:two:sided}]
Let $v_I^2=\E U_I^2$, $v_I\geq0$. We first compare $U_I$ with $v_IZ$. Denote by
$d(I)$ the supremum of $|\E f(U_I)-\E f(v_IZ)|$ over all $f\in C^3(\R)$ with
$\|f'''\|_\infty\leq1$. Since $U_I$ and $v_IZ$ have the same first two moments, we
may subtract from $f$ its Taylor polynomial of degree two at zero. Thus we may
assume that
\begin{align}\label{eq:smooth:taylor}
 |f''(x)|\leq|x|,\qquad |f'(x)|\leq x^2/2,\qquad |f(x)|\leq|x|^3/6 .
\end{align}
In particular, $d(I)\lesssim1$ for $N=1$.

\smallskip
\noindent\textit{Step~1: Splitting the interval.}
Let $N\geq2$, and split $I$ into two consecutive intervals $J_1,J_2$ with
$|J_1|=\lfloor N/2\rfloor$. Put
\begin{align*}
 Q=U_{J_1}+U_{J_2},\qquad D=U_I-Q .
\end{align*}
By \eqref{eq:interval:boundary}, $\|D\|_3\lesssim1$. By Taylor's formula and
\eqref{eq:smooth:taylor},
\begin{align*}
 \big|\E f(U_I)-\E f(Q)-\E[Df'(Q)]\big|
 \leq\E\big[D^2(|Q|+|D|)\big]\lesssim\sqrt N .
\end{align*}
To estimate the linear term we decompose $D$ according to the range of dependence.
With $\Delta_{k,j}$ as in Section~\ref{sec:proofs:prelim},
\begin{align*}
 D=\sum_{j\geq1}D_j,\qquad
 D_j=\sum_{i=1,2}\sum_{k\in J_i}
 \big(\E[\Delta_{k,j}\mid\FF_I]-\E[\Delta_{k,j}\mid\FF_{J_i}]\big).
\end{align*}
Since $\Delta_{k,j}$ depends only on the innovations at distance at most $j$ from
$k$, the term with index $k$ vanishes unless $k$ is within $j$ places of the point
where $I$ is split. Hence \eqref{eq:two:sided:shell:sum} gives
$\|D_j\|_3\lesssim\sqrt{j\wedge N}\,\theta_{j,3}$. Moreover, $D_j$ depends only on
the innovations in the last $2j$ places of $J_1$ and the first $2j$ places of $J_2$.
Remove these places from $J_1$ and $J_2$, and let $Q_j$ be the sum of the
projections for the two remaining intervals, where the projection for the empty
interval is zero. Then $Q_j$ is independent of $D_j$, and
$\|Q-Q_j\|_3\lesssim\sqrt{j\wedge N}$ by \eqref{eq:interval:boundary} and
\eqref{eq:interval:moment}. Since $\E D_j=0$, we obtain from
\eqref{eq:smooth:taylor}
\begin{align*}
 |\E[D_j f'(Q)]|
 &=\big|\E\big[D_j\big(f'(Q)-f'(Q_j)\big)\big]\big|\\
 &\leq\|D_j\|_3\|Q-Q_j\|_3(\|Q\|_3+\|Q_j\|_3)
 \lesssim \sqrt N(j\wedge N)\theta_{j,3}.
\end{align*}
In the same way, $|\E[D_jQ]|=|\E[D_j(Q-Q_j)]|\lesssim(j\wedge N)\theta_{j,3}$. Since
$U_{J_1}$ and $U_{J_2}$ are independent, $v_I^2-v_{J_1}^2-v_{J_2}^2=2\E[DQ]+\E D^2$.
Altogether,
\begin{align}\label{eq:smooth:split}
 |\E f(U_I)-\E f(Q)|+\sqrt N\,|v_I^2-v_{J_1}^2-v_{J_2}^2|
 \lesssim\sqrt N\Big(1+\sum_{j\geq1}(j\wedge N)\theta_{j,3}\Big).
\end{align}

\smallskip
\noindent\textit{Step~2: The recursion.}
For the Gaussian variables, $|f'(x)|\leq x^2/2$ gives
\begin{align*}
 \big|\E f(v_IZ)-\E f\big((v_{J_1}^2+v_{J_2}^2)^{1/2}Z\big)\big|
 \lesssim \sqrt N\,|v_I^2-v_{J_1}^2-v_{J_2}^2|,
\end{align*}
since all standard deviations involved are $O(\sqrt N)$. In $\E f(Q)$ we replace
$U_{J_1}$ and $U_{J_2}$, one after the other, by independent centered normal
variables with the same variances. By conditioning on the other summand, this
costs at most $d(J_1)+d(J_2)$. Together with \eqref{eq:smooth:split},
\begin{align*}
 d(I)\leq d(J_1)+d(J_2)+C\sqrt N\Big(1+\sum_{j\geq1}(j\wedge N)\theta_{j,3}\Big).
\end{align*}
We iterate this inequality down to intervals of length one. For each power of two
$r$, the intervals $A$ arising in the bisection with $r\leq|A|<2r$ number at most
$2N/r$, since every point belongs to at most two of them. Since
\begin{align*}
 \sum_{r}r^{-1/2}(j\wedge r)\lesssim\sqrt j,
\end{align*}
with $r$ running over the powers of two, the total cost is $O(N)$. Thus
$d(I)\lesssim N$.

\smallskip
\noindent\textit{Step~3: Proof of \eqref{eq:smooth:comparison}.}
By homogeneity, Step~2 gives $|\E f(U_I)-\E f(v_IZ)|\lesssim N\|f'''\|_\infty$. By
\eqref{eq:projection:variance}, $v_I^2=N\sigma^2+O(\sqrt N)$, so that
$|v_I-\sigma\sqrt N|\lesssim1$. Replacing $v_IZ$ by $\sigma\sqrt N\,Z$, and
$U_I$ by $S_I$, therefore costs $O(\|f'\|_\infty)$.

\smallskip
\noindent\textit{Step~4: Proof of \eqref{eq:w1:interval}.}
Let $f$ be $1$-Lipschitz, and let $J_1,J_2$ be as in Step~1. Replacing $U_I$ by
$U_{J_1}+U_{J_2}$ costs $O(1)$. Next we replace $U_{J_1}$ by
$\sigma\sqrt{|J_1|}\,Z$, independent of $U_{J_2}$, at a cost of at most
$\mathrm W_1(U_{J_1},\sigma\sqrt{|J_1|}\,Z)$. By
\cite[Lemma~2.1]{dedecker_rio_mean_2008}, the function
$g(x)=\E f(x+\sigma\sqrt{|J_1|}\,Z)$ satisfies
\begin{align*}
 \|g'\|_\infty\leq1,\qquad
 \|g'''\|_\infty\leq\frac{\int_\R|\phi''(u)|\,\dd u}{\sigma^2|J_1|}.
\end{align*}
Hence \eqref{eq:smooth:comparison}, applied to $g$ and the interval $J_2$, shows
that replacing $U_{J_2}$ by an independent normal variable with variance
$\sigma^2|J_2|$ costs $O(1)$. Taking the supremum over $f$, we obtain from the
Kantorovich duality \cite{villani2008optimal}
\begin{align*}
 \mathrm W_1(U_I,\sigma\sqrt N\,Z)
 \leq\mathrm W_1(U_{J_1},\sigma\sqrt{|J_1|}\,Z)+C .
\end{align*}
Iterating over the left halves gives
$\mathrm W_1(U_I,\sigma\sqrt N\,Z)\lesssim\log(e+N)$, and the bound for $S_I$ follows
from \eqref{eq:interval:boundary}.
\end{proof}

\section{Comparison of logarithms of moment-generating functions}\label{sec:appendix:heinrich}

In this appendix we prove Lemma~\ref{lem:cum:analytic}. The proof is based on the
factorization of Heinrich \cite[Lemma~3.1, (3.1)--(3.2)]{heinrich:ptrf:1982}, which
expresses the moment-generating function of a sum of one-dependent random variables
as a product of factors close to one.

\begin{proof}[Proof of Lemma~\ref{lem:cum:analytic}]
Put
\begin{align*}
 Y_i=e^{zB_i}-1,\qquad P_{-1}=P_0=1,\qquad P_j=\E\prod_{i=1}^j(1+Y_i),
\end{align*}
so that $P_L=\E e^{z\sum_iB_i}$. We use tildes for the corresponding quantities
defined in terms of the $\widetilde B_i$. The following observation will be used
repeatedly. For one-dependent random variables $V_1,\ldots,V_l$, the
Cauchy--Schwarz inequality, applied to the products over the odd and over the even
indices, gives
\begin{align}\label{eq:heinrich:cs}
 \Big|\E\prod_{i=1}^lV_i\Big|\leq\prod_{i=1}^l\|V_i\|_2 ,
\end{align}
since the variables within each of the two groups are independent. In particular,
$\E\prod_{i\leq j}e^{|zB_i|}<\infty$ for $2b|z|<1$, so that the functions $P_j$ are
analytic on the disk $b|z|\leq c$ if $c<1/2$.

\smallskip
\noindent\textit{Step~1: The recursion.}
Let $f_j=P_j/P_{j-1}$, with $f_0=1$. We expand the product in $P_j$ and collect, for
$1\leq l\leq j$, the terms which contain the last $l$ factors
$Y_{j-l+1},\ldots,Y_j$ but not $Y_{j-l}$. By one-dependence, the remaining factors
of such a term, which have indices at most $j-l-1$, are independent of these $l$
variables. With $b_{j,l}=\E\prod_{i=j-l+1}^jY_i$ we obtain
\begin{align}\label{eq:heinrich:recursion}
 P_j=P_{j-1}+\sum_{l=1}^j b_{j,l}P_{j-l-1},\qquad
 f_j=1+\sum_{l=1}^j b_{j,l}\prod_{i=j-l}^{j-1}f_i^{-1},
\end{align}
provided that the factors $f_i$, $i<j$, do not vanish.

\smallskip
\noindent\textit{Step~2: The factors are close to one.}
Let $u=Cb|z|$. Since $\E B_i=0$, the inequalities $|e^v-1|\leq|v|e^{|v|}$ and
$|e^v-1-v|\leq|v|^2e^{|v|}$ give, for $4c\leq1$ and $C$ sufficiently large,
\begin{align}\label{eq:heinrich:small}
 \|Y_i\|_2\leq |z|\|B_i\|_4\|e^{|zB_i|}\|_4\leq u,\qquad
 |\E Y_i|\leq |z|^2\|B_i\|_4^2\|e^{|zB_i|}\|_2\leq u^2 .
\end{align}
By \eqref{eq:heinrich:cs}, $|b_{j,l}|\leq u^l$, and $|b_{j,1}|\leq u^2$. Suppose
that $|f_i-1|\leq1/2$ for $0\leq i<j$. Then \eqref{eq:heinrich:recursion} yields
\begin{align*}
 |f_j-1|\leq 2u^2+\sum_{l\geq2}(2u)^l\lesssim u^2<1/2,
\end{align*}
if $c$ is sufficiently small. By induction, $|f_j-1|\lesssim u^2$ for all $j$.
Hence $\log P_L=\sum_{j=1}^L\log f_j$ is analytic, with principal logarithms on the
right.

\smallskip
\noindent\textit{Step~3: Comparison of the coefficients.}
Let $\eta_i=b^{-1}\|B_i-\widetilde B_i\|_4$. We have
\begin{align*}
 Y_i-\widetilde Y_i=z(B_i-\widetilde B_i)
  \int_0^1 e^{z(tB_i+(1-t)\widetilde B_i)}\,\dd t .
\end{align*}
By convexity, the bounds used in \eqref{eq:heinrich:small} also hold for
$tB_i+(1-t)\widetilde B_i$. Hence $\|Y_i-\widetilde Y_i\|_2\leq u\eta_i$ by
H\"older's inequality. Since $\E(B_i-\widetilde B_i)=0$, we may subtract one from
the integral before taking the expectation, which gives
$|\E(Y_i-\widetilde Y_i)|\leq u^2\eta_i$. Replacing the factors in $b_{j,l}$ one at
a time and using \eqref{eq:heinrich:cs}, we find
\begin{align}\label{eq:heinrich:coefficients}
 |b_{j,l}-\widetilde b_{j,l}|\leq u^l\sum_{i=j-l+1}^j\eta_i,\qquad
 |b_{j,1}-\widetilde b_{j,1}|\leq u^2\eta_j .
\end{align}
In the bounded case let $\eta_i=b^{-1}\|B_i-\widetilde B_i\|_1$. The integral above
is bounded by $e^{b|z|}$ in absolute value, and differs from one by at most
$b|z|e^{b|z|}$. Thus $\E|Y_i-\widetilde Y_i|\leq u\eta_i$ and
$|\E(Y_i-\widetilde Y_i)|\leq u^2\eta_i$. Since $|Y_i|\leq u$, we again obtain
\eqref{eq:heinrich:coefficients}.

\smallskip
\noindent\textit{Step~4: Comparison of the factors.}
In \eqref{eq:heinrich:recursion} each inverse is bounded by two in absolute value,
and $|f_i^{-1}-\widetilde f_i^{-1}|\leq4|f_i-\widetilde f_i|$. Hence the two
products of $l$ inverses differ by at most
$2^{l+1}\sum_{i=j-l}^{j-1}|f_i-\widetilde f_i|$. We take the difference of the two
recursions and sum over $j$. For given $l$, each index occurs at most $l$ times.
By \eqref{eq:heinrich:coefficients},
\begin{align*}
 \sum_{j=1}^L|f_j-\widetilde f_j|
 &\leq\Big(2u^2+\sum_{l\geq2}l(2u)^l\Big)\sum_{j=1}^L\eta_j
    +2\sum_{l\geq1}l(2u)^l\sum_{j=1}^L|f_j-\widetilde f_j| .
\end{align*}
Choose $c$ so small that $2\sum_{l\geq1}l(2u)^l\leq1/2$. Since the segment between
$f_j$ and $\widetilde f_j$ lies in the disk $|w-1|\leq1/2$, we conclude that
\begin{align*}
 |\log P_L-\log\widetilde P_L|
 \leq2\sum_{j=1}^L|f_j-\widetilde f_j|
 \lesssim u^2\sum_{j=1}^L\eta_j ,
\end{align*}
which is \eqref{eq:log:comparison}.

\smallskip
\noindent\textit{Step~5: Proof of \eqref{eq:log:third:II}.}
Grant \eqref{eq:log:blocks}, and let $|z|\leq2c/\rd$ with $c$ sufficiently small.
Since $\|B_i\|_4\lesssim\sqrt m$, we may now take $u=C\sqrt m\,|z|$ in
\eqref{eq:heinrich:small}. By Step~2, $f_j=1+O(u^2)$, and therefore
$\log f_j=f_j-1+O(u^4)$. In \eqref{eq:heinrich:recursion}, for $l\leq3$ the product
of the inverses is $1+O(u^2)$ and $b_{j,l}=O(u^2)$, whereas the terms with $l\geq4$
are bounded in sum by $\sum_{l\geq4}(2u)^l=O(u^4)$. Consequently,
\begin{align*}
 \log f_j=\sum_{l=1}^{3\wedge j} b_{j,l}+O(u^4).
\end{align*}
Expanding the product in the definition of $b_{j,l}$, $l\leq3$, we obtain a linear
combination of terms $\E e^{zT}$, where $T$ is a sum of at most three blocks. Thus
$\|T\|_8\lesssim\sqrt m$ and $\|T\|_{\psi_1}\lesssim\rd$. By Taylor's formula and
the Cauchy--Schwarz inequality,
\begin{align*}
 \bigg|\E e^{zT}-\sum_{i=0}^3\frac{z^i}{i!}\E T^i\bigg|
 \lesssim |z|^4\|T\|_8^4\|e^{|zT|}\|_2\lesssim m^2|z|^4,
\end{align*}
if $c$ is so small that $2|z|\|T\|_{\psi_1}\leq1$. We sum over $j$ and use
$L\lesssim n/m$. The resulting polynomial of degree three must be the Taylor
polynomial of $K$ at zero, whence
\begin{align*}
 K(z)=\frac{z^2}2\E W^2+\frac{z^3}6\E W^3+O(nm|z|^4),\qquad|z|\leq2c/\rd .
\end{align*}
Let $0<|z|\leq c/\rd$. On the circle of radius $|z|$ about $z$ the remainder is
bounded by $Cnm|z|^4$, and Cauchy's estimate gives
$|K'''(z)-\E W^3|\lesssim nm|z|$. Since $m|z|\leq cm/\rd\leq c$ and
$|\E W^3|\lesssim n$, this proves \eqref{eq:log:third:II}.
\end{proof}

\begin{small}
\bibliography{global,extra}{}
\bibliographystyle{plain}
\end{small}

\end{document}